\documentclass[11pt,a4paper]{article}
\usepackage[margin=24mm,headheight=15pt,headsep=7mm,footskip=12mm]{geometry}
\usepackage[T1]{fontenc}
\usepackage{lmodern,amsmath,amssymb,amsthm,mathtools,microtype,xcolor,etoolbox,mathrsfs,enumitem,bm}
\usepackage[colorlinks=true,citecolor=teal,linkcolor=teal,urlcolor=teal]{hyperref}

\newtheorem{theorem}{Theorem}[section]
\newtheorem{lemma}[theorem]{Lemma}
\newtheorem{proposition}[theorem]{Proposition}
\newtheorem{corollary}[theorem]{Corollary}
\theoremstyle{remark}\newtheorem{remark}[theorem]{Remark}
\numberwithin{equation}{section}
\newcommand{\C}{\mathbb C}
\newcommand{\Q}{\mathbb Q}
\newcommand{\Z}{\mathbb Z}
\newcommand{\PP}{\mathbb P}
\newcommand{\E}{\mathbb E}
\newcommand{\I}{\mathcal I}
\newcommand{\one}{\mathbf 1}
\newcommand{\Rset}{\mathcal R}
\newcommand{\OO}{\mathcal O}
\newcommand{\Nbar}{\overline N}
\newcommand{\ddc}{dd^c}
\DeclareMathOperator{\ord}{ord}
\DeclareMathOperator{\rk}{rk}
\DeclareMathOperator{\supp}{supp}

\allowdisplaybreaks
\newcommand{\tr}{\operatorname{tr}}

\newcommand{\Lie}{\mathcal L}

\newcommand{\Div}{\operatorname{div}}

\newcommand{\chartenergy}{\mathcal E}
\newcommand{\Id}{\operatorname{Id}}

\hypersetup{pdftitle={A sharp second main theorem for entire curves on surfaces},
  pdfsubject={The second main theorem with truncation at level one on smooth complex projective surfaces},
  pdfauthor={Bin Guo, Lei Hou, and Song-Yan Xie},
  pdfkeywords={Nevanlinna theory, second main theorem, truncation at level one,
    entire curves, projective surfaces, holomorphic foliations, jet differentials},
  bookmarksnumbered=true}
\makeatletter

\renewcommand{\subsectionmark}[1]{}
\def\ps@paper{\let\@mkboth\markboth
 \def\@oddhead{\normalfont\footnotesize\itshape\rightmark\hfil
   \normalfont\footnotesize\hyperlink{papercontents}{Contents}\quad\thepage}%
 \let\@evenhead\@oddhead\let\@evenfoot\@empty\let\@oddfoot\@empty}
\renewcommand*\@pnumwidth{2.3em}
\renewcommand*\@tocrmarg{3em}
\makeatother

\newcommand{\RR}{\mathbb R}
\title{A sharp second main theorem for entire curves on surfaces}
\author{Bin Guo, Lei Hou, and Song-Yan Xie}
\date{24 December 2026}
\begin{document}
\maketitle
\begin{abstract}
Let $X$ be a smooth complex projective surface, $D$ a reduced
simple normal crossings divisor and $A$ an ample line bundle.
We prove that for every $\varepsilon>0$ there is a proper algebraic subset
$Z_\varepsilon\supset D$ such that
\[
 T_{K_X+D}(f,r)\le \Nbar_D(f,r)+\varepsilon T_A(f,r)
\]
for every nonconstant entire curve $f:\C\to X$ with image
not contained in $Z_\varepsilon$, outside a set of radii of
finite Lebesgue measure. For a Zariski dense curve the error
is $o(T_A(f,r))$. Each point of $f^{-1}D$ counts once, even
over a crossing. The coefficient one is sharp. No positivity
assumption on $K_X+D$ is needed.

For a Zariski dense curve, failure of the inequality forces a
differential equation. We rescale by area and use a
Poisson sample to account for intersections lost at points of
concentration. On dense limits, positive excess would force
transverse expansion incompatible with the behavior of nearby
leaves. On algebraic limits, the equation controls contact between
branches.

To choose the exceptional set before the map, we prove that all
but finitely many integral curves $C\not\subset D$ of geometric
genus at most one satisfy
\[
 (K_X+D)\cdot C\le 2g(\widetilde C)-2+\#\nu_C^{-1}D
                       +\varepsilon A\cdot C ,
\]
where $\nu_C:\widetilde C\to X$ is the normalization followed by
inclusion. A sequence of exceptions of unbounded degree would
satisfy a common differential equation after passage to a
subsequence. Exact averaging on the normalizations preserves
both degree and reduced counting. This lets us use the dense
case on the limiting maps.
\end{abstract}

\begingroup\small
\par\endgroup

\section{Introduction}\label{sec:claim}

Let $X$ be a smooth projective surface and $D$ a reduced divisor
with simple normal crossings. If $K_X+D$ is big, the logarithmic
Green--Griffiths--Lang theorem for surfaces
\cite[Theorem~1.2]{GHX} implies that every Zariski dense entire
curve in $X$ meets $D$. \emph{How often must it do so?}
We prove a sharp second main theorem in Nevanlinna theory
that bounds the area growth of the curve in terms of the
frequency with which it meets $D$.

On the projective line, Picard's little theorem of 1879 \cite{Pic}
asserts that a nonconstant entire curve $f:\C\to\PP^1$ can omit
at most two points. In his foundational paper of 1925 \cite{Nev},
Nevanlinna introduced a single measure of growth against which
to compare the frequency with which $f$ takes each value.
For a single value $a\in\PP^1$, Jensen's formula gives the
first main theorem
\[
 T(r)=N_a(f,r)+m_a(f,r)+O(1).
\]
The remarkable point is that the characteristic $T(r)$ is
independent of the choice of $a$. The counting function $N_a$,
which counts preimages with multiplicity, and the proximity
function $m_a$ may each vary greatly with $a$, yet their sum
changes by at most a bounded term. If $f$ omits $a$, proximity
alone accounts for $T(r)$ up to $O(1)$.

The much deeper second main
theorem shows how much of $T$ must appear in the count when
several values are considered together. For $q\ge3$ distinct
points $a_1,\ldots,a_q$ one has
\[
 (q-2)T(r)\le\sum_{j=1}^q\Nbar_{a_j}(f,r)+o(T(r))
\]
outside a set of radii of finite Lebesgue measure. Each preimage
counts just once.

In 1929 Shimizu \cite{Shimizu} and Ahlfors \cite{AhlArea}
gave the characteristic its geometric interpretation
\[
 T(r)=\int_1^r\left(\int_{|z|<t}f^*\omega_{\rm FS}\right)
                    \frac{dt}{t}+O(1),
\]
where $\omega_{\rm FS}$ is the area form of the Fubini--Study
metric on $\PP^1$, normalized to have total area one.

Both the coefficient and the truncation have a geometric origin
(see Yamanoi \cite[\S\S4--5]{YamSurvey}). For a holomorphic map
$h:S\to\PP^1$ of degree $d>0$ from a compact Riemann surface,
Riemann--Hurwitz gives
\[
 (q-2)d\le 2g(S)-2+\sum_{j=1}^q\#h^{-1}(a_j).
\]
Indeed, counting a point of multiplicity $e$ just once costs
$e-1$, precisely its contribution to the ramification divisor.
Ahlfors' theory of covering surfaces \cite{AhlCover} extends
this principle to surfaces with boundary. For maps of discs,
normalized spherical area takes the place of degree, and boundary
length controls the error (see Eremenko \cite[\S5]{arerem}).

Regarded as hyperplanes, the points of $\PP^1$ lead to Cartan's
second main theorem \cite{Cartan}. For a linearly nondegenerate
entire curve in $\PP^n$ and $q\ge n+2$ hyperplanes in general
position, the coefficient is $q-n-1$, and the count for each
hyperplane is truncated at $n$.

As a point moves along the curve, its osculating $k$-plane
traces out the $k$th associated curve of Weyl and Weyl \cite{WW}.
Ahlfors
\cite{AhlCurves} proved a second main theorem for these curves.
For a linearly nondegenerate curve in $\PP^n$, Fujimoto
\cite{FujDer} obtained the optimal truncation level $(k+1)(n-k)$
for decomposable hyperplanes in general position. For linearly
degenerate curves, Chen \cite{Chen90} proved a defect relation
with multiplicities counted in full.

When restricted to the linear span of a curve, hyperplanes
in general position may be only in subgeneral position. Combining
Fujimoto's estimates for orders of vanishing \cite{FujDer}
with Nochka's weights \cite{Nochka}, Huynh and Xie \cite{HXW}
retained the optimal truncation for decomposable hyperplanes in
subgeneral position. For $k=0$ their theorem recovers the
Cartan--Nochka theorem.

One can also view Picard's three points as a single divisor of
degree three. Can a smooth hypersurface of high degree play the
same role in $\PP^n$? This is the question behind the logarithmic
form of the Kobayashi hyperbolicity conjecture \cite{Kob}.
It predicts that the complement of a general hypersurface of
sufficiently high degree is hyperbolic. As Zaidenberg
\cite[Theorem~1]{Zaidenberg} showed, a general hypersurface of
degree $2n$ in $\PP^n$ meets some line in just two distinct
points. The complement thus contains a copy of $\C^*$, forcing
the lower bound $d\ge2n+1$.

The compact form of the conjecture predicts that a general
hypersurface of sufficiently high degree in $\PP^n$ is Kobayashi
hyperbolic. By Brody's theorem \cite{Brody}, a smooth projective
hypersurface $H$ is Kobayashi hyperbolic if and only if every
holomorphic map $\C\to H$ is constant. The first case to
consider is that of a nonconstant map whose image has an
algebraic curve as its Zariski closure. By uniformization,
the normalization of this curve has genus zero or one.

Clemens \cite[Theorem~1.1]{Clemens} showed that a very general
hypersurface of degree $d$ in $\PP^n$, $n\ge3$, contains no
immersed rational curves for $d\ge2n-1$ and no immersed elliptic
curves for $d\ge2n$. Ein's results on complete intersections
\cite{Ein} apply to every integral curve on such a hypersurface.
Its geometric genus is at least one for $d\ge2n-1$ and at
least two for $d\ge2n$. For $n\ge4$, Voisin \cite{Voisin}
lowered these two thresholds to $2n-2$ and $2n-1$, respectively.

Clemens' idea of deforming a curve together with the ambient
hypersurface inspired Siu's method of slanted vector fields
\cite[\S2]{SiuAbel}.
To treat arbitrary entire curves, Siu drew on another key idea,
due to Bloch \cite{Bloch}. As Siu explains in \cite[\S1]{SiuAbel},
Bloch constructed jet differentials on surfaces in abelian
varieties and used the logarithmic derivative lemma to show
that they vanish along entire curves. The \emph{fundamental
vanishing theorem for entire curves} \cite{GG,SiuYeung,DemJets}
expresses this principle in general. On a smooth projective
variety, every holomorphic jet differential vanishing along an
ample divisor pulls back to zero under every entire curve.

One equation may admit a Zariski dense solution. Siu
\cite{SiuICM,SiuAbel} obtained further equations by
differentiating a family of jet differentials along
\emph{slanted vector fields} on the vertical jet space of the
universal hypersurface. Each jet lies in a fiber, but the
fields can vary both the jet and the defining polynomial.
Differentiation can lower the order of a zero. On restriction
to a fiber, the vanishing theorem applies again if clearing
the poles still leaves an ample divisor of zeros.

P\u{a}un \cite{Paun} and Rousseau \cite{Rou3} first constructed
such fields for $2$-jets on surfaces and $3$-jets on threefolds,
respectively. In arbitrary dimension $k$, Merker \cite{Merker}
constructed explicit frames on regular vertical $k$-jets with
pole order at most $k^2+2k$. Darondeau \cite{DarFields} obtained
the linear bound $5k-2$, also for logarithmic jets.

Combining Siu's method and Merker's frames with Demailly's
bundles of invariant jet differentials and holomorphic Morse
inequalities \cite{DemJets}, Diverio, Merker and Rousseau
\cite{DMR} proved the Green--Griffiths--Lang
conjecture for general projective hypersurfaces of sufficiently
high degree. Darondeau \cite{Dar} proved the logarithmic analogue
for their complements. In each case a single proper algebraic
subset contains every nonconstant entire curve.

Siu \cite{SiuHyp} proved the Kobayashi conjecture \cite{Kob}
for generic hypersurfaces of sufficiently high degree and their
complements. Brotbek \cite{Brot} proved the compact case using
Wronskians (see also \cite{BDlog} for another proof of the
logarithmic case).

Riedl and Yang \cite{RY} deduced hyperbolicity from a jet
criterion for algebraic degeneracy in higher dimension, at the
cost of a larger degree bound. Each hyperplane section raises
the codimension bound for the projected jet base locus by one.
Combining this argument with non-reductive geometric invariant
theory, B\'erczi and Kirwan \cite{BK} obtained a degree bound
of $O(n^4)$ in the compact case.

On surfaces, the study of entire curves leads naturally to
foliations. Consider a surface $X$ of general type with
$c_1^2>c_2$. Under this hypothesis Bogomolov \cite{Bog} proved
that $X$ contains only finitely many rational and elliptic
curves. The same hypothesis gives a nonzero symmetric
differential vanishing along an ample divisor. Over a general
point of $X$ its vanishing leaves only finitely many possible
tangent directions for an entire curve. If the curve were
Zariski dense, the Zariski closure of its tangent lift would
therefore be a surface $Z\subset\PP(T_X)$ generically finite
over $X$. At a general point of $Z$ the recorded direction
lifts to a line in $T_Z$. These lines define a foliation
tangent to the lifted curve.

For $X$ minimal with $c_1^2>2c_2$, Miyaoka \cite{Miy}
(see \cite[Theorem~2.3]{DEG}) showed that
$\OO_{\PP(T_X)}(1)|_Z$ is big on every irreducible surface $Z$
dominating $X$. Lu and Yau \cite[Theorem~1]{LuYau} used this
positivity to exclude Zariski dense entire curves.

McQuillan's seminal theorem \cite[Theorem~B]{McQ} excludes
Zariski dense entire curves tangent to a foliation on a surface
of general type. It applies directly on a resolution of $Z$,
which is again of general type since it is generically finite
over $X$. This yields algebraic degeneracy under Bogomolov's
original hypothesis \cite[Theorem~0.2]{McQ}.

In Brunella's proof \cite{BrEntire}, after reduction of
singularities, a Nevanlinna current associated with the lift pairs
nonnegatively with the tangent and normal line bundles of
the foliation. Its intersection with the canonical class of
the surface is thus nonpositive, contradicting bigness. Our
higher-order equations may yield higher-rank normal bundles.
We must then control each normal direction.

For surfaces in $\PP^3$, the challenge is to recover a
constraint on tangent directions from differential equations
of higher order. McQuillan \cite{McQ,McQHyp} proved that a
\emph{very general} surface of degree $d\ge36$ in $\PP^3$
is hyperbolic. Demailly and El Goul \cite{DEG} lowered the
bound to $21$ using invariant $2$-jet differentials.
By carrying out Siu's
strategy on vertical $2$-jets, P\u{a}un \cite{Paun} brought
the bound down to $18$ (see also \cite[\S1.3]{HHMX}).
In the logarithmic setting, Rousseau \cite{RouLog} used
vector fields on logarithmic jet spaces to prove hyperbolicity
of the complement of a very general plane curve of degree at
least $14$.

For surfaces in $\PP^3$ of degree $d\ge18$, Xie and Zhao
\cite[Theorem~A]{XZ} strengthened \emph{very general} to
\emph{general}. Hyperbolicity thus holds on a nonempty Zariski
open subset of the parameter space. Following a suggestion of
Siu, Hou, Huynh, Merker and Xie \cite{HHMX} used Grauert's
direct image theorem to construct invariant $2$-jet differentials
varying holomorphically with the surface. Together with the
family criterion of Xie and Zhao \cite[Theorem~B]{XZ}, their
work gives hyperbolicity for general surfaces of degree $17$
\cite[Remark~7.5]{HHMX}.

Cui, Hou, Liu and Xie \cite[Theorem~1.1]{CHLX} proved
hyperbolicity for general surfaces of degrees $15$ and $16$
in $\PP^3$ and for complements of general smooth plane curves
of degree $11$. In both settings they reached the threshold
for positivity of the leading term in Demailly's Riemann--Roch
formula for invariant $2$-jet differentials. To prove the
\emph{Key Vanishing Lemmas} \cite[Lemma~1.2]{CHLX}, they
used symmetries of special hypersurfaces to split linear
systems too large for direct computation into smaller ones
whose ranks they computed in parallel over finite fields.

In our view, no mathematician has had a more enduring influence
on complex hyperbolicity over the past century than Bloch.
He pioneered the use of jet differentials in the study of entire
curves and, with P\'olya \cite{BP}, helped initiate the study of
random polynomials. Nearly a century later, the geometry of
random zeros inspired Guo, Hou and Xie \cite{GHXLow,GHXKob}
to approach hyperbolicity from a new direction.

Their jet method dispenses with jet differentials. If the
exceptional set of equations were too large, it would support
a Frostman measure giving a lower bound for the volume of its
neighborhoods. Finite jets of Brody curves enter the opposite
estimate. How often can the first Taylor coefficients of a
varying equation along an approximating disc all be small at once?

For almost every equation of degree $d$ in $\PP^n$ with respect
to Fubini--Study volume, Guo, Hou and Xie \cite{GHXLow}
proved hyperbolicity of the hypersurface for $d\ge2n-2$ when
$n\ge13$, and of its complement for $d\ge2n+1$ in every
dimension. Both bounds are sharp. In the compact case only
finitely many pairs $(n,d)$ remain between the known obstructions
and the sufficient bounds. For sufficiently large $n$, the
exceptional sets in the respective degree ranges have real
Hausdorff codimensions $2(d-2n+3)$ and $2(d-2n)$
\cite[Theorem~1.1]{GHXKob}. In each case the entire exceptional
locus has exactly the Hausdorff dimension already accounted for
by lines.

The logarithmic Kobayashi conjecture thus has a sharp answer
in every dimension for almost every equation. The natural
next question in Nevanlinna theory is whether one can obtain
a second main theorem. The method of Guo, Hou and Xie does
not yet give such an estimate.

For a general hypersurface $D\subset\PP^n$ of sufficiently
high degree, Darondeau's theorem implies that every Zariski
dense entire curve in $\PP^n$ meets $D$. Huynh, Vu and Xie
\cite{HVX} strengthened this conclusion to a second main
theorem with truncation at one.
Their quantitative form of the logarithmic fundamental vanishing
theorem
\cite[Theorem~3.1]{HVX} gives a lower bound for the reduced
count as soon as one negatively twisted logarithmic jet
differential has nonzero pullback along the curve.
For $n\ge3$, it remains an open problem to obtain such a
second main theorem for hypersurfaces of low degree, in
particular at the sharp hyperbolicity threshold $d=2n+1$.

For surfaces, the weak second main theorem in
\cite[Theorem~1.3]{GHX} already gives a quantitative answer
when $K_X+D$ is big. Along every Zariski dense curve the
reduced count is bounded below by a positive multiple of the
characteristic of an ample line bundle. What is the optimal
bound?

The classical coefficient $q-2$ has an intrinsic meaning.
For a divisor $D$ of $q$ distinct points on $\PP^1$, it is
the degree of $K_{\PP^1}+D$. In 1972 Griffiths
\cite[Problems~C and~D]{Gri72} asked whether the defect
relation for equidimensional maps extends to entire curves.
His conjecture \cite[Conjecture~14.2]{VojNev} predicts the
main term $T_{K_X+D}(f,r)$ when intersections are counted
with multiplicity.

The \emph{Fundamental Conjecture of Entire Curves} discussed
by Noguchi \cite[(0.1)]{Nog05} and by Noguchi and Winkelmann
\cite[\S4.10]{NW} asks for the same main term when each point
of $f^{-1}D$ counts only once. Our main theorem settles this
long-standing conjecture in dimension two. It gives the full
logarithmic canonical term for every Zariski dense entire curve,
without any positivity assumption on $K_X+D$.

Vojta \cite[\S22 and Conjecture~26.7]{VojNev} also formulated
this level-one estimate with a uniform algebraic exceptional
set. We obtain this form as well. For any ample line bundle
$A$ and $\varepsilon>0$, the estimate with error
$\varepsilon T_A$ holds for every nonconstant entire curve
whose image is not contained in a fixed proper algebraic
subset of $X$.

For example, let $D\subset\PP^2$ be a reduced plane curve of
degree $d\ge4$ with simple normal crossings. Since
$K_{\PP^2}+D=\OO(d-3)$, the lower bound for a Zariski dense
curve is $(d-3)T_{\OO(1)}(f,r)$ up to a lower order term.
A tangency of any order and a visit to a crossing each count once.
For each $\varepsilon>0$, the coefficient $d-3-\varepsilon$
works for every nonconstant curve whose image is not contained
in a fixed proper algebraic subset (Corollary~\ref{eps:plane}).

\subsection{Main results}

We use standard notation from Nevanlinna theory
(see \cite{NW,RuBook}). Let $f:\C\to X$ be a holomorphic map
with $f(\C)\not\subset D$ and let $L$ be a line bundle with a
smooth Hermitian metric. We write
\[
 \begin{aligned}
 T_L(f,r)&=\int_1^r\left(\int_{|z|<t}f^*c_1(L)\right)\frac{dt}{t},\\
 \Nbar_D(f,r)&=\int_1^r\#\{z:|z|<t,\ f(z)\in D\}\frac{dt}{t}.
 \end{aligned}
\]
For a fixed divisor, weighting each nonzero preimage by
$\log^+(r/|z|)$ and the origin by $\log r$ changes the count by
$O_f(1)$. We use additive notation for line bundles and write
$\ddc=(i/\pi)\partial\bar\partial$. The choice of smooth metric
affects $T_L$ by $O(1)$. For an ample bundle $A$ we choose
a metric of positive curvature. On the disc of radius $t$,
consider the area swept out by $f$ with multiplicity and the
number of distinct points where $f$ meets $D$. Integrating
both quantities against $dt/t$ gives $T_A$ and $\Nbar_D$,
respectively.

\begin{theorem}[Second main theorem for Zariski dense curves]\label{thm:target}
Let $X$ be a smooth integral complex projective surface, $D$ a reduced
divisor with simple normal crossings, possibly empty, and $A$ an
ample line bundle on $X$. Let $f:\C\to X$ be a Zariski dense
entire curve. Outside a set of radii of finite Lebesgue measure,
\begin{equation}\label{eq:smt-outside}
 T_{K_X+D}(f,r)\le \Nbar_D(f,r)+o\bigl(T_A(f,r)\bigr).
\end{equation}
\end{theorem}

With an arbitrarily small loss in the estimate we can also
allow algebraically degenerate curves. The exceptional set in
$X$ can then be chosen independently of the map, although the
exceptional radii may still depend on it.

\begin{theorem}[Second main theorem with a uniform exceptional set]\label{eps:main}
Let $X,D,A$ be as in Theorem~\ref{thm:target}. For every
$\varepsilon>0$ there is a proper Zariski closed subset
$Z_\varepsilon\supset D$ of $X$, depending only on $X,D,A$ and
$\varepsilon$, such that every nonconstant entire curve
$f:\C\to X$ with $f(\C)\not\subset Z_\varepsilon$ satisfies
\begin{equation}\label{eps:analytic}
 T_{K_X+D}(f,r)\le\Nbar_D(f,r)+\varepsilon T_A(f,r)
\end{equation}
outside a set of radii of finite Lebesgue measure which may depend
on $f$ and $\varepsilon$.
\end{theorem}

To describe the exceptional set, consider a nonconstant
algebraically degenerate curve whose image is not contained
in $D$. Its Zariski closure is a curve $C$ of geometric genus
at most one. The map lifts to the normalization of $C$, where
the classical second main theorem measures the intrinsic
logarithmic degree. How far can this degree fall short of
$(K_X+D)\cdot C$?

\begin{theorem}[Finiteness of exceptional curves]\label{eps:geom}
Let $X,D,A$ be as in Theorem~\ref{thm:target}. For an integral curve
$C\not\subset D$ let $\nu_C:\widetilde C\to X$ be its normalization
followed by inclusion. For every $\theta>0$, all but finitely many
such curves of geometric genus $g_C\le1$ satisfy
\begin{equation}\label{eps:geom-bound}
 (K_X+D)\cdot C\le 2g_C-2+\#\nu_C^{-1}D+\theta A\cdot C .
\end{equation}
The points on $\widetilde C$ are counted without multiplicity.
\end{theorem}

Two branches of $C$ through the same point of $D$ give distinct
marks on $\widetilde C$. Each visit to either mark counts once
on the source. We may take $Z_\varepsilon$ to be $D$ together
with the finitely many curves of genus at most one that violate
\eqref{eps:geom-bound} for $\theta=\varepsilon/2$. The other
half of the error absorbs the remainder for each fixed map.
Section~\ref{eps:intro} also determines the smallest exceptional
set for each version of the estimate.

\begin{corollary}[Plane curves]\label{eps:plane}
Let $D\subset\PP^2$ be a reduced curve of degree $d\ge4$ with
simple normal crossings. Write $T_f(r)=T_{\OO(1)}(f,r)$. For every
$\varepsilon>0$ there is a proper Zariski closed set
$Z_\varepsilon\supset D$ such that every nonconstant entire curve
$f:\C\to\PP^2$ whose image is not contained in $Z_\varepsilon$
satisfies
\[
             (d-3-\varepsilon)T_f(r)\le\Nbar_D(f,r).
\]
For every Zariski dense $f$ one has
\[
             (d-3)T_f(r)\le\Nbar_D(f,r)+o(T_f(r)).
\]
In each case the exceptional set of radii has finite Lebesgue measure
and may depend on $f$.
\end{corollary}

Indeed, take $A=\OO(1)$ and use the induced metric on
$K_{\PP^2}+D=\OO(d-3)$ in Theorems~\ref{eps:main} and~\ref{thm:target}.
In the first estimate the exceptional set of radii may also
depend on $\varepsilon$.

\paragraph{Prescribed radii.}
The logarithmic derivative estimate at radius $r$ uses the
characteristic on a slightly larger disc. We can thus prescribe
the radii in Theorems~\ref{thm:target} and~\ref{eps:main}
as follows. Fix the curve $f$ and suppose that
\[
 \begin{gathered}
 r_i\longrightarrow\infty,\qquad H_i>0,\qquad 0<\epsilon_i\le1,\\
 \log r_i+\log(1/\epsilon_i)=o(H_i),\qquad
 T_A(f,r_i+\epsilon_i)=O(H_i).
 \end{gathered}
\]
For a Zariski dense curve as in Theorem~\ref{thm:target} one has
\begin{equation}\label{eq:target}
 T_{K_X+D}(f,r_i)\le \Nbar_D(f,r_i)+o(H_i).
\end{equation}
For every $\varepsilon>0$, with the same $Z_\varepsilon$ as in
Theorem~\ref{eps:main}, each fixed nonconstant curve $f$ with
$f(\C)\not\subset Z_\varepsilon$ satisfies
\begin{equation}\label{eps:prescribed}
 T_{K_X+D}(f,r_i)\le\Nbar_D(f,r_i)+\varepsilon T_A(f,r_i)+o(H_i).
\end{equation}

\begin{proof}[Deduction of \eqref{eq:smt-outside} from \eqref{eq:target}]
Write $T(r)=T_A(f,r)$. We first check that $T(r)/\log r\to\infty$.
For $k$ large, choose a nonzero section of $A^k$ vanishing at
$h^0(X,A^k)-1$ distinct points of the image. Its pullback is
not identically zero by density. The first main theorem gives
\[
 kT(r)\ge \bigl(h^0(X,A^k)-1\bigr)\log r-O_{f,k}(1).
\]
Let $r$ tend to infinity and then use the quadratic growth of
$h^0(X,A^k)$ in $k$.

If $2^j\le T(r)<2^{j+1}$ and $T(r+1/T(r))>2T(r)$, then $r$ lies
within $2^{-j}$ to the left of the first radius at which $T$
reaches $2^{j+1}$. These intervals have finite total length for
$j\ge0$. On any sequence of remaining radii tending to infinity
we may take $H_i=T(r_i)$ and $\epsilon_i=1/T(r_i)$ in
\eqref{eq:target}.
\end{proof}

\paragraph{Sharpness.}
Take $X=\PP^1\times\PP^1$ and let $D$ be the union of the fibers
of both projections over $0,1,\infty$. The curve
$f(z)=(e^z,e^{iz})$ is Zariski dense, since distinct monomials
give exponentials with distinct exponents $a+ib$. Here
$K_X+D=\OO(1,1)$ and
\[
 f^{-1}D=2\pi i\Z\cup 2\pi\Z.
\]
By Stirling's formula each progression contributes $r/\pi+O(1)$
to the integrated count. They meet only at the origin, which
has weight $\log r$. Subtracting this weight once and computing
the characteristic by angular integration, we obtain
\[
 T_{K_X+D}(f,r)=\frac{2r}{\pi}+O(1),\qquad
 \Nbar_D(f,r)=\frac{2r}{\pi}-\log r+O(1).
\]
Taking $A=\OO(1,1)$ shows that the coefficient of $\Nbar_D$
cannot be decreased. Even with coefficient one, a bounded error
would not suffice.

\subsection{From algebraic degeneracy to a sharp inequality}

To compare the sharp bound with the earlier estimate for
surfaces of log general type, we first recall the exceptional
set in the omission problem. The Green--Griffiths--Lang
conjecture \cite{GG,Lang,LangBook} asks for a proper algebraic
subset containing the images of all nonconstant entire curves
on a projective variety of general type. For a surface pair
$(X,D)$ with $K_X+D$ big, the exceptional curves in
\cite[Theorem~1.2]{GHX} are precisely the finitely many integral
curves $C\not\subset D$ for which
\[
             2g(\widetilde C)-2+\#\nu_C^{-1}(D)\le0,
\]
where $\nu_C:\widetilde C\to X$ is the normalization followed by
inclusion. With empty boundary these are the rational and elliptic
curves.

For the same pair, let $A$ be ample. The weak second main theorem
\cite[Theorem~1.3]{GHX} gives a constant $c=c(X,D,A)>0$
such that
\[
                 c\,T_A(f,r)\le \Nbar_D(f,r)
\]
for every nonconstant entire curve whose image is contained
neither in $D$ nor in the union of the exceptional curves above.
The estimate holds for all sufficiently large radii outside a
set of finite length. It includes algebraically degenerate curves
and even permits omitting one point of $f^{-1}D$ nearest the origin.

When $A=K_X+D$ is ample, Theorem~\ref{thm:target} gives
\[
                 (1-o(1))T_A(f,r)\le \Nbar_D(f,r)
\]
for every dense curve. Theorem~\ref{eps:main} gives the coefficient
$1-\varepsilon$ for all nonconstant curves with image not contained
in $Z_\varepsilon$. Both estimates hold outside a set of radii of
finite Lebesgue measure, which may depend on $f$ and, in the second
case, on $\varepsilon$. On $\PP^1\times\PP^1$ with the six fibers
used above, the curves $y=x^n$ show why $Z_\varepsilon$ must be allowed
to depend on $\varepsilon$ (Section~\ref{eps:intro}).

If $K_X+D$ is big, \eqref{eps:analytic} also recovers a bound
$\Nbar_D\ge cT_A$ outside a possibly larger exceptional set.
For integral curves of genus at most one outside this same set,
\eqref{eps:geom-bound} gives $2g_C-2+\#\nu_C^{-1}D\ge c A\cdot C$
(Corollary~\ref{eps:big}).

\subsection{Comparison with the logarithmic Green--Griffiths--Lang proof}
\label{sec:comparison-ghx}

Our proof and the proof of the logarithmic Green--Griffiths--Lang
theorem lead to the same geometric comparison. The first algebraic
relation among the derivatives of a dense curve defines a
one-dimensional foliation on the closure of a jet lift. Both
proofs compare the growth of a normal vector along a leaf with
the separation of nearby leaves \cite[\S\S19--20]{GHX}. They
differ in how they obtain the equation and the positivity
needed for the comparison.

\paragraph{The first equation.}
In \cite[Proposition~2.4 and \S2.4]{GHX}, bigness of $K_X+D$
provides a negatively twisted logarithmic jet differential.
Its vanishing forces an algebraic relation at some finite order.
Here we start with the excess
\[
                   T_{K_X+D}(f,r)-\Nbar_D(f,r).
\]
Write $y$ locally as a function of $x$ along the curve. If
$dy/dx,d^2y/dx^2,\ldots$ were algebraically independent over
$\C(X)$, the contact estimate of Section~\ref{ct:section} would
bound this difference from above by $o(H_i)$ for the sequences
in \eqref{eq:target}. Each boundary visit costs one
simple pole, even at a crossing. A positive excess on the scale
of $H_i$ therefore forces an equation, even when $K_X+D$ is
not big.

\paragraph{Where the coefficient is lost.}
The local disc estimate \cite[(21.2)]{GHX} already counts each
mark with coefficient one. To control the area $A_K$ outside a
neighborhood of an auxiliary divisor, the proof then uses
\[
              A_K\le\eta A+C_\eta(1+\ell+n),
\]
where $A$ is the disc area, $\ell$ its boundary length and $n$
the number of marks \cite[\S21.3]{GHX}. If this bound fails,
one obtains discs with $\ell+n=o(A)$ and a positive proportion
of their area over $K$. An auxiliary meromorphic coordinate
with poles at the marks then allows Duval's localization theorem
\cite{Duv} to produce discs avoiding the boundary
\cite[Lemma~21.2]{GHX}. Substituting the bound for $A_K$ in
the disc estimate adds a multiple of $n$ to the right-hand side,
so the coefficient of the count is no longer one.

Even on a sequence violating the sharp inequality, the marks
may have positive density. We therefore keep track of them
throughout the rescaling. Poisson sampling separates the losses
at different scales. After averaging over all limits, the
Riemann--Hurwitz formula on the finite-area limits compensates
for these losses (Section~\ref{ar:section}).

\paragraph{Two kinds of limit.}
On dense limits the excess supplies the positive degree needed
for the normal bundle argument. The resulting curvature can
change sign, so Section~\ref{sec:dense} uses its positive mean.
On algebraic limits a new discrepancy appears between the
ambient logarithmic degree and the degree on the normalization.
We add finitely many curves to the boundary and control the
cost on the others by comparing branches
(Sections~\ref{sec:law} and~\ref{sec:choose}).

This auxiliary boundary depends on the limiting distribution.
The exceptional set $Z_\varepsilon$ in Theorem~\ref{eps:main}
must work for all maps. To obtain it we derive a common equation
for a sequence of curves of unbounded degree and average exactly
on their normalizations (Sections~\ref{epsind:section}--\ref{eps:selection}).

\subsection{From arithmetic jets to a second main theorem}

OpenAI's estimates for logarithmic Witt jets
\cite[\S14]{OAIVojta} enter the finiteness theorems for
algebraic curves in \cite[\S2.1]{GHX}. Two ideas from OpenAI's
work on $abc$ and Vojta's conjecture illuminate the two terms
in our inequality.

\paragraph{Why the canonical class appears.}
Demailly \cite[(2.18)--(2.19)]{DemMorse} averaged over jet
orders. Cadorel \cite[Lemma~5.2.8]{Cadorel} used integration
over a simplex for Hasse--Schmidt jets. For Witt jets, OpenAI
showed that the row weights of a typical monomial concentrate
about a common value \cite[proof of Lemma~3.2]{OAIabc},
\cite[Lemma~13.2]{OAIVojta}. Each row corresponds to a line
quotient of a flag in the cotangent bundle. If every row has
weight $M$, each line quotient occurs $M$ times, giving
$K_X^{\otimes M}$ \cite[Proposition~13.3]{OAIVojta}.

In Section~\ref{ct:section} the best basis can vary from place
to place. A trace estimate for the Casimir operator gives a
subspace of asymptotically full dimension on which the row
degrees remain nearly equal in \emph{every} basis
(Lemma~\ref{ct:balanced}). Fix a finite list of bases.
Suppose that at almost every place some basis on the list is
admissible. One auxiliary polynomial and the
product formula bound the integral of the largest admissible
local contribution from this list. Letting the lists increase,
we obtain the nonpositivity of the degree of the stable quotient
by monotone convergence (Proposition~\ref{ct:symbol}).

For an entire curve, Jensen's formula supplies the product
formula. An excess bounded below by a positive multiple of $H_i$
along the prescribed radii forces a differential equation for
a Zariski dense curve (Theorem~\ref{ct:main}). On a compact
normalization the product formula simply says that zeros and
poles have equal total degree. For integral curves
$C_i\not\subset D$ with $a_i=A\cdot C_i\to\infty$ and $g_{C_i}=o(a_i)$,
a positive limit of $((K_X+D)\cdot C_i-\#\nu_{C_i}^{-1}D)/a_i$ yields a
\emph{common} equation on a subsequence
(Proposition~\ref{epsind:reduction}).

\paragraph{Why a crossing counts once.}
In OpenAI's construction of short logarithmic tangent vectors
\cite[\S10]{OAIVojta}, a denominator is allowed in just one
direction at a given prime. An alternating form can therefore
incur its cost only once. The same linear algebra occurs at the
end of the proof of Theorem~\ref{ct:main}. At a crossing $xy=0$, let
$a,b$ be the orders of $x\circ f,y\circ f$ at $z=0$.
A logarithmic form $\alpha\,dx/x+\beta\,dy/y$ along $f$ has
holomorphic contraction with $f'(z)$ precisely when
\[
                      a\alpha(0)+b\beta(0)=0.
\]
This single condition has colength one, whatever the two
orders of contact.

\subsection{The second main theorem in perspective}

What is the best coefficient? How much multiplicity must one
count? Which curves satisfy the same estimate? On the projective
line Nevanlinna's theorem \cite{Nev} settles all three questions
for fixed targets. Even here, retaining truncation at one
when the targets move is subtle, as Yamanoi's theorem on small
functions \cite{YamSmall} shows.

\paragraph{Why Cartan's count stops at $n$.}
By Borel's theorem \cite{Borel}, an entire curve omitting $n+2$
hyperplanes in general position in $\PP^n$ lies in a hyperplane.
In 1933 Cartan \cite{Cartan} made this quantitative. The key to
his truncation is the Wronskian
\[
 W(F)=\det\bigl(F_j^{(i)}\bigr)_{0\le i,j\le n}
\]
of a reduced homogeneous representation $F=(F_0,\ldots,F_n)$.
A linear change of coordinates multiplies $W(F)$ by a nonzero
constant, so we may take the hyperplanes through a given image
point as coordinate hyperplanes. If a coordinate vanishes to
order $h$, every entry in its column vanishes to order at least
$(h-n)_+$. The Wronskian thus accounts for all multiplicity
beyond $n$.

Ahlfors \cite{AhlCurves} gave a geometric proof using the
Pl\"ucker formulas to relate the growth of successive associated
curves. For both proofs see Ru \cite[Chap.~5]{RuBook}.
Even for lines in the plane, two further steps separate
Cartan's count from ours. At a tangency we count the point
once regardless of the order of contact. At a crossing we
count it once even though it lies on two lines.

\paragraph{Ahlfors' covering surfaces.}
In Ahlfors' islands theorem of 1935 \cite{AhlCover}, the
coefficient again comes from the Euler characteristic. Let $A$
and $\ell$ denote the normalized spherical area and boundary
length of a meromorphic map defined near a closed disc.
Over $q\ge3$ spherical discs with pairwise disjoint closures,
at least $(q-2)A-O(\ell)$ components of the inverse image are
relatively compact in the source disc. In Section~\ref{ar:section}
we use this estimate, in the form explained by Eremenko
\cite[\S5]{arerem}, to find inverse branches near a point sampled
by area. Duval's localization theorem \cite{Duv} shows how such
estimates can recover entire curves in a prescribed region.

\paragraph{The logarithmic canonical bundle.}
For a union $D$ of $q$ hyperplanes, $K_{\PP^n}+D=\OO(q-n-1)$.
This interpretation of Cartan's coefficient suggests what to
measure on a projective variety. For maps of maximal rank between
spaces of equal dimension, the canonical class enters through
the Jacobian determinant, as in the value distribution theory
of Stoll \cite{Stoll}, Carlson and Griffiths \cite{CG}, and
Griffiths and King \cite{GK}. On a surface, however, every
holomorphic two-form pulls back to zero along an entire curve.
To recover the canonical class from a single tangent
direction, we use the graph construction in \S\ref{ct:section}
and the conormal forms in \S\ref{sec:dense}.

\paragraph{The number of components and the total degree.}
For a union of hyperplanes in $\PP^n$, the number of components
and the total degree coincide. For a reduced hypersurface $D$
they play different roles. For $q$ components in general
position, the coefficient $q-n-1$ in the second main theorem
of Ru below depends only on $q$. The class
$K_{\PP^n}+D=\OO(d-n-1)$ depends on the total degree $d$.
The problem tends to become harder as either number decreases.

Shiffman \cite[p.~639]{Shi} proposed two bounds on the sum of
the ordinary defects. Eremenko and Sodin \cite[Theorem~1]{ES}
proved the bound $2n$ by potential theory when no component
contains the image. For Zariski dense curves Ru \cite{RuSMT}
proved the bound $n+1$. His second main theorem gives a positive
lower bound as soon as $q\ge n+2$, with each count normalized
by the degree of the corresponding component.

Ru's proof uses the filtration introduced by Corvaja and Zannier
\cite{CZ} in their extension of Schmidt's subspace theorem to
polynomials. Evertse and Ferretti extended the arithmetic theorem
to projective varieties \cite{EFsub}. Their comparison of Hilbert
and Chow weights \cite{EFweights} allowed Ru \cite{RuAnn} to
replace $n+1$ by $\dim V+1$ for dense curves in a smooth
projective variety $V$ and hypersurfaces in general position on $V$.

For an infinite family, the size of the individual defects
carries further information.
Du and Xie \cite[Theorems~1.1 and~1.2]{DuXie}
proved $\sum_j\delta_f(H_j)^{1/3}<\infty$ for hyperplanes in
general position and linearly nondegenerate curves of finite
lower order. This reaches the endpoint in Krutin's estimates
\cite{Krutin} and extends Weitsman's theorem \cite{Weitsman} for
meromorphic functions. They also treated sections by
hypersurfaces of uniformly bounded degree in general position
on a projective variety, assuming that none contains the curve.

\paragraph{The borderline case of $n+1$ components.}
At $q=n+1$ the classical coefficient vanishes. Yet for $d\ge n+2$
and smooth components with simple normal crossings, Noguchi,
Winkelmann and Yamanoi \cite{NWYdeg} proved that a dense curve
cannot omit $D$. The defining equations, raised to a common
degree, give a finite map of the complement onto $(\C^*)^n$.

Chen, Huynh, Sun and Xie \cite[Theorem~1.4]{CHSX} used the
ramification of this map to prove
$\sum_{j=1}^{n+1}\delta_f(D_j)<n+1$ for dense curves.
They assume $d\ge n+2$, general position and transverse
intersection of any $n$ components at smooth points. They
credit Yan \cite[p.~2863]{CHSX} with observing that a
parabolic version of a result of Yan and Chen \cite{YanChen}
gives truncation at one.

Ru and Wang \cite[Corollary~4]{RWdef} used
the greatest common divisor method for $n+1$ transverse
hypersurfaces, not all hyperplanes. Their strict inequality
holds for every nonconstant curve whose image is not contained
in an effectively determined proper algebraic subset. In the
plane they obtained truncation at one. They also treated
slowly moving targets.

\paragraph{Estimates with truncation at one.}
On semi-abelian varieties, Noguchi \cite{NogSemi} used jet
projections to prove algebraic degeneracy for curves omitting a
nonzero effective divisor. Seeking a quantitative form of this
result, Noguchi, Winkelmann and Yamanoi \cite{NWYI} obtained
finite truncation under additional hypotheses. Yamanoi
\cite{YamSMT} proved truncation at one for reduced divisors on
abelian varieties. Noguchi, Winkelmann and Yamanoi \cite{NWYII}
established the semi-abelian case, including estimates for jet
lifts.

The key step in the hypersurface theorem of Huynh, Vu and Xie
\cite[Theorem~3.1]{HVX} is a criterion for an individual curve.
One negatively twisted logarithmic jet differential with nonzero
pullback suffices for a level-one estimate. For a general
hypersurface of high degree, differentiation by slanted vector
fields produces such a differential for each Zariski dense curve.

On surfaces, a differential equation for the curve can itself
lead to the desired inequality. Building on McQuillan's work on
foliations \cite{McQ}, Rousseau \cite[Theorem~6.7 in the author's version]{RouOrb} obtained
the estimate for $K_X+D$ with error $\epsilon T_A$ on surfaces of
log general type when $f$ is Zariski dense and its first logarithmic
lift is algebraically degenerate in $\PP(T_X(-\log D))$.
Hou, Huynh, Merker and Xie
\cite[Theorems~2.6 and~2.7, \S6.5]{HHMX} showed how the
vanishing of suitable invariant logarithmic $2$-jet differentials
along $f$ can force this first-order degeneracy. In the plane
they obtained effective level-one estimates for a general curve of
degree at least $12$ \cite[Theorem~1.9]{HHMX}. Cui, Hou, Liu and Xie
\cite[Theorem~1.3]{CHLX} treated degree $11$. Hou, Wang and Xie
\cite[Theorem~1.3]{HWX} treated general pairs of degrees
$1\le d_1\le d_2$ with $d_1\ge3$, or $d_1=2$ and $d_2\ge5$,
or $d_1=1$ and $d_2\ge8$.

\paragraph{Three conics and the role of invariant $2$-jets.}
Dethloff, Schumacher and Wong \cite{DSW} proved that the
complement of three general conics in $\PP^2$ is hyperbolic.
The difficulty in passing from omission to counting in this
long-standing problem already appears in the search for
first-order jet differentials.

To see the effect of lowering the total degree by one, consider
a simple normal crossings union $D$ of three smooth curves
of degrees $2,2,k$. The bundle $E=\Omega^1_{\PP^2}(\log D)$
satisfies $c_1(E)^2-c_2(E)=k-2$. At $k=2$ the cubic term in
Riemann--Roch for symmetric powers vanishes. Hou, Huynh,
Merker and Xie \cite[Proposition~1.5]{HHMXconics} proved that for
three general conics one has
\[
 H^0\bigl(\PP^2,\operatorname{Sym}^m E\otimes\OO(-t)\bigr)=0
                    \qquad(m,t\ge1).
\]
Thus order two is the first at which a negatively twisted
logarithmic jet differential can enter the proof.

As Hou, Huynh, Merker and Xie \cite[Remark~1.11]{HHMXconics}
point out, their theorem on three conics is the first effective
second main theorem in higher dimension based on
a pair of algebraically independent, negatively twisted invariant
logarithmic $2$-jet differentials.

The distinction from Cartan's method is global. Cartan takes
the Wronskian of a homogeneous representation. For three conics
the authors construct two sections on the second stage of the
logarithmic Demailly--Semple tower and study their common zero
set. In local coordinates off $D$, the Wronskian
$x'y''-y'x''$ still occurs, as it must in every invariant
jet differential of genuine order two on a surface.

The dimension count in \cite[Proposition~5.3]{HHMXconics}
illustrates the method. In the range of twists covered there,
the two sections have common zero set of codimension at least
two off the vertical divisor. A nonzero evaluation gives a
counting estimate. If both vanish along the lift, the latter
lies generically in this common zero set. The second stage has
dimension four. The relevant components therefore project to
a proper subset of the three-dimensional first stage, and the
first lift is algebraically degenerate. The authors handle the
remaining numerical cases by working on the zero divisor of the
first equation or by proving vanishing.

This is how the invariant $2$-jets enter the estimate for three
conics in \cite[Theorem~1.6]{HHMXconics}. The same paper treats
three smooth curves with simple normal crossings when all three
degrees are at least two and one is at least three
\cite[Theorem~1.3]{HHMXconics}.

\paragraph{The exceptional set and Vojta's conjecture.}
In Vojta's dictionary between Diophantine approximation and
value distribution \cite{VojBook}, truncation at one corresponds
to taking the radical in the $abc$ conjecture. Vojta
\cite{VojABC} used this analogy to formulate an $abc$ conjecture
for varieties of arbitrary dimension. This parallel guides the
expositions by Ru \cite{RuBook} and by Noguchi and Winkelmann
\cite[\S9.5]{NW}. See also Cherry and Ye \cite{CY} for the
analytic theory.

For the union of the coordinate
hyperplanes and a reduced hypersurface in general position with
them, Guo and Wang \cite{GWabc} proved the
corresponding $abc$ inequality in the plane under a high
ramification hypothesis over the coordinate lines. Ru and
Wang \cite{RWabc} extended it to projective space, with high
ramification over the coordinate hyperplanes.

For a surface with reduced simple normal crossings boundary and
source $\C$ with the identity projection, Theorem~\ref{eps:main}
gives \cite[Conjecture~26.7(b)]{VojNev}. Indeed, use
$\varepsilon/2$ in \eqref{eps:analytic}. Since $T_A(f,r)\to\infty$
for each nonconstant $f$, the remaining margin absorbs any fixed
additive constant without changing the algebraic exceptional set.
For dense curves Theorem~\ref{thm:target} gives a single exceptional
set of radii for the $o(T_A)$ error. The smaller error in part~(a)
and the case of general ramified covers of $\C$ are not treated here.

The result is new even for four lines in general position in
the projective plane. Cartan's theorem gives truncation at two
for linearly nondegenerate curves. For Zariski dense curves,
Noguchi conjectured that one could truncate at one
(see Huynh \cite[Introduction, (0.0.7)]{HuThesis}).
Duval and Huynh \cite{DH} proved this under the additional
hypothesis that the cluster set lies in an algebraic curve.

For any $q\ge4$ lines in general position in $\PP^2$,
Corollary~\ref{eps:plane} retains Cartan's coefficient $q-3$
for Zariski dense curves and counts each preimage of the union
only once, even over a crossing. With a loss of $\varepsilon$
in the coefficient, the estimate holds for all nonconstant
entire curves whose images are not contained in a fixed proper
algebraic subset.

\subsection{The role of the differential equation}

A first-order equation restricts the tangent direction.
What is the analogue of the tangent lift at higher order?

Green and Griffiths \cite{GG} introduced jet differentials of
arbitrary order. Demailly \cite{DemJets} introduced
\emph{invariant} jet differentials and gave them a geometric
interpretation on the Demailly--Semple tower, building on
Semple's construction \cite{Semple}. At each stage one records
the tangent direction of the preceding lift. Demailly showed
that the tower compactifies regular jets modulo changes of
parameter and identified invariant jet differentials with
the direct images of $\OO_{X_k}(m)$ under the projections
$X_k\to X$.
Thus the vanishing of an invariant differential defines an
equation on the tower, independent of the parametrization.
For existence results see Demailly \cite{DemMorse}, and for
logarithmic jets see Noguchi \cite{NogJets} and Dethloff and Lu
\cite{DL}.
The fundamental vanishing theorem of Green and Griffiths,
Siu and Yeung, and Demailly \cite{GG,SiuYeung,DemJets} explains
why a negative twist is so useful. In \cite[\S2.3]{GHX}, bigness
of $K_X+D$ supplies a negatively twisted logarithmic jet differential,
and an entire curve omitting $D$ satisfies the resulting equation.
At higher order the foliation lives on a higher-dimensional variety.

Failure of the sharp inequality forces a differential equation
without any positivity assumption on $K_X+D$. For a dense curve
$f$, its first equation, of order $m_f$, controls contact between
branches of algebraic limits (\S\S\ref{sec:jets}--\ref{sec:choose}).
If positive excess persists on the dense limits, the same
argument gives a common equation of order $m_{\rm erg}$ on an
ergodic component.

For the uniform exceptional set a third application gives one
equation on a whole subsequence of algebraic curves of unbounded
degree (\S\ref{epsind:section}). These three orders need not
agree. We write $m$ for the order in use.

How much of the reduced count survives rescaling? We address
this question first for a single dense curve, then for a sequence
of algebraic curves (\S\S\ref{eps:intro}--\ref{eps:selection}).

\subsection{Outline of the proof of Theorem~\ref{thm:target}}

A contact of any order gives one simple pole. If $h$ is a local
equation of a boundary component and $h\circ f$ vanishes to
order $a>0$ at $z_0$, then
\[
 \frac{(h\circ f)'}{h\circ f}=\frac{a}{z-z_0}+O(1).
\]
At a crossing, the two principal parts span a single line.
To retain this count we must control the new zeros and poles
introduced by differentiation. We must also account for
intersections lost in a limit or seen at several scales.

Replacing $A$ by a very ample power with its embedding metric
multiplies $T_A$ by a fixed positive factor up to $O(1)$.
We do this in the dense case. If \eqref{eq:target} fails, we
can pass to a subsequence on which
\[
 M_i=T_A(f,r_i)\asymp H_i,\qquad
 \frac{T_{K_X+D}(f,r_i)-\Nbar_D(f,r_i)}{M_i}
       \longrightarrow\eta>0 .
\]
Indeed, on a subsequence we have, for some $c,C>0$,
\[
 cH_i\le T_{K_X+D}(f,r_i)-\Nbar_D(f,r_i)\le C M_i+O(1).
\]
The lower bound expresses failure of the estimate. The upper
bound follows by comparing curvatures. Since
$M_i\le T_A(f,r_i+\epsilon_i)=O(H_i)$, we can normalize by
$M_i$ and pass to a further subsequence.

\paragraph{1. The first differential equation.}
Choose rational functions $x,y$ forming a transcendence basis of
$\C(X)$. Evaluate them along $f$ and write
\[
 y_0=y,\qquad y_{j+1}=\frac{y_j'}{x'},\qquad
 \theta_j=dy_j-y_{j+1}\,dx .
\]
Primes denote differentiation in the source parameter and $d$
the algebraic differential in the field generated by the
coordinates and their derivatives. The contact forms $\theta_j$
annihilate the tangent vector to the lifted curve. The induced derivation on
differentials sends $\theta_j$ to $x'\theta_{j+1}$.

Suppose $y_1,y_2,\ldots$ are algebraically independent over
$\C(X)$. The contact forms then give infinitely many independent
differentials. Filter the differentials by the order of ordinary
derivatives in the source. Differentiation maps each successive
quotient onto the next, so the ranks stabilize at one or two.
For the valuations obtained from Jensen's formula, a stable
quotient has nonpositive degree (Proposition~\ref{ct:symbol}).

To see where the excess enters, let $\mathcal G$ be the saturated
graph of contraction of logarithmic one-forms with the tangent
vector $f'(z)$. In stable rank one, alternation followed by
differentiation maps $\det\mathcal G$ through the contact line
to a stable quotient. In stable rank two, projection to the
cotangent space followed by the symbol isomorphisms gives the
comparison. Both maps preserve integrality, so $\det\mathcal G$
has nonpositive degree.

The determinant of $\mathcal G\to f^*\Omega_X^1(\log D)$ has
a simple zero at each visit to $D$. Even at a crossing the
residue imposes just one condition. Jensen's formula and the
logarithmic derivative estimate give
\[
 T_{\det\mathcal G}(r_i)
    = T_{K_X+D}(f,r_i)-\Nbar_D(f,r_i)+o(H_i),
\]
which proves \eqref{eq:target} in this case
(Theorem~\ref{ct:main}).

At the other extreme, if $y_1$ is algebraic over $\C(X)$, the
Zariski closure of the tangent lift in $\PP(T_X)$ is a surface.
On a suitable smooth model the lift is tangent to a foliation.
The invariant part of the boundary together with the canonical
class of the model contributes no positive excess. The remaining
components contribute at most the reduced count up to $o(H_i)$
(Theorem~\ref{fo:thm:main}).

Positive excess thus forces the first algebraic dependence to
occur at some finite order $m\ge2$. Differentiating the first
equation expresses $y_{m+1}$ and all higher slopes in
$\C(X)(y_1,\ldots,y_m)$. The derivation $(x')^{-1}d/dz$ defines
a foliation by curves on the $(m+1)$-dimensional Zariski closure
of the jet lift.

\paragraph{2. Recovering the count on the jet space.}
The foliation gives a direction. To count visits in the original
parameter $z$ we also need the speed. On the birational model
of Section~\ref{sec:time}, let $\pi:U\to X$ be the projection
and $g$ the lift of $f$. Locally
\[
                         g'=\rho\,V(g),
\]
where $V$ is a primitive generator of the foliation. The factor
$\rho$ measures the change of time. Let $K$ be the dual of the
tangent line of the foliation and $P$ the reduced transverse part
of $\pi^*D$.

The transverse branches on the local charts are disjoint.
Differentiating a local equation of such a branch shows that a
hit at $a$ contributes $1+\ord_a\rho$ to the ordinary counting
function $N_P$. A hit on an invariant branch forces a pole of
$\rho$. This gives the comparison \eqref{eq:diff17}, valid even
over a crossing of $D$,
\[
 -N_\infty(\rho)\le N_P(g,r)-\Nbar_D(f,r)\le N_0(\rho).
\]
Interpolation and logarithmic derivatives control the poles
of $\rho$. A Wronskian formed by differentiating sections along $V$
gives a lower bound for $T_K$, which controls the zeros of $\rho$
by Jensen's formula. The zero and pole counts of $\rho$ and the
proximity to $P$ are $o(M_i)$ at $r_i$. In particular,
Lemma~\ref{lem:time} gives
\[
 T_K(g,r_i)=o(M_i),\qquad
 T_P(g,r_i)=\Nbar_D(f,r_i)+o(M_i).
\]
Thus $\pi^*(K_X+D)-K-P$ accounts for the entire excess $\eta$.
In step~5 the corresponding class will measure transverse growth.

\paragraph{3. What remains after rescaling by area?}
Much of the area of a dense curve may lie near algebraic curves.
Mix the restrictions of $f$ to $|z|<t$, $1\le t\le r_i$, with
measure $dt/t$. Their total area is $M_i$ and their integrated
boundary length is $o(M_i)$. We sample a disc and a point $z$
in it by area, then rescale to speed one at the origin. If $F$
is the speed of $f$, the sampling measure and rescaled map are
\[
 \frac{1}{M_i}\,\frac{dt}{t}\,f^*c_1(A)(z)
 \quad (1\le t\le r_i,\ |z|<t),\qquad
 s\longmapsto f\bigl(z+s/F(z)\bigr).
\]

After passing to a subsequence and coupling the samples,
Theorem~\ref{ar:limits} gives a nonconstant limit on the plane
or the plane minus one point. Almost surely convergence is
smooth off a locally finite set of points of area concentration.
An intersection there may appear only in the limit. Rescaling
again may use area already counted at the first scale.

To compare the scales, we draw a Poisson sample on each finite
disc according to area and use distinct sample points to
represent different concentrations. The resulting estimate
counts each concentration point once, regardless of its mass
(Theorem~\ref{ar:budget}). A limiting map of finite area extends
to a rational map on the sphere. If the domain is the whole
plane, Riemann--Hurwitz leaves an extra unit in the count.
Averaged over the whole distribution, these extra units cover
the losses even on maps of infinite area
(\eqref{ar:finite}--\eqref{ar:removed}).

For a finite-area limit on $\C$, let $d$ be the degree of the
extension onto the normalization of its image, also a sphere.
For $q$ distinct marks there, ramification and the removal of
infinity from the source leave at least
\[
                   dq-(2d-2)-1=d(q-2)+1
\]
distinct preimages in $\C$. A further puncture can cost the last
unit. Each extra unit enters the average divided by the area of
the limiting map.

\paragraph{4. Adding curves to the boundary.}
For a limiting map with image in a curve $C\not\subset D$,
let $e:E_C\to C$ be the normalization. The one-dimensional
estimate accounts, on average, for the logarithmic degree of
$E_C$. The ambient degree differs from it by
\[
 b_D(C)=(K_X+D)\cdot C-\bigl(2g(E_C)-2+\#e^{-1}D\bigr).
\]
Fix a countable algebraically closed field of definition of
$X,D,A$. A curve $C$ not defined over this field is generic
over it in a family sweeping out $X$. Variation in the family
gives $b_D(C)\le0$ (Proposition~\ref{ar:sweep}). It thus suffices
to consider the countable set $\Rset$ of curves defined over
this field, not contained in $D$ and occurring with positive
probability.

A geometric precedent for enlarging the boundary is the second
main theorem of Duval and Huynh \cite{DH}. When the cluster set
of a Zariski dense entire curve lies in an algebraic curve, they
add that curve to the boundary. After resolution, adjunction
brings Ahlfors' theory of covering surfaces into play.

Here the difficulty is to choose finitely many curves and
control the cost on the remaining branches. After resolution,
adjunction identifies the ambient and intrinsic logarithmic
degrees on each added component, with marks from the other
components. The discrepancy vanishes there but may increase
on every curve left out.

For a finite $T\subset\Rset$, resolve the enlarged boundary
$D+\sum_{C\in T} C$ and denote the resulting pair by $(Y,B)$.
Write $G_T$ for the contribution to the normalized excess from
the limiting maps dense in $Y$. Proposition~\ref{prop:add} gives
\begin{equation*}
 \eta\le G_T+
 \sum_{C\in\Rset\setminus T}\beta_C
       \left(b_D(C)+\sum_{u}w_T(u)\gamma_C(u)\right).
\end{equation*}
In step~5 we prove $G_T\le0$ for every fixed $T$. In step~6
we make the sum arbitrarily small by choosing $T$ suitably.

The distribution on $Y$ may depend on $T$, but both $\beta_C$
and $\gamma_C(u)$ are fixed on $X$ before the choice of $T$.
Here $\beta_C$ is the original probability of $C$ divided by
$A\cdot C$. The inner sum runs over points $u$ of $E_C$ above
the added curves. Visits to $u$ away from the original concentration
points, counted with their local multiplicities, offset all
but a fraction $\gamma_C(u)$ of the increase $w_T(u)$ in the
discrepancy. For the countable lists of intersection points we
have the joint bounds \eqref{eq:budgetlaw}
\[
 0\le\gamma_C(u)\le1,\qquad
 \sum_C\beta_C(A\cdot C)\le1,\qquad
 \sum_C\beta_C\sum_u\gamma_C(u)\le2 .
\]

\paragraph{5. Dense limits and transverse expansion.}
Suppose $G_T>0$. To detect this excess on individual curves
at large radii, we pass to the universal covers of the limiting
domains and compare Jensen averages of curvature and of distinct
boundary visits. Proposition~\ref{tr:transfer} gives an ergodic
component on which almost every entire map $v:\C\to Y$ satisfies,
for a fixed ample class $A_Y$,
\[
 \lim_{r\to\infty}
 \frac{T_{K_Y+B}(v,r)-\Nbar_B(v,r)}{T_{A_Y}(v,r)}
       =\lambda_0>0 .
\]
Since the limit holds along all radii, we can repeat steps~1
and~2 with radii chosen separately for each map. In fixed
rational coordinates, ergodicity gives a common first order
of dependence $m_{\rm erg}$ and a common jet closure almost
surely. Averaging the lifts gives a positive closed current
directed by the resulting foliation. The lift of $v$ need not
cover its leaf. For the transverse estimates we therefore pass
to the universal covers of typical leaves.

What does the excess measure on this new jet space? Write $\pi$
for its projection to $Y$, and use $K,P$ as in step~2 for the new
foliation and boundary. With degrees taken against the current,
the time estimate gives
\[
 \deg K=0,\qquad \deg\bigl(\pi^*(K_Y+B)-K-P\bigr)=\lambda_0 .
\]
Contraction of a logarithmic two-form with the field gives
a conormal form. The factor for $P$ cancels its transverse
poles. On the adapted charts we clear the remaining poles by
subtracting $I_{\rm mult}/q$, where $I_{\rm mult}$ is the
invariant part of $\pi^*B$ with multiplicities. We choose a
large prime $q$ after fixing the upper bound $\deg\pi^*B$
for $\deg I_{\rm mult}$. The resulting line still has positive
degree. As in step~1, the form and its first $m_{\rm erg}-1$
Lie derivatives span the conormal space at a general point.
Since $\deg K=0$, their wedge gives positive degree for the
conormal determinant.

Two difficulties remain before we can apply the transverse
comparison of \cite{GHX}. First, the determinant curvature may
change sign. Lemma~\ref{lem:signed16} uses its positive mean
to bound the order of area growth by one. Second, concentration
near the zeros of the field must be controlled without assuming
bigness. The formal flow produces sections with a fixed twist
(Lemma~\ref{dense:twist}), giving the estimate at the zeros in
Theorem~\ref{pwr:main}.

We transport a complete flag of normal subspaces along the leaves.
The conormal forms give positive slopes for the successive
quotients of a suitably chosen flag (Corollary~\ref{asim:main}).
On a typical covering plane, disc area grows linearly and the
rescaled area measures converge to a measure supported on finitely
many rays \cite[Theorems~14.1 and~16.1]{GHX}. We verify the
hypotheses of the comparison in Appendix~\ref{app:comparison}.

The determinant controls the sum of the slopes. For their
minimum we need the first conormal form. If it vanished
identically on the first line of the parallel flag with
nondecreasing slopes, so would all its Lie derivatives, contrary
to their generic independence. Jensen's formula on this line
therefore gives a positive lower bound for the least slope.

For a nonzero parallel normal vector $x(z)$ on this plane, put
\[
 L_x(r)=\frac1{2\pi}\int_0^{2\pi}
       \log^+\frac{\|x(re^{i\theta})\|}{\|x(0)\|}\,d\theta .
\]
By Jensen's formula, the positive slopes and linear area growth
give $\liminf_{r\to\infty}L_x(r)/r>0$ for \emph{every} nonzero
parallel normal vector. In the sectors between the rays, however,
comparison with nearby leaves yields \emph{one} nonzero direction
for which $L_x(2^n)=o(2^n)$. The crucial point is that the same
sequence of secants gives this direction in every sector
\cite[Proposition~19.3 and \S20.1]{GHX}. The two estimates
contradict each other \cite[Theorem~20.1]{GHX}, ruling out a
positive contribution from dense limits
(Proposition~\ref{prop:dense}).

\paragraph{6. How to choose the finite set of curves.}
We return to the original distribution on $X$. Enlarging $T$
reduces the mass left out but can increase $w_T(u)$. For a
branch at $u$ of an unselected curve $C$, let $q_{C'}(C,u)$
be its largest order of agreement with a branch of $C'$,
measured in a primitive parameter of the branch of $C$.
Take this order to be zero if $C'$ misses the point.
The blowup calculation \eqref{eq:branch} gives
\[
                   w_T(u)\le3\max_{C'\in T}q_{C'}(C,u).
\]
Only the largest contact enters, even when many selected curves
pass through the point.

To bound this maximum, return to the equation of order $m_f$.
Its relations persist on the limiting jets. Section~\ref{sec:jets}
groups the curves into finitely many families. The last has
bounded degree. Each earlier family satisfies a common equation,
possibly of lower order.

Choose a rational coordinate $x$ adapted to all intersections
under consideration. For two distinct branches of the same
nonterminal family through $p$, write $t=x-x(p)=v^\mu$ in a
primitive parameter $v$ of the first branch. Choose Puiseux
determinations in $t$ agreeing as far as possible. If they
first differ at exponent $z$, the contact order in $v$ is
$\mu z$. Above the local threshold the branches share the same
initial polynomial of the linearized equation. Subtracting
their equations shows that $z$ is a rational root of this
polynomial (\S\ref{sec:choose}).

At points visited by a typical limiting map we can bound these
roots even if the leading coefficient disappears under
specialization. In the first and second transverse variations
we test the coefficient of the highest derivative that survives
in the source parameter. With $L$ copies of the system we form
two determinants from polynomials centered at a variable source
point. Their quotient multiplies the winding number of this
coefficient by $L^2$, while the bounds on the normalized zero
counts grow only linearly in $L$ (Lemma~\ref{lem:cost} and
\eqref{eq:windquot}). Pass to the local limit at fixed $L$. By \eqref{eq:window}
the expected zero counts on a fixed window, with an area
bound on the triple disc, are summable over dyadic $L$
after division by $L^2$. Hence the winding vanishes almost
surely. At each visit both limiting scalar equations admit
full bases of meromorphic solution germs in the source
parameter (Lemma~\ref{lem:collision}).
Even at ramified visits, the residue bound on a finite chart
controls the rational roots (Lemma~\ref{lem:visit} and
\S\ref{sec:choose}).

A rational root can exceed the local threshold
\eqref{eq:threshold} in absolute value only at an omitted point.
There are at most two such points on each normalization.
At each such branch multiply the largest absolute value
of a rational root by the least common multiple of $\mu$
and the reduced denominators of all rational roots, as in
\eqref{eq:tors}. Branches of the same family agreeing beyond
the threshold have the same value.

In this family select all curves with no value above a fixed
cutoff. The selection may still be infinite. If an unselected
curve agrees beyond the threshold with a selected one, its
value at the contact is at most the cutoff. Its exclusion
must be due to a \emph{second} omitted point.

The normalization is then rational. The extra cost arises only
when the cutoff separates the two values. If both ends are
regular singular, pairing the residues bounds the difference
of the maximal absolute rational exponents in primitive
parameters by $O(A\cdot C)$. Their ratio equals that of the two
values. Averaging over a logarithmic range of cutoffs makes the
error small (\eqref{eq:pair} and~\eqref{eq:tonelli18}). If one end is irregular, Taylor determinants give
\eqref{eq:tailirr} for the largest positive rational exponent
at either end in primitive units, with zero as the default.
This suffices since the first differing exponent is positive.

Truncate the selection to a finite set before passing to the
next family. By \eqref{eq:fixedcost}, comparison with the curves
already chosen costs at most their total degree times the degree
of the later curve. In the reverse direction the separating
polynomial in \eqref{eq:separator} rules out contact above the
threshold on the earlier branch.
By Proposition~\ref{prop:finite18} and the branch bound, for any
$\epsilon>0$ we can choose a finite $T$ such that
\[
 \sum_{C\in\Rset\setminus T}\beta_C
 \left(|b_D(C)|+\sum_u w_T(u)\gamma_C(u)\right)<3\epsilon .
\]
Only now do we resolve the boundary and take a lifted distribution.
Steps~4 and~5 give $\eta\le G_T+3\epsilon\le3\epsilon$, a
contradiction for $\epsilon<\eta/3$.

\subsection{From a fixed curve to a uniform exceptional set}

The auxiliary boundary in step~6 depends on the limiting
distribution. The exceptional set $Z_\varepsilon$ must be
chosen before the map.

Fix an integral curve $C\not\subset D$ of geometric genus
$g_C\le1$. Write $a_C=A\cdot C$, $d_C=(K_X+D)\cdot C$ and
$q_C=\#\nu_C^{-1}D$. Put $\delta_C=\max(0,2g_C-2+q_C)$.
For a nonconstant entire map into $C$, measure growth in units
of $T_A(f,r)/a_C$. The characteristic of $K_X+D$ has leading
coefficient $d_C$. The one-dimensional second main theorem on
the normalization gives the lower bound $\delta_C$ for the
reduced count, attained to leading order by a suitable map.
Thus, up to lower order terms, the least nonnegative coefficient
of $T_A$ that works for all such maps is
\[
             \lambda_C=\frac{\max(0,d_C-\delta_C)}{a_C}
\]
(Proposition~\ref{eps:sharp}). Curves with $\lambda_C>\varepsilon$
must be excluded. At equality the choice of metrics can matter
(Proposition~\ref{eps:equality}). For Theorem~\ref{eps:main} we
use \eqref{eps:geom-bound} with $\theta=\varepsilon/2$, leaving
room for the error on each curve.

Take again the six fibers on $\PP^1\times\PP^1$ and
$A=\OO(1,1)$. The marks on the normalization of
$C_n=\{y=x^n\}$ are $0,\infty$ and the $n$th roots of unity.
These $n+2$ marks give logarithmic degree $n$, one less than
the ambient degree $n+1$. Thus $\lambda_{C_n}=1/(n+1)$.
Each $C_n$ must be excluded for some $\varepsilon$, yet for
fixed $\varepsilon>0$ only finitely many have
$\lambda_{C_n}>\varepsilon$.

If infinitely many curves of bounded $a_C$ violated the geometric
inequality, they would give a moving family with the same
numerical data, contrary to $b_D(C)\le0$ from step~4.
Since $2g_C-2$ is bounded and $|d_C|+q_C=O(a_C)$, it remains
to rule out a sequence of distinct rational or elliptic curves
with
\[
 a_i=A\cdot C_i\longrightarrow\infty,\qquad
 \frac{(K_X+D)\cdot C_i-\#\nu_{C_i}^{-1}D}{a_i}\longrightarrow\eta>0 .
\]
Both the differential equation and the bounded term in the
first main theorem may now vary with $i$.

\paragraph{One differential equation for the sequence.}
In Section~\ref{epsind:section} we pass to a subsequence on which
each fixed differential identity either holds eventually or fails
eventually. Orders of rational functions on the normalizations,
weighted by $1/a_i$, give the product formula needed in step~1.
An equation of order one would put the lifted curves in fibers
of a fixed pencil and hence bound their degrees. We thus obtain
a common equation of order at least two. For the Wronskian of
step~2 we now take sections on $X$ itself. For fixed $b$ a divisor
in $|bA|$ cannot contain $C_i$ once $a_i>bA^2$, so the restrictions
of a basis to $C_i$ remain linearly independent for all large $i$
(Section~\ref{epstime:sec}).

\paragraph{Why average on the normalization?}
Write $d_i=d_{C_i}$ and $q_i=q_{C_i}$. In \S\ref{epslaw:section}
we vary the common boundary of two complementary discs on the
sphere or average translates of a disc on the covering plane of
a torus, counting every sheet. Both procedures integrate area
forms and point masses exactly (Lemma~\ref{epslaw:sampling}).
When we enlarge the boundary and resolve it, the correction
divisor $J$ contributes its full degree $j_i$ on the lifted
normalization to both the ambient degree and the count.
The normalized excess is unchanged,
\[
    \frac{(d_i+j_i)-(q_i+j_i)}{a_i}=\frac{d_i-q_i}{a_i}.
\]
Here $q_i$ counts each original mark once. Only the auxiliary
divisor is counted with multiplicities. No map-dependent error
enters this identity. If dense limits contributed positive
excess, Proposition~\ref{tr:transfer} would give a \emph{single}
dense entire curve contradicting Theorem~\ref{thm:target} on
the resolved surface.

For the remaining limits we form the centered determinants of
step~6 on the compact normalizations (\S\ref{eps:selection}).
After division by $a_i$ and passage to the limit, their degrees
grow at most linearly in the size of the determinant. This
recovers the contact estimates with the same weights for every
finite boundary. The selection in step~6 now contradicts
$\eta>0$, proving Theorem~\ref{eps:geom} and hence
Theorem~\ref{eps:main}.

\subsection{Limitations of the method in dimension three}
\label{sec:dimension}

The logarithmic derivative has only simple poles in every
dimension. Why, then, does the proof stop at surfaces?

\paragraph{From one equation to a foliation.}
Where $dx\ne0$ along a curve on a surface, there is just one
unknown function $y(x)$. Suppose the first relation is
$P(y_m)=0$, with $P$ minimal over
$\mathcal K=\C(X)(y_1,\ldots,y_{m-1})$. Differentiation gives
\[
 P'(y_m)y_{m+1}+(\delta P)(y_m)=0,\qquad
 \delta=\frac{1}{x'}\frac{d}{dz},
\]
where $\delta P$ differentiates only the coefficients.
Since $P'(y_m)\ne0$ and $\delta \mathcal K\subset \mathcal K(y_m)$,
all further derivatives lie in the same field. Thus the first
relation already gives a finite-dimensional variety with a
distinguished line field (\S\ref{sec:time}).

On a threefold, write a germ as $(x,y(x),w(x))$. The relation
$dy/dx=y$ determines all derivatives of $y$ but leaves $w(x)$
arbitrary. A new derivative of $w$ is free at each order. A proper
closed subset of the fiber $\PP(T_{X,p})\simeq\PP^2$ can be
a curve of directions. Recovering a line field in this example
requires a second independent constraint. The first-order
argument in \S\ref{fo:section} also uses the classification
of foliations on surfaces.

\paragraph{From a determinant to each normal direction.}
Contracting a logarithmic volume form on a surface with the
tangent vector to the curve gives, up to a factor, $\theta_0=dy-y_1dx$. The identity
$\Lie_V\theta_j=(Vx)\theta_{j+1}$ makes this form cyclic.
Its first $m$ iterates, starting at order zero, span the
conormal space at a general point. Their wedge controls the
determinant, while $\theta_0$ itself detects the first parallel
line of the ordered flag (\S\ref{sec:dense}).

On a threefold carrying a line field, contraction of a volume
form gives a transverse two-form. For diagonal transport with
logarithmic growth rates $-1$ and $2$, the determinant grows
at rate $1$. Comparison with nearby leaves singles out one
direction, which could be the contracting one. This is why the
argument needs a lower bound even in the direction of least
growth.

\paragraph{Algebraic limits and the boundary.}
On a surface the Zariski closure of a nonconstant algebraically
degenerate limit is a curve and hence a divisor. We can count
omitted points on its normalization, add the curve to the
boundary and estimate the cost by contacts of plane branches
(\S\S\ref{sec:law} and~\ref{sec:choose}).

On a threefold these two roles separate. A limiting curve has
codimension two and cannot be a component of a boundary divisor.
A limiting surface can be added to the boundary, but its
intersections with the other components are now curves.
Counting omitted points on a normalization no longer estimates
this contribution.

\paragraph{Guide to the appendices.}
All references to \cite{GHX} use version~3. In the appendices
we recall the birational and measure-theoretic results of that
paper in our notation. We give the arguments affected by boundary
intersections, signed curvature and the fixed twist, and check
the hypotheses of the transverse comparison for the resulting
measured family of leaves.

\clearpage
\hypertarget{papercontents}{}
\begingroup\small
\makeatletter
\renewcommand*\l@section[2]{%
  \addvspace{2.3pt}%
  \@dottedtocline{1}{1em}{2.4em}{#1}{#2}}
\makeatother
\tableofcontents
\endgroup
\clearpage
\pagestyle{paper}
\part{Differential equations and area limits}

\section{The contact estimate for independent jets}\label{ct:section}
\begingroup
\newcommand{\ctavg}[1]{\left\langle #1\right\rangle_R}

\begin{theorem}\label{ct:main}
Let $X,D,A,f$ be as in Theorem~\ref{thm:target}, and let
$(r_i,H_i,\epsilon_i)$ satisfy the conditions preceding \eqref{eq:target}.
Choose $x,y$ as a separating transcendence basis of $\C(X)$ over $\C$.
Evaluate rational functions along $f$, write $\partial=d/dz$, and put
$y_0=y$, $y_{j+1}=(\partial y_j)/(\partial x)$. If $y_1,y_2,\ldots$ are
algebraically independent over $\C(X)$, then
\[
 \limsup_{i\to\infty}
 \frac{T_{K_X+D}(f,r_i)-\Nbar_D(f,r_i)}{H_i}\le0 .
\]
\end{theorem}

The differentials of the $y_j$ show that the derivatives of all orders of
the contact form $dy-y_1\,dx$ are linearly independent. To estimate the
degrees, we take the filtration by the order of ordinary derivatives with
respect to $z$. Differentiation maps each successive quotient space onto
the next one. Once the ranks stabilize, we prove that the degrees of these
quotient spaces are nonpositive.

In the case of rank one, we differentiate the contact line until its image
first leaves a certain fixed step of the filtration. In the case of rank
two, the whole cotangent space maps isomorphically onto a stable quotient
space. In both cases, we compare the degrees by means of the graph of the
map obtained by contraction with the tangent vector $f'(z)$. In projecting
from this graph, each visit to the boundary contributes exactly one unit.

\subsection{Differentials and degrees}

Choose a countable algebraically closed subfield $k\subset\C$ over which
the surface, the divisor, some very ample power of $A$, the coordinates and
the local algebraic charts used below are all given. Write $F_0=k(X)$ using
the model over $k$. By density, the evaluation map into the field of
meromorphic functions is injective. Take a finite tuple $u$ generating
$F_0/k$, and put
\[
 F_i=k(u,\partial u,\ldots,\partial^i u),\qquad
 F=\bigcup_{i\ge0}F_i,\qquad \Omega=\Omega^1_{F/k}.
\]
The derivation $\partial$ acts on ordinary K\"ahler differentials by
\[
 \nabla(a\,dg)=(\partial a)\,dg+a\,d(\partial g),\qquad
 \iota_\partial(dg)=\partial g,
\]
where $\iota_\partial$ is $F$-linear. The spaces $W_i=F\,dF_i\subset\Omega$
have successive quotient spaces $S_i=W_i/W_{i-1}$, where $W_{-1}=0$. By
separability, $W_0$ has $dx,dy$ as a basis.

We first list separately the properties of valuations which will be
supplied by Jensen's formula. Let $\mu$ be a finite measure on the space of
all additive real valuations $v$ on $F$ trivial on $k$, with the
$\sigma$-algebra generated by the evaluation maps. Assume
\begin{equation}\label{ct:product}
 \int |v(g)|\,d\mu<\infty,\qquad \int v(g)\,d\mu=0
 \qquad(g\in F^\times).
\end{equation}
Denote the valuation ring by $R_v$, and put $v(0)=+\infty$. Assume that
almost every place satisfies one of the following laws.
\begin{enumerate}
\item[(I)] We have $v(\partial g)\ge v(g)$ for all $g\in F$.
\item[(II)] The value group is $c_v\Z$ for some $c_v>0$,
$\partial R_v\subset R_v$, and $v(\partial g)=v(g)-c_v$ for $g\in F^\times$
with $v(g)\ne0$.
\end{enumerate}
The two cases are disjoint, and by countability all the above conditions
are measurable. The lattice $\Lambda_v\subset\Omega$ is the $R_v$-linear
span of all $d\log g$ with $g\in F^\times$ in case (I), and of all $dg$
with $g\in R_v$ in case (II). Here by a lattice we mean an $R_v$-module
spanning the whole space, possibly infinitely generated. In both cases we
have
\begin{equation}\label{ct:stable}
 \nabla\Lambda_v\subset\Lambda_v .
\end{equation}
In case (I), use $\nabla d\log g=d(\partial g/g)$ and note that
$dh=h\,d\log h$ belongs to $\Lambda_v$ for every nonzero $h\in R_v$. In
case (II), use $\partial R_v\subset R_v$.

We equip subspaces of $\Omega$ with the intersection lattices, quotient
spaces with the image lattices, and exterior powers with the lattices
spanned by exterior products. For a finite dimensional space $E$ equipped
with these lattices and a nonzero volume element $\xi\in\det E$, write
\[
 o_v(\xi)=\sup\{v(a):a\in F^\times,\ \xi\in a\Lambda_{\det E,v}\},
 \qquad
 \deg E=\int o_v(\xi)\,d\mu .
\]
By countability, all the membership conditions here are measurable. The
order of each fixed nonzero row has an integrable lower bound. In case (I)
use $dg=g\,d\log g$, and in case (II) use $dg=-g^2d(1/g)$ when $v(g)<0$. A
fixed finite expression in terms of the generators gives the corresponding
bounds on subquotients and determinants. The degree may be $+\infty$. By
\eqref{ct:product}, the degree is independent of the choice of the volume
element. If an $F$-linear isomorphism maps each lattice into the
corresponding target lattice, its determinant can only increase the order
of a volume element or leave it unchanged. Hence the degree of the domain
is at most the degree of the target space.

\subsection{Restriction of logarithmic differentials}

At a place of either type, denote by \(\Lambda^{\log}_{F,v}\) the
\(R_v\)-linear span of all \(d\log x\). Differentials of lower order may
have expressions with integral coefficients involving derivatives of higher
order. We eliminate these higher derivatives by valuations alone, since the
field of jets of a fixed order need not be closed under differentiation.

\begin{lemma}\label{ct:logspan}
If \(k\subset L\subset F\), then
\[
 \Lambda^{\log}_{F,v}\cap F\,dL
      =\sum_{x\in L^\times} R_v\,d\log x .
\]
\end{lemma}

\begin{proof}
To extend a valuation to a larger field, take a maximal local subring
dominating the given valuation ring. If this subring does not contain
\(x\ne0\), then by maximality its maximal ideal must generate the unit
ideal in the subalgebra obtained by adjoining \(x\). Thus \(x^{-1}\) is
integral over this local ring, and by the lying-over theorem for prime
ideals and maximality it belongs to this local ring. In a finite algebraic
extension, one sees from the minimal polynomial that the quotient of the
value groups is a torsion group. Hence the embedding of the lower value
group into the group of real numbers determines the real values of the
extended valuation.

\paragraph{Finite algebraic extensions.}
We prove that the logarithmic differentials upstairs can be expressed as
linear combinations of logarithmic differentials downstairs with integral
coefficients. Pass to a finite Galois extension \(L'/L\) with a chosen
valuation. Let \(G\) be the decomposition group, \(I\) the inertia group,
and put \(M=(L')^G,\ N=(L')^I\). Since every automorphism of finite order
of an ordered group is trivial, the elements of \(G\) preserve the
valuation. For \(\sigma\in I\), the residue class of \(\sigma(x)/x\)
depends only on the valuation of \(x\), and these characters embed \(I\)
into an abelian group. Indeed, they multiply under composition, and since
\(k\) contains roots of unity of all orders, each nonidentity element has
an eigenvector with eigenvalue different from one. Decompose \(x\) into its
nonzero \(I\)-character components \(x_\chi\). By averaging, each component
has valuation at least \(v(x)\) and satisfies \(x_\chi^{|I|}\in N\). Thus
we can use
\[
       d\log x=\sum_\chi(x_\chi/x)\,d\log x_\chi .
\]
In the remaining two steps we reduce the problem to the case of units. In
any polynomial relation, at least two terms attain the minimum valuation.
Hence some positive integral multiple of any value belongs to the lower
value group, so that we can make \(x^m/b\) a unit with \(b\) taken from
downstairs.

On \(N\), the action of \(G/I\) on residue classes is faithful, since every
residue class of \(L'\) can be represented by an element obtained by
averaging over the inertia group. Choose a unit \(z\in N\) whose conjugates
over \(M\) have pairwise distinct nonzero residue classes and for which the
orbit of these residue classes has maximal size. For this it suffices to
take a general \(k\)-linear combination of a finite list separating each
pair of elements. For any unit \(x\in N\), the element \(x+cz\) also has
the above property for general \(c\in k\). Their minimal equations have
integral coefficients, and the derivatives are units at the chosen roots.
Differentiating gives expressions for \(dz\) and \(d(x+cz)\) as linear
combinations of logarithmic differentials in \(M\) with integral
coefficients. Now use \(d\log x=(d(x+cz)-c\,dz)/x\).

For \(M/L\), consider the distinct conjugate valuation rings of \(L'\).
They are pairwise incomparable. Indeed, a strict coarsening would make some
nonzero value zero, and then by the above multiple property some nonzero
value downstairs would also become zero. For each of the other valuations
\(v'\), taking the ratio of one element from each of the two set
differences gives \(b\) with \(v(b)>0\) and \(v'(b)<0\). For general
\(c\in k\), the element \(1/(1+cb)\) is integral at all these places and
has residue classes one and zero respectively at the two specified places.
Taking the product over the \(v'\) and averaging over \(G\) gives
\(z\in M\) with residue class one at the given place and zero at all the
other places. For a unit \(x\in M\), use \(z\) and \(zx/(1+cx)\), where we
take a general \(c\) so that \(x/(1+cx)\) is integral at all the places in
this finite list and is a unit at the given place. For each of these two
elements, among its distinct conjugates only the chosen root has nonzero
residue class. Differentiate the two equations with integral coefficients
as above and use
\[
 d\log\bigl(zx/(1+cx)\bigr)=d\log z+(1+cx)^{-1}d\log x .
\]
It remains only to descend the coefficients to the original field. From
these finitely many rows downstairs choose a basis of their span for which
the valuation of the determinant in fixed coordinates is minimal. By
Cramer's rule, the coordinates of all the rows in this basis are integral.
Hence the coordinates of the original differential are also integral, and
by uniqueness these coordinates belong to the original field.

\paragraph{One transcendental variable.}
For \(L(x)/L\), factor the finitely many arguments of the logarithms over
some finite algebraic extension of \(L\). Apart from constants, the factors
are all of the form \(x-b\). Choose a nearest root \(b_*\) maximizing
\(v(x-b)\), and map \(dx\) to \(db_*\) while keeping all the differentials
of the coefficient field fixed. This projection fixes the given row in
\(F\,dL\) and maps each \(d\log(x-b)\) to zero or to
\[
              \frac{b_*-b}{x-b}\,d\log(b_*-b),
\]
where by maximality the latter is a multiple with integral coefficient.
Then apply again the algebraic extension step and Cramer's rule. Since only
finitely many elements occur in an expression, it suffices to adjoin
finitely many transcendental elements one by one and finally make a finite
algebraic extension.
\end{proof}

\paragraph{Ordinary rows.}
In case (II), the ordinary lattice $\Lambda_v$ is contained in the
logarithmic lattice and is precisely the part of it whose contraction with
\(\partial\) is integral. Indeed, each argument of a logarithm can be
written as the product of a unit and a power of a uniformizer \(\pi\). Then
the coefficient of \(d\log\pi\) must be divisible by \(\pi\), since
\(\partial \pi\) is a unit and the contractions of logarithmic
differentials of units are all integral. This turns the remaining multiple
of $d\log\pi$ into a multiple of $d\pi$ with integral coefficient.
Conversely, by $\partial R_v\subset R_v$ the contraction of every ordinary
row is integral.

\subsection{The degree of a stable symbol}

The operator $\nabla$ induces $F$-linear surjections $S_i\to S_{i+1}$ for
each $i\ge0$. Indeed, the terms obtained by differentiating scalars belong
to $W_i$, and $F_{i+1}$ is generated over $F_i$ by $\partial F_i$. By
\eqref{ct:stable}, these maps preserve the lattices. Hence the ranks start
from two, are nonincreasing and stabilize at some value $b$. At a step
$i\ge1$ where the ranks have stabilized, take a transcendence basis
$t_1,\ldots,t_b$ for the extension $F_i/F_{i-1}$, whose differentials give
a basis of $S_i$. By separability we have
$F_{i+1}=F_i(\partial t_1,\ldots,\partial t_b)$, and equality of the ranks
makes these new generators algebraically independent over $F_i$. Iterating
by induction, we see that all $\partial^j t_a$ for $j\ge1$ are
algebraically independent over $F_i$.

The product formula can be applied to only a single field element at a
time, but the optimal basis of $S_i$ may vary with the place. Fix a finite
list of bases such that almost everywhere there is an allowed choice.
Stability enables us to repeat each change of basis at arbitrarily many
higher steps. By this repetition we can construct a single element whose
valuation controls the optimal allowed choice in the list up to an
integrable error.

\begin{proposition}\label{ct:symbol}
If $i\ge1$ is a stable step of positive rank, then $\deg S_i\le0$.
\end{proposition}

\subsubsection{Simultaneous comparison of determinants}
Write $K=F_i$, put $U_{a,j}=\partial^j t_a$ for $j\ge1$, and denote by
$U_j$ the column vector formed by these $b$ components. On $K$, the
derivation is written as
\[
 \partial=\delta_0+\sum_a U_{a,1}\delta_a,\qquad
 \delta_a=\partial/\partial t_a\ \text{over }F_{i-1},\qquad
 \delta_0(t_a)=0,\quad\delta_0|_{F_{i-1}}=\partial .
\]
Here the $\delta_a$, including $\delta_0$, all take values in $K$. They
extend uniquely to algebraic extensions of $K$. Let $\xi$ be the volume
element of $S_i$ given by the images of the $dt_a$.

We consider the logarithmic rows $d\log f$ for $f\in K^\times$, and the
rows $dg$ with $g^m=f\in K^\times$ for $m\ge1$, including $df$ when $m=1$.
We use a tuple of $b$ rows only when the matrix $L$ obtained by evaluating
them at the $\delta_a$ for $1\le a\le b$ is invertible. At a place of type
(I), all logarithmic rows are allowed. At a place of type (II), we allow
$d\log f$ with $v(f)=0$, $df$ with $v(f)\ge0$ and $dg$ with $v(f)=mc_v$.
For a tuple of allowed rows, let the components of the column vector $V_j$
for $j\ge1$ be respectively
\[
 \partial^{j-1}(\partial f/f)\quad\text{or}\quad \partial^j g.
\]
They are integral under every extension of the valuation. In the case of
taking a radical, we can write $f=u_0\pi^m$, where $v(\pi)=c_v$ and $u_0$
is a unit in $R_v$. Then we have $g=\pi u_1$ with $u_1^m=u_0$.
Differentiating this unit equation repeatedly and dividing by $m u_1^{m-1}$
at each step, we see that the derivatives of all orders of $u_1$ are
integral. For the other rows the two valuation laws suffice.

Fix a finite list of tuples such that at almost every place at least one
tuple is allowed. The comparison we need is
\begin{equation}\label{ct:localcmp}
 \int \max_{\mathrm{allowed}}\{-v(\det L)\}\,d\mu\le0 .
\end{equation}
Since each row obtained by taking a radical is $g\,d\log f/m$, the
valuation of the determinant is independent of the choice of the extension.
Hence the integrand is measurable and integrable.

The leading linear transformation is the same at all orders. To recover its
determinant, we choose polynomials whose degrees in the rows are nearly
equal in every basis. Then, by imposing linear conditions on the
coefficients, we can simultaneously control the influence of the remaining
terms in all the transformations.

\paragraph{Triangular changes.}
Give \(U_j,V_j\) weight \(j\), and work over a common finite extension of
\(K\) containing these finitely many roots. Each tuple gives a
transformation
\begin{equation}\label{ct:transform}
       V_j=L U_j+Q_j(U_1,\ldots,U_{j-1}),\qquad j\ge1,
\end{equation}
where \(L\) is fixed and invertible, and each monomial of \(Q_j\) has
weight \(e\le j\) and has degree at least two in case of equality. If the
ordinary degree in the variables $U_{a,j}$ is \(N\), then the complexity of
its coefficient is at most \(c(1+N+j-e)\). Here, complexity at most \(h\)
means that it can be expressed as a polynomial in a fixed set of elements
of this extension, of ordinary degree at most \(h\) and with coefficients
in \(k\). This set of elements and \(c\) may depend on the transformation
taken, but are fixed for all \(j\).

To see this bound, apply the formula for \(\partial\) to each argument. In
the logarithmic case, one also has to divide by the corresponding argument
in the first step. Differentiating \(U_h\) increases the index. Applying
\(\delta_a\) (\(a>0\)) to a coefficient introduces a factor \(U_{a,1}\),
while applying \(\delta_0\) loses one unit of weight. Thus exactly
\(N+j-e\) differentiations act on the coefficients. Choose a finitely
generated algebra containing the initial data and stable under these
finitely many derivations. For this, it suffices to adjoin the inverse of a
common denominator of the values of these derivations on the field
generators. On differentiating this inverse, the result still lies in the
algebra. Hence each derivation increases the filtration degree by at most a
constant. The only linear term of full weight comes from introducing a
$U_{a,1}$ in the first step and then increasing its index step by step.

The inverse transformation satisfies the same complexity estimate. Solve
recursively for \(U_j\), using the same inverse matrix at each step. In the
substitution tree, each nonterminal vertex with zero weight loss has at
least two children. The weight loss of each of the other nonterminal
vertices is an integer at least one. The loss of a constant term is
positive. The sum of the losses telescopes to \(j-e\) for a term of final
weight \(e\). There are \(N\) variable leaves and at most \(j-e\) constant
leaves. The number of vertices with at least two children does not exceed
the number of leaves. The sum of the numbers of children of all vertices is
equal to the number of edges. Hence, after adjoining also the entries of
the inverse matrix to the generators, the sum of all the complexities is
\(O(1+N+j-e)\).

\subsubsection{Concentration in every row basis}
For $s\ge1$ and a positive integer $M$, put
\[
    m_s=bs+1,\qquad h_s=\sum_{j=1}^s 1/j,\qquad
                       \Lambda_s=m_s/h_s.
\]
Denote by \(\mathcal P\) the complex polynomial space in the entries of the
\(b\times s\) matrix \(U\) spanned by all monomials of weight at most
\(\Lambda_s M\). We say that a subspace is asymptotically full if the lower
limit of the dimension ratio as \(M\to\infty\) through the integers,
followed by \(s\to\infty\), equals one.

In a fixed basis, most monomials have nearly equal degrees in the rows, but
the space spanned by them need not be invariant under row transformations.
By means of a trace identity, we can obtain an invariant subspace of nearly
the same dimension, so that these bounds hold in \emph{every} basis.

\begin{lemma}\label{ct:balanced}
For fixed \(0<\delta<1/(4b)\), there exists a subspace \(\mathcal P_0\) of
asymptotically full dimension with the following property. For any
\(P\in\mathcal P_0\) and \(B\in{\rm GL}_b(\C)\), the degree of each
monomial of \(P(BU)\) in each row is between \((1-\delta)M\) and
\((1+\delta)M\). This assertion can be expressed by polynomial identities
saying that the coefficients of the terms outside the above range vanish
identically.
\end{lemma}
\begin{proof}
Give equal mass to all the exponent arrays \(I\) in \(\mathcal P\). For
fixed \(s\), we see from Riemann sums that the variables
\(\xi_{ij}=j I_{ij}/M\) converge in distribution to the uniform measure on
the simplex \(\sum\xi_{ij}\le\Lambda_s,\ \xi_{ij}\ge0\). The same
conclusion holds for polynomial moments and truncations given by linear
inequalities. Put \(\xi_*=\Lambda_s-\sum\xi_{ij}\). For each coordinate
(including \(\xi_*\)), the limit of the moment of order \(p\ge1\) is
\[
   \frac{\Lambda_s^p p!}{m_s(m_s+1)\cdots(m_s+p-1)}\le p!/h_s^p.
\]
From the same simplex integral, we see that for row \(i\) the normalized
degree \(\sum_j \xi_{ij}/j\) has mean one and variance at most \(2/h_s^2\).
By the triangle inequality, its \(p\)-norm is at most \((p!)^{1/p}\). Thus
the degrees in the rows concentrate separately, and the moments of any
fixed order of the normalized total degree are bounded.

To estimate in every basis the squares of the differences of the row
degrees from their average, make the monomials pairwise orthogonal with
squared norms \(I!\). Introduce the infinitesimal row operators and the
centered quadratic Casimir operator
\[
  E_{il}=\sum_j U_{i,j}\partial_{U_{l,j}},\quad E=\sum_i E_{ii},
       \qquad C=\sum_{i,l}E_{il}E_{li}-E^2/b.
\]
The adjoint of \(E_{il}\) is \(E_{li}\). From the elementary commutation
relations, we see that \(C\) commutes with every row operator, and
\(C\ge\sum_i(E_{ii}-E/b)^2\). Moreover,
\[
        {\rm tr}\,C=(b+1){\rm tr}\sum_i(E_{ii}-E/b)^2 .
\]
In fact, for \(i\ne l\), applying the cyclicity of the trace to
\((E_{ii}-E_{ll})[E_{il},E_{li}]\) gives
\({\rm tr}(E_{ii}-E_{ll})^2=2{\rm tr}(E_{il}E_{li})\). It then suffices to
sum over all unordered pairs.

Retain the joint eigenspaces satisfying \(|E-bM|\le b\delta M/2\) and
\(C\le\delta^2 M^2/4\), where the inequalities are understood for the
eigenvalues. By the trace identity and the variances of the row degrees,
the dimension of the discarded eigenspaces is asymptotically negligible. By
exponentiation, we see that the retained space is invariant under
elementary row transformations and also under the action of the diagonal
group. The operator inequality gives the above bounds for each row weight
in this space. The vanishing of the remaining coefficients takes the form
of polynomial identities in the matrix entries.
\end{proof}

The lemma holds over \(k\). In fact, the Euler and Casimir matrices are
both rational matrices, so we can first choose these joint eigenspaces over
\(\overline{\mathbb Q}\) and obtain the corresponding polynomial
identities, and then extend to \(k\).

\subsubsection{Simultaneous deletion of terms}
Each term of the remainder in an inverse substitution either lowers the
weight or increases the ordinary degree while keeping the weight unchanged.
Hence we discard terms of low weight or high degree. By letting the
coefficients vary in a small subspace of the field, we can impose these
conditions simultaneously for all the substitutions in the finite list.

Fix field generators \(k_1,\ldots,k_d\) of \(K/k\), and fix
\(0<\delta<1/(4b)\). Use the space of Lemma~\ref{ct:balanced} for varying
$s,M$. We want to find \(P\) in \(\mathcal P_0\) with coefficients in the
\(k\)-linear space spanned by products of at most
\(\lfloor\delta M\rfloor\) elements taken from \(k_1,\ldots,k_d\). More
precisely, take the tensor product over \(k\) with this linear space in
\(K\). Put \(d_0=\operatorname{trdeg}_{k}K\). From an algebraically
independent subset of the generators, we see that the dimension of the
coefficient space is at least \(c_\delta M^{d_0}\) for \(M\) sufficiently
large. By independence, evaluation at \(U\) gives an injection on this
tensor product.

For each transformation in the finite list, use the inverse transformation
to express \(P\) as a polynomial in \(V\). We require the vanishing of all
coefficients of monomials of degree \(N\) and weight \(e'\) satisfying
either of the following two conditions
\begin{equation}\label{ct:cut}
               N>(b+\delta)M,\qquad
                    \Lambda_s M-e'>\delta M .
\end{equation}
Each resulting monomial still lies in the original weight simplex. By the
estimate for the inverse transformation, the complexity of each coefficient
is \(O(M+N+\Lambda_s M-e')\). In fact, there are at most \(b(1+\delta)M\)
original factors, and the sum of their weight losses is at most
\(\Lambda_s M-e'\). The dimension over \(k\) of the space in which this
coefficient takes values is at most
\[
        C M^{d_0}\left(1+\frac NM+
                       \frac{\Lambda_s M-e'}M\right)^{d_0}.
\]
To obtain this bound, homogenize the finitely generated coefficient algebra
by taking the subalgebra generated by \(t\) and the products of \(t\) with
its generators in \(K'[t]\), where \(K'/K\) is the fixed finite extension.
This standard graded domain has dimension at most \(d_0+1\), so the Hilbert
polynomial gives the required bound. The constant is independent of
\(s,M\).

By the simplex moments in Lemma~\ref{ct:balanced}, the proportion of
discarded monomials tends to zero on taking the successive limits. The
second moment of the \(d_0\)-th power of the factor in parentheses is
bounded. Hence, by the Cauchy--Schwarz inequality and summation over the
finite list, the resulting codimension is negligible compared with
\(M^{d_0}\dim\mathcal P\). Choose first \(s\) sufficiently large and then
\(M\ge1/\delta\) sufficiently large so that there exists a nonzero \(P\).
Fix \(W=P(U)\ne0\), which is an element of \(F^\times\).

\paragraph{Retained terms.}
Write each inverse transformation as \(U_j=L^{-1}V_j+R_j\). The above two
truncations limit the number of occurrences of the remainders. In expanding
an original monomial of degree \(n\), suppose that \(q\) factors are taken
from the various \(R_j\). For a term retained after the truncation
\eqref{ct:cut}, at most \(\delta M\) of these factors lose weight. Each of
the others increases the degree by at least one, while a factor losing
weight can decrease the degree by at most one. Hence
\[
  q\le N-n+2\delta M\le(b+3)\delta M,
  \qquad N-(n-q)\le(2b+4)\delta M .
\]
The second bound estimates the number of variables contributed by the
various \(R_j\). The complexity of the coefficients of these factors
together with the original coefficient is at most \(C\delta M\), where the
constant is independent of \(s,M,\delta\). We estimate the \(n-q\) linear
factors together to recover the determinant.

Extend the valuation to a common finite extension of $F$ containing these
finitely many roots. Make a decomposition
\(L^{-1}=B\operatorname{diag}(s_1,\ldots,s_b)C_1\), where the entries of
$B,C_1$ are all integral and both matrices are invertible over the
valuation ring. Such a decomposition is obtained by choosing an entry of
smallest valuation as pivot and eliminating by row and column
transformations with integral coefficients. Write the argument of \(P\) as
\[
                 B\big(\operatorname{diag}(s_i)C_1 V+B^{-1}R\big).
\]
Expand first with respect to \(B\). By the polynomial identities of
Lemma~\ref{ct:balanced}, the bounds for the row degrees still hold over the
extension field. The entries of the outer matrix are all integral and need
not be included in the fixed coefficient algebra. After taking \(q\)
factors from \(B^{-1}R\), the exponents \(n_i\) of the respective \(s_i\)
satisfy
\[
              |n_i-M|\le\delta M+q .
\]
This applies to each retained coefficient in the expansion in \(V\). The
conditions in \eqref{ct:cut} only require the corresponding coefficients to
vanish after substitution, so cancellation among the discarded terms is
allowed. For an allowed tuple, all entries of $V$ are integral. The
contribution of the diagonal factors to the valuation is
\[
 \sum_i n_i v(s_i)=-M v(\det L)+
           O\left(\delta M\sum_i |v(s_i)|\right).
\]
By multiplying on the two sides by integral change-of-basis matrices and
their inverses, we see that the absolute values of the valuations of the
diagonal entries can be controlled by the pole orders of the entries of
$L,L^{-1}$. These bounds and the pole orders of the fixed coefficient
generators are all bounded above by a sum $B(v)$ of finitely many absolute
values $|v(h)|$, where $h\in K^\times$. In fact, for each nonzero algebraic
element, two terms in a polynomial equation satisfied by it must attain the
minimum valuation simultaneously. This bound is independent of $\delta,s,M$
and of the way of extending $v$. Hence the coefficient complexity estimate
gives
\[
 v(W)\ \ge\ -M v(\det L)-C\delta M B(v)
\]
for every allowed tuple in the fixed list. We can now take the maximum at
each place. Since $B(v)$ is integrable, integrating and applying
\eqref{ct:product} to the same $W$ at all places, we obtain
\[
 \int\max_{\mathrm{allowed}}\{-v(\det L)\}\,d\mu
       \le C\delta\int B(v)\,d\mu .
\]
Letting $\delta$ decrease to zero gives \eqref{ct:localcmp}.

\begin{proof}[Proof of Proposition~\ref{ct:symbol}]
We pass from finite lists to \emph{all} lattice determinants. In case (I),
first take the tuple consisting of \(d\log t_a\). In case (II), first take
all the tuples formed by choosing between \(dt_a,d(1/t_a)\) according to
the signs of the respective valuations. These tuples cover all the places
and give an integrable lower bound in \eqref{ct:localcmp}. Then enlarge the
list step by step to exhaust this countable set of tuples.

By Lemma~\ref{ct:logspan}, each row in \(\Lambda_v\cap W_i\) is a linear
combination of \(d\log f,\ f\in K^\times\) with coefficients in \(R_v\).
This also holds in case (II), since the ordinary lattice is contained in
the logarithmic lattice.

In case (II), we still have to reduce to allowed rows. Invert the arguments
of negative valuation. If a nonunit \(f_0\) occurs, put \(m_j=v(f_j)/c_v\),
where \(m_0>0\). Use the expressions obtained by dividing the logarithmic
differentials of the units \(f_j^{m_0}/f_0^{m_j}\) by \(m_0\) to eliminate
each row other than the pivot row, and combine the remaining multiples of
the pivot row. The contraction of the original row with \(\partial\) is
integral, and so are the contractions of the logarithmic differentials of
the units. Hence the valuation of the coefficient of the pivot row is at
least \(c_v\), since the valuation of \(\partial f_0/f_0\) is \(-c_v\).
Thus in some extension the remaining term is an integral multiple of
\(d(f_0^{1/m_0})\).

Hence, after extension, each lattice row lies in the module spanned by the
allowed rows with integral coefficients. By multilinearity, the projected
determinants have the same property. Applying the monotone convergence
theorem to \eqref{ct:localcmp} gives
\begin{equation}
                 -\infty<\deg S_i=\int o_v(\xi)\,d\mu\le0 .         \label{ct:degree}
\end{equation}

In fact, the contribution of the lattice determinant \(h\xi\) to the
supremum defining the order is \(-v(h)\). From its expression in the
extension we see that this contribution does not exceed the supremum in
\eqref{ct:localcmp}.
\end{proof}

\subsection{Valuations from Jensen's formula}

Jensen's formula relates the orders in the disc to the logarithms of the
absolute values on the circle. We shall normalize both by the same height
and take limits. The classical estimates for logarithmic derivatives (see
Hayman \cite{Hay} and Cherry and Ye \cite{CY}) control differentiation on
the circle. We use their two-radius form to keep track of the loss when the
two radii approach each other.

We return to the radii in Theorem~\ref{ct:main}. Write $R=r_i$, $H=H_i$,
$\rho=\epsilon_i$, and denote by $\ctavg{\cdot}$ the probability average on
the circle of radius $R$. We use the counting weight
$w_R(p)=\log^+(R/\max(1,|p|))$. We need the following two estimates
\begin{equation}\label{ct:two}
 T_g(R)=O_g(H),\qquad
 \ctavg{\log^+|\partial g/g|}=o_g(H)
 \qquad(g\in F^\times).
\end{equation}
From a homogeneous representation we see that the characteristic of each
fixed rational function of $f$ is $O(H)$ at radius $R+\rho$. For each fixed
nonzero meromorphic function $h$ and integer $j\ge1$, we have
\[
 \ctavg{\log^+|\partial^j h/h|}
 +\ctavg{\log^+|\partial^{j-1}(\partial h/h)|}
 \ll_{h,j} 1+\log R+\log(1/\rho)+\log(1+T_h(R+\rho)).
\]
To prove this estimate, take a regular intermediate circle with radius in
the middle third of \([R,R+\rho]\). By the first main theorem, on this
circle the average of \(|\log|h||\) is \(O_h(1+T_h(R+\rho))\). The total
number of zeros and poles inside it counted with multiplicities is at most
this quantity times \(O(R/\rho)\). Differentiate the Poisson--Jensen
formula \(j\) times. Up to constant factors, the boundary kernel and the
reflected terms of the zeros and poles are all controlled by some fixed
power of \(R/\rho\) times the above bounds. The sum of the absolute values
of the remaining terms is controlled by \(C_j\sum_c |z-c|^{-j}\), where the
sum is taken over the zeros and poles. For \(0<\beta<1/j\), by
subadditivity, the average of the \(\beta\)-th power of the latter sum is
\(O_{j,\beta}(1)\) times the total number of zeros and poles, in view of
the uniform integrability of \(|e^{i\theta}-a|^{-j\beta}\) for \(a\in\C\).
By the concavity of the logarithm we obtain the estimate for the
derivatives of \(\log h\). The ratios \(\partial^j h/h\) are all
polynomials in these derivatives. Finally,
\(N_R(\partial ^j h=\infty)\le(j+1)N_R(h=\infty)\). At radius \(R+\rho/2\)
take width \(\rho/2\) and apply successively the pole bound and the above
estimate to each generating coordinate, letting the order of
differentiation run through all orders needed to express $g$. Taking
rational combinations gives $T_g(R+\rho/2)=O_g(H)$. Applying the above
estimate once more to $g$ gives \eqref{ct:two}, since
$\log R+\log(1/\rho)=o(H)$ and $H\to\infty$.

\paragraph{Extraction on a prescribed subsequence.}
Take any subsequence of the sequence of radii. Enumerate \(F^\times\) as
\(g_j\). In the disc, take \(\lambda_y(g)=\ord_y g\) with weight
\(w_R(y)/H\) on the countable union of the supports of the divisors of the
\(g_j\). On the circle take \(\lambda_y(g)=-\log |g(y)|\), with measure the
normalized angular measure divided by \(H\), omitting the null set
consisting of zeros and poles. Denote this combined measure by \(\nu_R\).
By formula~\eqref{ct:two} and the first main theorem, we can choose weights
\(a_j>0\) such that
\[
       \sum_j a_j\left(1+\sup_R\int|\lambda_y(g_j)|\,d\nu_R\right)
           <\infty .
\]
To make all coordinates bounded and keep their integrals unchanged, we
rescale each sample and adjust its weight correspondingly for compensation.
Put
\[
  l_y=\sum_j a_j|\lambda_y(g_j)|,\qquad
  v_y(g_j)=\lambda_y(g_j)/l_y,\qquad
  c_y=\one_{\rm disc}/l_y .
\]
In the disc retain the samples satisfying \(0<l_y<\infty\), and on the
circle retain the samples satisfying \(\sqrt H\le l_y<\infty\). For
coordinate \(j\), the absolute value of the omitted integral is at most
\(1/(a_j\sqrt H)\). Push forward \(l_y\,d\nu_R\) to the product of the
intervals \([-1/a_j,1/a_j]\) and the interval \([0,+\infty]\) corresponding
to the last coordinate \(c\). Let $\mu$ be a weak limit obtained along a
further subsequence, which we shall regard below as a measure on the space
of valuations. Its mass is bounded, and from the control of the tails of
the series we see that almost everywhere \(\sum a_j|v(g_j)|=1\). The
limiting mass is allowed to be zero.

The product rule in additive notation passes exactly to the limit. For
sums, the error on the circle is at most \(\log 2/\sqrt H\). The constants
in \(k\) have limiting value zero. Now Jensen's formula gives the product
formula coordinate by coordinate.

The last coordinate records the spacing of the values in the disc. Near
\(c>0\) only samples in the disc occur. For finite positive \(c\), the
limiting values are all integral multiples of this step. The case
\(c=\infty\) can be excluded almost everywhere. In fact, on \(c_y>1/a_j\)
the \(j\)-th coordinate must be zero, and at infinity all such coordinates
would be zero, contrary to the normalization condition. If the limiting
measure has mass zero, the limits in all the degree comparisons below are
zero.

When \(0<c<\infty\), discreteness preserves the differentiation rule for
orders, including the case of units. For a function of nonzero order,
differentiation lowers its valuation by exactly \(c\), and hence this step
generates the value group. If \(\partial g\ne0\), then the integral of
\((v_y(g)-v_y(\partial g)-c_y)_+\) is \(o(1)\) by \eqref{ct:two}. Using
this bounded continuous test function, we obtain (I) at \(c=0\). By
countability we can impose all these test conditions simultaneously.

We can now interpret the normalized characteristics as degrees. For a fixed
projective point over this field, dividing by a nonzero coordinate and
discarding the zero coordinates gives \(b_i\) including 1. The
characteristic of the hyperplane bundle divided by \(H\) tends to
\(\int-\min_i v(b_i)\,d\mu\). In fact, apart from bounded initial terms and
metric terms, the orders at finite points and the logarithm of the maximum
norm on the circle both give \(-\min_i\lambda_y(b_i)\). This limit is
precisely the degree of the line bundle computed over the valuation rings.
Taking the difference of two very ample line bundles, we obtain the same
conclusion for any fixed line bundle, including determinant bundles on
projective flag bundles. Throughout we may restrict to the closure of the
point. In particular, these comparisons hold on projective Grassmann
bundles. Their universal lattice is the intersection of the plane on the
generic fiber with the lattice of the ambient bundle. Over $R_v$, each
universal submodule is a direct summand and its quotient module is
torsion-free.

\subsection{The two possible positive ranks}

\begin{proof}[Proof of Theorem~\ref{ct:main}]
Suppose that on some subsequence the normalized excess is bounded below by
a positive constant. Extract a further subsequence as described above. For
the contact forms
\[
 \theta_j=dy_j-y_{j+1}\,dx\in\Omega,\qquad
 \nabla\theta_j=(\partial x)\theta_{j+1},
\]
the above identity follows from $\partial y_j=y_{j+1}\partial x$ and the
Leibniz rule. The algebraic independence of $x,y_0,y_1,\ldots$ over $k$
implies the linear independence of the $\theta_j$. By triangularity the
iterates $\nabla^j\theta_0$ are linearly independent, with diagonal
coefficients $(\partial x)^j$. Thus $\Omega=\bigcup_i W_i$ is
infinite-dimensional and its stable rank $b$ is positive.

Put $\mathcal E=\Omega_X^1(\log D)$. Along the actual curve, its
meromorphic generic fiber is represented by $W_0$ over $F$. The contraction
$\iota_\partial$ evaluates logarithmic forms on the tangent vector $f'(z)$,
where this tangent vector is regarded as a meromorphic section of
$f^*(T_X(-\log D))$. For any smooth metric,
\begin{equation}\label{ct:speed}
 \ctavg{\log^+\|\iota_\partial\|}=o(H).
\end{equation}
In fact, we can take finitely many inner compact coordinate neighborhoods
such that on the corresponding larger open sets there are regular algebraic
coordinates and the branches of the boundary are all given by coordinate
equations. For logarithmic coordinates, apply \eqref{ct:two} directly. For
an ordinary coordinate, translate it by a constant in $k$ so that it
becomes a bounded unit on the compact coordinate neighborhood, and then
apply the same estimate. The estimates on the whole circle for these
finitely many sets of coordinates give \eqref{ct:speed}.

To impose the integrality condition on the contraction, take the graph of
$\iota_\partial$ in $\mathcal E\oplus\OO_X$. On the generic fiber, the
intersection of this graph with the first summand is the contact line
$C=F\theta_0$ in $\mathcal E$, namely the kernel of the contraction. Both
define points in Grassmann bundles over $X$ with coordinates in $F$. On the
source, they extend by saturation across the discrete exceptional set, as
can be seen by cancelling the common factors of the Pl\"ucker coordinates.
Denote the universal bundles along these two lifts by $\mathcal G$ and
$\mathcal C$ respectively. At each valuation under consideration, any
integral row vector of the model of $\mathcal G$ projects into $\Lambda_v$.
In fact, properness gives a center on $X$. In an algebraic coordinate
neighborhood of this center, the differentials of regular coordinates and
the logarithmic differentials of local boundary equations all belong to the
logarithmic lattice. In case (II), the last coordinate of the graph shows
that the contraction of this row vector is integral, and hence the
computation concerning the uniformizer after Lemma~\ref{ct:logspan}
applies. The same argument applies to each integral row vector of
$\mathcal C$, since its contraction is zero.

In the two cases of the rank, we shall estimate the same line bundle
$\det\mathcal G$. In the case of rank one, it is related to the contact
line by the following alternating map
\[
 \Psi:\det\mathcal G\longrightarrow\mathcal C,\qquad
 (a,s)\wedge(b,t)\longmapsto t a-s b .
\]
In fact, $\iota_\partial(a)=s$ and $\iota_\partial(b)=t$, so the
contraction of the image is zero. On the generic fiber, take $a\ne0$ in the
kernel and take $t\ne0$. Thus $\Psi$ is an isomorphism over $F$. At each
valuation, this formula sends integral row vectors of the graph to an
integral row vector in the kernel, hence into the saturated lattice of
$\mathcal C$.

\paragraph{Stable rank one.}
Take a stable level $l\ge1$. Let $j$ be the first index satisfying
$\nabla^j\theta_0\notin W_l$. By the above linear independence, such a
$j\ge1$ exists. Since $\nabla W_l\subset W_{l+1}$, we have the following
isomorphism between lines
\[
 C\longrightarrow S_{l+1},\qquad
 \eta\longmapsto \nabla^j\eta\bmod W_l .
\]
For $\eta=a\theta_0$, every term containing a derivative of $a$ belongs to
$W_l$ by the minimality of $j$. This gives $F$-linearity. To prove
integrality, we iterate on the whole row vector $\eta$ in \eqref{ct:stable}
even if $a$ itself has a pole. Thus the composition with $\Psi$ preserves
lattices. By the determinant comparison and Proposition~\ref{ct:symbol}, we
obtain
\[
 \lim T_{\det\mathcal G}(R)/H\le\deg S_{l+1}\le0 .
\]

\paragraph{Stable rank two.}
All symbols have rank two. For any stable $j\ge1$, the map
\[
 W_0\longrightarrow S_j,\qquad
 \eta\longmapsto\nabla^j\eta\bmod W_{j-1}
\]
is the composition of the symbol isomorphisms. The composition obtained by
first projecting the graph and then applying this map preserves lattices.
Thus $\lim T_{\det\mathcal G}(R)/H\le\deg S_j\le0$.

\paragraph{The cost of projection.}
On the source, the projection identifies $\mathcal G$ with the subsheaf of
$f^*\mathcal E$ consisting of row vectors whose contractions are
holomorphic. At a crossing point, using a local parameter centered at the
corresponding point on the source, write the two pulled-back equations as
$z^a u$ and $z^b v$, where $u,v$ are units. For a logarithmic row vector
with coefficients $\alpha,\beta$, the principal part of its contraction is
\[
                 \frac{a\alpha(0)+b\beta(0)}{z}.
\]
Even at a crossing point, the two branches give only one surjective residue
functional, with the multiplicities appearing as its coefficients. At a
smooth boundary point, only the first term occurs. Thus the quotient sheaf
has length one at each visit, and the zero divisor of the determinant of
the projection is $(f^{-1}D)_{\rm red}$. For the product metric, the Gram
determinant of the graph shows that the norm of this determinant on the
circle is $(1+\|\iota_\partial\|^2)^{-1/2}$. By Jensen's formula and
\eqref{ct:speed} we obtain
\[
 T_{K_X+D}(f,R)-T_{\det\mathcal G}(R)
       =\Nbar_D(f,R)+o(H).
\]
In both cases we obtain a contradiction to the strictly positive lower
bound on the chosen subsequence.
\end{proof}
\endgroup

\section{First-order algebraic relations}\label{fo:section}
\begingroup
\providecommand{\CC}{\mathbb C}
\providecommand{\PP}{\mathbb P}
\providecommand{\QQ}{\mathbb Q}
\providecommand{\ZZ}{\mathbb Z}
\providecommand{\RR}{\mathbb R}
\providecommand{\OO}{\mathcal O}
\providecommand{\FF}{\mathcal F}
\providecommand{\GG}{\mathcal G}
\providecommand{\ord}{\operatorname{ord}}
\providecommand{\av}{\operatorname{Av}}
\providecommand{\Sing}{\operatorname{Sing}}
\providecommand{\dd}{\mathrm d}
\providecommand{\dlog}{\mathrm d\log}
\providecommand{\Supp}{\operatorname{Supp}}
\providecommand{\divi}{\operatorname{div}}
\providecommand{\rk}{\operatorname{rk}}
\providecommand{\norm}[1]{\left\|#1\right\|}
\providecommand{\abs}[1]{\left|#1\right|}
\subsection{Statement and radius convention}
If a dense curve does not satisfy \eqref{eq:target}, then by
Theorem~\ref{ct:main} its successive slopes satisfy an algebraic relation.
Below we shall prove that its tangent lift must be Zariski dense in
$\PP(T_X)$, thus excluding first-order relations.

For a fixed divisor, the use of the following weights changes the counting
function by $O(1)$. For a locally finite subset $A\subset\CC$, put
\[
 s_r(A)=\sum_{a\in A}w_r(a),\qquad
 w_r(a)=\log^+(r/|a|)\quad(a\ne0),\qquad w_r(0)=\log r .
\]
Denote by $\av_r$ the normalized angular average. For the characteristic
$T_L(f,r)$ of a line bundle, we use a smooth metric, integrate the
pulled-back first Chern form over discs, and then take the average with
respect to $\dd t/t$ from $1$ to $r$. When there is no confusion, we omit
$f$ or $r$. For an effective divisor $E$ not containing the generic image
point, $N_E$ counts the orders with weights $w_r$. Then
\[
               T_E=N_E+\av_r\big(-\log\norm{s_E(f)}\big)+O(1)
\]
for its canonical section. All metrics are kept fixed. We use additive
notation for line bundles.

Fix any sequence $r\to\infty$ and corresponding numbers $H\to\infty$ and
$0<\delta\le1$ such that for some fixed ample line bundle $A$ we have
\begin{equation}\label{fo:eq:two}
 \log r+\log(1/\delta)=o(H),\qquad T_A(f,r+\delta)=O(H).
\end{equation}
The errors below are all relative to this sequence. We may replace $\delta$
by a fixed positive proper fraction of itself. Changing the ample line
bundle does not affect this convention.

\begin{theorem}\label{fo:thm:main}
Let $X$ be a smooth projective surface and $D$ a reduced simple normal
crossing divisor (possibly empty). Suppose that $f:\CC\to X$ is Zariski
dense and that the curve $f_{[1]}$ formed by the tangent lines is
algebraically degenerate in $\PP(T_X)$. Then on every sequence satisfying
\eqref{fo:eq:two} we have
\begin{equation}\label{fo:eq:target}
                  T_{K_X+D}(f,r)\ \le\ s_r(f^{-1}D)+o(H).
\end{equation}
\end{theorem}

For two meromorphic functions, the improvement obtained can already be seen
at a common preimage point of two marked values. This point contributes
only once.

\begin{corollary}\label{fo:cor:joint}
Let $x,y$ be meromorphic functions on $\CC$, algebraically independent over
$\CC$. Suppose that $y'/x'$ is algebraic over $\CC(x,y)$. For arbitrary
finite sets $M_x,M_y\subset\PP^1$ consisting of distinct marked points,
along the sequences in \eqref{fo:eq:two} corresponding to $f=(x,y)$, we
have
\[
 (|M_x|-2)T_x+(|M_y|-2)T_y
 \ \le\ s_r\big(x^{-1}M_x\cup y^{-1}M_y\big)+o(H).
\]
\end{corollary}
\begin{proof}
Take the marked coordinate curves in $\PP^1\times\PP^1$. In affine
coordinates, the slope is the coordinate on the general fiber of
$\PP(T_X)$.
\end{proof}

For example, $x=e^h$ and $y=e^{a h}$ satisfy the above assumptions if $h$
is a nonconstant entire function and $a\notin\QQ$. The distinct exponents
$u+av$ give linearly independent exponential functions, and the slope is
$ay/x$. Both exponential functions omit zero and infinity. The union in the
corollary counts a simultaneous visit to two marked points once, while
separate applications of the one-variable theorem would count it twice.

\subsubsection{Elementary estimates on the chosen sequence}
If $u$ is a fixed nonzero meromorphic function satisfying
$T_u(r+\delta)=O(H)$, then
\begin{equation}\label{fo:eq:log}
        \av_r\log^+|u'/u|=o(H),\qquad T_{u'}(r+\delta/2)=O(H).
\end{equation}
Here $T_u$ denotes the usual characteristic on $\PP^1$. For the two-radius
logarithmic derivative estimate, choose a circle of radius between
$r+2\delta/3$ and $r+3\delta/4$ avoiding the divisor. By the
Poisson--Jensen formula, an upper bound for $|u'/u|$ on $|z|\le r+\delta/2$
is
\[
 C(r+1)\delta^{-2}(1+H)+
                \sum_a\big(|z-a|^{-1}+C/\delta\big).
\]
The sum runs over the zeros and poles inside the outer circle, counted with
multiplicities. Their total number is $O((r+1)(1+H)/\delta)$ by the
counting bound at radius $r+\delta$. The Poisson term uses the estimate
$\av|\log|u||=O(1+H)$ there. The average of $|z-a|^{-1/2}$ on each circle
of radius at least one is uniformly bounded. Taking the square root,
averaging and then using the concavity of the logarithm, we obtain the
first estimate at both required radii with error
$O(1+\log H+\log r+\log(1/\delta))$. At $r+\delta/2$, the identity
$u'=u(u'/u)$ then bounds the proximity term of $u'$ by $O(H)$. Since the
pole count of $u'$ is at most twice that of $u$, we get the second
estimate. Constant functions with zero derivative cause no difficulty.

Every fixed rational function of $f$ defined at its generic point has
characteristic $O(H)$ at the outer radius. The same estimate holds for a
fixed rational map to a projective space. Represent the map by sections of
a sufficiently high power of some ample line bundle and cancel the common
zeros. The projective coordinates are germs of meromorphic functions on the
source, so after cancellation of the common zeros, the map extends across
isolated points of indeterminacy. Thus, when lifting to a resolution of the
image by the birational inverse map, \eqref{fo:eq:two} still holds. The
line lift uses rational functions of the coordinates and their first
derivatives, so \eqref{fo:eq:two} still holds after shrinking $\delta$ by a
fixed factor.

\subsection{A dense leaf on a reduced model}
The tangent lift in the theorem determines a foliation on a resolution of
its image. We first establish the estimates on such a surface and
distinguish the boundary components invariant under the foliation from the
boundary components crossed by the leaves.

Let $Y$ be a smooth projective surface, $B\subset T_Y$ a saturated rank-one
foliation, and $g:\CC\to Y$ a Zariski dense entire curve tangent to it.
Throughout the argument on $Y$, we require that \eqref{fo:eq:two} hold for
$g$ with an ample line bundle on $Y$ and the same $r,H$. As mentioned
before, for each fixed birational lift, we may replace $\delta$ by a fixed
positive fraction of it.

A saturated rank-one subsheaf of a vector bundle on a smooth surface is
reflexive, hence invertible. Put $K_B=B^\vee$ and let $S$ be the finite
zero set of the anchor map $B\to T_Y$. We assume that $B$ is reduced in the
sense of Seidenberg \cite{Seid}. At a singularity, a local generator $V$
either has two nonzero eigenvalues whose ratio does not belong to
$\QQ_{>0}$, or has exactly one nonzero eigenvalue. We use the following
classical facts in \cite[\S3]{br}.
\begin{itemize}
\item There are at most two local invariant irreducible analytic curve
germs through such a singularity, and each germ is smooth.
\item Reduction can be achieved by point blow-ups. Every subsequent point
blow-up of a reduced foliation preserves its reducedness and produces an
invariant exceptional curve.
\end{itemize}
For the last assertion, one can lift a local generator in a chart of the
blow-up. At a regular point one needs to clear a simple pole, while at a
reduced singularity the linear part is not a scalar matrix. In both cases
the saturated transform leaves the exceptional divisor invariant.

Visits to a fixed point give only finitely many image germs. For vanishing
along each germ, each increase of the vanishing order by one imposes at
most one linear condition, while the dimension of the space of sections
grows quadratically with the degree.

\begin{lemma}\label{fo:lem:visits}
Under the assumption that \eqref{fo:eq:two} holds for $g$, for any finite
set $P\subset Y$, we have
\[
              \sum_{g(a)\in P} w_r(a)\ord_a(g^*\mathfrak m_{g(a)})=o(H).
\]
Here the $\ord$ of an ideal means the minimum of the orders of its local
generators.
\end{lemma}
\begin{proof}
At a regular point, all image germs arriving at the point lie on the same
smooth local leaf. At a singularity, a nonconstant holomorphic map germ has
an irreducible analytic image germ, which is invariant by tangency. Thus
only finitely many smooth germs occur over $P$.

Fix a very ample line bundle $A$ on $Y$. For all sufficiently large
integers $m$, choose a nonzero section $s_m$ of $mA$ vanishing to order at
least $L_m=\lfloor c m^2\rfloor$ along each of the listed germs at the
given points. This is possible when $c>0$ is sufficiently small, since each
germ imposes at most $L_m$ conditions and $h^0(Y,mA)=(A^2/2)m^2+O(m)$. By
the smoothness of these germs, the vanishing order after composition is at
least $L_m\ord_a(g^*\mathfrak m_{g(a)})$, while density ensures that
$s_m(g)\not\equiv0$. By the First Main Theorem, the product of $L_m$ and
the above sum is at most $m T_A(g,r)+O_m(1)$. It suffices to divide by $H$,
take the upper limit for each fixed $m$ and then let $m$ tend to infinity.
\end{proof}

Let $u$ be the meromorphic section of $g^*B$ given in a local frame by
$g'=uV$. We denote its scalar coefficient by the same letter and denote the
weighted counts of its zeros and poles by $N_0(u)$ and $N_\infty(u)$
respectively.

The scalar $u$ is used to compare the parameter on the source with the time
along the vector field. To estimate its poles, we only need to count visits
to the singularities. To estimate its size on the circle, we also need to
control the approach to the singularities. At a saddle-node, we shall
interpolate along a formal separatrix, using only finitely many of its
coefficients each time.

\begin{proposition}\label{fo:prop:time}
For a reduced foliation on a surface with a dense tangent curve, we have
\begin{equation}\label{fo:eq:time}
    T_{K_B}=o(H),\qquad
    N_0(u)+N_\infty(u)+\av_r\abs{\log\norm u}=o(H).
\end{equation}
\end{proposition}
\begin{proof}
The ideal generated by the coefficients of $V$ contains some fixed power of
the ideal of $S$. Dividing the corresponding component of $g'$ by the
coefficient of least order in $V$, we see that the pole order of $u$ is at
most a fixed multiple of $\ord_a g^*\mathfrak m_{g(a)}$ at a visit to $S$.
Lemma~\ref{fo:lem:visits} then gives $N_\infty(u)=o(H)$.

We prove $\av_r\log^+\norm u=o(H)$. On compact subsets of the regular part,
apply \eqref{fo:eq:log} to local algebraic coordinates bounded on the
chosen charts. At a nondegenerate singularity, take coordinates $(x,y)$
centered at the point. Since $|V|\ge c\max(|x|,|y|)$, the larger modulus of
the two components of the vector field is at least a positive constant
times the modulus of the corresponding coordinate. Thus applying
\eqref{fo:eq:log} to this coordinate suffices to estimate the contribution
of the time factor. In all these estimates, a set of angles of measure zero
may be omitted.

At a saddle-node, choose local algebraic coordinates $(x,y)$ diagonalizing
the linear part, so that $Vy=\lambda y+O(|(x,y)|^2)$, $\lambda\ne0$ and
$Vx=O(|(x,y)|^2)$. There exists a unique invariant formal graph $y=\phi(x)$
tangent to the eigenline corresponding to the zero eigenvalue. Indeed,
the equation $Vy-\phi' Vx=0$ along $y=\phi(x)$ determines each coefficient
of degree $j\ge2$ with nonzero multiplier $\lambda$. No convergence is
needed here.
For any integer $L\ge2$, take the polynomial truncation up to degree $L$
and write $y_L=y-\phi_{\le L}(x)$. Then we have
\[
        V y_L=y_L(\lambda+O_L(|x|+|y_L|))+O_L(x^{L+1}).
\]
In a fixed small chart, when $|y_L|\ge |x|^L$, we have
$|u|\le C|(y_L\circ g)'/(y_L\circ g)|$. Here $y_L$ is a rational function
on $Y$. On the complementary region, by the isolatedness of the zero, for
some exponent $b$ independent of $L$, we have
\[
                   |u|\le C_L |x|^{-b} |g'|.
\]
Here we use interpolation to compensate for the effect of the power of the
reciprocal of the distance. Take $L=\lfloor c m^2\rfloor$ and a nonzero
section $s_m\in H^0(Y,mA)$ vanishing to order $L$ along the formal graph as
in Lemma~\ref{fo:lem:visits}. Taylor expansion in $y_L$ gives
$\norm{s_m}\le C_m|x|^L$ on $|y_L|<|x|^L$. Make a global normalization so
that $\norm{s_m}\le1$. By the First Main Theorem, the contribution of
$b\log^+(1/|x|)$ on this region to the mean is at most
\[
                   \frac{b}{L}\big(mT_A(g,r)+O_m(1)\big).
\]
The positive logarithm of the speed in the ambient metric is $o(H)$ by a
finite covering and \eqref{fo:eq:log}. For each $m$, the region outside the
small charts of the singularities is compact and regular. Taking limits in
the same order as above gives the asserted upper bound.

Since $g$ is dense, the foliation has no rational first integral. In
particular, $K_B$ is pseudo-effective by the nef model theorem
\cite[Corollary 1 and the following paragraph]{br}. Applying the First Main
Theorem to some multiple of $K_B+\epsilon A$ for each rational number
$\epsilon>0$ gives $\liminf T_{K_B}/H\ge0$. Now the identity
\[
 T_{K_B}+ N_0(u)+\av_r\log^+\frac1{\norm u}
                =N_\infty(u)+\av_r\log^+\norm u+O(1)
\]
gives \eqref{fo:eq:time}.
\end{proof}

\subsection{The moving intersection points}
Let $\Delta$ be a reduced divisor on $Y$ and write it as $I+J$, where $I$
consists of the invariant components. To count visits to $J$, we first
separate its branches from the singularities of the foliation. Once the
branches are smooth, each blow-up at such a singularity decreases the order
of the normal component along the branch. All newly produced exceptional
curves are invariant. We apply Proposition~\ref{fo:prop:time} on the final
model.

\begin{lemma}\label{fo:lem:separate}
After some point blow-ups, we may assume that $J$ is disjoint from $S$. At
the same time we may also keep the reduced total inverse image of a simple
normal crossing divisor a simple normal crossing divisor.
\end{lemma}
\begin{proof}
First resolve the reduced divisor. All exceptional components produced on
the reduced model are invariant. Suppose that a smooth non-invariant branch
passes through a singularity. Write the branch as $y=0$ and the generator
as $V=a(x,y)\partial_x+b(x,y)\partial_y$. Then $k=\ord_0 b(x,0)$ is
positive and finite. In the chart $y=xt$ of the blow-up, the transformed
generator is
\[
        a(x,xt)\partial_x+
                    \frac{b(x,xt)-t a(x,xt)}{x}\partial_t .
\]
Since the linear part at the center is not a scalar matrix, no exceptional
factor needs to be canceled. The order of the normal coefficient along the
strict transform is now $k-1$. The strict transform of a smooth branch has
exactly one point over the center. Thus at each step of blowing up a
singularity on $J$, the sum of these finite orders at the points where the
branches meet the singularities decreases, even if two branches pass
through the point. The assertion on normal crossings can be verified in the
two standard charts.
\end{proof}

Apart from finitely many tangency points and crossing points, the
multiplicity of each visit is equal to one plus the vanishing order of $u$.
The estimate of the time factor controls this excess, while interpolation
controls all visits to these exceptional points.

\begin{proposition}\label{fo:prop:transverse}
On the separated model, we have
\[
              T_J(g,r)=s_r(g^{-1}J)+o(H).
\]
This estimate counts the points in the union of the inverse images.
\end{proposition}
\begin{proof}
We first estimate the proximity function. At any point of a component $C$
of $J$, choose a regular algebraic equation $h=0$ and an algebraic frame
$V$ of $B$. Some $V^k h$ must be nonzero at the point. Otherwise, the local
leaf would be contained in $C$, and hence by analytic continuation $C$
would be invariant. Shrink the chart to a relatively compact subchart on
which $|V^k h|$ has a fixed positive lower bound. The functions $h_j=V^j h$
($0\le j\le k$) are all nonzero rational functions. Away from isolated
zeros and poles, we have
\[
             \frac{h_{j+1}(g)}{h_j(g)}
                    =\frac{1}{u}\frac{(h_j\circ g)'}{h_j\circ g}.
\]
Multiplying these equalities, the intermediate factors on the left cancel
successively. Thus on this chart, the positive part of the logarithm of
$1/|h(g)|$ is at most a constant plus the sum of the positive parts of the
logarithms of the moduli of the right-hand sides of the equalities. On
finitely many compact subcharts, these averages are all $o(H)$ by
\eqref{fo:eq:log} and \eqref{fo:eq:time}. This proves $m_C=o(H)$.

Each component has only finitely many points of tangency, since the normal
coefficient restricted to the smooth connected curve corresponding to this
component is a nonzero holomorphic section. These points of tangency
together with the intersection points of the components of $J$ form a
finite set $P$. Outside $P$, by straightening the foliation we see that a
visit to $J$ contributes exactly $1+\ord_a u$ to $N_J$. At a point of $P$,
the order on the plaque is a fixed finite integer. Thus, during a visit to
$P$, the order in $N_J$ is bounded above by some fixed multiple of
$\ord_a(g^*\mathfrak m_{g(a)})$, even when two factors vanish
simultaneously. The conclusion follows from Lemma~\ref{fo:lem:visits} and
the estimate for zeros in \eqref{fo:eq:time}.
\end{proof}

\subsection{The invariant divisor}
We still need to count the invariant components with coefficient one. The
estimate for the time factor makes the limiting nef class of the curve
orthogonal to $K_B$. We use the classification of foliations to turn this
orthogonality into an upper bound for the degree of $K_Y+I$.

\begin{proposition}\label{fo:prop:invariant}
On a smooth reduced model with a Zariski dense tangent entire curve, for
any reduced invariant divisor $I$, we have
\[
                    \limsup T_{K_Y+I}(g,r)/H\le0 .
\]
\end{proposition}

\subsubsection{The degree class}
From any subsequence we can further extract a subsequence along which the
numerical linear functional
\[
              \alpha\cdot L=\lim T_L(g,r)/H
\]
is defined for all line bundles on the fixed smooth surface. In fact, the
Néron--Severi space is finite dimensional, numerically trivial line bundles
admit flat metrics, and the bounds given by ampleness assure boundedness on
a basis. We identify numerical classes of curves with numerical classes of
divisors by the intersection form. By the First Main Theorem, $\alpha$ is
nef. We can make the same construction on finitely many other models, and
the classes thus obtained are compatible under pushforward. The case
$\alpha=0$ is obvious.

By Proposition~\ref{fo:prop:time}, we have $\alpha\cdot K_B=0$. We use two
results on foliations on surfaces.
\begin{enumerate}[label=(\alph*)]
\item The nef contraction theorem and the theorem on numerical dimension
zero, in the formulation of
\cite[Corollary 1, the paragraph following it, and Theorem 2]{br}. The
reduced foliation is not a fibration by rational curves. There exists a
birational morphism $\rho:Y\to Y_0$ to a projective surface with at most
cyclic quotient singularities, and
\[
            K_B=P+N,\qquad P=\rho^*K_{B_0}\ \text{nef},\qquad
                   N\ge0,\quad \Supp N=\operatorname{Exc}(\rho).
\]
If $P\equiv0$, then there exists a finite cover of $Y_0$ by a smooth
projective surface, which is étale in codimension one and on which the
lifted foliation is generated by a global holomorphic vector field with
only isolated zeros.
\item The classification of foliations admitting a Zariski dense tangent
entire curve, in the formulation of
\cite[Theorem 21 and the start of \S6.1]{gu}. After a birational
transformation, the foliation is either transverse to the general fibre of
some rational or elliptic fibration, or induced by a holomorphic vector
field on some finite covering surface. In the latter case, we only use a
dominant and generically finite rational map from a smooth projective
surface under which the pullback foliation is generated by a global
holomorphic vector field.
\end{enumerate}
Since the pairing of each term in the decomposition with the limiting class
is nonnegative, we have $\alpha\cdot P=0$, and $\alpha\cdot E=0$ holds for
every component $E$ of $N$.

\subsubsection{Vanishing positive part}
Suppose that $P\equiv0$. Put $I_0=\rho_* I$, where the contracted
components are omitted. The surface $Y_0$ is $\QQ$-factorial. We have
\[
     \alpha\cdot(K_Y+I)=(\rho_*\alpha)\cdot(K_{Y_0}+I_0)
\]
since the discrepancy divisors are all exceptional. Let $q:M\to Y_0$ be the
cover in (a) and $V$ the generating vector field. Since the cover is étale
at the generic point of each divisor, we have
$K_M+(q^{-1}I_0)_{\rm red}=q^*(K_{Y_0}+I_0)$ as rational divisor classes.

The flow of $V$ has a Zariski dense orbit. In fact, take a regular
noncritical map germ of $\rho g$ over the étale locus and lift it locally.
The lifted map germ lies in an orbit, while by analytic continuation the
original map germ is Zariski dense. The above assertion follows from the
finiteness of $q$. The identity component of the automorphism group of a
smooth projective variety is an algebraic group \cite{aut}. The Zariski
closure of the one-parameter subgroup in it has an open orbit and preserves
each component of $(q^{-1}I_0)_{\rm red}$. For the latter assertion,
invariance under the flow holds first on the smooth part of the component
and then on its closure, and the stabilizer of the component is Zariski
closed.

There are two global vector fields in the Lie algebra of this group which
are linearly independent at a general point. Their exterior product
vanishes along each component of $(q^{-1}I_0)_{\rm red}$, since both are
tangent to the component there. This exterior product gives a nonzero
section of the following line bundle
\[
                       -K_M-(q^{-1}I_0)_{\rm red}.
\]
Pushing forward its effective divisor and dividing by $\deg q$, we see that
$-(K_{Y_0}+I_0)$ is numerically equivalent to an effective rational
divisor. By pullback we see that the class $\rho_*\alpha$ pairs
nonnegatively with effective divisors. This proves the required inequality
when $P\equiv0$.

\subsubsection{A comparison under a generically finite map}
A global vector field makes the canonical class of its foliation
anti-effective. Over reduced singularities, the discrepancy coefficients
have the sign needed to carry this comparison over to a resolution.

\begin{lemma}\label{fo:lem:cover}
If a holomorphic vector field on a smooth projective surface $M$ induces
the foliation $B$ through a dominant and generically finite rational map
$M\dashrightarrow Y$, then $P\equiv0$.
\end{lemma}
\begin{proof}
Resolve the map by $b:Z\to M$ and denote the resulting morphism by
$\pi:Z\to Y$. Denote the saturated foliation on $Z$ by $B_Z$. We claim that
\[
                         K_{B_Z}-\pi^*K_B\ \text{is effective}.
\]
On $Z$ the differential induces a nonzero rational homomorphism
$B_Z\to\pi^*B$. At the generic point of any curve mapping onto a curve
this homomorphism is regular, since the anchor of $B$ gives a subbundle
outside finitely many points. For a contracted prime divisor $E$, restrict
its divisorial valuation to $\CC(Y)$. Up to a positive multiple, the
restriction is still a divisorial valuation. In fact, under a finite
extension of function fields, the index of the value groups is finite and
the residue field extension is also finite. On a smooth surface, a
divisorial valuation can be represented by a curve after finitely many
point blowups. Lift $\pi$ rationally to this model. By properness we obtain
a morphism near the generic point of $E$, and $E$ maps onto a curve on this
model. The preceding subbundle argument applies. Under a point blowup of a
reduced foliation, if the centre is a singular point, the new canonical
bundle is the pullback of the original canonical bundle, and if the centre
is a regular point, it is this pullback plus the exceptional curve. This
follows from the coordinate calculation in Lemma~\ref{fo:lem:separate} and
the pole of order one at a regular centre. The pullbacks of these
discrepancy divisors near $E$ are all effective. This proves the above
claim for every prime divisor.

On $M$, the given vector field defines a nonzero section of the saturated
tangent line bundle of the foliation. Its dual, the canonical bundle of
the foliation, is therefore anti-effective. On $Z$, the canonical bundle
of the lifted foliation differs from the pullback of this bundle by a
$b$-exceptional divisor. For an ample divisor $A_M$, we obtain
\[
        0\ge b^*A_M\cdot K_{B_Z}\ge b^*A_M\cdot\pi^*P\ge0 .
\]
Applying the Hodge index theorem to the big and nef class $b^*A_M$, we
obtain $\pi^*P\equiv0$, since $(\pi^*P)^2\ge0$. Hence $P\equiv0$.
\end{proof}

\subsubsection{The transverse fibration}
Suppose that $P\not\equiv0$. By (b) and Lemma~\ref{fo:lem:cover}, there
exists a rational or elliptic fibration whose general fibre is transverse
to the foliation. We may replace $Y$ by a common smooth resolution of this
model and $Y$ so that $p:Y'\to C$ is a morphism. Denote the resolution
morphism by $\nu:Y'\to Y$ and the transformed foliation by $B'$. By the
stability of reducedness under point blowups, $B'$ is reduced on this
surface. For a smooth general fibre $F$, we have
\[
 K_{B'}\cdot F=0,\qquad
 K_{B'}=\nu^*P+\nu^*N+E',\quad E'\ge0 .
\]
The first equality holds because $B'|_F$ maps isomorphically onto the
constant line bundle given by the tangent line to the base. A general fibre
avoids all the centres of the birational transformations on the fibration
side. Thus $F\cdot\nu^*P=0$. Both $F$ and $\nu^*P$ are nef and nonzero, and
$F^2=0$. By the Hodge index theorem, $\nu^*P$ is a positive multiple of
$F$. Applying the same theorem to a limiting class $\alpha'$ on the surface
upstairs, we see that $\alpha'$ is a nonnegative multiple of $F$, since
$\alpha'\cdot\nu^*P=\alpha\cdot P=0$.

Let $I'$ consist of the strict transform of $I$ and all the exceptional
curves of $\nu$, each component having coefficient one. These curves are
all invariant. By the local description in \cite[\S3]{br}, a reduced
invariant divisor on a reduced surface has at most normal crossings. Thus
we have
\[
                         \nu^*(K_Y+I)\ \le\ K_{Y'}+I'
\]
up to linear equivalence, which follows from the fact that the multiplicity
is at most two at each blowup. It suffices to prove
\begin{equation}\label{fo:eq:fibre}
                (K_{Y'}+I')\cdot F=2g(F)-2+I'\cdot F\le0.
\end{equation}

To prove this bound, notice that too many invariant marked points would
determine the horizontal lift uniquely. Remove finitely many values from
the base of $p$ so that the fibres are smooth, the foliation is everywhere
transverse to the fibres, and the horizontal part of $I'$ is finite étale
over the remaining base. Over a small disc, parallel transport gives
biholomorphic maps between the fibres preserving the marked points. In
fact, we can lift the coordinate vector field on the disc and use the
compactness of the fibres. Thus, when $g(F)=1$, the smooth family is
isotrivial.

Suppose that $I'\cdot F\ge3$ in genus zero, or $I'\cdot F\ge1$ in genus
one. After a finite base extension, the required marked points give
distinct algebraic horizontal sections. In genus zero, three of these
sections identify the generic fibre with $\PP^1$ marked at $0,1,\infty$. In
genus one, the marked elliptic curve has constant $j$-invariant and becomes
a fixed elliptic curve with origin after a further finite extension. In
fact, an isomorphism over the algebraic closure of the function field can
be defined over some finite extension. In both cases, we can shrink the
base to obtain an algebraic product isomorphism.

In the product, the difference between the horizontal lift of a local
vector field on the base and the product lift is, on each compact fibre, a
holomorphic vector field vanishing at the constant marked points. By the
degree of the tangent bundle, such a vector field must be zero. Thus the
projection to the fixed fibre gives a nonconstant rational first integral
on a generically finite cover. It descends to a nonconstant first integral
downstairs. In fact, extend a nonzero generator of the rational foliation
as a derivation to this finite extension of function fields.
Differentiating the monic minimal polynomial of a nonconstant first
integral upstairs and using minimality, we see that all its coefficients
are annihilated by this derivation, while at least one coefficient is
nonconstant. This contradicts the existence of a dense tangent curve. Hence
\eqref{fo:eq:fibre} holds, which completes the proof of
Proposition~\ref{fo:prop:invariant}.

\subsection{Passage from a web and conclusion}
\begin{proof}[Proof of Theorem~\ref{fo:thm:main}]
Let $W$ be the Zariski closure of $f_{[1]}$. By cancelling the common zero
divisor of the components of the derivative, we can extend the line lift
across the critical points. Since $W$ maps dominantly to $X$ and is a
proper subvariety of the threefold $\PP(T_X)$, it is an irreducible surface
generically finite over $X$. On a smooth resolution, its tautological line
determines a line in the tangent space on the dense open set where the map
is étale. Saturate this rational line, reduce the singularities, resolve
the inverse image of the boundary, and finally apply
Lemma~\ref{fo:lem:separate}. In this way we obtain a smooth projective
surface $Y$, a generically finite morphism $\pi:Y\to X$, a reduced
one-dimensional foliation $B$, and a dense tangent lift $g$ of $f$. Under
all the rational modifications made on the line lift, \eqref{fo:eq:two}
still holds after decreasing $\delta$ to a fixed fraction of its original
value.

Put $\Delta=(\pi^{-1}D)_{\rm red}=I+J$. Pullback of logarithmic two-forms
gives a nonzero morphism
\[
                         \pi^*(K_X+D)\longrightarrow K_Y+\Delta .
\]
In adapted coordinates, the pullback of each boundary equation is a
monomial times a unit, and the ordinary Jacobian determinant is nonzero at
the generic point. Thus we have
\[
 \begin{aligned}
      T_{K_X+D}(f,r)
      &\le T_{K_Y+I}(g,r)+T_J(g,r)+O(1)\\
      &\le s_r(g^{-1}J)+o(H)\le s_r(f^{-1}D)+o(H)
 \end{aligned}
\]
by Propositions~\ref{fo:prop:transverse} and~\ref{fo:prop:invariant}. This
also covers the case $D=0$.
\end{proof}
\endgroup

\section{Area limits of holomorphic discs}\label{ar:section}
\begingroup
\setlist[enumerate]{label=\textup{(\roman*)},leftmargin=2em}
\def\Prob{\mathbb P}
\def\dd{\mathrm d}
\def\FS{\omega_{\mathrm{FS}}}
\def\im{\mathrm i}
\def\points{\mathsf P}
\def\GG{\mathcal G}
\def\dist{\operatorname{dist}}

Duval \cite{DuvSing} proved that an algebraic curve on a projective surface
to which an Ahlfors current gives positive mass is a rational or elliptic
curve. His improvement \cite{Duv} of Brody's lemma (see \cite{Brody} for
the original lemma) gives an entire curve which meets a given compact set
of positive current mass in a set of positive area. For the Second Main
Theorem, we need to know \emph{how much} area passes to each kind of limit
and which intersections are still preserved after taking limits. As Huynh
and Xie \cite{HX} proved, even a single entire curve can give rise to
infinitely many Ahlfors currents with distinct cohomology classes.

Even if each disc avoids the divisor, intersection points may still appear
in the limit. Blow up the origin of $\C^2$ and denote the exceptional curve
by $E$. For $h\ge1$, consider the lifted discs
\[
 t\longmapsto(t^h,\varepsilon,[t^h:\varepsilon]),
 \qquad \varepsilon>0 .
\]
They avoid $E$. Outside the origin, these discs converge to
$(t^h,0,[1:0])$, whose extension intersects $E$ with order $h$. In the
coordinate $t=\varepsilon^{1/h}s$, the limit is $(0,0,[s^h:1])$, namely a
bubble of degree $h$ on $E$. These two scales correspond to the same point
on the original disc. To avoid double counting, one must compare these two
scales before taking the limit.

In this section, $D$ denotes the source disc, $A$ denotes the area of the
limit map, and $H$ denotes the hyperplane class of a fixed embedding of the
target space. In applications, if we need to discard subdiscs, we still
keep the original affine scale when estimating the remaining concentration
points.

\subsection{Discs and roots}

Let $X\subset\PP^N$ be a smooth projective variety. Fix a Fubini--Study
form $\omega$ on $X$, and normalize it so that the area of a projective
line is one. Denote the hyperplane class by $H$. Each member of the $i$-th
family consists of a bounded Euclidean open disc $D\subset\C$ and a
nonconstant map $f$ holomorphic on some neighborhood of $\overline D$ with
values in $X$. Equip this family with a finite positive measure $\tau_i$.
Throughout the paper we use standard Borel parameter spaces and measurable
families. Write $f^*\omega=F^2\,\dd A$, where $\dd A$ is the plane area
measure. Assume that
\begin{equation}\label{ar:hyp}
 \begin{split}
 0<M_i&=\int\!\!\int_D f^*\omega\,\dd\tau_i<\infty,\\
 B_i&=\int \operatorname{length}_\omega(f|_{\partial D})\,\dd\tau_i,
 \qquad B_i+\|\tau_i\|=o(M_i).
 \end{split}
\end{equation}
The length is counted with multiplicity. In applications, the measure
$\tau_i$ may mix concentric discs taken from the same entire curve.

Sample a disc, the map on it and a point $z$ according to the probability
measure $\dd\tau_i\, f^*\omega(z)/M_i$. Call $z$ the root. It is almost
surely a regular point. To normalize the speed at the root, write
\begin{equation}\label{ar:scales}
  \ell=1/F(z),\qquad \Delta_i=(D-z)/\ell,\qquad
  g_i(t)=f(z+\ell t),\qquad \nu_i=g_i^*\omega=G_i^2\,\dd A .
\end{equation}
In particular, $G_i(0)=1$. Put $\nu_i=0$ outside $\Delta_i$. Denote by
$D(a,s)$ the Euclidean open disc with center $a$ and radius $s$.

Isolated points may carry finite mass, and besides these there is at most
one point in every neighborhood of which the area is unbounded. Denote the
set of points of the former kind by $S$, and delete the point $P$ of the
latter kind from the domain.

\begin{theorem}\label{ar:limits}
Under condition \eqref{ar:hyp}, every subsequence admits a further
subsequence and a coupling of the samples preserving the above marginal
distributions such that the following hold almost surely.
\begin{enumerate}
\item $\Delta_i$ eventually contains each compact subset of $\C$. There is
a domain $\Omega$ equal to $\C$ or $\C\setminus\{P\}$, where $P\ne0$. In
the latter case, for every neighborhood of $P$, its $\nu_i$-area tends to
infinity.
\item There is a holomorphic map $g:\Omega\to X$ satisfying
$\nu=g^*\omega=G^2\,\dd A$, $G(0)=1$, and
\begin{equation}\label{ar:measurelim}
                 \nu_i\ \longrightarrow\ \nu+\sum_{a\in S} b_a[a]
                           \quad\text{locally weakly on }\Omega .
\end{equation}
Here $S\subset\Omega$ is locally finite, $0\notin S$, and each $b_a$ is a
positive integer. $g_i$ converges smoothly on compact subsets of
$\Omega\setminus S$ to $g$.
\item If $A=\nu(\Omega)<\infty$, then $g$ extends to a nonconstant rational
map on $\PP^1$.
\end{enumerate}
The limit data satisfy the change of root identity \eqref{ar:exchange}
below.
\end{theorem}

We record $P$ even when $g$ extends across it, since the area of the
approximating discs still becomes unbounded there. Write $J=1$ when $P$
occurs, and $J=0$ otherwise. Put
\begin{equation}\label{ar:fullmass}
            V=\begin{cases}A+\sum_{a\in S} b_a& J=0,\\
                          \infty& J=1.\end{cases}
\end{equation}
Thus, $A$ measures the area of the map itself, while $V$ also counts all
the mass concentrated at finite points of the parameter plane.

\subsubsection{Exchange of two roots}

On the original disc, two points integrated with respect to the same area
measure can be interchanged. Rescaling preserves this symmetry as long as
each move is measured in the unit of length at its starting point.

Denote the data in Theorem~\ref{ar:limits} by $p$, and their law by
$\Prob$. For a regular point $t$ outside $S$, change the root to $t$ by
$s\mapsto t+s/G(t)$, and denote the transformed data by $p[t]$. For every
nonnegative Borel function $\Phi$, we have
\begin{equation}\label{ar:exchange}
   \E\int_\Omega\Phi(p,t)\,\dd\nu(t)
       =\E\int_\Omega\Phi(p[t],-tG(t))\,\dd\nu(t).
\end{equation}
In the new coordinate, the second argument on the right hand side is just
the position of the old root. If a family of point sets or measures
transforms by pullback under these changes of root, we call it compatible.

By means of this symmetry, even when the total area is infinite, we can
still count points per unit area. For a compatible locally finite set $Q$
on $\Omega$, distribute a unit mass at each point $a$ uniformly with
respect to $\nu$ over a disc centered at $a$. Increase the radius of this
disc until its area reaches $1/2$ or its radius reaches half the distance
from this point to $P$, whichever occurs first (the latter rule applies
only when $P$ exists). The resulting disc $U_a$ has positive and finite
area, since $A$ is at least one if finite. The expectation of the density
received at the root is defined to be the intensity
\begin{equation}\label{ar:intensity}
                     \I([Q])=\E\sum_{a\in Q}
                             \frac{\one_{\{0\in U_a\}}}{\nu(U_a)} .
\end{equation}
By the exchange property, the intensity obtained is the same however we
compatibly choose the probability densities with respect to $\nu$. On the
part where $A<\infty$, we may distribute each unit mass over the whole
domain, thus obtaining $\E[\#Q/A\,\one_{\{A<\infty\}}]$ on this part. We
adopt the convention $1/\infty=0$.

In the case without deletion, Theorem~\ref{ar:budget} below gives
\begin{equation}\label{ar:concentration}
                  \I([S])\le \E\left[\frac{\one_{\{V<\infty\}}}{A}\right].
\end{equation}
Only limits with finite full mass contribute to the right hand side, while
the left hand side counts the concentration points even for maps of
infinite area.

\subsection{Compactness at a sampled root}\label{ar:sec:compactness}

\subsubsection{An inverse disc estimate}\label{ar:sec:inverse}

We need a quantitative form of the inverse disc estimate. As the target
discs shrink, the coefficient of the area error term must tend to zero,
while the coefficient of the boundary length term may depend on the size of
the target discs. For a nonconstant meromorphic function $x$ defined on
some neighborhood of a closed disc, denote by $A_x$ the spherical area, by
$L_x$ the spherical boundary length, and by $n(y)$ the number of preimages
of $y$ in this disc (the total spherical area is normalized to one). Then
we have
\begin{equation}\label{ar:countn}
             \int |n(y)-A_x|\,\FS(y)\le C L_x .
\end{equation}
In fact, it suffices to apply Stokes' formula to the pullback of the
logarithm of the chordal distance to $y$. The $dd^c$ of this logarithm is
$[y]-\FS$, where $dd^c=(2\pi)^{-1}\Delta\,\dd A$, and the integral of the
norm of its differential with respect to $y$ is uniformly bounded
(independently of the point of evaluation). The image of the boundary and
the branch values can both be neglected.

For $q\ge3$ open round discs on the sphere with pairwise disjoint closures,
denote by $I_j$ the number of relatively compact connected components over
the $j$-th disc. These are precisely the islands in Ahlfors' theory of
covering surfaces \cite{AhlCover}. We follow Eremenko \cite[\S5]{arerem}.
They satisfy
\begin{equation}\label{ar:ahl}
                     \sum I_j\ge(q-2)A_x-C_{\mathcal U}L_x .
\end{equation}
Here and below, the subscript $\mathcal U$ indicates that dependence on the
whole finite family of target discs is allowed.

Choose on the sphere a connected finite graph with piecewise smooth edges
such that it has exactly $q$ faces and each face contains one closed disc.
For example, first surround the first $q-1$ discs separately by circles,
and then join these circles by a tree consisting of arcs in the complement.
In a plane coordinate chart containing this graph, translate the graph by a
translation vector chosen uniformly at random from a small disc, keeping
the above inclusions. Almost surely no vertex lies on the image of the
boundary, all edges meet this image transversely, and the whole graph
avoids the branch values (one may subdivide at corners if necessary). By
\eqref{ar:countn}, the expected number of preimages of a single vertex is
$A_x+O_{\mathcal U}(L_x)$. In the translation plane, applying the area
formula to the difference of the positions on the boundary image and on an
edge, we see that the expected number of intersections of each edge with
the image of the boundary is $O_{\mathcal U}(L_x)$ (one only needs to
consider a compact neighborhood of this edge).

Keep all lifted vertices and completely lifted edges. Each incomplete lift
starting from the initial vertex of an edge uses up one boundary
intersection. Hence, by Euler's formula on the sphere, the expectation of
the number of edges minus the number of vertices of the resulting plane
graph is at least the right hand side of \eqref{ar:ahl}, and so is the
expected number of bounded faces. The interior of each bounded face
contains no other preimages of the graph. In fact, any omitted edge segment
leads to the boundary of the source disc without crossing the retained
graph. It follows that this face maps properly onto a target face and
contains at least one island. This proves \eqref{ar:ahl}.

Denote by $s_j$ the number of islands of degree one, and by $\bar n_j$ the
mean value of $n$ on the $j$-th disc. Since all islands map properly onto
this disc, we have $s_j\ge2I_j-\bar n_j$, and hence
\[
              0\le\sum(\bar n_j-s_j)\le4A_x+C'_{\mathcal U}L_x .
\]
In the finite coordinate chart, take a square grid of spacing $\delta>0$
near $|x|\le1$. Draw discs of radius $6\delta$ centered at the grid points
whose distance from this region is at most $2\delta$, and divide them
according to the residue classes of the indices into $14^2$ classes so that
in each class the discs have pairwise disjoint closures. When $\delta$ is
sufficiently small, each class has at least three members. If there is an
island of degree one passing through $z$ over the disc centered at the
nearest grid point, then this island gives a holomorphic inverse map on
$D(x(z),4\delta)$. Multiplying the deficits by the maximum of the areas of
the grid discs and summing over the classes, we obtain
\begin{equation}\label{ar:inversefailure}
 \int_{\substack{|x(z)|\le1\\\text{inverse missing}}}
            |x'(z)|^2\,\dd A(z)\le C\delta^2 A_x+C_\delta L_x .
\end{equation}
Here we have used the comparability of flat area and spherical area on a
bounded coordinate chart.

\subsubsection{A regular disc about zero}

In the rescaled coordinate \eqref{ar:scales}, let $r_i$ be the supremum of
the rational numbers $0<r<1$ satisfying $\overline D(0,r)\subset\Delta_i$
and $\nu_i(D(0,r))<1/2$.

The unit speed at the root alone is not sufficient to obtain a disc of
regularity of uniform size. A random projection can detect this speed with
a probability having a uniform positive lower bound, and preserves the area
in expectation, thus allowing us to apply the inverse disc estimate.

\begin{lemma}\label{ar:tiny}
There exist constants $c,C>0$ such that for all sufficiently small
$\delta$, we have
\[
           \Prob(r_i<c\delta)\le C\delta^2+C_\delta B_i/M_i .
\]
\end{lemma}

\begin{proof}
Take $x$ to be the ratio of the results of applying the first two rows of a
unitary matrix chosen at random according to Haar measure to the
homogeneous coordinates of $f$, respectively. At each fixed regular point,
with probability at least $p_0>0$ we have
\[
            |x(z)|\le1,\qquad c_1F(z)\le |x'(z)|\le C_1F(z).
\]
This follows from the transitivity of the unitary group on points equipped
with a complex tangent line. The expectation of the spherical area density
after projection is equal to the original area density. In fact, the law of
the ratio of the two is independent of the point and the direction, and
almost every projection has degree one on a projective line, so it suffices
to integrate on a projective line. Hence, $\E A_x$ is equal to the area of
$f$ on this disc, and by the Cauchy--Schwarz inequality, $\E L_x$ is at
most its boundary length. For each fixed point, almost all projections are
defined at this point. Before applying \eqref{ar:inversefailure}, one may
also first cancel the common zeros of the two functions on the disc.

Besides the starting points where no inverse map exists, we also need to
discard those starting points for which the inverse sheet over
$D(x(z),4\delta)$ has $f$-area at least $1/2$. The flat area of these
starting points under projection is at most
$32\pi\delta^2\int_D f^*\omega$. In fact, for a point $w$ on a sheet, the
possible starting values are at a distance of at most $4\delta$ from
$x(w)$. By uniqueness on a connected disc, for each starting value there is
at most one inverse map passing through $w$. Integrating first over the
starting values and then over $w$ gives the assertion.

By the Koebe one-quarter theorem, each remaining inverse sheet contains the
disc with center $z$ and radius $\delta/|x'(z)|$. Hence, on the event of a
good projection, if $r_i<\delta/(2C_1)$, then the corresponding starting
point must be among those discarded. Integrating \eqref{ar:inversefailure}
together with the additional error term over the projections and the discs,
we see that the left hand side controls the product of the area of the bad
roots and $p_0c_1^2$, thus proving the assertion. Inverse sheets can be
tested in a measurable way. For example, one may first perform continuation
on slightly smaller closed discs and then exhaust the original disc by
these closed discs.
\end{proof}

\subsubsection{At most one point of unbounded area}\label{ar:sec:square}

Choose $c_i\to\infty$ tending to infinity sufficiently slowly so that
$c_iB_i=O(M_i)$. On the original closed disc take the measure
\[
                      U=f^*\omega+c_i|df|_{\partial D},
\]
and extend it by zero to the plane, where the second term is the image
length measure on the source circle multiplied by $c_i$. Denote by $U_i$
the transform of this measure under \eqref{ar:scales}. For an integer
$L\ge2$, put
\[
             Q_{i,L}=\inf_{a\in\Q+\im\Q}
                      U_i(D(0,L)\setminus D(a,1/L)).
\]

We may leave aside for the moment a small disc of arbitrarily large mass.
If the mass left outside each such small disc is still large, then
subdivision must decrease the sum of the truncated masses by a fixed
amount, and these decreases can be summed telescopically over the scales.

\begin{lemma}\label{ar:square}
Uniformly in $i,L$ and $b>0$, we have
\[
                  \Prob(Q_{i,L}>2b)\le C L^2(1+\log L)/b .
\]
\end{lemma}

\begin{proof}
Take nine dyadic grids on the original plane, each of which is nested. In
each coordinate direction, when the side length is $2^j$, take one of the
three origins $(-1)^j2^j a/3$, $a=0,1,2$, and use half-open squares. Assign
to each root point a square $W$ containing $D(z,L\ell)$ such that its side
length $s$ belongs to $[8L\ell,16L\ell)$. Such a square can always be
chosen, since the grid boundaries can be avoided in each coordinate
direction. The root points assigned to the same square all satisfy
$F(z)\le16L/s$, and hence their total area is at most $256L^2$.

Choose a depth $d=O(1+\log L)$ such that every descendant square $W'$ at
this depth has diameter less than $\ell/L$ for each root point assigned to
$W$. If a root point satisfying $Q_{i,L}>2b$ is assigned to this square,
then for every such descendant square we have $U(W\setminus W')>2b$, since
in the rescaled coordinates, $W'$ can be contained in some open disc of
radius $1/L$ with rational center. Put $v(W)=(U(W)-b)_+$. Then
\[
                 v(W)-\sum_{W'}v(W')\ge b .
\]
This can be verified separately in the three cases where the number of
descendant squares of mass greater than $b$ is zero, one or at least two.
Even if no bad root point is assigned to the square, the above difference
is always nonnegative. In each grid, sum in groups according to the residue
classes of the levels modulo $d$. The sum in each group telescopes and is
bounded above by $U(\C)$. It suffices to sum first over finitely many
levels and then use exhaustion. Multiplying the number of bad squares by
the upper bound for the area assigned to each and then taking the mixture
over the discs, we obtain the lemma.
\end{proof}

\subsubsection{Recording the joint limit}\label{ar:sec:joint}

To locate a point where the area is unbounded, we record upper bounds for
the masses of open discs. In this way, even if local weak convergence does
not hold on the whole plane, we can still obtain a compact space of
records. In the one-point compactification of
$\C\times(0,\infty)\times[0,\infty)$, record a locally finite positive
measure $\xi$ on $\C$ by the closed set
\[
      \mathcal E(\xi)=\{\infty\}\cup
        \{(a,r,h):\xi(D(a,r))\le h\}.
\]
The closed subsets of this compactification that contain $\infty$ form
a compact space for the Hausdorff distance induced by any compatible
metric. The map $\xi\mapsto\mathcal E(\xi)$ is measurable. Indeed, for
an open set not containing $\infty$, we can test intersection by rational
triples after slightly shrinking the disc and slightly increasing $h$.

Suppose that $\mathcal E(\xi_i)$ converges, and let $O$ be the union of all
the open discs corresponding to the finite triples in its limit. Then the
mass of each compact subset of $O$ is bounded along the sequence. Outside
$O$, the mass of every neighborhood of any point tends to infinity, since
otherwise some subsequence with bounded mass would give a finite triple. On
$O$ take the limit $\xi$ of a locally weakly convergent subsequence, and
give infinite mass to all sets meeting $O^c$, thus obtaining $\widehat\xi$
on the plane. With the same definition of $\mathcal E$ for this extended
measure, we have
\begin{equation}\label{ar:epigraph}
                    \lim_i\mathcal E(\xi_i)=\mathcal E(\widehat\xi).
\end{equation}
In fact, for a finite triple in the limit, it suffices to shrink the disc
first, use the lower bound for the mass on open sets and then use
exhaustion. Conversely, suppose that $\widehat\xi(D(a,r))\le h<\infty$.
Choose $r_j\uparrow r$ with $r_j<r$ and $\xi(\partial D(a,r_j))=0$.
For fixed $j$, the triples
$(a,r_j,\max\{h,\xi_i(D(a,r_j))\})$ converge to $(a,r_j,h)$ along the
chosen subsequence. Now let $j\to\infty$.
This method still applies even if the boundary of the original disc meets
$O^c$. By averaging continuous test functions over small discs, the masses
of the discs determine the restriction of $\xi$ to $O$, thus proving local
weak convergence of the whole sequence there. By making the corresponding
transformations of the centers and radii of the triples, we see that this
construction is continuous under convergent sequences of similarities
provided the limit is invertible.

Record $\mathcal E(U_i)$, $\mathcal E(\nu_i)$, the variables $Q_{i,L}$,
$r_i$, the distance to the boundary of the source domain in the new
coordinates and the radius of the rescaled source disc, using $[0,\infty]$
when necessary. At the same time record the graph measure
\begin{equation}\label{ar:graph}
        \Gamma_i(\dd t,\dd y)=
       \pi^{-1}\exp(-|t|^2)\one_{\Delta_i}(t)\,\dd A(t)\,\delta_{g_i(t)}(\dd y)
\end{equation}
on the product space of the compactified plane and $X$. Extract a weak
limit and realize the convergence as almost sure convergence in this
countable product of compact metric spaces. We now recall the construction.
Draw a single point from the limiting law. At the $j$-th step, partition
the product space into finitely many sets of diameter at most $2^{-j}$
whose boundaries have limit measure zero. This follows directly from a
finite covering by balls. Choose the next term of the subsequence so far
out that, for this partition, the cell probabilities differ from their
limits by at most $2^{-j}$ in total variation. Couple the cell of the
limiting point with the sampled cell by matching their common masses.
Given the sampled cell, retain the original conditional distribution of the
whole sample on this cell. Almost sure convergence follows from summability,
while the distributions of the discs and the root points are kept unchanged.

The limit of $r_i$ is almost surely positive by Lemma~\ref{ar:tiny}, and
the limit of each $Q_{i,L}$ is almost surely finite by
Lemma~\ref{ar:square}. The rescaled radius tends to infinity. In fact, in a
disc of radius $R$, the total area of the root points satisfying
$RF(z)\le K$ is at most $\pi K^2$, and $\|\tau_i\|=o(M_i)$.

For $U_i$, the above open set $O$ misses at most one point, since otherwise
there would be two neighborhoods at a positive distance from each other
whose masses both tend to infinity, contradicting the bound corresponding
to some $L$. On compact subsets of $O$, since the weight given to the image
length keeps increasing, the image length of the original boundary after
rescaling tends to zero. For $\nu_i$, the open set obtained from
\eqref{ar:epigraph} contains $O$ and a neighborhood of the origin. It
remains to prove that the boundary of the source domain itself eventually
leaves every compact set.

\subsubsection{Interior and boundary limits}\label{ar:sec:boundary}

We first recall the interior compactness argument. On a neighborhood of a
fixed closed disc on which the sequence of areas is bounded, take
holomorphic lifts $v_i$ in homogeneous coordinates whose components have no
common zero (one can take the ratios of the components to some component
which is not identically zero and then clear the poles). Using the harmonic
extension of the logarithm on the boundary and its harmonic conjugate,
after multiplication by a holomorphic unit we may assume that $\|v_i\|=1$
on the boundary. Then
\[
                 \log\|v_i\|\le0,\qquad dd^c\log\|v_i\|=\nu_i.
\]
The $L^1$ norm of the Dirichlet Green function with respect to the
observation variable is uniformly bounded in the pole, so these logarithms
are bounded in $L^1$, and a Montel limit $v$ cannot be identically zero as
a vector. For any component whose limit is not identically zero, in every
smaller disc on whose boundary the limit has no zero, by factoring out the
factors corresponding to the finitely many moving zeros, we see that the
logarithm of the modulus of this component converges in $L^1_{\rm loc}$.
This also gives the uniform integrability of the logarithms of the vector
norms. Applying $dd^c$ after local $L^1$ convergence, we see that the area
limit is equal to the usual area of the projective map plus point masses
whose sizes are equal to the orders of the common factors of $v$. Away from
these points the convergence is smooth. By uniqueness, the maps can be
glued on overlapping discs, and the graph measures determine the limit on
ordinary open sets. At the origin there is no point mass by the bound on
$r_i$, and $G(0)=1$.

Suppose that along some subsequence the distance from the boundary of the
source domain to the root point remains bounded. We shall prove that the
shrinking of the image of a boundary arc forces the interior limit map to
be constant. Take a further subsequence such that the rescaled discs tend
to a half-plane $U$ containing the origin in its interior, thus obtaining a
nonconstant interior limit map on $U\cap O$. Choose $q\in\partial U\cap O$
such that it is not an atom of the local limit of $U_i$. Then take
sufficiently small $0<r<1$ such that $\overline D(q,r)\subset O$ and the
$\nu_i$-area of this closed disc is eventually less than $1/4$. The image
length of the original boundary here tends to zero. Moreover,
\[
 \int_{r^2}^r\operatorname{length}_\omega
     (g_i|_{\partial D(q,s)\cap\Delta_i})^2\,\frac{\dd s}s
                         \le 2\pi\nu_i(D(q,r)).
\]
Thus we can cut out by an arc of image length $O(|\log r|^{-1/2})$ a
lens-shaped domain containing $D(q,r^2)\cap\Delta_i$. For fixed $r$, as
long as $i$ is sufficiently large, the two circles intersect for all the
radii used here.

The whole image of the lens-shaped domain is close to the image of its
boundary, since otherwise there is a point $y$ in the image whose distance
to the boundary image has a fixed positive lower bound. Denoting the
chordal distance by $[\,\cdot\,,y]$, we have
\[
             dd^c\log[g_i,y]\ \ge\ [g_i^{-1}(y)]-\nu_i.
\]
This formula can be obtained by taking the exterior product of a
homogeneous lift with a unit representative vector of $y$ and then removing
all common scalar factors. On the boundary, the norm of
$d^c\log[\,\cdot\,,y]$ is uniformly bounded. If the image length of the
boundary is $l_i$, then by Stokes' formula we get $1\le1/4+Cl_i$, which is
impossible when $r$ is sufficiently small and $i$ is sufficiently large.
Thus we can fix a sufficiently small $r$ and take a subsequence such that
all the images lie in the same bounded part of the same affine coordinate
chart.

Take a further subsequence if necessary, and subtract from these affine
coordinates their constant limits on the original boundary arc. In
$D(q,r^2)$, extend these differences by zero outside $\Delta_i$. By
boundedness and almost everywhere convergence in the interior, they
converge in $L^1$. Since they converge uniformly to zero on the boundary
arc of the source domain and the length of this arc is bounded, the
boundary terms produced by $\overline\partial$ in the sense of
distributions tend to zero. Thus the limit is still holomorphic across the
straight line and is identically zero on the outer side of the line,
contradicting the fact that the limit is nonconstant on the connected set
$U\cap O$.

It follows that these domains exhaust the whole plane. On each compact
subset we eventually have $U_i=\nu_i$, so the open sets in
\eqref{ar:epigraph} coincide and are precisely $\Omega$. Combining the
interior argument with the uniqueness given by $\Gamma_i$, we obtain
\eqref{ar:measurelim} along the whole coupled subsequence, as well as
smooth convergence outside $S$.

Now suppose that $A<\infty$. Take a punctured disc at each missing point of
the sphere. By the same length-area inequality, there is a sequence of
circles tending to this missing point whose image lengths tend to zero.
Take a subsequence such that these images tend to the same point $y$.
Almost every hyperplane has finite inverse image on this punctured disc. In
fact, the average of $dd^c\log(|l(v)|/\|v\|)$ over random unit linear forms
$l$ is zero for any local homogeneous lift $v$, since the average of the
logarithm is a finite constant. Applying the Poincar\'e--Lelong formula
first to compactly supported test functions and then using exhaustion, we
get the stated conclusion. Choose such a hyperplane not passing through
$y$. In a smaller punctured disc, the image of the map lies in the
corresponding affine coordinate chart. Its coordinates are bounded on the
chosen circles and hence also bounded on the annuli between them, so they
can be extended. This proves the assertion on rational maps.

\subsection{Change of root and intensity}\label{ar:sec:transport}

Retain only $p=(\mathcal E(\widehat\nu),\Gamma)$, where we use the extended
area obtained from \eqref{ar:epigraph} and the limit graph measure. These
data determine the limit data measurably. In fact, the masses of the discs
can be read off from the vertical sections of the closed set. From the
discs of finite mass and their subdiscs with rational parameters we can
recover $\Omega$, and then by local disc averages we can recover the
measure on it. Using the orthogonal projections onto the lines spanned by
unit representative vectors, embed $\PP^N$ into the space of Hermitian
matrices. Averaging these coordinates in $\Gamma$ over small discs, we
obtain the continuous map $g$ on $\Omega$ (even at the points of $S$), and
its derivatives can be read off from difference quotients. To list the
atoms of the remaining measure, take discs relatively compact in $\Omega$
with rational parameters for which the remaining mass is positive and the
coordinate variance is zero, and then take their barycenters and remove
repetitions.

For any ordinary point $t\in\Omega\setminus S$ satisfying $G(t)>0$, when we
take the point corresponding to $t$ as the new root point along the coupled
samples, we use in the previous coordinates the maps $s\mapsto t+s/G_i(t)$.
These maps converge to the required invertible affine transformation. By
\eqref{ar:epigraph}, the transformed area data converge. Using the fixed
Gaussian weight in the new coordinates, we see from almost everywhere
convergence that the transformed graph measures also converge. In
particular,
\[
       p_i[t]\longrightarrow p[t],\qquad -tG_i(t)\longrightarrow -tG(t).
\]
At the new root point, smooth convergence again holds on some small disc.
The data used here omit the auxiliary variables $Q_{i,L},r_i$ and $U_i$
used in extracting the subsequence.

Interchanging the variables in $f^*\omega(z) f^*\omega(w)$ on each original
disc, dividing by $M_i$ and taking the mixture over the discs, we obtain
the finite version of \eqref{ar:exchange}. To exclude the contribution of
atoms in the limit, we impose upper bounds on the distance between the two
points measured in both units of length. This symmetric restriction gives
an upper bound for the area density away from the root point.

Take a nonincreasing continuous cutoff function $\chi$ on $[0,\infty)$
which is identically one on $[0,1]$ and identically zero on $[2,\infty)$.
Put
\[
 W_L(p,t)=\chi(|t|/L)\chi(|t|G(t)/L),\qquad
 H_L(p)=\int_\Omega W_L(p,t)\,\dd\nu(t)
\]
and use the sampled domain for the finite versions. For each sample we have
$H_L(p_i)\to H_L(p)<\infty$. Near the origin this follows from smooth
convergence, while away from the origin the integrand with respect to
planar area is bounded above by $4L^2/|t|^2$ on $|t|\le 2L$. The same
conclusion holds for $H_L(p_i[t])$ for each of the above ordinary points
$t$.

To obtain a bound uniform for all samples, multiply the integrands on both
sides of the identity in the finite case by
\[
     W_L(p_i,t)\,\chi(H_L(p_i)/T)\,\chi(H_L(p_i[t])/T).
\]
This factor remains symmetric under exchange. For bounded continuous test
functions, using first the bound given above for each sample and then the
uniform bound $2T\|\Phi\|_\infty$ for the inner integral, we can pass to
the limit. By the equality of finite measures, the truncated identity holds
also for Borel test functions. Applying the monotone convergence theorem,
let first $T$ and then $L$ increase to infinity. This proves
\eqref{ar:exchange} and thus completes the proof of
Theorem~\ref{ar:limits}.

\subsubsection{Distributing measures}

We now extend \eqref{ar:intensity} to compatible locally finite positive
measures $\xi_p$ on $\Omega$. For each unit of mass, prescribe the density
received at the root, thus obtaining a nonnegative Borel function $k(p,a)$,
called a compatible kernel, which satisfies the normalization condition
\[
               \int_\Omega k(p[t],(a-t)G(t))\,\dd\nu(t)=1
\]
for almost every sample and for $\xi_p$-almost every $a$. The small discs
in \eqref{ar:intensity} give such a kernel. For any nonnegative Borel
function $l$, we have
\begin{equation}\label{ar:mass}
 \E\int l(p,a)\,\dd\xi_p(a)
   =\E\int k(p,a)
          \left(\int l(p[t],(a-t)G(t))\,\dd\nu(t)\right)\dd\xi_p(a).
\end{equation}
Indeed, insert the normalization condition of $k$ on the left hand side and
apply \eqref{ar:exchange}, transforming at the same time the position of
$a$. Taking any other compatible kernel as the test function, we see that
$\I(\xi)=\E\int k(p,a)\,\dd\xi_p(a)$ is independent of the choice of the
kernel.

For a compatible scalar density $\psi$, we have $\I(\psi\nu)=\E\psi(0)$.
Taking $\xi=\nu$ for the exchange and using the normalization condition of
the kernel after reversing the move, we obtain this formula. More
generally, when one measure is mapped to another by a compatible
probability kernel, the intensity is preserved. It suffices to distribute
the second measure over the area and then apply \eqref{ar:mass} to the
composite kernel. If a subprobability kernel is used instead, the intensity
can only decrease or remain unchanged.

An event is called invariant if moving the root to almost every ordinary
point leaves the event unchanged. After multiplication by its indicator
function, \eqref{ar:exchange} still holds. We may also take conditional
laws given invariant Borel data. Using the bounded windows above and a
countable generating algebra, we can deduce that the identity holds almost
surely for the conditional laws.

In particular, if a property at a point is defined by moving the root to
this point, and the property holds at almost every point of almost every
map, then it holds also at the root. For the proof, it suffices to apply
\eqref{ar:exchange} to the failure indicator at one end, first in positive
finite windows and then by exhaustion.

We give below two useful consequences.
\begin{enumerate}
\item Taking in \eqref{ar:mass} the function $l=1$, we see that a
compatible positive measure of intensity zero is almost surely zero.
Indeed, almost surely $k(p,a)=0$ for $\xi_p$-almost every $a$, so that the
nonnegative iterated integral on the right hand side is zero.
\item On $A=\infty$, any compatible positive measure whose total mass is
almost surely finite must be zero. Otherwise, on the invariant event that
this measure is nonzero, normalize it to a probability measure and
distribute it over the area by means of the small disc kernel. The
resulting density $\psi$ has integral one on this event and zero otherwise.
By \eqref{ar:exchange}, the probability of this event is equal to
$\E[A\psi(0)]$, and the latter can only be zero or infinity.
\end{enumerate}

\subsection{Concentration after removal of subdiscs}\label{ar:sec:poisson}

For each member of the $i$-th family, let $D_i^{\circ}\subset D$ be a
measurable set chosen independently of the root and depending measurably on
the disc and its map. In the coordinates of \eqref{ar:scales}, write
\[
  e_i(t)=\one_{D_i^{\circ}}(z+\ell t),\qquad \nu_i^\circ=e_i\nu_i .
\]
We retain only the roots lying in $D_i^{\circ}$, but still use the full
$M_i$ as the normalization denominator. Here the whole disc is allowed. In
the coupling of Theorem~\ref{ar:limits}, include $e_i(0)$ together with the
epigraphs of the retained areas in the joint limit. This indicator function
converges almost surely to some limit $e\in\{0,1\}$, and domination gives a
locally weak limit of the retained areas on $\Omega$.

Suppose that almost surely, on every compact subset of $\Omega\setminus S$
where $G>0$, the function $e_i$ is eventually identically equal to
$e_i(0)$. Thus when the root is retained, the ordinary area is also
retained, but part of the mass of an atom may be lost. Denote by $\E_\circ$
integration with respect to the limit measure restricted to $e=1$ (without
further normalization). On this part,
\begin{equation}\label{ar:retained}
     \nu_i^\circ\longrightarrow \nu+\sum_{a\in S} b_a^\circ[a],
     \qquad 0\le b_a^\circ\le b_a,\qquad S_\circ=\{a\in S:b_a^\circ>0\}.
\end{equation}
Indeed, the convergence outside $S$ follows from the smooth convergence of
the maps, the assumption on the indicator functions and the discreteness of
the zero set of $G$. After restriction to these records,
\eqref{ar:exchange} still holds. In the two-root identity in the finite
case, multiply the symmetric cutoff function by $e_i(0)e_i(t)$. This factor
tends to $e$ for almost every $t$. The proof in
Section~\ref{ar:sec:transport} applies with the original speeds, and the
resulting intensity is denoted by $\I_\circ$.

\begin{theorem}\label{ar:budget}
Under the above assumptions,
\begin{equation}\label{ar:retainedbudget}
       \I_\circ([S_\circ])\le
                \E_\circ\left[\frac{\one_{\{V<\infty\}}}{A}\right].
\end{equation}
Here $V$ is the full mass in \eqref{ar:fullmass} before any deletion. The
inequality holds also if the normalizing denominators give the full laws a
total mass tending to a positive finite constant.
\end{theorem}

\begin{proof}
Multiplying both sides by the limit mass gives the last assertion. In the
probability case, we assign distinct sample points to the various
concentrations of mass detected below. All assignments are made on the
original disc to avoid using the same piece of area twice in two
observations at different scales.
\par\smallskip\noindent\emph{Representative points.} Fix $\lambda>0$. On
each disc we make a Poisson sampling with intensity
$\lambda\one_{D_i^{\circ}}f^*\omega$ and give the points independent marks
uniformly distributed on $[1,2]$. Each time we need only compute the
expectation on a single disc. Equivalently, we sample independently
according to the retained area a number of points having a Poisson
distribution with mean $\lambda\int_{D_i^{\circ}} f^*\omega$. Below we use
the marked form of the Mecke equation \cite[Theorem~4.1]{LastPenrose}. For
a nonnegative statistic depending on a distinguished sample point and the
whole point configuration, the expectation of its sum over all
distinguished points is equal to the integral of the expectation of this
statistic after inserting an extra marked point at $z$, with respect to
$\lambda\one_{D_i^{\circ}}(z)f^*\omega(z)$. This is because there are $j+1$
ways of choosing the distinguished point in the term with $j+1$ points,
which just cancel the corresponding factor in $(j+1)!$.

Write $\ell(z)=1/F(z)$. A point with mark $u$ has priority value
$u\ell(z)$, and almost surely no two points have the same priority value.
Given $L\ge1$, two sample points are called neighbors of each other if they
satisfy
\[
               |z-w|\le L\min(\ell(z),\ell(w)).
\]
A representative point is a sample point whose priority value is strictly
greater than those of all its neighbors. The random marks remove ties in
priority value, and the boundedness of their values ensures that points of
much finer scales cannot take priority.

We detect a concentration of mass by means of a cluster of sample points of
much finer scales. The following test conditions both give an upper bound
for the full area around the cluster and avoid repeated assignments.

Fix $K>2$, $B,m>1$ and $0<\epsilon<1/(10K)$. At \emph{each} sample point
$z$, use its rescaled coordinates \eqref{ar:scales} so that $z$ is at the
origin. Consider families of centers $a\in\Q+\im\Q$ satisfying $1/K<|a|<K$
and having pairwise distances greater than $8\epsilon$, and impose the
following three conditions on each $a$.
\begin{enumerate}
\item $D(a,4\epsilon)$ is contained in the rescaled domain, and its full
rescaled area is less than $B$.
\item This outer disc contains sample points, and all these points lie in
$D(a,\epsilon)$. Each such point, denoted in the original coordinates by
$w$, satisfies
\begin{equation}\label{ar:smallscale}
              \ell(w)< \frac{\epsilon\ell(z)}{4(1+L+m)} .
\end{equation}
\item In the region $4\epsilon\le |t-a|\le |a|+2\epsilon$, no sample point
other than $z$ satisfies
\[
                     \ell(w)\ge \epsilon\ell(z)/(K+1).
\]
\end{enumerate}
Since only points with rational coordinates are taken as centers, the
maximum cardinality $n_i(z)$ of such families is measurable.

For each center in a family attaining the maximum cardinality, take the
point $w$ of highest priority value in its inner disc. This point must be a
representative point. By \eqref{ar:smallscale}, all its neighbors lie in
the outer disc and hence also in the inner disc. Moreover, in the
coordinates at $w$, the disc of radius $m$ is contained in the same outer
disc, so that its full area is less than $B$.

The third test condition ensures that these assignments are injective even
for different sample points $z$. The inner discs corresponding to the
centers at the same point are already pairwise disjoint. Suppose that two
distinct points $z,z'$ choose the same $w$, and that the distance from $z$
to $w$ is not less than that from the other point to it. Then in the
coordinates at $z$, the point $z'$ is at a distance at most $|a|+2\epsilon$
from $a$. If it lies in the outer disc, it must lie in the inner disc. But
since it also chooses $w$, by \eqref{ar:smallscale} at $z'$ we get
$\ell(z')>4\ell(w)$, contradicting the maximality of the priority value of
$w$. If it lies outside the outer disc, then
\[
          (K+1)\ell(z')\ge |z'-w|\ge 3\epsilon\ell(z),
\]
contradicting the third test condition. This argument holds for any $z$ and
$z'$, whether or not they themselves are representative points.

Denote by $\E_{i,\circ}$ integration over the retained roots followed by
division by $M_i$, and by $\E_z$ the expectation taken by inserting a
marked point at the root, given the disc and the root sampled according to
area. Let $p_{i,L}(z)$ be the probability that the root becomes a
representative point under this insertion. Summing the injectivity
inequality in each point configuration and taking expectations, then mixing
over the discs and dividing by $M_i$, we obtain by the insertion formula
\begin{equation}\label{ar:finiteinject}
       \E_{i,\circ}[\lambda\E_z n_i(z)]\ \le\
       \E_{i,\circ}\left[\lambda p_{i,L}(z)
                  \one_{\{\nu_i(D(0,m))< B\}}\right].
\end{equation}

\par\smallskip\noindent\emph{Lower bound for the left hand side.} Write
$F_a(r)=\nu(D(a,r)\cap\Omega)$ and $F_a^+(r)=\lim_{s\downarrow r}F_a(s)$
(infinite values are allowed). We claim that, taking first the lower limit
in $i$ and then the lower limit as $\epsilon\downarrow0$, the left hand
side of \eqref{ar:finiteinject} is bounded below by
\begin{equation}\label{ar:leftpoisson}
   \E_\circ\sum_{\substack{a\in S_\circ,\ 1/K<|a|<K\\ b_a<B}}
              \lambda e^{-\lambda F_a^+(|a|)}(1-e^{-\lambda b_a^\circ}).
\end{equation}

Consider a coupled sample satisfying $e=1$ and having the convergence
stated in Theorem~\ref{ar:limits}. Take and fix any finite subset of the
above set of atoms. For sufficiently small $\epsilon$, choose centers with
rational coordinates at distances at most $\epsilon/10$ from the respective
atoms, satisfying the separation condition, so that each outer disc avoids
the origin, the possible puncture and all the other atoms. The limiting
total mass of each of these outer discs is strictly less than $B$ when
$\epsilon$ is sufficiently small, and the limiting mass of its boundary is
zero. Thus the first test condition eventually holds.

In each outer disc, letting first $i\to\infty$ and then
$\epsilon\downarrow0$, we see from \eqref{ar:retained} that the retained
area between the inner and outer circles tends to zero, and so does that of
the part violating \eqref{ar:smallscale}. On this part,
$G_i\le4(1+L+m)/\epsilon$. For fixed $\epsilon$, the upper limit of the
truncated retained area density is almost everywhere at most $G^2$
(including the case of equality in the speed test). Hence by the reverse
Fatou inequality, the upper limit of this area does not exceed the ordinary
area of the outer disc. Thus in the iterated limit, the retained area of
the admissible part of the inner disc tends to $b_a^\circ$. Moreover, the
probability that the discarded part of the outer disc contains a sample
point is at most the product of $\lambda$ and the retained area of this
part.

The points forbidden by the third test condition satisfy
$G_i\le(K+1)/\epsilon$. By the same density argument, the upper limit of
the retained area of this region is at most $F_a(|a|+3\epsilon)$, where $a$
now denotes the exact position of the atom. This conclusion still holds
even if the enlarged disc contains $P$.

Since the forbidden region and the admissible inner region are disjoint,
the event that there is no other point in the forbidden region is
independent of the event that there is a point in the admissible inner
region. The probability of missing a given region is the exponential of
minus $\lambda$ times its retained area. It suffices to multiply the
probabilities of the above two events and then subtract the probability
that the discarded part of the outer disc contains a point. The centers
passing all the tests form an admissible family, so that by linearity of
expectation we can add the lower bounds. Then multiply by the factor
$e_i(0)$ and apply Fatou's lemma, and take the supremum over all finite
subsets. These centers are used only for the pointwise estimate of the
measurable maximum.

\par\smallskip\noindent\emph{Upper bound for the right hand side.} Given
the mark $u$ of the inserted point, the mean number of neighbors of higher
priority value is
\begin{equation}\label{ar:competition}
   \lambda\int_{\{|t|\le L,\ |t|G_i(t)\le L\}}
                       \Prob(U>uG_i(t))\,\dd\nu_i^\circ(t),
\end{equation}
where $U$ is uniformly distributed on $[1,2]$, and the integration is
restricted to the disc on which the sampling is made. Integrating the
exponential of the negative of this mean over $1\le u\le2$ gives $p_{i,L}$.
By Fubini's theorem, for almost every $L$, the level set $|t|G(t)=L$ almost
surely has plane area zero. On $e=1$, for each such fixed $L$,
\eqref{ar:competition} converges to the corresponding expression with
respect to ordinary area. When $G_i>2$, the integrand with respect to plane
area is zero, and on $\{e=1\}$, the indicator function of the retained set
tends to one at almost every point of the limit domain.

Denote by $V_m$ the mass on $D(0,m)$ of the full extension measure in
\eqref{ar:epigraph}. The upper limit of the indicator function in
\eqref{ar:finiteinject} is at most $\one_{\{V_m\le B\}}$. After taking the
limits in $i$ and $\epsilon$ as above, first let $m\to\infty$, then let
$L\to\infty$ along the admissible values, and finally let $K,B\to\infty$.
Notice that the left hand side \eqref{ar:leftpoisson} is independent of
$m,L$. Applying the bounded convergence theorem to the right hand side and
the monotone convergence theorem to the left hand side, we obtain
\begin{align}
 &\E_\circ\sum_{a\in S_\circ}\lambda e^{-\lambda F_a^+(|a|)}(1-e^{-\lambda b_a^\circ})
      \nonumber\\
 &\qquad\le\E_\circ\left[
  \one_{\{V<\infty\}}\int_1^2
   \lambda\exp\left(-\lambda\int\Prob(U>uG(t))\,\dd\nu(t)\right)\dd u
              \right].\label{ar:poissonlaw}
\end{align}
The order of taking limits here is essential. By first testing a
representative on a disc of fixed radius $m$ and then increasing the radius
while keeping the upper bound for the area unchanged, we can exclude all
limits for which the full measure has infinite total mass.

On the invariant event $V<\infty$, moving the root according to $\nu/A$
preserves the law by \eqref{ar:exchange} with the factor $1/A$. At the new
root $t$, the inner integral in the exponent on the right hand side of
\eqref{ar:poissonlaw} before multiplication by $\lambda$ becomes
\[
             A\,\Prob\{U/G(s)>u/G(t)\mid u,t\},\qquad s\sim\nu/A .
\]
Here $s,U$ are independent of each other. When $t\sim\nu/A$ is independent
of the uniformly distributed $u$, the law of the variable $u/G(t)$ has no
atoms, so its tail probability is uniformly distributed on $[0,1]$. Thus
the right hand side of \eqref{ar:poissonlaw} is exactly
\[
                \E_\circ\left[\one_{\{V<\infty\}}\frac{1-e^{-\lambda A}}{A}\right].
\]

For the left hand side, we make a local averaging by applying
\eqref{ar:mass} with $\xi=[S_\circ]$. For a fixed point $a\in S_\circ$,
choose a disc centered at $a$ with closure contained in $\Omega$ and with
ordinary area $c>0$. After changing the root, since the ordinary disc area
is continuous and strictly increasing here, integrating the factor
$\lambda\exp(-\lambda F_a^+(|t-a|))$ with respect to $\nu$ on this disc
gives $1-e^{-\lambda c}$. After multiplication by
$1-e^{-\lambda b_a^\circ}$, this expression tends to one as
$\lambda\to\infty$. Thus however small the retained mass is, each atom
contributes at least one unit. Applying Fatou's lemma to \eqref{ar:mass}
gives \eqref{ar:retainedbudget}, where each term in the sum satisfies
$b_a^\circ>0$. Taking $D_i^{\circ}=D$ gives \eqref{ar:concentration}.
\end{proof}

\subsection{Bounded potentials on the limiting domains}\label{ar:sec:potential}

The exchange identity \eqref{ar:exchange} still allows us to integrate by
parts even when the area density $G^2$ vanishes at some points and the
total area is infinite. On any invariant set on which the potential is
uniformly bounded, it follows from the symmetry of the kernel and its mass
being one that the potential and its Green average have the same
expectation at the root.

\begin{lemma}\label{ar:bounded}
Let $v$ be a compatible bounded continuous real function on the domains and
$\rho,\eta$ be compatible locally finite positive measures on these
domains. If
\[
                           dd^c v\ \ge\ \rho-\eta ,
\]
then $\I(\rho)\le\I(\eta)$. Here the bound for $v$ may depend on the whole
unrooted map. When equality holds in the inequality, the two intensities
are equal.
\end{lemma}

\begin{proof}
The operator $-dd^c+\nu$ has a symmetric positive kernel $\GG(z,w)$ on
$\Omega$ satisfying the normalization condition
\begin{equation}\label{ar:greenmass}
                        \int\GG(z,w)\,\dd\nu(w)=1 .
\end{equation}
We give its construction below. Exhaust the plane by discs, or the
punctured plane by annuli centered at the puncture. For a relatively
compact domain $U$ in this exhaustion, start with the ordinary Dirichlet
kernel $K_0$ of $-dd^c$. For an annulus, we can use Fourier series on the
two circles to subtract from the disc kernel the harmonic extension of its
boundary values. Construct in finitely many steps the kernel $K_a$ of
$-dd^c+a\nu$ for $0\le a\le1$. Denote by $K_a\nu$ the operator acting on
functions with kernel $K_a$ and measure $\nu$. Put
\[
                 K_{a+h}=\sum_{j=0}^\infty(-h)^j(K_a\nu)^j K_a
\]
when $h\|K_0\nu\|_{\infty\to\infty}<1/2$. At each step the maximum
principle gives $0\le K_a\le K_0$. This holds first for smooth nonnegative
data and then extends by continuity to points off the diagonal. The kernel
obtained by the first convolution is bounded and continuous, since the
integrals of the squares of the logarithmic singularities over small discs
are uniformly small and $\nu$ has a bounded smooth density on
$\overline U$. Hence the tail of the series converges uniformly. This
series gives the inverse operator in the sense of distributions with zero
boundary values, and interchanging the order of integration shows that its
kernel is symmetric. If the step sizes are chosen from a countable list,
the construction is measurable with respect to the given data.

By the maximum principle, the resulting $K_1=\GG_U$ increases as the domain
increases, and at the same time we have
\[
             h_U=1-\GG_U\nu,\qquad
        0\le h_U\le1,\qquad dd^c h_U=h_U\nu ,
\]
where $\GG_U\nu$ acts on the constant function one. The decreasing limit is
bounded and subharmonic and extends across the possible puncture, hence is
constant on the plane. Combining the equation in the sense of distributions
with $\nu\ne0$, we see that this constant must be zero. Moreover, the disc
mean value inequality gives pointwise convergence, thus proving
\eqref{ar:greenmass} for the increasing limit $\GG$ of the kernels.

This limit is finite off the diagonal. For this it suffices to use
subharmonicity away from the pole and apply \eqref{ar:greenmass} on a small
annulus surrounding the point under consideration on which the area density
has a positive lower bound. Since the zeros of $G$ are isolated, such
annuli exist even at these zeros. By domain comparison the kernel is
independent of the choice of exhaustion, hence transforms by pullback under
change of root.

We need only consider the case $\I(\eta)<\infty$. First restrict to
invariant sets given by upper bounds for $\sup_\Omega |v|$ and exhaust the
whole space by these sets, and at the same time add a constant so that
$0\le v\le C$. Comparison on $U$ gives almost everywhere
\[
               v+\GG_U\rho
                \ \le\ \GG_U(v\nu+\eta)+C h_U .
\]
For smooth data this follows by applying $-dd^c+\nu$ and using the boundary
conditions. For general data, convolve $v,\rho,\eta$ with the same smooth
approximate identity on a slightly larger relatively compact neighborhood,
and then test the resulting comparison inequality against smooth
nonnegative compactly supported densities. Passing to the limit by symmetry
and the continuity of the solution of the Dirichlet problem with the test
density as datum gives the stated almost everywhere inequality.

Exhaust $\Omega$ and use the monotone convergence theorem and $h_U\to0$.
The resulting inequality is intrinsic, hence by \eqref{ar:exchange} we can
evaluate it at the root. For a compatible positive measure $\xi$, the
kernel $\GG(w,z)\,\dd\nu(z)$ distributes one unit of mass from each $w$ by
\eqref{ar:greenmass}, hence by symmetry we get
$\E\int\GG(0,w)\,\dd\xi(w)=\I(\xi)$. After taking expectations, the
potential on the left hand side and the Green average on the right hand
side both give the finite quantity $\E v(0)$, and canceling these two terms
proves the assertion. For the equality case, it suffices to apply the above
argument again to $-v$.
\end{proof}

In particular, the current obtained by integrating $g^*\alpha/\nu$ at the
root over any invariant event is $dd^c$-closed. In fact, it suffices to
apply the lemma to the pullback of a smooth function on $X$, with both the
positive and negative parts of its complex Hessian controlled by a constant
multiple of $\nu$. For the whole law, closedness against any exact form
also follows directly from Stokes' formula and the boundary assumption.

\subsubsection{Distribution on a curve}

On the event $\mathcal C$ that the Zariski closure of $g$ is a curve $C$,
denote by $e:E\to C$ its normalization and by $g=e\circ b$ the
corresponding factorization, and put $a_C=H\cdot C$. Denote by $g_E$ the
genus of $E$. Then by the uniformization theorem we have $g_E\le1$. Put
\[
            \dd\beta(C)=\frac1{a_C}\,\dd(\operatorname{law}(C)|_{\mathcal C})
\]
where in taking the marginal law of the curve we do not renormalize on this
event. In particular, $\int a_C\,\dd\beta=\Prob(\mathcal C)$. For almost
every curve under this marginal law, the conditional law is
\begin{equation}\label{ar:rootmarginal}
            \operatorname{law}(b(0)\mid C)=e^*\omega/a_C .
\end{equation}

We explain below the measurability needed for conditioning on the curve.
For each degree, the space of homogeneous polynomials vanishing on the
image of $g$ can be obtained by countably many evaluations on a dense set
of ordinary points of the source domain. The kernels of these evaluation
matrices are Borel measurable with respect to the given data, and they
determine the homogeneous ideal and hence the projective closure. Index the
integral algebraic curves by their Hilbert points. By the Borel injection
theorem \cite[Proposition A.2.10]{arber}, the sequences of homogeneous
subspaces determined by these curves form a Borel image set, and the
inverse map is also Borel measurable. The map from the Hilbert points is
Borel measurable, for example by stratifying for each degree so that the
formation of the space of sections commutes with base change.

These curves can be stratified into countably many locally closed families
such that there is a simultaneous normalization on each stratum. In fact,
first spread out the finite normalization of the generic fiber over an open
set, shrink this open set to ensure that the source family is smooth and
the map is finite and birational on each fiber, and then repeat this
process on the complement. Here birationality can be ensured by spreading
out an isomorphism between dense open sets to the families and controlling
the dimensions of the complements. Any nonconstant holomorphic map to $C$
factors uniquely through the normalization. To determine its lift $b$
measurably, we can first use the points over the smooth locus and then take
limits at the remaining points. Finite divisors on the normalizations can
be parametrized by relative symmetric powers. The discrete inverse images
used below are measurable as counting measures, for example by first
determining the zeros on discs with no zeros on the boundary and then
taking an exhaustion.

Condition on the invariant datum $C$. For a smooth test function $\varphi$
on $E$, put $c=\int_E\varphi\,e^*\omega/a_C$ and solve
\[
                  dd^c\psi=(\varphi-c)e^*\omega .
\]
The right hand side has integral zero. In solving the equation, we can use
the logarithm of the chordal distance on the sphere and Fourier series in
flat coordinates on an elliptic curve. Applying Lemma~\ref{ar:bounded} to
$\psi\circ b$ with both signs gives $\E[\varphi(b(0))\mid C]=c$, thus
proving \eqref{ar:rootmarginal}. The above proof applies equally well when
we further condition on any invariant data. Hence for any smooth positive
area form $\alpha$ on $E$, we have
\begin{equation}\label{ar:ordinary}
             \I(b^*\alpha\mid C)=\frac1{a_C}\int_E\alpha.
\end{equation}
Since the finite zero set of $e^*\omega$ has conditional mass zero, we can
integrate the ratio outside this zero set. For any smooth real $(1,1)$-form
$\alpha$ on $X$, its ratio $g^*\alpha/\nu$ at an ordinary root is bounded,
and its conditional mean on the curve $C$ is $\int_E e^*\alpha/a_C$ by
\eqref{ar:rootmarginal}.

\subsection{A curvature estimate with marked values}\label{ar:sec:curvature}

In the following we work on $A=\infty$ and condition on $C$. All
intensities in this subsection are with respect to this conditional law. On
the normalization take a finite set $Z\subset E$ of distinct marked points,
denote its reduced inverse image by $\points=b^{-1}(Z)\subset\Omega$, and
denote the ramification divisor of $b$ by $R_b$.

In passing from counting with multiplicities to counting distinct visits,
we need to subtract the ramification over the marked points. Keeping the
remaining ramification in the inequality allows us to determine when all
other visits must be simple.

\begin{proposition}\label{ar:prop:curve}
For almost every such conditional law, we have
\begin{align}
              a_C\I(b^*[x])&\le1\qquad (x\in E),\label{ar:upperpoint}\\
       \I([\points])&\ge \frac{2g_E-2+\#Z}{a_C}
                      +\I(R_b|_{\Omega\setminus\points}).
                                                      \label{ar:curveineq}
\end{align}
The first formula counts with multiplicities. The laws to which the proof
applies can be chosen before specifying the finite set.
\end{proposition}

\subsubsection{The upper bound for a point}

Choose a smooth probability area form $\alpha$ on $E$ and take a function
$u$ with a logarithmic pole at $x$ satisfying $dd^cu=[x]-\alpha$. It is
bounded above. Then
\[
             \sigma_M=dd^c\max(u\circ b,-M)+b^*\alpha
\]
is a positive measure of intensity $1/a_C$ by Lemma~\ref{ar:bounded} and
\eqref{ar:ordinary}. This measure converges locally weakly to $b^*[x]$,
since the corresponding potentials converge in local $L^1$.

Here and below we shall use the following lower semicontinuity of the
intensity. Suppose that compatible positive measures converge locally
weakly. Test these measures against $\GG(0,w)$ at the root on $\Omega$. As
the increasing limit of nonnegative Dirichlet kernels extended by zero,
this function is lower semicontinuous in $w$. For each sample approximate
this function from below by compactly supported continuous test functions
and apply Fatou's lemma. Then by \eqref{ar:greenmass} we get
\begin{equation}\label{ar:lsc}
                   \I(\xi)\le\liminf_j\I(\xi_j).
\end{equation}
This proves \eqref{ar:upperpoint}.

\subsubsection{A length on the punctured target}

Suppose $d_0=2g_E-2+\#Z>0$. Still taking the above $\alpha$, for
$0<\epsilon<1$ choose a conformal length element $\lambda(w)|\dd w|$ on
$E\setminus Z$ satisfying
\begin{equation}\label{ar:negative}
      dd^c\log\lambda\ge(1-\epsilon)d_0\alpha,\qquad
      dd^c\log\lambda\ge c\lambda^2\,\dd A,\quad c>0 .
\end{equation}
Here the first inequality gives the degree term in the counting, and the
second inequality controls the pullback length element on discs avoiding
the inverse images of the marked points. To obtain these two inequalities
at the same time, equip $T_E(-Z)$ with a smooth metric such that applying
$dd^c$ to the logarithm of the norm of a nowhere vanishing local frame
gives $d_0\alpha$. Starting from any smooth metric, we need only solve an
equation with smooth right hand side of integral zero. Outside $Z$ regard
this metric as giving the length of tangent vectors. Then in a coordinate
$w$ at a marked point the coefficient of this length element is a smooth
positive factor divided by $|w|$.

In pairwise disjoint small coordinate discs of radii less than one, add to
the logarithm of the coefficient of this length element the correction term
\[
                    -\chi(w)\log\frac{L-\log|w|}{L}
\]
where $\chi$ is one near zero and zero near the outer circle. On the
transition annulus, the second derivatives of the correction term are
$O(1/L)$, and in the smaller punctured disc the added Laplacian term is
$1/(|w|^2(L-\log|w|)^2)$. First choose $L$ sufficiently large and fix it,
and then take $c$ sufficiently small to obtain both inequalities in
\eqref{ar:negative}.

On $\Omega\setminus\points$ write the pullback length as $e^u|\dd t|$, so
that
\begin{equation}\label{ar:u}
              dd^cu\ge (1-\epsilon)d_0 b^*\alpha+
                                 R_b|_{\Omega\setminus\points}.
\end{equation}
Put $\points_*=\points\cup(\C\setminus\Omega)$ and
$R(t)=\dist(t,\points_*)$. By the Ahlfors--Schwarz comparison principle
\cite{AhlSchwarz} we get
\begin{equation}\label{ar:schwarz}
                              u+\log R\le C .
\end{equation}
For completeness, we compare $e^u$ on a closed disc of radius $r$ in the
domain with the marked points removed, in the coordinate with the center of
the disc as origin, with $C'r/(r^2-|t|^2)$. By the second inequality in
\eqref{ar:negative}, if $2\pi c(C')^2\ge4$, the logarithm of the ratio of
the two cannot attain a positive maximum, while at a critical point the
ratio is zero. Now let $r$ tend to the distance in question. If $\points_*$
is empty, then by the arbitrariness of $r$ the map must be constant.

\subsubsection{The distance to the nearest marked point}

The logarithm of the distance contributes one unit at each marked preimage,
independently of the multiplicity, and the negative part of its Laplacian
is supported on the boundaries of the Voronoi cells. The closed set
$\points_*$ is countable and may accumulate at the puncture. We claim that
on $\Omega$ we have
\begin{equation}\label{ar:voronoi}
 dd^c\log R=[\points]-\eta,\qquad
             \eta=\sum_{a\in\points_*}\eta_a,\qquad
                    \eta_a\ge0,\quad \|\eta_a\|\le1 .
\end{equation}
To obtain $\eta_a$, transport the uniform angular probability measure
centered at $a$ along the rays until the rays leave its closed Voronoi
cell, namely the set of points whose distance to $a$ is no greater than the
distance to any other member, and retain the finite endpoints which lie in
$\Omega$ and have positive distance to $a$. Each cell is convex. From the
linear inequalities defining the cells we see that this construction is
measurable and compatible with similarities.

To verify \eqref{ar:voronoi}, we divide the integral
\[
                -\frac{1}{2\pi}\int\nabla\log R\cdot\nabla\varphi\,\dd A
\]
for a smooth test function of compact support on $\Omega$ according to the
nearest point. Nonuniqueness of the nearest point occurs only on a union of
countably many straight lines. The distance function is locally Lipschitz,
and on each cell the indicated weak gradient agrees almost everywhere with
the usual radial gradient. The isolated zeros in $\Omega$ give the usual
logarithmic singularities. Since there are only finitely many such zeros
near the support of the test function, $1/R$ is integrable on this support,
so that the sum of the integrals converges absolutely. In polar coordinates
centered at $a$, the radial integral equals the value of the test function
at $a$ minus its value at the endpoint of the ray, where the value at
infinity is taken to be zero. If there is a puncture, the test function
vanishes there and gives no positive term. This proves \eqref{ar:voronoi}
and also covers the case of accumulation at the puncture.

If there is a measure coming from the puncture, this measure is compatible
and has total mass at most one, hence it vanishes on $A=\infty$ by
Section~\ref{ar:sec:transport}. Each of the remaining measures is obtained
by distributing at most one unit of mass from its corresponding point. Thus
\begin{equation}\label{ar:edge}
                  \I(\eta)\le\I([\points])\le\#Z/a_C .
\end{equation}

\begin{proof}[Proof of Proposition~\ref{ar:prop:curve}]

The function $v=u+\log R$ is a compatible scalar. In fact, the shifts
arising from the logarithm of the length density and the logarithm of the
distance cancel each other. At a critical point outside $\points$, the
function tends to $-\infty$. At a point $a$ of $\points$ of local degree
$r$, from the expression of the length and the series expansion in powers
of $t-a$ we get
\[
                        v=-\log|\log|t-a||+O(1).
\]
Hence $v_M=\max(v,-M)$ is continuous after filling in these points and is
bounded by \eqref{ar:schwarz}. The measure $\sigma_M=dd^cv_M+\eta$ is
positive. Away from the marked points this follows from
\[
                    v_M-\log R=\max(u,-M-\log R)
\]
and \eqref{ar:voronoi}, since both functions on the right hand side of the
former are subharmonic there, while at the marked points $v_M$ is locally
constant.

By Lemma~\ref{ar:bounded} we have $\I(\sigma_M)=\I(\eta)$. Combining the
logarithmic and double logarithmic estimates, we see that the functions
$v_M$ converge in local $L^1$ to $v$. Thus $\sigma_M$ converge locally
weakly to a positive measure $\sigma$, which agrees with $dd^c u$ on
$\Omega\setminus\points$. The smooth form $b^*\alpha$ gives no mass to
$\points$. From \eqref{ar:u}, \eqref{ar:lsc}, \eqref{ar:ordinary} and
\eqref{ar:edge} we get
\[
         \frac{(1-\epsilon)d_0}{a_C}+
             \I(R_b|_{\Omega\setminus\points})
                        \le\I(\sigma)\le\I([\points]).
\]
Letting $\epsilon\downarrow0$, we obtain \eqref{ar:curveineq} in the case
$d_0>0$. Equivalently, adding the ramification at $\points$ to both sides,
we get
\begin{equation}\label{ar:weighted}
             \I(b^*[Z])\ge
                  \frac{2g_E-2+\#Z}{a_C}+\I(R_b).
\end{equation}
If $d_0\le0$, we first enlarge $Z$ to make the quantity positive and then
apply \eqref{ar:upperpoint} to each added point. This proves
\eqref{ar:weighted} and its equivalent form \eqref{ar:curveineq} in all
cases, and the proposition is proved.
\end{proof}

\subsection{A joint bound for the lost intersections}\label{ar:sec:counting}

We first count the marked preimages on each limit map and then discard the
preimages falling at the concentration points (where convergence may fail).
The second step needs to be carried out on the whole law, since the area
lost at one scale may reappear on another limit map.

Write $\points=b^{-1}(Z_C)$ on $\mathcal C$ for a finite set $Z_C$ given
measurably on the normalization. Outside $\mathcal C$, let
$\points=Q_{\rm high}$ be any compatible locally finite set, and extend
$Q_{\rm high}$ by the empty set on $\mathcal C$. All intensities here are
taken with respect to the whole law.

Suppose $A<\infty$. Then $E\simeq\PP^1$, the parametrization $b$ extends to
a rational map of degree $d\ge1$ on the sphere, and $A=d a_C$. By the
Riemann--Hurwitz formula there are at least $d\#Z_C-(2d-2)$ distinct
preimages on the sphere. Thus, after removing the point at infinity and the
possible puncture, we get
\begin{equation}\label{ar:finite}
                   \frac{\#\points}{A}
                  \ \ge\ \frac{2g_E-2+\#Z_C}{a_C}+\frac{1-J}{A}.
\end{equation}
Of the two units left in the Riemann--Hurwitz formula, one is used to
compensate for the point at infinity and the other to compensate for the
puncture if there is one. Thus there still remains $(1-J)/A$ per unit area
before removing $S$.

We may add to the right hand side of \eqref{ar:finite} the term
$\|R_b|_{\Omega\setminus\points}\|/A$. In fact, we have subtracted all the
ramification on the sphere, whereas the counting actually involves only the
ramification over $Z_C$. Put
\[
          \mathfrak r=\I(\one_{\mathcal C}R_b|_{\Omega\setminus\points}).
\]
Combining this improvement with \eqref{ar:curveineq} on the part of
infinite area, we get
\begin{equation}\label{ar:unremoved}
 \I([\points])\ \ge\
       \int(2g_E-2+\#Z_C)\,\dd\beta
                 +\mathfrak r+\I([Q_{\rm high}])+\E[(1-J)/A].
\end{equation}
The closure of the image of each map of finite area is a curve, hence even
if $\Prob(\mathcal C)<1$, the expectation in the last term is still taken
over the whole law. By \eqref{ar:concentration} it is an upper bound for
$\I([S])$, and since maps of finite area satisfy $A\ge1$, this upper bound
is finite. Thus we may discard all the intersections at the concentration
points together in the same estimate and obtain
\begin{equation}\label{ar:removed}
 \I([\points\setminus S])\ \ge\
       \int(2g_E-2+\#Z_C)\,\dd\beta+\mathfrak r+\I([Q_{\rm high}]).
\end{equation}
By monotonicity the estimate still holds even if there are positive terms
taking the value infinity. In particular, the whole contribution of the
higher dimensional part is still retained on the right hand side, even if
some of its points lie in $S$.

The proof of \eqref{ar:unremoved} uses only the exchange identity and the
characterization of maps of finite area. Thus the proof applies also to the
finite retained law in Theorem~\ref{ar:budget}, with the curve marginal
taken to be the curve marginal of this law itself. Since $V<\infty$ implies
$J=0$, \eqref{ar:retainedbudget} gives an upper bound for the loss caused
by removing $S_\circ$ on this whole law.

\subsubsection{Two types of loss at a marked value}\label{ar:sec:loss}

To distinguish the loss at the concentration points from the loss due to
truncation, we condition on $C$, retaining both the finite area and the
infinite area cases, and denote the resulting intensity by $\I_C$. For
$x\in E$, put
\begin{align*}
 \Delta_C(x)&=1-a_C\I_C(b^*[x]),\\
 \delta_C(x)&=1-a_C\I_C([b^{-1}x\setminus S]),\\
 \gamma_C(x)&=1-a_C\I_C((b^*[x])|_{\Omega\setminus S}).
\end{align*}
Here the first defect uses the full counting with multiplicities, the
second defect counts the distinct visits after removal, and the third
defect restores the multiplicities of the retained visits. Combining
\eqref{ar:upperpoint} on the part of infinite area with the degree on the
part of finite area, we get
\[
                 0\le\Delta_C(x)\le\gamma_C(x)\le\delta_C(x)\le1 .
\]
For any countable set $W_C$ of distinct marked values given measurably on
each curve, we have
\begin{equation}\label{ar:jointdefect}
   \int\sum_{x\in W_C}\delta_C(x)\,\dd\beta(C)
       \ \le\ \int(2-2g_E)\,\dd\beta(C).
\end{equation}
The loss at the concentration points can be controlled only after summing
over the curves. For finite lists of uniformly bounded cardinality, apply
\eqref{ar:removed} to the whole law, taking $\points=b^{-1}W_C$ on the
curve part and $Q_{\rm high}=\varnothing$ on the remaining part, and then
use monotone convergence to exhaust the given lists by finite lists. In
particular, the inequality in \eqref{ar:jointdefect} still holds upon
replacing $\delta_C$ by $\gamma_C$, and this form retains the
multiplicities of the visits outside $S$.

\subsection{Logarithmic normal quotients of moving curves}\label{ar:sec:applications}

Let $Y$ be a reduced divisor with simple normal crossings on $X$. For a
curve $C$ in the law, let $W$ be the component containing $C$ of the
intersection of the components of $Y$ containing $C$, and if there are no
such components, take $W=X$. Let $B$ be the boundary cut out on $W$ by the
remaining components, and take $Z_C=\supp(e^*B)$. Consider the logarithmic
differential
\[
              T_E(-Z_C)\longrightarrow e^*T_W(-\log B).
\]
Let $R_C$ be its zero divisor and $Q_C$ the quotient bundle modulo the
saturation of its image. We agree that the logarithmic tangent bundle is
the sheaf of vector fields preserving each local boundary ideal. The image
of $T_E(-Z_C)$ in $e^*T_W(-\log B)$ is generically nonzero. At a point of
contact of order $h$ with a local component, the logarithmic coefficient
corresponding to $t\,\partial_t$ is $h+O(t)$, hence the bundle map is
regular there and its zero divisor has no contribution there. By the
adjunction formula we get $(K_X+Y)|_W=K_W+B$, and taking determinants we
get
\begin{equation}\label{ar:det}
              (K_X+Y)\cdot C=2g_E-2+\#Z_C-\deg R_C-\deg Q_C.
\end{equation}
The terms involving marked values and degrees in \eqref{ar:det} are all
integrable with respect to $\beta$. The number of marked values does not
exceed the sum of the intersection numbers with the finitely many
components not containing $C$. From the smooth curvature forms we see that
each such intersection number is bounded above by a fixed multiple of
$a_C$. For each other fixed line bundle on $X$, a similar estimate holds
for the absolute value of its degree on the curve. A general pencil of hyperplanes gives a map $E\to\PP^1$ of degree
$a_C$, whose ramification divisor contains $R_C$ (since the latter occurs
only outside the marked points). This gives $\deg R_C\le 2a_C+2g_E-2$, and
then the determinant formula gives an upper bound for $|\deg Q_C|$.

We give below a criterion for the nonnegativity of $\deg Q_C$. Fix a
countable algebraically closed field $k\subset\C$ as a field of definition
of the above data. In the Hilbert scheme, take the smallest closed
subvariety defined over $k$ and containing the point corresponding to $C$.
This point is generic over $k$ on this parameter space. As in
Section~\ref{ar:sec:potential}, take the family of normalizations over its
smooth open part, and denote the closure of the image of the evaluation map
of this family by $Y(C)$. It is the smallest closed subvariety defined over
$k$ and containing $C$. In fact, for any fixed such subvariety, the field
embedding into $\C$ shows that the inclusion holds on the generic fiber,
and hence holds on the whole family after shrinking the parameter space. If
the Hilbert point is defined over $k$, then $Y(C)=C$. Otherwise, since the
varying integral algebraic curves are distinct from one another, we have
$\dim Y(C)\ge2$.

By varying the parameters of a family sweeping out the target space, we can
supply the missing normal directions. To extend these directions across the
marked points, we fix the local parameter of the parametrization and
differentiate its coefficients. This does not lower the orders of the
boundary equations.

\begin{proposition}\label{ar:sweep}
If $Y(C)=W$, then $Q_C$ has sections which are generically linearly
independent and span its generic fiber. In particular, $\deg Q_C\ge0$.
\end{proposition}

\begin{proof}
If $W$ is a curve, the quotient bundle is zero. Otherwise, choose
$\dim W-1$ parameter directions such that their images together with the
fiber tangent direction have full rank generically on the curve. Here we
use generic smoothness in characteristic zero. Rational sections of $Q_C$
are then defined by taking the parameter variations modulo the fiber
tangent direction, using the usual tangent bundle outside $B$.

We check regularity at each point of $E$. Each chosen vector at a point
generic over $k$ gives a derivation from the function field of the
parameter space to $\C$ over $k$. Choosing a transcendence basis and
differentiating separable equations, we can extend it to a $k$-derivation
$\partial$ of $\C$. Applying $\partial$ coefficient by coefficient to the
local formal power series of the parametrization with the parameter $t$
fixed gives a lift of the same parameter vector along the formal arc. More
precisely, first compose the evaluation of the $k$-coordinate ring of the
total family on the arc with coefficientwise differentiation, and extend
this derivation linearly after base change. Its difference from any local
algebraic lift of the vector belongs to the relative tangent bundle, hence
after evaluation gives a multiple of $e_t$, so that the two give the same
section of the quotient bundle over $\C((t))$.

For a local equation $x$ over $k$ of a boundary component, since
coefficientwise differentiation does not lower the order, the series
$\partial(x(e))/x(e)$ has no pole. Together with the usual coordinates in
the remaining directions, this gives a regular logarithmic representative
over $\C[[t]]$, hence the sections of the quotient bundle have no poles.
The above argument applies also at the zeros of $\dd e$. The determinant of
these sections is nonzero, and the assertion follows.
\end{proof}

If $X$ is a surface, $C$ is not contained in $Y$, and $C$ is not defined
over $k$, then $W=X$ and $Y(C)=X$. Thus by \eqref{ar:det} we get
\[
 (K_X+Y)\cdot C-(2g_E-2+\# Z_C)\le0.
\]
For a component of $Y$, taking the marked points cut out by the remaining
components, we get equality by the adjunction formula.
\endgroup

\section{Jensen averages on the covering plane}\label{tr:section}

The exchange identity gives averages over the distribution of rooted maps,
while for treating either curvature or distinct visits to the boundary, we
need limits of Jensen averages on individual planes. Since the domain in
Section~\ref{ar:section} may have one puncture, we turn to its universal
cover. A reference map to the sphere determines an affine coordinate on
this cover and provides a common denominator for the above two kinds of
averages. We shall first prove a ratio theorem in this setting and then
explain how to transfer the sampling measure and the counting to the cover.

\subsection{Inverse branches and changes of mark}

Let $\omega=\rho(a)\,dA(a)$ be the spherical area of total mass one written
in the affine chart, where $dA$ denotes Lebesgue area. For a locally finite
measure $\eta$ on the plane, write
\[
 I_R(\eta)=\int_1^R \eta(D_r)\,\frac{dr}{r},\qquad
 J_R(\eta)=\int_{D_R}\log(R/|t|)\,d\eta(t),\qquad D_r=\{|t|<r\}.
\]
For $R\ge1$, we have $I_R=J_R-J_1$ whenever all the terms are finite.

Consider tuples of entire maps to fixed compact projective manifolds, with
one distinguished map $x$ to $\PP^1$. The space $\mathcal P$ of such tuples
satisfying $x(0)\in\C$ and $x'(0)=1$ is a Polish space in the compact-open
topology, even with countably many factors. Indeed, uniform convergence on
compact sets preserves holomorphicity, and the derivative condition is
closed on the open set where $x(0)$ is finite. For $p\in\mathcal P$, put
$a(p)=x_p(0)$ and let $\mathcal U_p=\{t:x_p(t)\in\C,\ x_p'(t)\ne0\}$. For
$t\in\mathcal U_p$, the change of marking $p\mapsto p[t]$ acts on each
component $g$ by
\[
                       g_{p[t]}(s)=g_p(t+s/x_p'(t)).
\]
For each bounded disc $D$ in the affine chart with rational center $c$ and
rational radius, let $B_D$ consist of the markings satisfying the following
conditions. We have $a(p)\in D$, and there is an inverse branch $k_p$ of
$x_p$ satisfying $k_p(a(p))=0$ which extends holomorphically to a
neighborhood of $\overline D$. This is an open set, and by the inverse
function theorem along this compact inverse sheet, the inverse branch
varies continuously on $\overline D$. Let $\ell=p[k_p(c)]$ be the label at
the center and $H_\ell$ the corresponding inverse map. Denoting the set of
center labels by $L_D$, we have
\[
 B_D\simeq D\times L_D,\qquad
 p=\ell[H_\ell(a)],\qquad
 k_p(b)=\frac{H_\ell(b)-H_\ell(a)}{H_\ell'(a)}.
\]
These boxes cover $\mathcal P$. Within the same box, moving the marking
along the same inverse sheet changes only the first coordinate.

A Borel probability measure $m$ on $\mathcal P$ is called an \emph{area
law} if in each box it can be written as $dm=d\omega(a)\,d\beta_D(\ell)$
for some finite measure $\beta_D$. Denote by $\mathscr I_m$ the completed
$\sigma$-algebra of events which, in each box, depend only on the label in
that box up to a null set. If all such events have probability zero or one,
the area law is called ergodic. Two inverse branches agreeing at one point
of the intersection of the two discs agree on the whole intersection. Thus
the overlap in the first box is of the form $(D\cap D')\times L_{DD'}$,
where the label set is Borel and the change of labels is a partial Borel
bijection independent of $a$. Dividing by $\omega(D\cap D')$, we see that
this change preserves the transverse measure. It follows that a null set of
labels remains null after saturation by finite chains of boxes.

For any $m$-null set $N$, we obtain
\begin{equation}\label{tr:null}
    \big|\{t\in\mathcal U_p:p[t]\in N\}\big|_{dA}=0
                 \quad\text{for almost every }p .
\end{equation}
Indeed, it suffices to remove the labels for which the sections of $N$ have
positive area and their saturation. The plane with the discrete exceptional
set removed is path connected. Each compact path in it can be covered by a
finite chain of inverse sheets, and the whole regular set can be covered by
countably many inverse sheets. The same argument also shows that the
representatives of any invariant function on the label spaces agree with
one another, and hence the function is almost everywhere constant along
almost every plane.

\subsection{Maximal and ratio estimates}

Moving the marking also changes the unit of length, so successive moves do
not simply add up. By recording a nonzero tangent vector at the marking, we
can recover the usual translations and thus carry out the plane covering
argument in the same coordinate.

\begin{lemma}\label{tr:max}
For $f\in L^1(m)$ and $h>0$, we have
\[
 m\left\{p:\sup_{r>0}
       \frac{\int_{D_r}|f(p[t])|\,x_p^*\omega}
            {\int_{D_r}x_p^*\omega}>h\right\}
             \le \frac{C}{h}\|f\|_1 .
\]
The same estimate holds for the corresponding ratio of $J_r$ integrals.
\end{lemma}
\begin{proof}
On $\mathcal P\times\C^\times$ introduce the transformations and the
measure
\[
 T_w(p,\lambda)=(p[\lambda w],\lambda x_p'(\lambda w)),\qquad
 d\Lambda=\frac{dm(p)}{\rho(a(p))}\frac{dA(\lambda)}{|\lambda|^4}.
\]
Up to null sets, each fixed $T_w$ preserves $\Lambda$. Taking coordinates
$u=H_\ell(a)$ and $b=\lambda H_\ell'(a)$ in a box, we can write the measure
as $d\beta_D(\ell)\,dA(u)\,dA(b)/|b|^4$, and the translation acts by
$(u,b)\mapsto(u+wb,b)$. For almost every $\lambda$, the line segment from
$0$ to $\lambda w$ avoids the discrete exceptional set, so we can proceed
along the segment piece by piece using finitely many boxes and rational
subdivision points. In this countable family of descriptions, take the
first applicable one. The inverse transformation is $T_{-w}$, and wherever
the maps are defined, composition corresponds to addition. By Fubini's
theorem, the same law holds for almost all parameters in the integrals.

Let $U,V\ge0$ be integrable with respect to $\Lambda$. Then the set of
points at which $\int_{D_r}U\circ T_w\,dA(w)>h\int_{D_r}V\circ T_w\,dA(w)$
holds for some radius $r$ has $V\,d\Lambda$-measure at most
$C\int U\,d\Lambda/h$. First consider only finitely many radii not
exceeding $L$. In each translation plane, select in decreasing order of
radii the discs with centers in $D_B$ for which the above inequality holds,
selecting a disc only when its center has not yet been covered. Make a
maximal selection for each radius. Since the centers are separated from one
another, only finitely many discs are selected. At any common point of
selected discs, apart from a possible center at this very point, the angle
between the directions to any two different centers is at least $60$
degrees, since the distance between any two centers is no less than the
larger of the two radii. Thus the covering multiplicity is bounded. Hence
the integral of $V\circ T_w$ over the set of eligible centers does not
exceed $C/h$ times the integral of $U\circ T_w$ over $D_{B+L}$, and the
measurability of both integrals is independent of the particular selection
of discs. Integrate again with respect to $\Lambda$, use invariance and
divide by $\pi B^2$, then let $B\to\infty$ and successively exhaust all
positive rational radii. Fubini's theorem gives local integrability on
almost every translation plane, from which follows the continuity of the
integrals in the radius.

To return to the original measure, truncate the logarithm of the speed and
apply the above estimate with
\[
 V_n(p,\lambda)=|\lambda|^2\rho(a(p))\one_{\{|\log|\lambda||<n\}},
              \qquad U_n=V_n|f(p)|.
\]
On the translated disc of radius $r/|\lambda|$, the change of variable
$t=\lambda w$ gives the desired integrals with the common cutoff
$\one_{\{|\log|\lambda x_p'(t)||<n\}}$. Write $\lambda=\exp(nu+i\theta)$,
where $-1<u<1$. The cutoff tends to one almost everywhere in $t$ for each
such $u$. Applying Fatou's lemma to the numerator and the dominated
convergence theorem to the denominator, we see that if the inequality is
strictly violated at some radius, it is still strictly violated for all
sufficiently large $n$. Here $V_n\,d\Lambda=n\,dm\,du\,d\theta$. Divide by
$4\pi n$ and apply Fatou's lemma once more. Finally, the estimate for $J_r$
follows by integrating the disc inequality with the positive weight $ds/s$
over $0<s<r$.
\end{proof}

The area growth of an individual plane may be very uneven, but for test
functions obtained by applying the Laplacian to bounded functions, Jensen's
formula gives a bound for the numerator uniform in the radius. By a density
argument and the maximal estimate, we shall extend this limit assertion to
all integrable test functions.

\begin{proposition}\label{tr:ratio}
For $f\in L^1(m)$, we have almost everywhere
\begin{equation}\label{tr:ratioeq}
 \lim_{R\to\infty}\frac{J_R(f(p[\cdot])x_p^*\omega)}
                         {J_R(x_p^*\omega)}
                     =\E_m(f\mid\mathscr I_m)(p).
\end{equation}
The limit holds along all radii and also holds with $I_R$ in place of
$J_R$. For nonnegative $f$, the above assertion holds also for the extended
conditional expectation wherever the local integrals are finite.
\end{proposition}
\begin{proof}
The denominator grows at least as a positive multiple of $\log R$. For
bounded invariant functions, the assertion follows from \eqref{tr:null} and
the preceding argument on overlaps. We now construct test functions of
conditional mean zero. In a box take $h=\phi(a)\psi(\ell)$, where
$\phi\in C_c^\infty(D)$ and $\psi$ is a bounded Borel function, and extend
it by zero outside the box. Then the test function
$f=(2\pi\rho)^{-1}\Delta_a h$ has conditional mean zero given
$\mathscr I_m$. Along each plane, $h(p[t])$ extends to a bounded smooth
function. Indeed, near a critical point mapped into $D$, if an inverse
sheet passes through a nearby point, then by analytic continuation we have
identically $k(x_p(t))=t$ on a whole small disc in the original parameter
plane, contradicting the fact that the point is critical. At a pole or near
the boundary of $D$, it suffices to use the support condition, and on the
regular set we use the box coordinates directly. Now the pullback density
in the numerator is $dd^c(h(p[\cdot]))$, so by Jensen's formula the
absolute value of the numerator does not exceed twice the supremum norm of
$h$.

To see why these two classes of functions span a dense subspace of
$L^1(m)$, take any bounded function whose pairing with every test function
of Laplacian type is zero. Taking a countable dense class of $\phi$ and
arbitrary $\psi$, we see that the function is harmonic in the sense of
distributions on almost every plaque. For almost all labels, its bounded
harmonic representatives agree on overlaps. After removing a saturated null
set of labels, we thus obtain bounded harmonic functions on $\mathcal U_p$.
The removed points are all removable singularities, so by Liouville's
theorem these functions are all constant. Hence a function in the above
annihilator must be invariant, and if its pairing with every invariant
function is also zero, it must be zero. Combining Lemma~\ref{tr:max} with
the $L^1$ contraction property of conditional expectation, we can extend
convergence from this dense subspace to the whole space. For example, the
measure of the set where the upper limit of the absolute error exceeds
$2\epsilon$ is bounded above by $(1+C)\|f-g\|_1/\epsilon$, where $g$ is any
approximating function. By the maximal estimate, the difference between
$J_R$ and $I_R$ is fixed and finite almost everywhere.

For $f\ge0$, first truncate and take the monotonically increasing
conditional expectations. This proves the assertion where the limit of
these conditional expectations is infinite. On invariant parts where the
conditional expectation is bounded, it suffices to apply the integrable
case to the test function restricted to the part in question and use
\eqref{tr:null}.
\end{proof}

When we condition on the invariant data, the product structure in each box
is still preserved. To prove ergodicity, we shall compute the same set of
Jensen limits twice, first for the original law and then for its
conditional laws.

\begin{proposition}\label{tr:erg}
Every area law disintegrates into ergodic area laws.
\end{proposition}
\begin{proof}
By separability modulo null sets, choose a countable family of invariant
events generating $\mathscr I_m$ modulo null sets. Encode them by the
sequence $\xi$ of indicator functions of their Borel representatives and
disintegrate the measure with respect to $\xi$, denoting the resulting
conditional probability measures by $m_c$. In each box, the code depends
almost everywhere only on the label. For a countable generating class of
rectangles $A\times F$, almost every $c$ satisfies
\[
              m_c(A\times F)=
              \frac{\omega(A)}{\omega(D)}\,m_c(D\times F),
\]
as follows by integrating against arbitrary bounded functions of the code.
This proves the product property in the box. On a countable $\pi$-system
generating the Borel sets of $\mathcal P$, apply \eqref{tr:ratioeq} to each
indicator function successively for $m$ and $m_c$. The resulting limit
equals both the probability under $m_c$ and the conditional expectation
given $\mathscr I_{m_c}$, so this system of sets is independent of the
latter field. Ergodicity then follows by a monotone class argument.
\end{proof}

\subsection{Lifting the exchange identity}\label{tr:lift}

Let $\mu$ be a probability measure on the rooted maps $g_p:\Omega_p\to Y$
in Section~\ref{ar:section} satisfying the exchange identity of that
section. Below we use only this identity and the form of the domain, namely
$\Omega_p=\C$ or $\C\setminus\{P\}$ (where $P\ne0$). Denote by
$\nu_p=g_p^*\omega_A=G_p^2\,dA$ the usual sampling area obtained from the
projective embedding, where $G_p(0)=1$. To distinguish rerooting on this
domain from rerooting on entire maps, denote by $p_t$ the data in the
coordinate $s\mapsto t+s/G_p(t)$. The compatible meromorphic function $h_p$
also transforms by the same substitution. Assume that almost surely
$h_p(0)$ is finite and $\lambda_p=h'_p(0)\ne0$, and that
\[
   \beta_p=h_p^*\omega,\qquad W_p=\frac{\beta_p}{\nu_p},\qquad
               0<Z=\int W_p(0)\,d\mu(p)<\infty .
\]
All ratios of areas in this section are computed away from the discrete
zeros of the denominator. Consider the covering map
\[
 T_p(u)=
 \begin{cases}
 u/\lambda_p,&\Omega_p=\C,\\
 P(1-\exp(-u/(P\lambda_p))),&\Omega_p=\C\setminus\{P\}.
 \end{cases}
\]
It is surjective, unramified and preserves local orders of contact. Put
\[
 q=\Pi(p)=(x_q,y_q)=(h_p\circ T_p,g_p\circ T_p),\qquad
 m=\Pi_*(W_p(0)\mu/Z).
\]
Then $x'_q(0)=1$. The weight converts the sampling area at the root into
the spherical area of the reference map, while the covering map normalizes
its derivative. From the values on a countable dense set we see that the
above constructions are all Borel measurable.

To prove that $m$ is an area law, we lift the exchange identity to the
cover. On a punctured domain, we must match each lift of the second point
with a lift of the first point under the reverse move. At an ordinary point
$t=T_p(u)$ where $h_p(t)$ is finite and $h'_p(t)\ne0$, we have
\begin{equation}\label{tr:reverse}
 \lambda_{p_t}=\frac{h'_p(t)}{G_p(t)},\qquad
 T_p(u+v/x'_q(u))=t+\frac{T_{p_t}(v)}{G_p(t)},\qquad
 \Pi(p_t)=q[u].
\end{equation}
In the punctured case, here we use the new puncture $(P-t)G_p(t)$ and
$x'_q(u)=h'_p(t)(P-t)/(P\lambda_p)$. In particular, the operation of taking
the reverse vector $-u x'_q(u)$ maps $T_p^{-1}(t)$ bijectively onto
$T_{p_t}^{-1}(-tG_p(t))$. Indeed, the period group of $T_p$ is
$\Lambda_p=2\pi i P\lambda_p\Z$ in the punctured case and $\{0\}$
otherwise, and we have $\Lambda_{p_t}=x'_q(u)\Lambda_p$, where the factor
is the same at every lift of $t$.

For every nonnegative Borel test function $\Phi$, we have
\begin{equation}\label{tr:exchange}
 \int dm(q)\int_\C\Phi(q,u)\,x_q^*\omega(u)
 =
 \int dm(q)\int_\C\Phi(q[u],-u x'_q(u))\,x_q^*\omega(u).
\end{equation}
Indeed, multiplying the left hand side by $Z$ gives
\[
  \int d\mu(p)\int_{\Omega_p}W_p(0)W_p(t)
        \sum_{T_p(u)=t}\Phi(\Pi(p),u)\,d\nu_p(t).
\]
The product of the two weights is symmetric under the exchange of the two
roots. Apply this exchange identity together with the reverse bijection in
\eqref{tr:reverse}. Since each fiber can be enumerated by a Borel logarithm
and all its period translates, Tonelli's theorem still applies even when
the fibers are infinite.

In \eqref{tr:exchange} restrict to the case where $q\in B_D$ and
$u\in k_q(D)$. Since the inverse map at the new marking is
$b\mapsto x'_q(u)(k_q(b)-u)$, this condition is symmetric and the label of
the center remains unchanged. Restrict the first value to $A'\subset D$ and
its label to $F$, and let the second value vary freely in $D$. A change of
variables on this sheet gives
\[
    m(A'\times F)\,\omega(D)=m(D\times F)\,\omega(A').
\]
This proves the product property directly on the space of lifted maps, even
when the original sample cannot be recovered there.

\subsection{Discrete measures on the cover}

We make a radial smoothing at each point. For the Jensen average with lower
radius one, by the mean value property we need only consider the discs
meeting the unit circle or the outer circle.

For an area law satisfying $x_q^*\omega(\C)=\infty$ almost surely, consider
on the plane a measurable locally finite divisor $\xi_q=\sum_b m_b[b]$ with
positive integral masses at all its points, which transforms by pullback
under change of marking. Replace each point mass by a smooth radial
probability kernel $\varphi_b\,dA$ with radius determined by
\[
   r_b=\min\{D_b/(100m_b),s_b\},\qquad
   x_q^*\omega(D(b,s_b))=1 ,
\]
multiplied by $m_b$. Here $D_b$ denotes the distance to the nearest other
point (taken to be infinity if there is only one point). The above area
condition determines a unique finite radius. We translate and dilate the
same smooth kernel of integral one on the unit disc, and this construction
is compatible with affine changes of variables. The resulting discs form a
locally finite family, since for any fixed point $b_*$ of the divisor we
necessarily have $D_b\le |b-b_*|$ when $b\ne b_*$. Write
$\xi_q^\circ=\sum_b m_b\varphi_b\,dA$ and
$F_\xi(q)=(\xi_q^\circ/x_q^*\omega)(0)$. Then in the sense of measures we
have $\xi_q^\circ=F_\xi(q[\cdot])x_q^*\omega$.

As $R\to\infty$, we have
\begin{equation}\label{tr:smooth}
                 I_R(\xi_q^\circ)-I_R(\xi_q)=O_q(1).
\end{equation}
Indeed, the kernel of $I_R$ is $\log\max(R,|u|)-\log\max(1,|u|)$. Only
finitely many discs meet the unit circle, and hence only finitely many
discs can affect the second term, while the first term is harmonic on any
disc not meeting the outer circle and is globally Lipschitz with constant
$1/R$. For a divisor containing at least two points, any disc meeting the
outer circle satisfies $|b|\le2R$ and $D_b\le3R$ for $R$ sufficiently
large, as is seen by comparison with $b_*$. Starting from any intersection
point of such a disc with the outer circle, the arcs of length $D_b/10$
taken on either side along the outer circle both lie in $D(b,D_b/3)$. Since
these larger discs are pairwise disjoint, the total error is at most
$\sum m_b r_b/R=O(1)$, where the sum is taken over the discs crossing the
outer circle. The cases of the empty set and a single point follow
directly.

\begin{corollary}\label{tr:zero}
Under the above setting, if
$\liminf_{R\to\infty}I_R(\xi_q)/I_R(x_q^*\omega)=0$ almost surely, then for
almost every plane we have $\xi_q=0$ on the whole plane.
\end{corollary}
\begin{proof}
For each positive integer $j$, apply Proposition~\ref{tr:ratio} to
$\min(F_\xi,j)$.
By \eqref{tr:smooth} its conditional expectation is zero, hence $F_\xi=0$
almost everywhere. Then by equality~\eqref{tr:null} we get $\xi_q^\circ=0$
on almost every plane, and thus $\xi_q=0$.
\end{proof}

Next we compare the smoothed density on the covering space with the
intensity on the original domain. Each point of the base space may have
infinitely many lifts, but the kernels at the various lifts together
distribute exactly one unit of mass in each fundamental domain.

Let $\xi_q$ be the pullback by $T_p$ of a compatible point measure
$\zeta_p$ on $\Omega_p$, and suppose that it can be read off from $q$.
Denote by $\rho_p^*(u)$ the planar density of $T_p^*\nu_p$. For a point $a$
of $\zeta_p$, put
\[
 k(p,a)=\frac{\sum_{T_p(b)=a}\varphi_b(0)}{\rho_p^*(0)}.
\]
By \eqref{tr:reverse}, at $t=T_p(v)$ the corresponding kernel is
\[
 k(p_t,(a-t)G_p(t))
      =\frac{\sum_{T_p(b)=a}\varphi_b(v)}{\rho_p^*(v)}.
\]
The two Jacobian factors cancel each other. If $U$ is a fundamental domain
for $\Lambda_p$ and $b_0$ is any lift of $a$, then
\begin{align*}
 \int_{\Omega_p} k(p_t,(a-t)G_p(t))\,d\nu_p(t)
   &=\int_U\sum_{\gamma\in\Lambda_p}
                  \varphi_{b_0+\gamma}(v)\,dA(v)\\
   &=\sum_{\gamma\in\Lambda_p}\int_{U-\gamma}
                  \varphi_{b_0}(v)\,dA(v)=1 .
\end{align*}
The translations in the group of covering transformations preserve both the
reference area and the divisor, and hence also preserve these kernels.
Since only the root receiving the mass is required to be an ordinary point,
this computation also covers the case where $a$ is a point of concentration
or a critical point. By the independence of the intensity from the choice
of the distributing kernel in Section~\ref{ar:section}, the intensity
$\I_\mu$ of the original probability measure satisfies
\begin{equation}\label{tr:intensity}
       \int F_\xi\,dm
        =Z^{-1}\int d\mu(p)\int k(p,a)\,d\zeta_p(a)
        =Z^{-1}\I_\mu(\zeta).
\end{equation}

\subsection{The dense event}

Now we transfer a positive mean excess to individual dense entire curves.
Averaging over pencils shows that for almost every pencil, the
characteristics of the reference map and of the original embedding are
asymptotically equal. From this we can choose an ergodic component on which
the excess tends to a positive limit along all radii.

\begin{proposition}\label{tr:transfer}
Let $\mu$ be as in Section~\ref{tr:lift}, defined on the space of maps with
Zariski dense image in a smooth projective surface $Y$. Let $B$ be a
reduced simple normal crossing divisor (possibly empty), and $\omega_A$ the
sampling form coming from a very ample class $A$. Suppose that
\[
 \int\frac{g_p^*c_1(K_Y+B)}{\nu_p}(0)\,d\mu(p)
                  -\I_\mu([g_p^{-1}B])>0 ,
\]
where the square brackets mean counting distinct points. For almost every
pencil in the Gaussian ensemble below, the resulting law of entire maps has
an ergodic component concentrated on dense maps such that almost surely,
writing $M(R)=I_R(x_q^*\omega)$, we have
\[
 \frac{M(R)}{\log R}\longrightarrow\infty,\qquad
 \frac{T_A(y_q,R)}{M(R)}\longrightarrow 1,\qquad
 \frac{T_{K_Y+B}(y_q,R)-\Nbar_B(y_q,R)}{M(R)}
          \longrightarrow\lambda_0>0.
\]
These limits hold along all radii, and the component can be chosen so that
$\lambda_0$ is a fixed positive constant.
\end{proposition}

\begin{proof}
Take $h_p=h\circ g_p$, where $h$ is the ratio of two independent standard
complex Gaussian linear forms in the embedding coordinates. For almost
every pencil and almost every sample, the two sections have no common zero
on the whole domain. Indeed, for each map the zero set of the first form is
almost surely discrete, and the second form almost surely avoids all these
zeros. Considering the minimum of the sum of the squares of the two norms
on compact discs in the domain with rational center coordinates and
rational radius, we see that the criterion for a common zero is measurable.
At the root, the value of the function is almost surely finite and the
derivative is almost surely nonzero.

For each fixed immersed root, the mean of $W_p(0)$ over the pencils is one.
Take a homogeneous lift of norm one at the root with derivative orthogonal
to its value. Then the values $U\in\C^2$ and the derivatives $V\in\C^2$ of
the two forms are independent complex Gaussian vectors with covariance
matrices $I_2$ and $\sigma^2 I_2$ respectively, where $\sigma$ is the norm
of the derivative of this lift. The area ratio is then
$\|\operatorname{pr}_{U^\perp}V\|^2/(\|U\|^2\sigma^2)$. Averaging first
over $V$ and then using the density $s e^{-s}$ of $\|U\|^2$, we get that
almost surely $0<Z<\infty$ and that the average of $Z$ over the pencils is
one.

For each such pencil and each smooth real $(1,1)$-form $\alpha$ on $Y$, the
test function $f_\alpha(q)=(y_q^*\alpha/x_q^*\omega)(0)$ is integrable,
since in the sense of forms we have $|\alpha|\le C\omega_A$, and
\begin{equation}\label{tr:curvature}
 \int f_\alpha\,dm=
 Z^{-1}\int \frac{g_p^*\alpha}{\nu_p}(0)\,d\mu(p).
\end{equation}
By Proposition~\ref{tr:ratio}, $I_R(y_q^*\alpha)/M(R)$ converges to the
invariant conditional mean of this test function. To determine the
normalization, consider the logarithm of the joint norm of the two sections
on the entire map. It is smooth and bounded above, and its $dd^c$ is equal
to $x_q^*\omega-y_q^*\omega_A$. Hence Jensen's formula gives
$M(R)\le T_A(y_q,R)+O_q(1)$. Since $M(R)\to\infty$, the conditional mean
corresponding to $\omega_A$ is at least one, and its integral is $1/Z$.
Hence $Z\le1$.

Averaging over the pencils forces equality. Since for almost every pencil
we have $Z=1$, this conditional mean is at least one and has integral one,
hence for each such choice we have almost surely $T_A(y_q,R)/M(R)\to1$. A
dense plane in the surface necessarily has infinite area, since by
Section~\ref{ar:section} finite area would give a rational extension. Thus
$T_A(y_q,R)/\log R\to\infty$, and consequently $M(R)/\log R$ also tends to
infinity. In particular, the spherical area of $x_q$ on the plane is
infinite.

Take $\zeta_p=[g_p^{-1}B]$ and $\xi_q=[y_q^{-1}B]$ and apply the preceding
discrete construction. These correspondences are measurable. For example,
one can count the zeros of a local equation in discs with no zero on the
boundary and isolate the distinct points. By the First Main Theorem we get
\[
 I_R(\xi_q)\le T_B(y_q,R)+O_q(1)\le C T_A(y_q,R)+O_q(1).
\]
Together with \eqref{tr:smooth}, Proposition~\ref{tr:ratio} gives an upper
bound for the conditional expectation of each positive truncation of
$F_\xi$ by $C$. Hence $F_\xi$ is integrable and the reduced counting ratio
tends to its conditional expectation. Here, for each fixed plane, $I_R$
differs by only a bounded term from the counting function obtained by using
the counting weight $\log^+(R/|t|)$ away from zero and $\log R$ at zero.

By \eqref{tr:curvature} and \eqref{tr:intensity}, the integral of the
difference of the two conditional means corresponding respectively to
$c_1(K_Y+B)$ and $F_\xi$ is equal to the positive excess in the assumption
divided by $Z$. Thus in the measure decomposition of
Proposition~\ref{tr:erg}, this difference is constant on almost every
component and is strictly positive on a set of components of positive
measure. Since the covering map is surjective, denseness holds almost
surely. By testing homogeneous polynomial relations of each degree at
countably many points in the source space, we see that this event is
measurable. Now choose such a component on which the asserted limits also
hold almost surely.

Since the above limits hold along all radii, we can choose the radii
separately on each plane. On a typical plane, there exist arbitrarily large
$r$ such that $T_A(r+1/T_A(r))\le 2T_A(r)$, since otherwise repeated
iteration would at least double the characteristic at each step while the
total increment of the radius would be finite. For these radii, $H=T_A(r)$
and $\epsilon=1/H$ satisfy $\log r+\log(1/\epsilon)=o(H)$.
\end{proof}

\subsection{Two omitted values}

The condition of omitting two values allows us to take a logarithm on the
covering plane. To prove that this logarithm is an affine function, we
consider a differential expression invariant under affine changes of the
parameter, whose spherical area is negligible along some sequence of radii.
The ratio theorem then forces this area to be zero on the whole plane.

\begin{proposition}\label{tr:omitted}
Consider a conditional probability measure satisfying the exchange identity
of Section~\ref{ar:section} on the space of maps taking values in a fixed
curve $C$. Let the normalization of this curve be $e:E\to C$, and write
$a_C=\int_Ee^*\omega_A$. Suppose that the maps to the normalization almost
surely omit two fixed points of $E$. Then $E\simeq\PP^1$. In a coordinate
$w$ taking the two omitted values to zero and infinity respectively, when
expressed in the original affine coordinate $s$ (with the puncture
translated to zero if there is one), these maps almost surely have one of
the following forms
\[
 \begin{array}{ll}
     w=c\exp(\alpha s),\quad c\alpha\ne0,&\Omega=\C,\\
     w=cs^d,\quad c\ne0,\quad d\in\Z\setminus\{0\},&
                    \Omega=\C^\times .
 \end{array}
\]
All other values are visited simply. On either of the above invariant
events (with $d$ fixed in the second case), let a compatible projective map
be a rational map of fixed degree $D_*$ in the variable $w$ in the first
case and in $s$ in the second case. Conditioned on any such event of
positive probability, its mean area density at the root with respect to the
original sampling area is $D_*/a_C$ and $D_*/(|d|a_C)$ respectively.
\end{proposition}

\begin{proof}
The universal cover of the domain is the plane. By Liouville's theorem we
can exclude the case where the target curve has genus at least two, while
in the case of genus one, the entire lift taking values in the plane must
omit all period translates of a lift of an omitted value, which contradicts
Picard's theorem.

In Section~\ref{tr:lift}, take $h_p$ to be the coordinate $w$ of the map to
the normalization. From the root distribution $e^*\omega_A/a_C$ of
Section~\ref{ar:section} we see that $W_p(0)$ is almost surely positive and
finite, and $Z=1/a_C$. Thus before passing to the covering space, the
reweighted probability measure is equivalent to the original probability
measure. On the whole plane write $x=x_q=e^G$ and $h=x'/x=G'$. Under an
affine substitution, the meromorphic function $h'/h^2$ remains unchanged
except for composition with the substitution. Hence dividing its spherical
area by $x^*\omega$ gives a compatible nonnegative density test function.

On $|s|=R$, by the first main theorem and the mean value property, the mean
of $|\Re G|$ is at most $2T_x(R)+O_q(1)$. By the Schwarz integral formula,
for $j=1,2$ and $r<R$ we have
\[
 \max_{|s|\le r}|G^{(j)}(s)|\le
            \frac{C_j R(1+T_x(R)+O_q(1))}{(R-r)^{j+1}} .
\]
We have $T_x(r)\ge c_q r^k$ for some $k\ge1$ and sufficiently large $r$, as
is seen from the Taylor coefficient of some nonconstant term by taking the
corresponding Fourier coefficient of $\Re G$. As above, take arbitrarily
large $r$ such that $R=r+1/T_x(r)$ and $T_x(R)\le2T_x(r)$. Then
$T_h(r)+T_{h'}(r)=o(T_x(r))$, and hence also $T_{h'/h^2}(r)=o(T_x(r))$.
Apply Proposition~\ref{tr:ratio} to each bounded truncation of the density
test. Its Jensen ratio has lower limit zero, so its conditional expectation
vanishes. By \eqref{tr:null}, the spherical area is zero on the whole of
each typical plane, and $h'/h^2$ is constant, so $1/h$ is an affine
function. Since $h$ is entire and not identically zero, this affine
function has no zero, so $h$ is constant. This proves the exponential form
on the covering space. For the unpunctured source, an affine change gives
the first assertion. In the punctured case, periodicity with respect to
$2\pi i P\lambda_p\Z$ forces this exponential function to descend to an
integral power of $1-t/P$ in the original coordinate $t$, and a further
translation gives the second form.

For the monomial type, the total ordinary area is equal to $|d|a_C$. By the
exchange principle, the root follows the distribution obtained by dividing
this area by its total mass, and the total projective area is $D_*$. For
the exponential type, the strip $|\Im(\alpha(s-s_0))|<\pi$ centered at the
root $s_0$ covers the punctured target once except for a ray of zero area.
Its indicator function is symmetric in the two points and invariant under
affine changes of the parameter. The ordinary area of this strip is $a_C$,
and its projective area is $D_*$. Applying the exchange principle to the
product of its indicator function and the relative projective density at
the second point, we obtain that $D_*$ is equal to $a_C$ times the
conditional mean of the density at the root. The above calculation also
applies in the presence of compatible additional records.
\end{proof}

\part{The second main theorem for dense curves}
\section{The actual time and the reduced transverse part}\label{sec:time}
If the inequality does not hold at the specified radii, we can take a
subsequence such that
\begin{equation}\label{eq:bad}
       M_i=T_A(f,r_i)\asymp H_i,\qquad
       (T_{K_X+D}(f,r_i)-\Nbar_D(f,r_i))/M_i\longrightarrow\eta>0 .
\end{equation}
The comparability follows by controlling the curvature by $A$. In what
follows, $M$ will also denote a differential module. On the original discs,
we always normalize by $M_i$.

\subsection{The field and the choice of model}
Choose general rational coordinates $x,y$ on $X$, and put $y_0=y$,
$y_{j+1}=y_j'/x'$ along the curve. Under the condition \eqref{eq:bad}, the
first algebraic dependence of $y_m$ over $\C(X)(y_1,\ldots,y_{m-1})$ must
occur at some finite order $m\ge2$. In fact, Theorem~\ref{ct:main} excludes
the case of algebraic independence to infinite order. By the chain rule, a
relation of first order would make the projectivized tangent lift lie in
some proper algebraic subset, and thus Theorem~\ref{fo:thm:main} would
contradict \eqref{eq:bad}. Applying $(x')^{-1}d/dz$ to the separable
equation at the first occurrence of algebraic dependence, we see that
$y_{m+1}$ belongs to $\C(X)(y_1,\ldots,y_m)$, and hence all the slopes
of higher orders also belong to this field. By the chain rule and
separability over $\C(x,y)$, the ranks are all intrinsic.

Let $Z_0$ be the reduced projective closure over $X$ of the jet lift up to
$y_m$, of dimension $d=m+1$. The derivation $\delta=(x')^{-1}d/dz$ on its
function field defines a rational contact line, with $\delta x=1$ and
$\delta y_j=y_{j+1}$ for $0\le j<m$.

For a sufficiently large prime $q$, take the normal proper birational model
$U\to Z_0$ with projection $\pi:U\to X$ in Theorems~\ref{quo:reduction}
and~\ref{log:charts}. We use the following properties.
\begin{itemize}
\item The ordinary small smooth algebraic charts are free in codimension
one. The dual of the primitive line $B$ is $K$. At each zero of a primitive
generator $V$, the linear part is not nilpotent. There is \emph{no full
radial component} in the sense of \eqref{quo:zero}. In the equality case of
the interpolation below, Lemma~\ref{srf:radial} will turn this exclusion
into a relation among the coefficients of the germ.
\item Write the decomposition into the invariant part and the transverse
part as $\pi^*D=I_{\rm mult}+P_{\rm mult}$, and denote their respective
reductions by $I,P$. On the ordinary small charts, the transverse branches
are smooth, pairwise disjoint and everywhere transverse. In codimension
one, the adapted charts ramify only over the marked invariant prime
divisors, and the differential identifies the abstract field lines.
\end{itemize}

By Chow's lemma and resolution of singularities, choose a proper birational
morphism $w:W\to U$, where $W$ is smooth and projective. This morphism is
an isomorphism over an open set of the normal variety $U$ containing all
points of codimension one. After canceling the common factors in the
rational representation, the dense jet map lifts to $W$. By continuation,
its projection $g$ to $U$ is tangent to the field. Let $U^\circ$ be the set
of ordinary free points where the field is nonzero and $w$ is locally an
isomorphism over the base. Then $Z=U\setminus U^\circ$ has codimension at
least two.

The field gives the direction of the lift, and the speed of the lift with
respect to the original parameter is the factor in $g'=\rho V(g)$ on an
ordinary chart. At $a$ put $z-a=t^n$ to kill the monodromy action on the
punctured disc, where $n\le n_0$, with the upper bound given by the maximum
of the orders of the chart groups. By finiteness, the lift $y(t)$ extends
across the center, and we write $y'=\widetilde\rho V(y)$. Dividing by a
nonzero component of the field, we see that the coefficient is meromorphic,
and
\begin{equation}\label{eq:orders17}
 \widetilde\rho=nt^{n-1}\rho_z,\qquad
 \ord_a\rho=\frac{\ord_t\widetilde\rho-n+1}{n},
\end{equation}
where $\rho_z$ is the pullback of the coefficient for differentiation with
respect to $z$ to the $t$-disc. A change of primitive frame multiplies the
coefficient by a unit. A power killing the stabilizer characters descends
to the quotient. We compute the orders and norms on common Cartier powers
and then divide by the corresponding exponents. The metrics used are
obtained by pulling back smooth metrics on the descended powers to $W$. On
compact subcharts, the norm is comparable to the absolute value of the
coefficient. Poles can occur only over $Z$.

\subsection{Two radii without exceptional circles}
Denote by $M_r$ the probability mean on the circle. For a fixed very ample
class $H_0$ on $Z_0$, put $S(r)=T_{H_0}(g,r)$ by projection, and take
$T(r)=T_A(f,r)$ with the metric of the embedding. For any nonnegative
characteristic $T$, put
\[
 \mathcal L_T(r,h)=1+\log r+\log(1/h)+\log(1+T(r+h))
                \qquad (r\ge2,\ 0<h\le1).
\]
The constants below may depend on the fixed map and each fixed test.

A binary form of degree $b>0$ with meromorphic coefficients gives a map
$Q:\C\to\PP^b$ after canceling local common factors. Suppose that the
leading and last coefficients and the discriminant are all generically
nonzero (omit the discriminant when $b=1$). For all its root branches
$u_j$, we have
\begin{equation}\label{eq:ald17}
 M_r\log\left(2+\sum_j|u_j'/u_j|\right)
                  \le C_Q \mathcal L_{T_Q}(r,h).
\end{equation}
Let $E$ be the pullback by $Q$ of the zero divisor of the product of the
leading and last coefficients and the discriminant, if any. Put
$B_*=1+T_Q(r+h)$. By the first main theorem, counting multiplicities, we
have $\#(E\cap D_{r+h/2})\le C_Q(r+h)B_*/h$. In fact, even for the counting
function integrated with lower limit one, the weight of each point is at
least $\log((r+h)/(r+h/2))$. For $1\le s\le r+h/2$, we have
\[
 M_s\sum_j |\log |u_j||\le C_Q B_* .
\]
Apply the elementary root bound to the polynomial and its reciprocal
polynomial. The logarithms of the ratios of the coefficient norm to the
absolute values of the leading and constant coefficients are both
hyperplane proximity functions and are still integrable near isolated
zeros.

For a point on $|z|=r$ outside $E$, take
$\ell=\tfrac14\min(h,\operatorname{dist}(z,E\cap D_{r+h/2}))$. On this
disc, all the roots split into nowhere vanishing holomorphic branches.
Differentiating the radial averaging kernel for harmonic functions gives
\[
 |u_j'(z)/u_j(z)|\le C\ell^{-3}\int_{D(z,\ell)}
                   |\log |u_j||\,dA\le C_Q\ell^{-3}(r+h)^2B_* .
\]
By comparison with the angular distance, we see that $M_r|z-a|^{-1/2}\le C$
holds uniformly in $a$ for $r\ge1$, and hence
$M_r\ell^{-1/2}\le C(h^{-1/2}+\#(E\cap D_{r+h/2}))$. Taking first the sixth
root and then using the concavity of the logarithm, we prove that
\eqref{eq:ald17} holds even on circles meeting $E$. At any fixed point of
the source, by the monodromy action and the root bound, all the branches
are meromorphic after a finite power substitution. Hence in the original
parameter, each $u_j'/u_j$ is $O_a(|z-a|^{-1})$ near this point.

For any fixed rational lift or jet lift $\Phi$ used below, we have
\begin{equation}\label{eq:jet17}
 T_\Phi(r)\le C_\Phi(T(r)+\mathcal L_T(r,h)).
\end{equation}
A rational representation in homogeneous coordinates contributes at most
its degree times the characteristic of the input plus a bounded term, since
the common zero divisor is subtracted. For a product we take the sum of the
characteristics. For a nonconstant meromorphic function $b$, the order of
each pole of $b'$ is one more than that of the corresponding pole of $b$.
Applying \eqref{eq:ald17} to a polynomial of degree one gives
\[
 T_{b'}(r)\le 2T_b(r)+C_b\mathcal L_{T_b}(r,h).
\]
We argue by induction on the number of differentiations and rational
operations. In the differentiation step, apply this bound with gap $h/2$.
The estimate at $r$ retains $T(r)$, while the estimate at $r+h/2$ obtained
with the remaining gap $h/2$ enters only in logarithmic form. This proves
\eqref{eq:jet17}. In particular, using the other half of the gap, we see
that the characteristic of each fixed lift is $O_\Phi(M_i)$ even at
$r_i+\epsilon_i/2$.

For any fixed nonzero algebraic function of these lifts, take its minimal
equation over the field generated by the meromorphic jet coordinates used.
Applying \eqref{eq:jet17} at $r+h/2$ and \eqref{eq:ald17} at $r$, both with
gap $h/2$, we obtain the bound $O(\mathcal L_T(r,h))$ for the circle mean
of the logarithm in the latter estimate. Differentiating the separable
equation, we see that each fixed derivative of higher order is algebraic
over some jet field of finite order. Thus the same logarithmic derivative
estimate holds whenever this derivative is nonzero.

\subsection{The time estimate}
We consider a fixed dense tangent lift on this model and use
\eqref{eq:jet17} only when passing finally to $T$. Normalize so that
$\|\sigma_P\|\le1$, and put $m_P=M_r(-\log\|\sigma_P(g)\|)$, taken to be
zero when $P$ is empty.

Even at a crossing, the reduced counting assigns only one unit of weight to
each point of the source. At a transverse intersection, the local
intersection number on the covering space gives a weight $k/n$ in $N_P$,
equal to $1+\ord_a\rho$. At an intersection with an invariant branch, the
one unit missing in $N_P$ is made up by a pole of $\rho$. Thus the
comparison \eqref{eq:diff17} requires simultaneous control of the zeros and
poles.

\begin{lemma}\label{lem:time}
Let $Z'\subset U$ be any fixed closed algebraic subset of codimension at
least two. Include $Z$ in $Z'$, and count each point of the inverse image
only once. For each $\tau>0$ and all $r\ge2$, $0<h\le1$, we have
\begin{equation}\label{eq:quant17}
\begin{split}
 &\Nbar_{Z'}(g,r)+|T_K|+N_0(\rho)+N_\infty(\rho)
       +M_r\big|\log\|\rho\|\big|\\
 &\hspace{13mm} +m_P+|T_P-\Nbar_D(f,r)|
                 \le \tau T(r)+C_{\tau,Z',f}\mathcal L_T(r,h).
\end{split}
\end{equation}
In particular, the reduced counting function of this inverse image is
$o(M_i)$, and
\begin{align}
 T_K&=o(M_i),&
 N_0(\rho)+N_\infty(\rho)+M_{r_i}\big|\log\|\rho\|\big|
                   &=o(M_i),\label{eq:time}\\
 T_P&=\Nbar_D(f,r_i)+o(M_i).\label{eq:trans}
\end{align}
\end{lemma}

\begin{proof}
We adapt the interpolation method in
\cite[\S5.2, in particular Lemma~5.2]{GHX} to a form suitable for germs in
the original parameter. A test section of degree $k$ is a nonzero
restriction to $Z_0$ of a homogeneous polynomial corresponding to $kH_0$.
Normalize its norm to be at most one, and put $v_\sigma=-\log\|\sigma\|$.
Its zeros on the dense lift are discrete. Counting these zeros with
multiplicities in $N_\sigma$, we have
\begin{equation}\label{eq:test17}
        N_\sigma(r)+M_r v_\sigma(g)=kS(r)+O_\sigma(1).
\end{equation}
The dimension of the space of test sections is $\asymp k^d$. We wish to
obtain high orders of vanishing along the lifted germs at the cost of
degrees growing sublinearly.

\paragraph{Eliminating a nonzero normal block.}
On a small smooth algebraic chart, let $\mathfrak a$ be the ideal of an
irreducible subvariety $C$ of dimension $s$ in the zero set, and let
$p\ge1$ be the total multiplicity of the nonzero eigenvalues at its generic
point. For sufficiently large $N$, over the local ring at this point there
exist a column vector $F$ with components in $\mathfrak a$, an invertible
matrix $A_*$, and a test section of degree $k_N=O(N^{(d-p)/d})$, such that
in a local frame we have
\begin{equation}\label{eq:graph17}
 VF=A_*F\bmod\mathfrak a^N,\qquad
 \sigma_N\in(F)+\mathfrak a^N .
\end{equation}

Choose rational \'etale coordinates $X,u,b$, with the lengths of the groups
respectively $p,l=d-s-p,s$, where $X,u$ generate $\mathfrak a$. Over
$\C(C)$ decompose the normal action into an invertible block and a
nilpotent block. Since the linearization is zero on the tangent space of
the center, the normal quotient space carries the whole nonzero spectrum.
In the completion $\C(C)[[X,u]]$ we have
\[
 VX=AX+O(\mathfrak a^2),\quad Vu=Ju+O(\mathfrak a^2),\quad
 Vb=O(\mathfrak a),
\]
where $J$ is strictly upper triangular. Lifting a simple root over $\C(b)$
gives a coefficient field on which all the normal partial derivatives
vanish. Assign to $X,u_i,b$ the weights $w=l+1,w+i,0$ respectively. Then
$D_*=V-(AX)\cdot\partial_X$ strictly raises the weight. Starting from zero,
iterate
\[
 H\longmapsto A^{-1}\big[D_*(H-X)\big]_{X=H}.
\]
This iteration preserves $H=O(u^2)$. A change of weight $\ge j$ affects the
differentiation term only in weights greater than $j$. In the substitution,
replacing one $X$ by this change increases by at least $j-w$ a weight which
was already greater than $w$. Thus the iteration converges to an invariant
formal graph.

To estimate the degrees on the center, we localize the affine rings once so
that the coordinate derivations and the inverse matrix are all regular.
With respect to fixed generators, by the product rule, the increase of
degree caused by applying a derivation once is bounded above by some
constant. Thus the Taylor coefficients of order $i$ of the vector field and
the ratios of projective coordinates have degree $O(i+1)$ on the center. A
term in $A^{-1}D_*$ which increases the weight by $h\ge1$, even if it
contains a tangential derivative, increases the degree by at most $C h$. In
fact, the weight of its normal monomial is at most $h+w+l$. By induction,
the coefficient of weight $j$ in $H$ has degree at most $C(j-w)$, since
substituting it for $X$ likewise increases the weight by $j-w$. Modulo
$(u)^N$, the restriction of a test section of degree $k$ to the graph has
$O(N^l)$ coefficients, whose degrees on the center are $O(k+N)$. By the
affine Hilbert estimate, making these coefficients zero imposes at most
$O(N^l(1+k+N)^s)$ linear conditions. Taking a sufficiently large constant
multiple of $N^{(d-p)/d}$ as $k$, we obtain a nonzero test section. When
$p=d$, we only need the constant term to vanish. The kernel of the
substitution map is generated by $X-H$ and is stable under $V$, and its
coefficient matrix equals $A$ on the center. Since $V$ preserves
$\mathfrak a^N$, reduction modulo $\mathfrak a^N$ in the ordinary local
ring gives \eqref{eq:graph17} on a possibly smaller open set.

\paragraph{The pointwise bound off a discrete set.}
For each $\delta>0$, there exist finitely many nonzero algebraic functions
over $\C(Z_0)$, whose branches along the given map are $h_j$, and finitely
many test sections such that
\begin{equation}\label{eq:point17}
 \log^+\|\rho\|\le C_\delta L+\sum_\alpha c_\alpha v_{\sigma_\alpha}(g),
 \qquad L=\log(2+\textstyle\sum_j|h_j'/h_j|),\quad
 c_\alpha\ge0,\quad\sum_\alpha c_\alpha k_\alpha<\delta.
\end{equation}
On a compact subset of each chart, take the rescaled norm $w_J\le1$ of the
generators of an ideal and put $v_J=-\log w_J$. Adding the bounded chart
coordinates to the list of functions defining $L$, we have on each local
branch
$|g'|_{\rm chart}
\le Ce^L$,
and hence $D_0=(\log^+\|\rho\|-L)_+\le v_{I_V}+O(1)$, where $I_V$ is the
coefficient ideal of $V$. Enlarging the list of functions can only decrease
$D_0$ or leave it unchanged.

For the above center $C$, clear the denominators in \eqref{eq:graph17} by a
regular function generically nonzero on $C$, and denote its rescaled norm
by $w_0$ and its proximity by $v_0$. Here the denominators of the inverse
matrix of $A_*$ are also included. On this compact subset,
\[
 \|\sigma_N\|\le C_1w_0^{-a}(|F|+w_{\mathfrak a}^N),\qquad
 |F|\le C_1w_0^{-a}(|VF|+w_{\mathfrak a}^N).
\]
Add the nonzero components of $F$ to $L$. When
$|F|\le2C_1w_0^{-a}w_{\mathfrak a}^N$, use the estimate for the test
section. Otherwise, absorb the error term into the second estimate and use
$|\rho|\,|VF|\le e^L|F|$ to control the speed. In either case, putting
$D_C=\min(D_0,v_{\mathfrak a})$, we have
\[
 D_C\le N^{-1}v_{\sigma_N}+C_N\min(D_C,v_0)+O_N(1)
 \le N^{-1}v_{\sigma_N}+C_N'\sum_{C'}D_{C'}+O_N(1).
\]
The first truncation uses $C_N\ge1$. For the second truncation, we apply
the Nullstellensatz to the components $C'$ of the intersection of $C$ with
the zero set of the denominator and truncate at $D_0$. Choose $N$ so that
$k_N/N$ is less than half of the assigned allowance. After fixing $C_N'$,
distribute the remaining allowance among the centers of lower dimension.
Finally, apply the same ideal inequality to the components of the zero set
of $I_V$ and sum over finitely many compact subsets. The quasi-finite
presentations of the charts ensure that the above functions are all
algebraic functions. Their exceptional sets project into proper
subvarieties, and the dense map meets these proper subvarieties only at
discrete parameter values. This proves \eqref{eq:point17}.

\paragraph{Reduced counts on the chosen model.}
We assert that for each $\eta>0$ we have
\begin{equation}\label{eq:reduced17}
             \Nbar_{Z'}(g,r)\le\eta S(r)+O_{\eta,Z',g}(1).
\end{equation}
Let $e$ be the least positive order of the nonzero coordinate increments of
$y(t)$ in \eqref{eq:orders17}. By dimension, there exists a fixed test
section vanishing on the image of $Z'$ in $Z_0$. At each visit, this
section has order at least $e/n_0$ with respect to $z$. Thus
\eqref{eq:test17} gives a counting estimate with level-one truncation and
an arbitrarily small coefficient in the case $e>E$, provided that $E$ is
sufficiently large.

For the remaining finitely many $e$, we transfer the interpolation method
of \cite[Proposition~5.3, (5.4)]{GHX} to the inverse image of $Z'$ in
ordinary charts. On a dense open set of each irreducible center of
dimension $s\le d-2$, for each of the following classes of curve germs, we
seek a test section of degree $o(N)$ and of order at least $N$ with respect
to $t$. Fix a sufficiently large $N$ for each class. The allowance used is
the degree multiplied by $n_0/N$, by \eqref{eq:test17}. The exceptional
closed set may depend on these choices. Distribute the remaining allowance
among its finitely many irreducible components and then proceed by
induction on the dimension.

At a regular point, even if there is ramification in the parameter, the
holomorphic flow box theorem still shows that the curve germ lies on a
unique integral curve. In an affine frame, make the first $N$ flow
coefficients $V^j\sigma/j!$ vanish on the center. Taking
$k=\lceil N^{1-1/(2d)}\rceil$, we see by the product rule with respect to
fixed generators that this requires imposing $O(N(1+k+N)^s)=o(k^d)$
conditions.

At a zero of the vector field, the least order of the components of $V(y)$
is at least $e$, while the least order of the components of $y'$ is $e-1$,
so $\widetilde\rho$ has a pole. For poles of order at least two,
\eqref{eq:graph17} already suffices. In fact, if the least order of $F(y)$
is $j<N$, then $A_*F(y)$ has order $j$, while $\widetilde\rho^{-1}(F(y))'$
has higher order, a contradiction.

\paragraph{Simple poles in the lifted parameter.}
At a simple pole, the leading coefficient of $y-y(0)$ is an eigenvector of
$A=dV_{y(0)}$, with corresponding eigenvalue $\lambda\ne0$. Put
$\mu=\lambda/e$. By $\mu\widetilde\rho\,dt=dt/t+dH$ and $H(0)=0$, changing
the parameter to $t\exp H$ removes the regular part and keeps the orders
unchanged. At the point $b$ of the center, the recursion in rational
\'etale coordinates becomes
\[
 y=b+\sum_{j\ge e}v_j t^j,\quad
 (j\mu-A)v_j=[t^j]\big(V(b+\xi)-A\xi\big),\qquad
 \xi=\sum_{e\le i<j}v_it^i.
\]
In the splitting field of the characteristic polynomial of $A$, take the
normalization of a smooth affine open set of the center. After shrinking
the base, we obtain an integral finite \'etale cover. Consider in turn each
distinct nonzero eigenvalue $\lambda$. For each $j\ge e$ for which $j\mu-A$
is generically singular, take a basis of its kernel and give the
corresponding parameters $c_\nu$ weight $w_\nu=j$. Take a right inverse on
the image and extend it linearly, and at the same time impose the condition
that the right hand side belongs to this image. There are at most $d$ such
indices. Shrink the base once so that all the chosen objects are regular
and the ranks are constant. At index $j$, all the coefficients and
compatibility equations are homogeneous of weight $j$.

The number $l$ of parameters satisfies $s+l\le d$, since the tangent space
of the center is contained in $\ker A$. In case of equality, one more
relation is needed. We assert that at least one compatibility polynomial is
nonzero.

Suppose that all these polynomials vanish identically. Equality implies
that there is a complete basis of eigenvectors and that all the nonzero
eigenvalues are of the form $j\mu$. Each nonresonant determinant equals
some nonzero constant times $\mu^d$. Thus to deal with all orders, it
suffices to shrink once so that $\mu$ becomes a unit and the objects chosen
at the finitely many resonant indices are all regular. The recursion then
gives a formal coordinate map $Y(b,c)$ by putting $t=1$. This is well
defined since the ordinary degree of a term of weight $j$ is at least
$j/\max w_\nu$. The coefficients of the linear terms in $c$ are just the
chosen eigenvectors, whose span is complementary to the tangent space of
the center. Since the cover is \'etale, the parameters of the base still
give local coordinates on the center. The map $Y$ conjugates the vector
field to $\mu(b)\sum w_\nu c_\nu\partial_{c_\nu}$, and the spectral ratios
are fixed positive rational numbers. After dividing the weights by their
greatest common divisor, we obtain by the criterion of
Lemma~\ref{srf:radial} a full radial component, but this has been excluded
on $U$.

Denote the fixed affine ring of this cover by $A_0$. For the generically
nonsingular indices, divide the adjugate matrix by $D_j=\det(j\mu-A)$, and
for $j<N$ remove the zero set of this determinant. Since the cover is
integral and finite over the open stratum, the images of these finitely
many proper closed sets are still proper closed sets. Substitute the
truncated series into a test section of degree $k$ and retain the terms of
order less than $N$. The terms have a common denominator
\[
          \prod_{\substack{e\le j<N\\D_j\not\equiv0}}
                           D_j^{\lfloor N/j\rfloor}.
\]
Each nonlinear substitution splits an order into at least two positive
orders. Thus, in any term after expansion, the occurrences of order $j$ are
not nested in one another, and their total weight is at most $N$. The
degrees of the numerator matrices and $D_j$ are uniformly bounded with
respect to $j$, while the Taylor coefficients of order $a$ have degree
$O(a+1)$ in the fixed ring. The substitution trees have altogether $O(k+N)$
vertices, counting also the $k$ factors of the test section. Thus the
degree obtained after clearing the denominators is $O(k+N\log(2N))$.

Now put $t=1$ in the truncated expression after clearing the denominators
and work in $A_0[c]$ (in case of equality, work in the quotient ring of
this ring modulo one nonzero homogeneous compatibility equation). Since the
denominator has weight zero, making this single image vanish suffices to
make all the retained coefficients vanish. The integral domain $A_0[c]$ has
dimension $s+l$. In case of equality, the equation lowers the dimension by
one. Thus in both cases the number of conditions to be imposed is
$O((N\log(2N))^{d-1})=o(k^d)$ for the chosen $k$. The actual curve germs
satisfy the compatibility equations, so a nonzero test section in the
kernel has the required order. This proves \eqref{eq:reduced17}.

\paragraph{Both signs of the speed.}
Write $m^\pm=M_r\log^\pm\|\rho\|$, where both terms are nonnegative. At a
pole, divide \eqref{eq:point17} by $\log(1/|z-a|)$ and let $z\to a$. By the
local estimate after \eqref{eq:ald17}, the pole order is at most
$C_\delta+\sum c_\alpha\ord_a
\sigma_\alpha(g)$,
and the constant term occurs only over $Z$. As for the circle mean, apply
\eqref{eq:ald17} to the finitely many listed algebraic functions over
$\C(Z_0)$. Their coefficient maps are rational on $Z_0$, so the logarithmic
error is $O_\delta(\mathcal L_S(r,h))$. Combining the pole estimate and the
proximity function estimate with \eqref{eq:test17}, we obtain
\[
 N_\infty(\rho)+m^+\le C_\delta\Nbar_{Z'}(g,r)
          +\delta S(r)+O_\delta(\mathcal L_S(r,h)).
\]
With the constant now fixed, apply \eqref{eq:reduced17} with
$\eta=\delta/(1+C_\delta)$. The sum of the first two terms is at most
$2\delta S(r)+O_{\delta,Z',g}(1)$.

To control the zeros, we estimate the characteristic of the dual line
bundle from below. Take $n\asymp k^d$ linearly independent test sections of
degree $k$. In a local frame, their Wronskian
$\det(V^i s_j)_{0\le i<n,1\le j\le n}$ is regular on ordinary charts.
Multiplying all the coefficients by a unit $u$ multiplies this determinant
by $u^n$, while by triangularity, replacing $V$ by $bV$ multiplies this
determinant by $b^{\binom n2}$. After taking a uniform power to clear the
denominators, we obtain a section of $nkH_0+\binom n2 K$. Where the speed
is finite and nonzero, further multiplication by $\rho^{\binom n2}$ gives
the Wronskian on the source. By density, the restrictions are linearly
independent over $\C$. Taking a basis with distinct orders at some point
gives a nonzero leading term of Vandermonde type. Thus the pullback of $K$
to $W$ is pseudo-effective by letting $k\to\infty$. For fixed $k$, the
First Main Theorem gives
\[
 T_K\ge -2k S(r)/(n-1)-O_k(1).
\]
Choose $k$ so that $2k/(n-1)<\delta$. Since $\rho$ is a meromorphic section
of the vector field line bundle $B=-K$ written in additive notation,
Jensen's formula with the same weights on the source gives
\[
 T_K=N_\infty(\rho)+m^+-N_0(\rho)-m^-+O(1).
\]
Hence
$N_0(\rho)+m^-\le 3\delta S(r)
+O_{\delta,Z',g}(\mathcal L_S(r,h))$.
The same estimate with coefficient $2\delta$ also holds for $|T_K|$. The
degree of the Wronskian has already been fixed before the radius varies.

\paragraph{One parameter at a crossing.}
On a small ordinary chart near $P$, let $p$ define its unique reduced
branch. Some fixed Cartier multiple $bP$ has a local algebraic equation $a$
downstairs, and on this chart we have $a=u p^b$, where $u$ is a unit. Thus,
after shrinking the chart, the absolute value of
\[
              p\,Va/a=b Vp+p\,Vu/u
\]
has a positive lower bound near this branch. On compact subsets we have
$\|\sigma_P\|\asymp |p|$, so on these compact subsets
$\|\rho\|/\|\sigma_P(g)\|$ is bounded above by a constant multiple of
$|(a\circ g)'/(a\circ g)|$, while away from $P$ it is bounded above by a
constant multiple of $\|\rho\|$. By a finite covering and \eqref{eq:ald17}
we obtain
\[
 m_P\le M_r\log^+\frac{\|\rho\|}{\|\sigma_P(g)\|}+m^-
      \le m^++m^-+O(\mathcal L_S(r,h)).
\]

At a transverse intersection, put $k=\ord_t p(y(t))$. Since $Vp$ is a unit,
differentiation gives $\ord_t\widetilde\rho=k-1$. Thus the weight in $N_P$
is $k/n=1+\ord_a\rho$, independent of the multiplicities in $\pi^*D$.

At an intersection with an invariant branch, the vector field must vanish
upstairs. If it were a regular point, the lifted speed would be holomorphic
and the flow would preserve this branch, which would confine a germ of the
dense curve to the boundary. At a zero of the vector field, the above
comparison of orders gives $\ord_t\widetilde\rho\le-1$, and hence
$\ord_a\rho\le-1$. No transverse branch passes through such a point. These
two cases exhaust the inverse image of $D$. Even at a crossing downstairs,
what we compare are the weights at the same parameter value, hence
\begin{equation}\label{eq:diff17}
 -N_\infty(\rho)\ \le\ N_P-\Nbar_D(f,r)\ \le\ N_0(\rho).
\end{equation}

By $T_P=N_P+m_P+O(1)$, the left hand side of \eqref{eq:quant17} is at most
$20\delta S(r)+O_{\delta,Z',g}(\mathcal L_S(r,h))$. This intrinsic estimate
holds for every fixed dense tangent map into this model. Further by
\eqref{eq:jet17} we get $S(r)\le C(T(r)+\mathcal L_T(r,h))$ and
$\mathcal L_S(r,h/2)=O(\mathcal L_T(r,h))$. Applying the estimate with
spacing $h/2$ and taking $20C\delta\le\tau$, we obtain \eqref{eq:quant17}.
Finally put $h=\epsilon_i$, divide by $M_i$, and let first $i$ tend to
infinity and then $\tau$ tend to zero.
\end{proof}

\paragraph{Fixed source derivatives.}
On a compact subchart, put $b=\rho_z$ in an algebraic primitive frame. For
fixed $j$, measured in the original units, the local pole order of
$\partial_z^j b$ has the upper bound
\[
             (-\ord_a\rho)_++j\one_{\{g(a)\in Z\}} .
\]
Indeed, each differentiation of a Puiseux series lowers the order by at
most one, and outside $Z$ the coefficients are holomorphic. For the
positive logarithm on the circle, apply
\[
 \log^+|\partial_z^j b|\le \log^+|b|+
 \sum_{i=0}^{j-1}\log^+
       \left|\partial_z^{i+1}b/\partial_z^i b\right|
\]
wherever defined, and treat the identically zero derivatives directly. Each
local $b$ is generically a branch of $x'/(Vx)(g)$. For the logarithmic
derivatives on the right hand side, take all branches in the finite list as
in \eqref{eq:ald17} and \eqref{eq:jet17}. For the first term, take only the
branch in the present compact subchart, whose norm is bounded above by
$C\|\rho\|$. Taking the maximum over the available subcharts, we get the
integrated estimate for the poles and the circle estimate for the positive
logarithm, both of which are $o_j(M_i)$, just as required in
Section~\ref{sec:source}. The constants here may depend on $j$.

\begin{remark}\label{rm:rad17}
The choice of the model is essential. Even for a dense curve satisfying a
second-order equation, the counting function of a single point with
level-one truncation may still be large on $X$ and on the unmodified smooth
part of $Z_0$. Take $X=(\PP^1)^2$, $D=0$, $a=\sqrt2$, $b=\sqrt3$, and put
\[
 x=e^z,\quad u=x-1,\quad v=u e^{az},\quad w=u e^{bz},\qquad
 f=(x,Y),\quad Y=u^2(v+w).
\]
Since exponential functions with distinct exponents are linearly
independent, the three coordinates $x,v,w$ are algebraically independent.
Putting $R=av+bw$, we have $Y_x=3u(v+w)+u^2R/x$ and
$Y_{xx}=6(v+w)+6uR/x+u^2((a+b-1)R-ab(v+w))/x^2$. Thus generically from
$Y,Y_x$ we can recover $v,w$ over $\C(x)$. After elimination we get a
linear relation among $Y,Y_x,Y_{xx}$, in which the coefficient of $Y$ is
$12x^2+3(a+b-1)ux+ab u^2$, so the jet closure is smooth at $(1,0,0,0)$. The
parameters at which the jet lift passes through this point are exactly
those at which $f$ passes through $(1,0)$, namely $2\pi i\Z$. Integrating
the periodic error of mean zero, we see that their common counting function
with level-one truncation is $r/\pi+O(1)$, while from the dominant
exponential on the right half-plane we get
$T_{\OO(1,1)}(f,r)=(4+b)r/\pi+O(1)$.

Near $(1,0,0)$, in the birational coordinates $(x,v,w)$, the vector field
and the original speed are
\[
 V=xu\partial_x+(x+au)v\partial_v+(x+bu)w\partial_w,
 \qquad \rho=1/u .
\]
Its linear part is the identity. In the coordinates $(u,vx^{-a},wx^{-b})$,
the vector field $V/x$ is radial, and the speed has a simple pole at each
of the above parameters. After blowing up this point and taking the
saturation, the vector field in the $u$-chart becomes
$x\partial_u+a(v/u)\partial_{v/u}+b(w/u)\partial_{w/u}$, and the speed is
one. Now all visits fall on the same divisor. By the Vandermonde
determinant, their directions $(1,e^{2\pi i ja},e^{2\pi i jb})$ ($j\in\Z$)
are Zariski dense on this divisor. This example has no positive excess.
\end{remark}

\section{Area laws and the cost of adding curves}\label{sec:law}

Mix the restrictions of the map to the concentric discs of radii
$1\le t\le r_i$ with respect to the measure $dt/t$. Their total $A$-area is
$M_i$. If the characteristic of a fixed lift is $O(M_i)$ at
$r_i+c\epsilon_i$ for some fixed $c>0$, then its mixed boundary length is
$o(M_i)$. Indeed, the square of the length on the circle of radius $t$ is
at most a constant times $t$ times the radial derivative of the disc area.
From the characteristic of the outer disc we see that the integral of this
square with respect to $(\log(r_i/t)+h)\,dt/t$ is $O(M_i)$, where we take
$h=\log(1+c\epsilon_i/r_i)$. Thus applying the Cauchy--Schwarz inequality
with weight $\log(r_i/t)+h$, we see that the square of the mixed length is
bounded above by $O(M_i)\log((\log r_i+h)/h)=o(M_i^2)$.

As in Theorem~\ref{ar:limits}, sample a root according to area, translate
it to zero and rescale to unit speed. The limit map is defined on
$\Omega=\C$ or on $\C$ with one point removed. On compact subsets of
$\Omega$, the area measures converge to the sum of the ordinary area $\nu$
and atoms on a locally finite set $S_X$. The maps converge smoothly outside
this set, and the origin is almost surely an ordinary point. By the
two-root exchange formula \eqref{ar:exchange}, after distributing each mass
over the ordinary area by any compatible probability kernel, the intensity
$\I$ of the compatible point masses is the expectation of the density at
the root.

\paragraph{Simultaneous marks.}
We can record countably many fixed projective functions, zero and pole
divisors with bounded normalized counting functions, and entire projective
maps with bounded normalized characteristics. To explain why the added
measures are locally finite, in the original coordinates let $G_i$ be the
speed in the root metric and $\nu_i$ the corresponding area. Take the roots
for which the disc centered there with radius $3R/G_i(z)$ is contained in
the source domain and has area at most $B_0$. For all such roots and any
positive measure $\sigma_i$, we have
\begin{equation}\label{eq:window}
 \int_{\text{such roots}} \sigma_i(D(z,R/G_i(z)))\,d\nu_i(z)
                    \le B_0\|\sigma_i\|.
\end{equation}
For a fixed receiving point, take a sending radius greater than half the
supremum of all sending radii. Then the corresponding triple disc contains
all sending roots, and the bound follows from Fubini's theorem. After
mixing and dividing by $M_i$, we get tightness on smaller windows with
countably many radius and mass cutoffs. For projective maps, use local area
compactness as in Section~\ref{ar:sec:boundary}, allowing the limit to be a
constant map.

These records undergo the same affine transformation as the root. Under the
symmetric cutoffs of Section~\ref{ar:sec:transport}, the density away from
the root is still bounded above by $4L^2/|t|^2$ when the distance cutoff is
$L$. Near the root we use smooth convergence and the speed cutoff. Testing
first with continuous functions of finitely many records and then passing
to a monotone class proves compatibility under ordinary changes of root.

More precisely, even before local finiteness is known, we can record the
closed epigraph of the masses of open discs as in \eqref{ar:epigraph}. When
the limit speed is nonzero, the transformation of centers and radii is
continuous. For graphs with measures, we use also the corresponding
transformation of the Gaussian reference density, working first on compact
sets and then using the uniform Gaussian tail estimate. When the closed
$3R$-disc is contained in $\Omega$ and its total limit mass is strictly
less than $B_0$, by slightly enlarging the outer disc and increasing the
mass cutoff, the actual test conditions are eventually satisfied. Applying
Fatou's lemma to \eqref{eq:window}, we see that the mass on each smaller
disc is finite, since failure at any point therein would force the actual
mass on the $R$-disc to tend to infinity.

The above conclusions hold simultaneously for all rational cutoffs, hence
by exchange they hold for almost every ordinary center in a typical sample.
Any point of $\Omega$ (even a critical point or an atom) lies in a disc
centered at one of the above centers, with the corresponding triple disc
relatively compact in $\Omega$. Indeed, the set of possible centers has
positive ordinary area, and after rescaling by the speeds at these centers
we can use rational radii. This proves local finiteness on the whole of
$\Omega$ without having to cross the puncture. For counting marks of total
mass $o(M_i)$, the same argument shows that their local limit mass is zero.
The same holds for speed marks counted without multiplicity, since the
absolute value of each nonzero fractional order is at least the reciprocal
of the largest order of the chart groups. Since each mark counted without
multiplicity has mass one, under the coupling there will eventually be no
such marks on any given compact subdisc. This conclusion applies both to
visits to the removed set and to zeros and poles of the speed in
Lemma~\ref{lem:time}. Each of these countably many tests is fixed before
letting $i\to\infty$.

There is also a global upper bound. For an added projective map whose
characteristic satisfies $\le C_*M_i+o(M_i)$, on any event where its limit
expression is given, the integral of the density of its limit ordinary area
with respect to the rooting area is at most $C_*$. The concentration set of
each added map is locally finite and transforms with the change of root. By
exchange, for this countable family the root almost surely avoids all these
sets. The bound follows from smooth convergence there and Fatou's lemma,
without having to count the auxiliary atoms. The bound can be applied
separately to each map in a finite list. For a single vector with a uniform
bound on the characteristic, the bound is independent of the number of
coordinates.

In successively extracting subsequences, we first fix the original law, so
that we can specify its countably many atoms, the corresponding jet curves,
all the layers of Section~\ref{sec:jets} and the individual tests on the
curves, and include also the rational functions defined over the countable
field of definition of these tests. Taking a further joint limit, we get
simultaneous convergence for this countable family, with the original
marginal law preserved in each subsequent resolution.

\subsection{The original weights}

We need to extract two weights from the original law. One converts the
degree on a curve into the contribution per unit area. The other measures
the proportion of the expected multiplicity at a single point lost when
only ordinary visits are counted.

Condition on a curve image $C$ with normalization $e:E_C\to C$ of genus
$g_C\le1$, and factor the map as $e\circ b$. The law of the root on $E_C$
is $e^*\omega_A/a_C$, where $a_C=A\cdot C$, by \eqref{ar:rootmarginal}. For
an atom put
\[
 \beta_C=\mathbb P_X(C)/a_C,\qquad
 \gamma_C(u)=1-a_C\I_{X\mid C}
             \big((b^*[u])|_{\Omega\setminus S_X}\big).
\]
Choose a countable algebraically closed field of definition $k_0$ for
$X,D,A$. Let $\Rset$ consist of the curve atoms of positive mass defined
over $k_0$ and not contained in $D$. We add only these curves to the
boundary. By \eqref{ar:jointdefect}, for any countable lists of distinct
marked values on these curves, we have
\begin{equation}\label{eq:budgetlaw}
 0\le\gamma_C\le1,\qquad
 \sum_{\Rset}\beta_C a_C\le1,\qquad
 \sum_{\Rset}\beta_C\sum_u\gamma_C(u)\le2 .
\end{equation}
The common concentration estimate gives a single upper bound of two for
this weighted sum over all curve atoms.

For a finite set $T\subset\Rset$, put $R=\sum_{C\in T} C$, and resolve
$D+R$ by blowing up the points where the reduced total boundary does not
have simple normal crossings. Write
\[
 \pi:Y\to X,\quad B=(\pi^{-1}(D+R))_{\rm red},\qquad
 J=K_Y+B-\pi^*(K_X+D)
\]
using the relative Jacobian. By the point blow-up formula we get
$0\le J\le\pi^*R$, and its support contains every component of $B$ outside
the inverse image of $D$. For $C$ not contained in $D+R$ and with lift
$\tilde e$, put
\begin{align*}
 b_D(C)&=(K_X+D)\cdot C-(2g_C-2+\#e^{-1}D),\\
 j_T(u)&=\ord_u\tilde e^*J,\qquad
 w_T(u)=j_T(u)-\one_{\{e(u)\notin D\}}
                           \quad (u\in e^{-1}R).
\end{align*}
Extend $w_T$ by zero elsewhere. Then $w_T\ge0$ and
$b_B(\widetilde C)=b_D(C)+\sum w_T$. On any boundary component the other
components give the marks, and by the adjunction formula the excess is
zero.

Thus adding a curve, though removing its own excess, may increase the
excess on other curves. At each branch, visits avoiding the original
concentration points cancel this increase with their full multiplicities,
leaving only the proportion $\gamma_C(u)$.

\begin{proposition}\label{prop:add}
For every finite set $T$, we can take a lifted area law on $Y$ such that
\begin{equation}\label{eq:add}
 \eta\le G_T+
 \sum_{C\in\Rset\setminus T}\beta_C
       \left(b_D(C)+\sum_{u\in e^{-1}R}w_T(u)\gamma_C(u)\right).
\end{equation}
For this lifted law, denote by $\I_Y$ the ordinary intensity, by $\E_Y$ the
expectation and by $\mathcal D$ the event that the image is dense. Then
\[
 G_T=\E_Y\left[\one_{\mathcal D}
     \frac{v^*c_1(K_Y+B)}{v^*\omega_Y}(0)\right]
       -\I_Y(\one_{\mathcal D}[v^{-1}B]).
\]
Here we count the visits of the principal map $v$ on \emph{all} of its
native domain (including visits at concentration points). The denominator
is always $M_i$. For each $T$ the weights on the right hand side are taken
from the original law.
\end{proposition}

In \eqref{eq:add}, only the dense term needs a new law. First fix the
original law and the lists of marked points, thus determining $\beta_C$ and
$\gamma_C(u)$. By Proposition~\ref{prop:finite18} and \eqref{eq:branch} we
get a finite set $T$ such that the contribution of the curves is less than
$3\epsilon$. Then resolve $D+R$ and lift the law.
Proposition~\ref{prop:dense} gives $G_T\le0$, which contradicts
\eqref{eq:add} when $3\epsilon<\eta$. Throughout the process we need a lift
only for this one choice of $T$.

\begin{proof}
Denote by $v_i$ the actual lifts to $Y$, and write $u_i=\pi v_i$. Sample
according to the lifted embedding area, still using the original
denominator. The total mass has both an upper bound and a strictly positive
uniform lower bound. In making the coupling, first divide by the total mass
and multiply back by the total mass after extracting a subsequence. The
ratio $q_i=u_i^*\omega_A/v_i^*\omega_Y$ is uniformly bounded and converges
at ordinary roots. Weighting by its limit $q$ and rescaling by $1/\sqrt q$
recovers the original law on $q>0$. For a nonconstant projection, by
exchange the mass of roots satisfying $q=0$ is zero.

For such a projection, the two domains of finite area coincide. One
inclusion follows directly from the density bound. To prove the reverse
inclusion, take a circle in the domain of finite area of the projection,
avoiding the concentration points and the inverse images of the finitely
many base points of $X\dashrightarrow Y$. In a homogeneous representation
with the fixed components removed, since the term of common zeros has to be
subtracted, the Poincar\'e--Lelong formula gives an upper bound for the
lifted area inside this circle, namely a constant times the projected area
plus a bounded boundary term. This argument still holds even around
projected bubbles. Hence $S_X\subset S_Y$, and all the new concentration
points lie over the centers of blowing up.

A curve which is not contracted has the same normalization on the two
models. Since each root law is given by area divided by degree, the mass
divided by degree on either model is exactly $\beta_C$. Under the common
normalization, the intensities of compatible point measures are the same.
In fact, multiplying a distributing kernel for the original area by $q$
gives one for the lifted area. The discrete critical set has area zero.

Choose compatible metrics and put
\[
 n_i=[u_i^{-1}D]+v_i^*J,\qquad
 \theta=\pi^*c_1(K_X+D)+c_1(J).
\]
The square brackets mean taking the reduced part, and $n_i\ge[v_i^{-1}B]$.
By the First Main Theorem for $J$, the original excess is bounded above by
the mixed integral of $\int v_i^*\theta-\|n_i\|$, up to $O(1)$. The mixed
total count of $n_i$ is $O_T(M_i)$.

\paragraph{Collapsing the new bubbles.}
Take pairwise disjoint coordinate balls in $X$ around the finitely many
centers of blowing up, and let their radii tend to zero sufficiently
slowly. In the inverse images of these balls select relatively compact disc
components $U$ whose boundaries are smooth Jordan curves avoiding the
counting points and which satisfy
\[
 \int_U v_i^*\omega_Y\ge1/2,\quad
 \ell_Y(v_i|_{\partial U})<a_i,\quad
 c(U)=\|n_i|_U\|-\int_U v_i^*\theta\ge1-a_i ,
\]
where $a_i\downarrow0$. Since we use the area of an embedding of integral
degree, each nonzero complete bubble has area at least one. In each disc of
the mixture, retain only the components relatively compact in it. Fix a
point in each selected disc, remove the closed disc from the area measure
and at the same time replace its count by the mass $c(U)$ concentrated at
this point, and denote the resulting measures by $\nu_i^o,n_i^o$. Since the
interior curvature has already been subtracted in the replacement mass, the
exterior curvature minus the new count gives back exactly the original
difference. We number the components by interior rational points and take
regular level values, so as to make the above choices measurably.

\paragraph{A local calculation.}
We return to the discs at the beginning of \S\ref{ar:section}. To
illustrate this counting method, locally take $D=0$ and add three lines
$C_k=\{y=kx\}$, $1\le k\le3$. On the blow-up,
\[
 B=E+\sum_k\widetilde C_k,\qquad
 J=2E+\sum_k\widetilde C_k .
\]
The strict transform of $y=0$ meets $E$ away from the three marked points,
so on its primitive branch we have $j_T=2$ and $w_T=1$. The disc has
altogether $3h$ simple intersection points, situated at
$t^h=\varepsilon/k$. The contribution of the bubble to the curvature is
$h(K_Y+B)\cdot E=h$, since the adjunction formula gives $-2+3=1$ on $E$.
Letting $\varepsilon$ tend to zero first and then shrinking the
neighborhood, we get
\[
                 c(U)\longrightarrow 3h-h=2h\ge 1+h\,w_T .
\]
The first unit counts this visit and the second term counts its full order.
Equality holds when $h=1$.

\paragraph{The local lower bound.}
Suppose that the projection is nonconstant and its image is not contained
in $D+R$. For $s\in S_Y\setminus S_X$ lying over $p$, we can choose
suitable level values so that almost surely there is a selected disc
shrinking to $s$, capturing the full lifted atomic mass there and
satisfying
\begin{equation}\label{eq:collapse}
                  \liminf c(U)\ge\one_{\{p\in D\}}+\ord_s v^*J .
\end{equation}
First fix a small level value. The projected maps still converge smoothly
across the point, and the distance of the projected limit from $p$ is
$|t-s|^l$ times a smooth positive factor. Small enough level values cut out
a single disc. Since there is radial transversality on a collar and the
core is strictly inside, such discs are stable under smooth convergence.
For a fixed level value, the lifted boundaries converge smoothly. By the
extension of the principal lift, their limiting length tends to zero as the
level value tends to zero. In this iterated limit, the area tends to the
full lifted atomic mass. When $p\in D$, Hurwitz's theorem gives the
original reduced hit. The integral of $v_i^*J-v_i^*c_1(J)$ is just the
logarithmic boundary flux, which tends to the order in \eqref{eq:collapse},
while the projected curvature tends to zero. When $p\notin D$, the
indicated order is at least one.

For all the discs at a given index, we need a common set of level values
independent of the root. Couple the full lifted record with the projected
record, and on compact windows measurably enumerate the points under
consideration without repetition, separating them from one another by
rational subdiscs. For the first $h$ points (adding empty entries if
necessary), choose a common vector of small radii, with each radius
decreasing to zero. We require that the limiting components be pairwise
disjoint and lie within $1/(4h)$ of their respective centers, that the
boundary lengths be less than $1/(4h)$ and that the errors in the area and
flux tests both be less than $1/(4h)$, allowing however an exceptional set
of mass at most $2^{-h}$. Since the small level limit holds pointwise at
finitely many points, such a choice is always possible. Taking further
regular level values, we can avoid all the actual counting points. With
these radii fixed, take a sufficiently late term of the sequence so that
the actual tests hold with tolerance $1/h$ and the set of failures has mass
at most $2^{1-h}$. Along this subsequence put $a_i=1/h$, starting with
$h\ge3$. The above enumeration is used only to determine the level values.
We apply the selection rule to \emph{all} components in each actual disc.

Mark separately the exterior area and the removed area. When again taking a
joint subsequence, retain a copy of the original limit data, including the
enumerated coordinates, the full atomic masses and the required orders,
with its law kept fixed. Since the distance between the original actual
record and the data of this copy tends to zero in probability, the original
actual record still converges to the copied data. By summability, each
entry eventually passes the tests. Under the new coupling, the copied
centers and masses converge to their respective limiting values, where an
empty entry is represented by an isolated symbol.

Testing on each small closed disc centered at the limiting center, we see
that in the limit the removed measure contains at least the full atomic
mass there. Since it is dominated by the full area measure, there is no
residual atom there. Similarly, in each neighborhood the lower limit of the
replacement count is at least the mass in \eqref{eq:collapse}. Thus, by
means of the coupling we need not assume that the enumeration of atoms
varies continuously under weak convergence, and exchange is used only for
the geometric records.

\paragraph{Exterior exchange and the common allowance.}
Retain the exterior roots, still with $M_i$ as denominator, and denote
their limiting finite law by the subscript $o$. Record at the same time the
value of the exterior indicator at the root and the two area measures. On
an ordinary immersed local patch, for sufficiently large indices no
selected boundary can meet a smaller compact patch in it. In fact, the
speed there has a positive lower bound. If a boundary with image length
tending to zero touches the smaller patch, it must stay in the larger patch
and its parameter diameter tends to zero, and then by smooth convergence
the full area on its bounded side tends to zero, contradicting the area
test. The domain remains connected after removal of a locally discrete set.
Hence, using a chain of finitely many such patches, we see that on any
compact subset of the set of immersion points outside $S_Y$, the values of
the exterior indicator eventually all agree with its value at the root.

In the symmetric two-root truncations include both area records and
multiply by the exterior indicators at both ends. Since the second point is
almost everywhere an ordinary point, this product converges to the
indicator at the single root. Using the full speeds as in
Section~\ref{ar:sec:transport} and applying the dominated convergence
theorem, we obtain exchange for the exterior law with respect to ordinary
area.

In the case of a nonconstant projection, the indicator is almost surely
one. In fact, in the limit an interior root projects to some center of
blowing up, while the projected root law gives mass zero to these centers,
and in the case of a nonconstant projection we have almost surely $q>0$.
Hence restriction to the exterior preserves the curvature intensity and the
visit intensity on both the event of a dense image and the event that the
curve is not contracted.

Thus, for exterior samples we have locally on $\Omega$
\[
          \nu_i^o\longrightarrow \nu+\sum_{s\in S_Y}b_s^o[s],
 \qquad 0\le b_s^o\le b_s,\qquad S_o=\{s:b_s^o>0\},
\]
where $\nu=v^*\omega_Y$ and $b_s$ are the full lifted atomic masses. By
construction, the points in \eqref{eq:collapse} lie outside $S_o$. Put
$A_v=\int_\Omega\nu$ and denote by $V_{\rm tot}$ the extended real-valued
\emph{full} limiting area in \eqref{ar:fullmass} (this area is infinite in
the presence of a puncture). We need the following estimate
\begin{equation}\label{eq:outside}
             \I_o([S_o])\le
             \E_o[\one_{\{V_{\rm tot}<\infty\}}/A_v].
\end{equation}
Since representatives of concentration points may be at another scale, we
impose the exterior restriction on the finite discs before taking the
limit.

Apply Theorem~\ref{ar:budget}, taking $\nu_i^o$ as the retained area and
using the full speed at each change of scale. The selection of discs
precedes the choice of the root, and stability of the indicator guarantees
the local hypotheses. The retained atoms have masses $b_s^o$, while the
finite mass event uses $V_{\rm tot}$ before removal. Thus
\eqref{ar:retainedbudget} gives \eqref{eq:outside}.

\paragraph{One count.}
Let $Q$ consist of all visits to the marked boundary points on the
normalization of a curve, or all visits of a map with dense image to $B$.
At each point of $Q\setminus S_o$, the limiting local lower count of
$n_i^o$ is at least one. Isolate the point by an arbitrarily small closed
annulus in the set of ordinary immersion points, which eventually lies in
the exterior. A selected disc entering the inner disc cannot cross this
annulus, so its replacement point is also inside. Outside $S_Y$, take an
outer disc of full mass less than $1/2$. This excludes selected discs, and
we can apply Hurwitz's theorem to a component which does not contain the
image. On $S_Y\setminus S_o$, in order to remove a positive atomic mass,
some selected disc must enter each neighborhood. The annulus keeps the
whole disc and its replacement point in this neighborhood.

For a curve visit over $u\in e^{-1}R$ outside $S_X$, with local mapping
degree $h$, the count includes, besides the same unit as above, also
$h w_T(u)$. Outside $S_Y$, use the actual order $h j_T(u)$ and the original
reduced hit over $D$. Again, an ordinary disc of area less than $1/2$
excludes selected discs. At a new atom use \eqref{eq:collapse}, and outside
$D$ the required inequality is $h j_T\ge1+h(j_T-1)$.

Distribute each actual count or replacement mass with density
$\varepsilon^{-1}$ over the exterior area, taking roots $z$ such that the
closed disc with center at the counting point $a$ and radius $|z-a|$ is
contained in the source disc and its exterior mass is less than
$\varepsilon$. The mass so distributed is at most the available mass. In
the limit use $\Omega\setminus S_o$ and ordinary area. After a slight
enlargement, local weak convergence shows that each strict test still
holds. For each finite list of points, first take pairwise disjoint
neighborhoods and then apply Fatou's lemma. For $a\in\Omega\setminus S_o$,
choose $r_0>0$ such that $\overline D(a,r_0)\subset\Omega\setminus S_o$.
When $0<\varepsilon<\nu(D(a,r_0))$, the integral of the limiting kernel
over the new roots is one. In fact, by continuity and strict increase of
the disc mass, $\nu(D(a,|t-a|))$ pushes $\nu|_{D(a,r_0)}$ forward to
Lebesgue measure on $(0,\nu(D(a,r_0)))$, while larger radii cannot pass the
mass test. Thus, by \eqref{ar:mass} and Fatou's lemma, as $\varepsilon$
decreases to zero we obtain the full intensity as a lower bound. Applying
this argument to the two contributions together, we get
\[
 \I_o([Q\setminus S_o])+
 \sum_{\Rset\setminus T}\beta_C
                \sum_{u\in e^{-1}R} w_T(u)(1-\gamma_C(u)).
\]
The second term uses the equality of intensities under change of model and
counts $h$ times the weight outside $S_X$. Since the local estimate already
includes both the first unit and the extra weight, we need to apply Fatou's
lemma only once.

Denote by $d\beta_o$ the measure obtained by dividing the exterior curve
marginal law by the lifted degree, by $Z_C$ the marked boundary points on
the normalization of each curve, and by $J_0$ the puncture indicator, and
put $1/A_v=0$ on maps of infinite area. Before removing $S_o$, dropping the
nonnegative ramification term in \eqref{ar:unremoved} gives
\[
\begin{split}
 \I_o([Q])\ \ge\ &
   \int (2g_C-2+\#Z_C)\,d\beta_o
   +\I_o(\one_{\mathcal D}[v^{-1}B])\\
 &+\E_o[(1-J_0)/A_v].
\end{split}
\]
In fact, finiteness of the ordinary area forces the map to be a rational
map of degree $d$ to the normalization. By the Riemann--Hurwitz formula
there are at least $d\#Z_C-(2d-2)-1-J_0$ distinct native hits. Divide by
$A_v$. For curves of infinite area, the intrinsic curve inequality uses
only exchange. Note that $V_{\rm tot}$ is measured before removal, while
$A_v$ is the ordinary area. By \eqref{eq:outside} and
$V_{\rm tot}<\infty
\Rightarrow J_0=0$
we get
\[
 \I_o([S_o])\le
 \E_o\!\left[\frac{\one_{\{V_{\rm tot}<\infty\}}}{A_v}\right]
 \le \E_o\!\left[\frac{1-J_0}{A_v}\right].
\]
Hence, even for maps with dense image, the extra term from maps of finite
area suffices to compensate for the whole loss at concentration points. We
subtract it once over the whole law. The actual count controls
$[Q\setminus S_o]$, and the negative part of the curve integrand is bounded
above by two.

The curvature densities with respect to the lifted area are uniformly
bounded and converge at ordinary roots. Hence the normalized mixed
integral of the exterior curvature converges to the integral of the
limiting density against the exterior root law. After subtracting the
counts, there remain $G_T$ and the excess $b_B$ of each curve, less the
above additional contributions. Both the contracted curves and the chosen
curves are boundary components. Curves not defined over the original
countable field sweep out the surface over this field even after
resolution. By Proposition~\ref{ar:sweep}, variation in the family
generically generates the logarithmic normal quotient, hence $b_B\le0$.
Substitution of the identity for $b_B$ gives \eqref{eq:add}.
\end{proof}

\section{The dense event}\label{sec:dense}

Suppose that the dense part still has positive excess. Taking the
determinant of the conormal rows obtained successively, we get positive
mean curvature. Keeping only the first row, we get a positive lower bound
for the \emph{minimum} normal slope. By Lemma~\ref{lem:signed16}, the mean
controls the area growth. The lower bound for the slope forces expansion in
every normal direction, including the direction determined by comparison of
nearby leaves. Near the zeros of the vector field, this comparison also
needs the fixed twist in Lemma~\ref{dense:twist}.

\begin{proposition}\label{prop:dense}
For the dense part of each distribution in Proposition~\ref{prop:add}, we
have $G_T\le0$.
\end{proposition}
\begin{proof}
Denote by $X,D$ the surface and the boundary after resolution, and by $A$
the very ample class of the lifted sampling metric. Suppose that $G_T>0$.
Restrict the distribution to the dense event of mass $w>0$ and then divide
by $w$.

\subsection{A single field and a closed current}

Apply Proposition~\ref{tr:transfer} to this conditional distribution, whose
mean excess is $G_T/w>0$. Choose an ergodic component with positive
limiting excess $\lambda_0$. This limit may differ both from $G_T/w$ and
from the original excess $\eta$. Denote by $M(t)$ the characteristic of the
pencil on this component. Almost surely, along all radii we have
\[
  T_A/M\longrightarrow 1,\qquad
  (T_{K_X+D}-\Nbar_D)/M\longrightarrow\lambda_0>0,\qquad
  M(t)/\log t\longrightarrow\infty .
\]

Apply Proposition~\ref{tr:ratio} to the densities and
Corollary~\ref{tr:zero} to the discrete tests. In particular, if the lower
limit of the normalized Jensen counting function of a compatible effective
integral divisor is zero, then the divisor is empty on almost every plane.

For the derivative estimates, choose arbitrarily large radii satisfying
$T_A(t+1/T_A(t))\le2T_A(t)$. Otherwise iteration would give a blow-up at a
finite radius. Fix on the whole component a separating transcendence basis
$x,y$ of $\C(X)$. For each typical plane, apply \S\ref{sec:time} along its
own sequence of such radii. Affine changes of the parameter act on the
slopes of all orders by composition. For each order and each degree, the
space of homogeneous relations is the kernel of the map of evaluation on a
countable dense set of ordinary points. This space is a measurable
invariant, hence by ergodicity the order $m=m_{\rm erg}$ at which a
dependence first occurs and the jet closure are almost surely fixed. Extend
the test functions on the resulting model by zero outside this invariant
event.

The degree of $D$ measured in units of $M$ is fixed on this component by
Proposition~\ref{tr:ratio}. Take $q$ sufficiently large so that the
quotient of this degree by $q$ is less than $\lambda_0/2$, then fix the
model and require that $W\to U$ be an isomorphism on the free nonstationary
open set. The additional exceptional images have codimension at least two
on $U$. For the embedding metric on $W$, Proposition~\ref{tr:ratio} shows
that the limiting area ratio equals its mean on this component (possibly
infinite). On each typical plane, \eqref{eq:jet17} gives an upper bound for
the area ratio along the chosen radii, hence this mean is finite. Since the
embedding area density controls the absolute density of any fixed smooth
form up to a constant factor, the ratio theorem applies to this form along
all radii.

Denote by $\widetilde y$ the lift and by $x_\theta$ the reference pencil
map in Section~\ref{tr:section} for the sample $\theta$. For smooth
$(1,1)$-forms $\alpha$ on $W$, by ergodicity we get a positive current
$R_W$ satisfying
\[
 R_W(\alpha)=
 \int\frac{\widetilde y^*\alpha}{x_\theta^*\omega_{\rm sph}}(0)\,d\mathfrak p(\theta)
 =\lim_{t\to\infty}\frac{I_t(\widetilde y^*\alpha)}{M(t)}
\]
for almost every sample. Here $\mathfrak p$ is the chosen probability
measure and $\omega_{\rm sph}$ has mass one. By evaluating rational
expressions and extending at isolated exceptional parameters, we see that
the lift is measurable. Take a countable dense family of smooth test forms
containing the $(1,1)$ parts of the exterior derivatives of the forms in
some family of 1-forms dense in the $C^1$ topology. Since the area ratio is
finite, we can pass to arbitrary test forms. For exact forms, applying the
height estimate for the lift at a fixed fraction of the outer gap, together
with Stokes' formula and the mixed boundary estimate of
Section~\ref{sec:law} at the chosen radii, we see that the limit is zero,
hence $R_W$ is closed. For any fixed proper algebraic subset $E\subset W$,
apply Proposition~\ref{tr:ratio} to the integrable density at the root
\[
 {\bf1}_{E}(\widetilde y(0))\,
 \frac{\widetilde y^*c_1(H_W)}{x_\theta^*\omega_{\rm sph}}(0),
\]
where $H_W$ is equipped with a positive embedding metric. Since
$\widetilde y^{-1}(E)$ is discrete, the numerator measure on the plane is
zero, so the trace mass of $E$ is zero. In an ordinary flow box, $R_W$ is
directed by the foliation. By closedness, it is the product of integration
along plaques and an invariant transverse measure as described in
Section~\ref{ptr:sec}.

Count together the reduced inverse image of the deleted locus on $U$ and
the zeros of the velocity outside this locus. An affine change of the
parameter composes the velocity with this change and multiplies it by a
nonzero constant in the same frame, hence the reduced divisor transforms by
pullback. By \eqref{eq:orders17} it is locally finite. Outside the deleted
locus, the order of each zero of the velocity is an integer at least one,
hence by Lemma~\ref{lem:time} the lower limit of the normalized counting
function along the chosen radii is zero. Thus by Corollary~\ref{tr:zero}
there are no such points on almost every entire plane. The image lies in
one ordinary leaf. By Liouville's theorem and density, the universal cover
of this leaf is the plane. The map itself need not cover the leaf.

The plaque measure corresponding to $c_1(H_W)$ is the image measure of the
root distribution under $\theta\mapsto\widetilde y(0)$, weighted before
projection by the above area ratio with the indicator function removed.
This conclusion holds first for continuous test functions and then extends
to Borel test functions. Since the pencil map is regular at the marked
point and has nonzero derivative there, the weight is almost surely finite
and strictly positive. Saturated events pull back to invariant events of
the ergodic root distribution, hence the transverse distribution is
ergodic.

If there were an atom, we would get a dense leaf with a common positive
lower bound for the Lelong numbers on all its plaques. By Siu's theorem
\cite{Siu}, the corresponding upper level set is analytic and thus a proper
algebraic subset, contradicting density. Proposition~\ref{iend:main}
excludes analytic ends. Section~\ref{stube:setup} uses bounded strictly
plurisubharmonic potentials to construct closed lifts of finite mass to the
charts. The additional ramification lies on invariant components. By
uniqueness, the whole ordinary dense leaf is disjoint from these
components. Transverse components are allowed.

\subsection{A signed source with positive mean}

Denote by $d(\cdot)$ the degree on this current normalized as above. By
Lemma~\ref{lem:time} and the limits along all radii on this component, we
get
\[
 d(K)=0,\qquad d(P)=\lim\Nbar_D/M,\qquad
 \Lambda_q=\pi^*(K_X+D)-K-P-I_{\rm mult}/q,\qquad
 d(\Lambda_q)>0.
\]
By the First Main Theorem on dense planes, the degree of an effective
divisor is nonnegative. In particular, since the difference is effective,
we have $0\le d(I_{\rm mult})\le d(\pi^*D)$. This upper bound was already
fixed on the sampling surface before choosing $q$, hence
\[
 d(\Lambda_q)=\lambda_0-\frac{d(I_{\rm mult})}{q}
 \ \ge\ \lambda_0-\frac{d(\pi^*D)}q>\frac{\lambda_0}{2}.
\]
On an adapted chart, the first conormal row is the map
$\Lambda_q\to N_{\rm ad}^\vee$ with local expression
\[
                p\,\sigma_{I_{\rm mult}/q}
                       \iota_V\pi^*(\xi_X/d_X),
\]
where $\xi_X$ is a local volume form on $X$, $d_X$ is a boundary equation
and $p$ is a reduced transverse equation.

At the generic point of a prime divisor with local parameter $t$, each
pulled-back logarithmic factor is of the form $a\,dt/t+d\log u$, where $u$
is a unit. The exterior product kills the terms containing two factors
$dt/t$, hence at most a simple pole remains. On an invariant prime divisor
over the boundary, the adapted pullback of $I_{\rm mult}/q$ has integral
multiplicity at least one. On a transverse prime divisor, the reduced
equation $p$ supplies the required factor. This proves regularity in
codimension one, and then by extension regularity on the smooth charts. At
a general point, this row equals a unit times $dy-y_1dx$. Take the
reflexive determinant
$L=(\bigwedge^m N_{\rm ad}^\vee)^{**}=\omega_{\rm ad}\otimes B$, where the
equality holds outside the zeros of the vector field and extends across a
set of codimension two. Let $\alpha$ be the image of a local frame of
$\Lambda_q$. Multiplying this frame by $a$ and the vector field generator
by $b$ transforms the rows $\mathcal L_V^j\alpha$ triangularly, with
diagonal entries $ab^j$. At the generic point we have
$\mathcal L_V(dy_j-y_{j+1}dx)=(Vx)(dy_{j+1}-y_{j+2}dx)$. Thus the first $m$
rows are linearly independent, since $x,y_0,\ldots,y_{m-1}$ form a
separating transcendence basis. Their exterior product gives a nonzero
section of $L\otimes\Lambda_q^{-m}\otimes K^{\binom m2}$. Taking a common
power, we can descend the effective divisor to the coarse model. Thus we
have $L=m\Lambda_q-\binom m2 K+E$ for some effective divisor $E$, and
$d(L)>0$. This determines the sign of the \emph{mean} curvature. The
curvature itself may change sign as allowed in Lemma~\ref{lem:signed16}.
When estimating the minimum slope, we shall return to the single form
$\alpha$.

On the affine universal covering plane $y$, take a horizontal determinant
frame $e$ of $L^\vee$ and put
\[
 F=2\partial_z\log\|e\|,\qquad
 \partial_{\bar z}F=\pi\sigma,\quad
 \sigma=y^*c_1(L),\qquad
 \omega=y^*c_1(H_W)=v^2dA,\quad w_U=\|y_U'\|_B .
\]

Using local embeddings and a partition of unity, choose a smooth metric for
a descended power of $L$ on $U$ itself and then pull it back to $W$. The
derivatives of this metric with respect to the time of the primitive vector
field are bounded on compact adapted subcharts. For a local volume form
$\Xi$ on an adapted chart, we have
$\mathcal L_V(\iota_V\Xi)=(\operatorname{div}_\Xi V)\iota_V\Xi$. Even when
the anchor map approaches a zero, this formula still gives the partial
connection coefficient in the determinant frame. The vector field line
bundle on the chart is isomorphic to the pullback of $B$, hence we get
$|F|\le Cw_U$. Thus $F\,dz$ is intrinsic, $|\sigma|\le C\omega$, and by
ergodicity on every saturated part of positive measure we have
$[\sigma]_\omega>0$. Here the square brackets denote the conditional ratio
of the totals on plaques.
\paragraph{Cylinders.}
Two linearly independent periods would give a compact leaf, contradicting
density. On a cylinder, give weight one half to each of the two choices of
a primitive period. Normalize the chosen period to $i$ and write $z=t+iu$
modulo $i$. The enumeration of the lifts of the marked point in
Lemma~\ref{ptr:lift} shows that the two choices are measurable. On this
oriented space, the normalized coordinates along plaques differ only by a
translation, hence the product of affine area and the transverse measure
gives a translation-invariant measure $d\ell$, possibly infinite. Since the
horizontal frame changes by a constant factor under the deck translation,
$F$ is periodic. Put
\[
 B(t)=\Re\int_0^1 F(t+iu)\,du,\qquad
 a(t)=\int_0^1 v^2(t+iu)\,du>0 .
\]
Integrating $\partial_{\bar z}F=\pi\sigma$ over one period, in density
notation we get $B'=2\pi\int_0^1\sigma(t+iu)\,du$, and $|B'|\le Ca$.
Further, by invariance under imaginary translations and Tonelli's theorem
we get $\int a\,d\ell=\int v^2\,d\ell<\infty$.

In the new time $ds=a(t)\,dt$, the real translation flow preserves
$a\,d\ell$ on its domain of definition. In a flow box, this measure is the
product of $ds\,du$ and the transverse measure. If both time endpoints are
finite, then the area on the cylinder is finite, so by removability of
singularities the map extends across both punctures, contradicting density.
If exactly one endpoint is finite, measure the distance from this end in
$s$. Whichever end is taken, the flow gives bijections between successive
strips with distances in $(n,n+1]$, $n\ge0$. The strips have equal measure,
and by finiteness of the measure they all have measure zero. Thus the new
flow is almost everywhere complete.

Take smooth bounded truncations $\chi_j$ of the identity function such that
$|\chi'_j|\le1$ and $\chi'_j=1$ on $[-j,j]$. By $|B'/a|\le C$, we can
differentiate their invariant integrals in the new time to get
\[
 0=\int \chi'_j(B)\frac{B'}a\,a\,d\ell .
\]
By the dominated convergence theorem and invariance under imaginary
translations, we get $0=\int B'\,d\ell=2\pi\int\sigma\,d\ell$. After
forgetting the orientation, this contradicts positivity on every saturated
set of positive measure. Thus the cylinders have measure zero.

\paragraph{The signed growth criterion.}
For any intrinsic form $G\,dz$ satisfying $|G|\le C w_U$, we have
\begin{align}
 r^{-2}\int_{D_r}\log^+(r|G|)\,dA
       &\le C_y(1+\omega(D_r))(1+\log r),\label{eq:log1}\\
 M_r\log^+|G|&=o(T(r))
       \quad\text{on the finite order event},\label{eq:log2}
\end{align}
where $T=1+J_r\omega$ uses the full Jensen kernel.

At a general point, $\zeta\mapsto dx(\zeta)V/(Vx)$ is independent of the
choice of the primitive frame. Taking a common power, we can define a
rational bundle map on $W$. After clearing its divisorial poles, we get
$w_U\le Cv\|\sigma_E\|^{-c}$ outside some fixed effective divisor $E$. For
$1\le t\le r$, the First Main Theorem gives for the proximity function of
$E$ on circles the upper bound $C_y+C\omega(D_r)\log r$. The contribution
of the unit disc is locally integrable. By concavity, the normalized area
mean of $\log^+(rv)$ is bounded above by $C+C\log(1+\omega(D_r))$, which
proves the first estimate.

When the upper order is finite, apply the intrinsic time estimate with gap
one, and use the inner characteristic for the cost of each section. The
logarithmic error is $O_y(\log r)$, and since the plane area is infinite,
this error is $o(T(r))$. Letting the budget for the sections tend to zero,
we obtain the second estimate.

The positive conditional mean controls Jensen averages of the signed
source, but to estimate the absolute value of its primitive $F$, we still
have to control cancellation on smaller discs. Below we state the result in
a form applicable to transported flags.

\begin{lemma}\label{lem:signed16}
On the measured covering planes, take a smooth positive $\omega=v^2dA$ such
that its total plaque mass is finite and its plane mass is infinite.
Suppose that the exchange property, the maximal inequality and the density
ratio theorem in Lemma~\ref{ptr:lift} and Theorems~\ref{amax:main}
and~\ref{ajr:main} all hold. Let $F\,dz$ be smooth and intrinsic, with
$\partial_{\bar z}F=\pi\sigma$ in density notation, $\sigma$ real,
$|\sigma|\le C\omega$, and almost surely $[\sigma]_\omega>0$. Require that
at almost every marked point, \eqref{eq:log1}--\eqref{eq:log2} hold for
$G=F$ in the unit $v(0)=1$, where \eqref{eq:log2} is required only where
$T$ has finite upper order. Then almost surely
\begin{equation}\label{eq:order}
 \omega(D_r)+T(r)+r^{-1}\int_{D_r}|F|\,dA
                      =O_{y,\epsilon}(r^{1+\epsilon})
                  \qquad(\epsilon>0).
\end{equation}
\end{lemma}

\subsection{From signed sources to the order bound}
\begin{proof}
Take the upper order $\limsup_{r\to\infty}\log(1+u(r))/\log r$. For the
area and the normalized disc integral below, a fixed affine change of
coordinates does not change their upper orders. On each set of the
exhaustion $[\sigma]_\omega\ge1/j$, divide $F,\sigma$ by this ratio which
is constant on each plane, so that the conditional mean is one. The
constants may depend on the restriction made.

\paragraph{Correction at sending centers.}
At almost every marked point, the source can be corrected so as to
approximate the area measure on every disc centered at this point. More
precisely, for any $\epsilon_0>0$, there is a countable family
$B=F-2\partial_z h$ satisfying
\[
 |B-F|\le C_h v,\qquad
 \partial_{\bar z}B=\pi\lambda,\quad
 \lambda=\omega+\kappa,\quad |\lambda|\le C_h\omega
\]
such that for almost every marked point $p$, there is a member of the
family satisfying
\begin{equation}\label{eq:tv16}
  |\kappa|(D(p,t))\le\epsilon_0\,\omega(D(p,t))\qquad(t>0).
\end{equation}
In fact, the densities of the plaque Laplacians $\ddc h$ span a dense
subspace of the space of functions of conditional mean zero in $L^1$ with
respect to plaque area. Take finite sums of smooth test functions in inner
plaques with bounded measurable transverse functions as coefficients, and
exhaust the charts by finite blocks so that on the supports of the test
functions in each block, both the speed and its reciprocal are bounded.
Testing in the transverse variable, we see that any bounded annihilator is
harmonic along almost all plaques. Outside the saturations of transverse
null sets, the harmonic representatives agree on the overlaps. They lift to
bounded harmonic functions on the covering planes and hence are constant on
each plane. Conversely, by integration we see that saturated functions
annihilate the tests.

By duality, we can approximate $\sigma-\omega$ by the above terms obtained
by applying the Laplace operator, with summable $L^1$ errors. Applying the
maximal inequality to the \emph{total variations} of these errors, we
obtain \eqref{eq:tv16}. Here the differential equation uses
$\ddc h=(\Delta h/2\pi)dA$.

Fix a correction. By concavity, its contribution to \eqref{eq:log1} is at
most $C_h+C\log(1+\omega(D_r))$. Exhaust the admissible centers by
constants $K\ge2$, requiring these constants to bound from above $C_h$ and
the constant in \eqref{eq:log1} corresponding to $B$, and to satisfy
\[
 |B|\le K v(p),\qquad
 K^{-1}v(p)^2dA\le\omega\le Kv(p)^2dA,\qquad
 |\lambda|\le Kv(p)^2dA
 \quad\text{on }D(p,1/(Kv(p))).
\]
Here we need not require $K$ to be uniform for all corrections.

\paragraph{Finite order.}
We first derive a rough polynomial bound. Take $\epsilon_0\le1/8$. For
sufficiently large dyadic numbers $R$, at each center satisfying
$\omega(D(p,R/v(p)))\ge R^4$, choose $R\le r_p v(p)\le2R$ and a dyadic
number $M\ge R^4/2$ such that
\[
 M\le\omega(D(p,r_p))\le\omega(D(p,(1+4/M)r_p))\le4M .
\]
Round the mass down to a dyadic number, and if the requirement is not
satisfied, repeat this procedure with the enlarged radius. At each
repetition the dyadic mass at least doubles, while the radius stays
bounded, so the procedure must terminate.

Send according to area to all points in the chosen disc. At the receiving
point $0$, fix $M$ and consider all sending points. If there are sending
points, then by continuity of the speed their radii have a positive infimum
$r_-$, and since the plane area is infinite and $\omega(D_{4r_p/M})\le4M$,
their radii also have a finite supremum. Take a sending radius $r_*$
greater than half of this supremum, and put $L=r_*/M$. On $D_L$ write
\[
 B(z)=\int_{D_L}\frac{d\lambda(a)}{z-a}+H(z),\qquad
 \sup_{D_{L/2}}\log^+|zH(z)|\le C_K M^4 .
\]
To derive this bound, apply \eqref{eq:log1} at the sending point of radius
$r_*$ to the disc enlarged by a factor $1+1/M$. Then the ratio of Euclidean
areas is $O(M^2)$, $\log R=O(\log M)$, and the mass is at most $4M$. The
integral of the absolute value of the Cauchy term is $O_K(LM)$, and then by
concavity and the submean inequality we obtain the bound for the
holomorphic part $H$.

In $D_{32r_-}$ the area of the set of sending points is $O(R^2)$, since
$v(p)\le2R/r_-$. In each shell $t\le |p|<2t$ farther out containing sending
points, where $t$ is dyadic, the area of the set of sending points is still
$O(R^2)$. There are altogether $O(1+\log M)$ shells satisfying $16t\ge L$.
For the remaining shells, put $I_t=\omega(D_{t/4})$ and
$m_t=\omega(D_{5t}\setminus D_{t/4})$. From some sending disc of radius
less than $2r_-$ we obtain $I_t\ge M$. Take any sending point in the shell.
We have $D_{t/4}\subset D(p,3t)\subset D_{5t}$, hence
\[
 \lambda(D_{t/4})\ge I_t-\epsilon_0(I_t+m_t).
\]
Replace $p/(p-a)$ by one in $D_{t/4}$ and by zero outside $D_{4t}$. The sum
of the absolute errors over the shells is $O_K(M)$, as is seen by
integrating $C_K|a|/t$ and $C_Kt/|a|$ respectively on the corresponding
regions with respect to $\omega$ and summing the geometric series.
Moreover, $\sum m_t=O(M)$. The integral of the middle part is
$O_K(R(1+m_t))$ by the local density bound at distance at most $t/(2KR)$
from $p$ and the mass bound farther away. Since $|pB(p)|\le C_K R$, except
for at most $O_K(R)$ shells containing sending points, in each such shell
we have $|pH(p)|\ge M/2$ at the chosen sending point.

To estimate the number of subsequent shells, put $U=\log^+(|zH(z)|/M^4)$.
It vanishes identically on $D(p,t/(4KR))$. In fact, by the same integral
bound nearby and the total mass bound $4M$ farther away, we have
$|zH(z)|\le C_K RM$ on this disc. Once $|pH(p)|\ge M/2$ holds, the supremum
of $U$ reaches one within $O(\log M)$ doublings of the radius, as far as
the available radius permits, by the maximum principle for $H$ and the
factor $z$. On each subsequent shell containing sending points, comparing
$U$ with the harmonic logarithmic barrier centered at $p$ with radii
$t/(4KR)$ and $6t$ respectively, we obtain
\[
 \sup_{D_t}U\le\left(1-\frac{\log 2}{\log(24KR)}\right)\sup_{D_{8t}}U.
\]
Separating the dyadic indices modulo three and using the upper bound
$C_K M^4$, we see that there are only $O_K((1+\log M)^2)$ such shells. By
the exchange property, dividing the received area by the lower bound for
the mass sent and then summing over dyadic numbers $M$, we see that the
plaque area of the exceptional set is at most a constant times
\[
 \sum_{M\ge R^4/2}^{\rm dyadic}R^2(R+(1+\log M)^2)/M.
\]
This expression is summable over dyadic numbers $R$. By exhaustion, the
order of the area is almost surely at most four, and hence so is the order
of $T$.

\paragraph{A zero test using densities only.}
To apply Theorem~\ref{ajr:main} to discrete masses, we replace the discrete
masses by densities so that the resulting error in Jensen's formula is
bounded. For an intrinsic locally finite divisor with positive integer
masses $m_a$, let $D_a$ be the distance to the nearest other point, taking
infinity if there is only one point. Spread out each mass by a smooth
radial probability kernel of radius
\[
            r_a=\min\{1/v(a),\,D_a/(100m_a)\}.
\]
The resulting density is intrinsic. Since for a fixed point $a_*$ we have
$D_a\le|a-a_*|$ for $a\ne a_*$, these discs form a locally finite family.
At every center outside the divisor, the difference of the two full Jensen
integrals is $O(1)$ for this plane and this center. Except for the discs
meeting the center or the outer circle, radial averaging leaves the kernel
unchanged. When the radius is sufficiently large, the error from the former
kind of discs is bounded. For a disc meeting the outer circle of
sufficiently large radius $R$, the error is at most $2m_a r_a/R$. Near the
point of intersection, an arc of length $D_a/10$ is contained in
$D(a,D_a/3)$, since $D_a\le 3R$. These larger discs are pairwise disjoint,
so the sum of the errors is $O(1)$. If there is only one point, the bound
is obvious.

By plaque integration, an ordinary marked point almost surely does not lie
on the divisor. If the lower limit of the normalized Jensen counting
function is zero, then applying the density ratio theorem to each bounded
positive truncation, and then using exhaustion together with countably many
plaque chains, we see that on almost every plane this divisor is absent.

\paragraph{Entire remainder.}
Denote by $\alpha,\beta$ the orders of $\omega(D_R)$ and
$R^{-1}\int_{D_R}|F|\,dA$ respectively. The area bound controls a
regularized Cauchy transform of the source, and we still need to control
the entire function remaining after subtracting this transform. For $k=5$,
put
\[
 G_k(z)=\int\left(\frac1{z-a}
       +\one_{\{|a|>1\}}\sum_{j=0}^{k-1}\frac{z^j}{a^{j+1}}\right)
                                                        d\sigma(a).
\]
When $|a|>2R$, the kernel on $D_R$ is $O_k(R^k/|a|^{k+1})$, while the
integral of the absolute value of the first term over the disc is at most
$CR$ when $|a|\le2R$. Since $\alpha\le4$, the integral defining the
transform converges locally in $L^1$, and its disc norm has a polynomial
bound. Hence $H=F-G_k$ is an entire function. Under an affine
transformation, the kernels of the first terms agree as differential forms,
and the difference of the remaining parts is a polynomial of degree $<k$,
as can be seen by first truncating the two integrals on the same physical
compact sets and then taking the limit. Therefore, $U=H^{(k)}$ is an
intrinsic holomorphic differential of weight $k+1$.

By concavity, the disc average of $\log^+|G_k|$ is bounded by $O(\log R)$.
Integrating \eqref{eq:log2} in polar coordinates and using
$T(R)/\log R\to\infty$, we obtain the bound $o(T(R))$ for the disc average
of $\log^+|H|$. By the submean inequality and the Cauchy estimates we
obtain $\sup_{D_R}\log^+|U|=o(T(4R))$. Also by finiteness of the order,
there are arbitrarily large $R$ such that $T(4R)\le C_y T(R)$. Applying
Jensen's formula and the zero test at these radii, we see that when
$U\not\equiv0$, this differential almost surely has no zeros.

In affine coordinates we have $U=e^P$, where by the estimate of the real
part on enlarged discs we see that $P$ is a polynomial. The same zero test
excludes the possibility that the intrinsic differential $P'\,dz$ has a
nonempty finite zero divisor. If $P=az+b$, $a\ne0$, take the unit
$|a|\,|dz|$ and exhaust this case by intrinsic sets satisfying both
$v/|a|\le j$ and $|\log(|U|/|a|^{k+1})|\le j$. The second bound confines
each set to a strip, and the first bound limits its area in a disc in this
unit to $O_j(R)$. At almost every marked point, some such set must have
positive conditional ratio. Thus by the Jensen ratio theorem, integrating
the disc area bound gives $T(R)=O_y(R)$, which contradicts the linear
growth of the supremum of $\log^+|U|$. Therefore $U$ is constant, $H$ is a
polynomial, and $\beta<\infty$.

In fact we must have $\beta\le\max(1,\alpha)$. Otherwise, on some saturated
event of positive measure we can fix a nonintegral rational number $s$
strictly between the two. Take $k=\lfloor s\rfloor$. Summing over annuli,
we see that the $L^1(D_R)$ norm of the same integral is bounded by
$O_y(R^{s+1})$, using $\omega(D_t)=O_y(t^s)$ for $t\ge1$. The resulting
entire difference has finite order of disc growth, hence is a polynomial of
degree $l=\beta-1>s-1$. Its leading coefficient $c$ determines an intrinsic
unit $|c|^{1/(l+1)}|dz|$, since $l\ge k$ and the regularization changes
only the terms of lower degrees. In these units, exhaust the marked points
by sets satisfying the following conditions. We have $|F(p)|\le K$, the
bound $\omega\le KdA$ holds within distance $1/K$, and
$\omega(D(p,t))\le Kt^s$ for $t\ge1$.

At these marked points we have $G_k(p)=O_{K,y}(|p|^{s-1})$ for $|p|\ge2$.
This follows by summing the nearby kernel about $p$ and the correction
terms and the tail about zero. Thus the leading term of the polynomial
confines the marked points of each fixed block to a bounded set on each
plane. However, by $T(R)/\log R\to\infty$, a block of positive conditional
ratio has infinite area on this plane. This proves the stated bound. The
bound also holds for each correction $B$, since
$\int_{D_R}|B-F|\,dA\le C_h R\sqrt{\omega(D_R)}$.

\paragraph{Local packing for signed sources.}
We adapt the method of proof of \cite[Lemma~9.3]{GHX}. Choosing the scales
with the positive measure $\omega$, we see from the correction estimate
that the signed source and the area measure have the same local limit.

For $1<d\le2$, there exist $\delta,\epsilon_0>0$ depending only on $d$ such
that for any fixed $K$ and sufficiently large $R$, the following property
holds. Suppose that on $D_8$ we have
\[
 \partial_{\bar z}B=\pi\lambda,\qquad
 \omega(D_8)+|\lambda|(D_8)+\int_{D_8}|B|\,dA\le R^{d+\delta}.
\]
Suppose that at marked points $p\in E\subset D_1$ we have $|B(p)|\le KR$,
and that \eqref{eq:tv16} holds for every disc centered at the point and
contained in $D_8$, where $\kappa=\lambda-\omega$. On $D(p,1/(KR))$ assume
\[
 K^{-1}R^2 dA\le\omega\le KR^2 dA,\qquad |\lambda|\le KR^2 dA.
\]
Taking continuous representatives at the marked points, we have the
Euclidean area bound
$|E|\le
R^{d-2-\delta}$.

Otherwise, let $\delta,\epsilon_0\downarrow0$ and at each step take
sufficiently large $R$ so that $K=R^{o(1)}$ and $|E|\ge R^{d-2-o(1)}$.
Extend the measures by zero, put $m=\omega(D_8)+R^{d+\delta}$, and sample
according to the following probability measures
\[
 \rho=(\omega+R^{d+\delta}\delta_{10})/m,\qquad
 \tau=\one_E dA/|E|\le R^{o(1)}\rho.
\]
In choosing the scale, the mass estimates involve only $\rho$. Put
$P_t(x)=t/(2\pi(t^2+|x|^2)^{3/2})$, $s_j=2^{-j}$,
$T_j=s_j^2(P_{s_j}*\rho)$, $I_j=-\log_2 T_j$ and $N=\lfloor\log_2R\rfloor$.
On $E$ we have $I_0=O(1)$ and $0\le I_{j+1}-I_j\le3$. The local lower
density bound gives $T_N\gtrsim K^{-3}/m$, while
$\int T_N\,d\tau\le s_N^2/|E|$. Hence $\int I_N\,d\tau=dN+o(N)$. For
$a=(1+d)/2$, choose $0\le k<N$ uniformly and independently choose
$p\sim\tau$. Then
\[
 T_j(p)\le2^{-a(j-k)}T_k(p)\quad(k\le j\le N)
\]
with probability bounded below. In fact, the successive minima over the
tails of $I_j-aj$ increase by at most three at each step and increase only
at such indices, while the expectation of the total increase is at least
$(d-a)N+o(N)$.

We have to retain a positive proportion of the marks in the limit. Write
$A_j=P_{s_j}*\tau$, $C_j=P_{s_j}*\rho$. Then uniformly we have
$0\le H_j=\int A_j\log(A_j/C_j)dA=o(N)$. When $s=s_k$, take independent
Poisson increments $p\to z\to y$ of scales $\varepsilon s,(1-\varepsilon)s$
respectively, where $\varepsilon=2^{-L}$ and $L\to\infty$ sufficiently
slowly. Given $k,y$, the ratio of the conditional densities of $z$ starting
from $\rho$ and $\tau$ respectively is
\[
 Z=\frac{C_{k+L}(z)A_k(y)}{A_{k+L}(z)C_k(y)} .
\]
The semigroup identity gives $\mathbb E(Z\mid k,y)=1$ and
$\mathbb E(Z-1-\log Z)=N^{-1}\sum_{k<N}(H_{k+L}-H_k)
\le L\sup H_j/N=o(1)$,
hence the probability that $Z\ge1/2$ and $|z-p|\le s\sqrt\varepsilon$ hold
simultaneously tends to one. The joint event that both inequalities and
the suffix bound hold still has probability bounded away from zero after
discarding the first and last $\beta N$ scales and the event $|p-y|>Hs$,
provided that $\beta$ is sufficiently small and $H$ sufficiently large.
Fix $k,y$ for which the conditional probability of this joint event is
bounded away from zero.

Put $S(x)=(x-y)/s$, $M_*=mT_k(y)$ and $\sigma_R=m S_*\rho/M_*$. Since
$\int P_1\,d\sigma_R=1$, we can take a vague limit $\sigma_*$. Restrict the
conditional distribution given $k,y$ to this joint event without
normalizing again. Then the measures of $S(p)$ and $S(z)$ have a common
nonzero compactly supported subsequential limit $\sigma_0$. By the
likelihood ratio, the measure of $S(z)$ is bounded above by
$2P_{1-\varepsilon}(P_\varepsilon*\sigma_R)dA$, thus in the order of
measures we have $0<\sigma_0\le 2P_1\sigma_*\le\sigma_*$. For a continuous
compactly supported test function $f$, this passage to the limit uses the
uniform relation $P_\varepsilon*(fP_{1-\varepsilon})=fP_1+o(1)P_1$, which
follows from the approximate identity property on compact sets and the tail
estimate of the kernel on the remaining region.

Each $x\in\supp\sigma_0$ is the limit of points $x_R=S(p)$ coming from this
joint event. By $T_k(p)\asymp_H T_k(y)$, together with the suffix bound and
the bound for $T_N$, we get
\[
 Rs\gtrsim R^\beta,\quad
 M_*\gtrsim_H K^{-3}(Rs)^a,\qquad
 \sigma_R(D(x_R,t))\le C_H t^a\quad(1/(Rs)\le t\le1).
\]
For the last assertion, it suffices to compare $st$ with the next dyadic
scale larger than it. In particular, we have $\sigma_*(D(x,t))\le C_H t^a$
for $0<t<1$.

Put $\lambda_R=S_*\lambda/M_*$. Enclose any fixed compact set $E$ in a disc
$D(x_R,A)$ of fixed radius. When $R$ is sufficiently large, this disc
misses the auxiliary atom, so by \eqref{eq:tv16} we get
\[
 |\lambda_R-\sigma_R|(E)
 \le\epsilon_0\,\sigma_R(D(x_R,A))=O_{A,H}(\epsilon_0)=o(1).
\]
Here the mass bound follows from $\int P_1\,d\sigma_R=1$ and $|x_R|\le H$.
The bounds on centered balls also hold for $|\lambda_R|$. To prove
$\int P_1\,d|\lambda_R|=O_H(1)$, we can compare with the kernel centered at
$x_R$ and integrate over level sets up to distance six from $p$ in the
original scale. Farther out use $s^3 R^{d+\delta}/M_*=O(1)$ by the atom at
$10$.

For a smooth cut-off function $\chi$ identically one on $D_{3H}$ and
supported in $D_{4H}$, we can write on $D_{2H}$
\[
 \frac{s}{M_*}B(y+s\zeta)=
        \int\frac{\chi(w)}{\zeta-w}\,d\lambda_R(w)+L_R(\zeta).
\]
The second derivative of the holomorphic remainder $L_R$ is uniformly
bounded. In fact, before rescaling, first subtract the full Cauchy
transform on $D_8$. The $L^1$ norm of the remaining holomorphic part is
$O(R^{d+\delta})$, hence its second derivative after rescaling is
$O(s^3R^{d+\delta}/M_*)$, and the second derivative of the omitted kernel
is $O_H(P_1(w))$.

At $x_R$, the left hand side is $O(KRs/M_*)=o(1)$. In the integral, the
part at distance less than $1/(KRs)$ contributes $O(Rs/M_*)$ by the
rescaled density upper bound $K(Rs)^2/M_*$. The next annulus extending out
to $1/(Rs)$ contributes $O_H(K(Rs)^{1-a})$. The remaining part extending
farther out to a fixed small distance $t$ contributes $O_H(t^{a-1})$ by
summing a geometric series. Thus, by means of continuous cut-off functions,
we see that the integral converges to the usual value of the Cauchy
transform of $\chi\sigma_*$ at $x$.

Now by Taylor's formula, taking two distinct points in $\supp\sigma_0$
suffices to control the affine part of $L_R$. Such points must exist since
$\sigma_0$ has no atoms. Adding a locally uniform subsequential limit of
the holomorphic remainders to the limiting Cauchy transform, we get a field
with positive source term $\pi\sigma_*$ and vanishing on $\supp\sigma_0$.
This contradicts Theorem~\ref{plf:reflect}, since this set has positive
$\sigma_*$ mass and the growth exponent is $a>1$. It is precisely in this
last step that the positivity of the limiting source term is essential.

\paragraph{Excluding all orders above one.}
We combine the local estimate with the dyadic shells and the interchange of
marks in \cite[Theorem~9.4]{GHX}. Suppose
$d=\operatorname{ess\,sup}\alpha>1$. We use the preceding
$\delta,\epsilon_0$ when $d\le2$. When $d>2$, take $\delta=(d-2)/2$,
$\epsilon_0=1/8$. Choose $\theta,\eta>0$ such that
\[
 3\eta+\theta<\delta,\qquad 2\eta<(d-1)\theta,\qquad
 \eta+\theta<d-1.
\]
Use corrections with error $\min(\epsilon_0,1/8)$ and fix one correction
and one piece of the exhaustion. Write $s=d+\eta$, $N=R^s$, $M=R^{d-\eta}$
and $r_p=R/v(p)$. By the order bounds, we can enlarge $K$ and further
exhaust this piece so that
\[
 \begin{split}
 \omega(D(p,h/v(p)))&\le K h^s\qquad(h\ge1),\\
 \omega(D(p,64r_p))+r_p^{-1}\int_{D(p,64r_p)}|B|\,dA
    &\le N\qquad(R\ge K).
 \end{split}
\]
Let each center for which the annulus $r_p/2\le |p-q|<r_p$ has area at
least $M$ send mass to the points $q$ of this annulus according to area.
At $q=0$, divide the senders into shells according to $t\le r_p<2t$,
where $t$ runs over dyadic scales, hence $t/2\le |p|<2t$. The largest
scale $T_0$ containing senders is finite by the infinitude of the area
and $\omega(D_{32t})\le N$.
In the coordinate $z=4t\zeta$, the local hypotheses hold after enlarging
$K$ by a fixed factor, since the rescaled speeds of the senders are between
$2R$ and $4R$. The bound on $D_8$ is $O_K(N)$, which can be absorbed by
$R^{d+\delta}$. After restoring the density, the packing estimate gives an
upper bound $O_K(R^{d-\delta})$ for the area of the senders in a single
shell. When $d>2$, use $O_K(R^2)$ instead.

Next we count the shells containing senders. Subtract the Cauchy transform
of $\lambda$ on $D_{32T_0}$. By the integral bound of some sender at the
largest scale, the holomorphic remainder has supremum $O_K(N/T_0)$ on
$D_{2T_0}$. Put $A_t=D_{8t}\setminus D_{t/8}$ and $m_t=\omega(A_t)$. As in
the argument for the finite order case, we have
\[
 pB(p)=\lambda(D_{t/8})+\int_{A_t}\frac{p}{p-a}\,d\lambda(a)
                   +O(D_t),\qquad \sum_t(D_t+m_t)\le C_K N,
\]
where the holomorphic part contributes a summable error $C_K tN/T_0$. If
$m_t\le MR^{-\theta}$, then the annulus receiving the mass from $p$ is
contained in $D_{4t}$, hence $\omega(D_{t/8})\ge M-m_t$. Applying
\eqref{eq:tv16} at $p$ to $D(p,3t)$, we get $\lambda(D_{t/8})\ge M/2$.
The absolute value of the annular integral is bounded by
$C_K R(1+m_t^{1-1/s})=o(M)$. In units of $1/v(p)$, we use the local
bound and the mass of the unit disc within
distance one, then the $h^s$ estimate up to $\max(1,m_t^{1/s})$, and
farther out we use the total mass for control. After division by $M$, the
exponent in the second term is at most $(2\eta-(s-1)\theta)/s<0$. Since
$|pB(p)|=O_K(R)=o(M)$, each such shell contributes at least a positive
constant times $M$ to $D_t$. Thus the total number of shells containing
senders is $O_K(NR^\theta/M)$.

By interchange, the plaque area of the senders is at most
$C_K R^{d-\delta} N R^\theta/M^2=C_K R^{3\eta+\theta-\delta}$, which is
summable over dyadic scales $R$. Summing over the annuli and taking the
exhaustion by pieces, we get almost surely $\alpha\le d-\eta$, a
contradiction. Thus $\alpha,\beta\le1$, and integration gives
\eqref{eq:order}.
\end{proof}

\subsection{Fixed twist by the formal flow}\label{sec:flow}

The order bound has not yet settled the question of how much area can
concentrate near the zeros of the field. To control this concentration,
Theorem~\ref{pwr:main} requires arbitrarily many sections under a fixed
twist. If the dimensions obtained under each fixed twist are bounded, the
formal flow will give sufficiently many independent vector fields, thus
contradicting the strict degree inequality.

\begin{lemma}\label{dense:twist}
In the above setting, suppose $d(K)=0$ and $d(\pi^*(K_X+D)-P)=\lambda_0>0$,
and let $H$ be the pullback of some very ample class on $Z_0$. Then there
exists a positive integer $k$ such that
\begin{equation}\label{eq:twist}
                      \sup_{r_K\mid a,\ a\ge0}
                         h^0(U,kH+aK)=\infty ,
\end{equation}
where $r_K$ is the Cartier index of $K$.
\end{lemma}
\begin{proof}

Suppose the contrary. Then on a smooth projective resolution $w:W\to U$,
the dimensions obtained by twisting the powers of $L_0=w^*(r_K K)$ by any
fixed divisor are also bounded. In fact, taking hypersurfaces containing
the images of the components with positive coefficients of the given
divisor, we see that some multiple of $w^*H$ dominates this divisor, and
$w_*\OO_W=\OO_U$. The class of $L_0$ is pseudo-effective by the field
Wronskians in the proof of Lemma~\ref{lem:time}. Take a positive current
$T_0$ in this class. For the restriction to a curve and the estimate of the
fractional parts, we follow the method of \cite[Lemma~7.4]{GHX}. For a very
ample divisor $A_0$ on $W$, write $n=\dim W$. We claim that
\[
 h^0(W,K_W+n A_0+j L_0)\ge
 (jL_0-\textstyle\sum_D\lfloor j\nu_D(T_0)\rfloor D)
                              \cdot A_0^{n-1}-C .
\]

Put $D_j=\sum_D\lfloor j\nu_D(T_0)\rfloor D$. By the mass bound, this is a
finite effective divisor. The remainder $jT_0-[D_j]$ is positive by the Siu
decomposition \cite{Siu,Cadg}. Local division along each prime divisor
shows that the multiplier ideal of $jT_0$ is the product of $\OO(-D_j)$ and
the multiplier ideal of the remainder. Further by Skoda's integrability
theorem \cite{Skoda}, the latter ideal is trivial in codimension one. Take
a general complete intersection of $n-1$ members of $|A_0|$ so that it
avoids the cosupport of this ideal. By the Nadel vanishing theorem
\cite{Nadel} in the form given in \cite[(5.6), (5.7), (5.11)]{DemMeth}, the
higher cohomology groups of the sheaf
$\OO(K_W+k A_0+j L_0)\otimes\mathcal J(jT_0)$ all vanish for $k\ge1$. Thus
when $k=n$, the Koszul resolution gives the surjectivity of the restriction
map. Here tensoring preserves exactness since this sheaf is invertible near
the curve and the resolution is locally split outside the curve. The
Riemann--Roch theorem on the curve gives the asserted bound, where the
constant is independent of the metric. Denote the residual current by
$T_{\rm res}$. Then the degree on the right hand side is at least
$j T_{\rm res}\cdot A_0^{n-1}$, while the boundedness of the left hand side
forces $T_{\rm res}=0$. There are at most finitely many divisorial terms.
Otherwise choose arbitrarily many coefficients in $(0,1/2)$ and make
$(j+1)$ times all of them simultaneously close enough to integers that the
fractional parts at $j$ are bounded below by a fixed positive constant.

If the irregularity of $W$ is zero, then by linear algebra over the
rationals, we can take in the same class a finite positive rational linear
combination of the same divisors as above. Clearing the denominators and
killing the torsion, we get a section of some power of $L_0$. Otherwise,
the Albanese map is nonconstant on some dense leaf germ, hence there exists
a holomorphic one-form whose pairing with the field is nonzero. This
pairing is regular at the points of codimension one on $U$, since the
birational inverse map is regular at these points, and it extends after
taking a common power. In both cases some Cartier multiple satisfies
$\ell K\sim E_U\ge0$. Put $E=w^*E_U$.

We claim the following uniform estimate
\begin{equation}\label{eq:open}
                     \sup_{j\ge0}h^0(W,mA_0+jE)
                                    \le C(m+1)^n .
\end{equation}
When $m\ge1$, remove the fixed divisor $D\le jE$, leaving $M'=mA_0+jE-D$.
Its linear system gives a positive current $T_{M'}$ without divisorial
part. In the class $A_0+hE$, for an integer satisfying $h\ge j/m$, take
\[
          T_{M'}/m + [hE-(jE-D)/m].
\]
Applying the same restriction estimate to this metric, we see that the
residual degree is at least $M'\cdot A_0^{n-1}/m$. The boundedness of the
dimensions obtained under the fixed twist $K_W+(n+1)A_0$ gives
$M'\cdot A_0^{n-1}=O(m)$. Cutting by a general curve through a fixed smooth
point, we see that the vanishing order of any nonzero section of $M'$ at
this point does not exceed this degree. Counting the dimension of jets at
this point proves \eqref{eq:open}. The case $m=0$ follows by inclusion.

Take a component of the normalized finite root cover $p:Y\to U$ of the
section of $\ell K$. Remove $E_U$ and the closed exceptional set of
codimension at least two from the base, and denote the inverse image of the
remaining open set by $Y^\circ$. Then the dual root on it gives a regular
vector field $V$. Since a local lifting of a dense leaf germ remains dense
in the finite cover, the field of constants of this vector field on
$F=\C(Y)$ is $\C$. The poles in codimension one of algebraic sections on
this open set can only lie over $E_U$. By choosing rational coordinates,
clearing divisorial poles and using normality, we can embed the coherent
sheaf $p_*\OO_Y$ into a direct sum of a fixed finite number of copies of
$\OO_U(k_0H)$. For $H'=p^*H$, we thus get
\[
 h^0(Y^\circ,mH')=O((m+1)^n).
\]
In fact, the space on the left hand side is the increasing union of the
spaces allowing poles of order $j$ along $p^*E_U$. By the projection
formula, the dimension of each space is bounded above by a fixed multiple
of $h^0(W,(m+k_0)w^*H+jE)$. Take $c$ such that $cA_0-w^*H$ is effective and
apply \eqref{eq:open} with $c(m+k_0)$. The resulting estimate is
independent of $j$.

Compare the coordinates with their translates under the formal flow. Write
$C_t=\C((t))$ and let $\Phi_t=\exp(tV)$ be the formal automorphism over
$\C[[t]]$ with inverse $\Phi_{-t}$. For the coordinates $h_j$ coming from
$H'$, the sections $h^\alpha\Phi_t(h^\beta)$ of degree $m$ in each of the
two groups of coordinates belong to the same formal line bundle, whose
reduction is $2mH'$. The global sections modulo $t$ inject into the space
of sections after reduction, since the local sections obtained by division
by $t$ can be glued together. Lift a basis of the image space and
successively divide the remainders by $t$. By completeness and
separatedness of the formal sections, their rank is $O(m^n)$ over $C_t$.

Therefore, the field generated by the ratios in these two columns has
transcendence degree at most $n$ over $C_t$. In fact, take a nonzero
coordinate in each column as denominator. Multiplying all the monomials of
total degree at most $m$ in an algebraically independent subsequence of
these ratios by the same powers of the two denominators, we obtain sections
of bidegree $(m,m)$, whose number is $O(m^n)$. The map given by the first
column is generically finite, and by comparing coefficients we know that
$F,C_t$ are linearly disjoint, hence
\begin{equation}\label{eq:alg}
                            \Phi_t F\text{ is algebraic over }C_t F .
\end{equation}
At the same time, $F$ and $\Phi_t F$ are also linearly disjoint over $\C$.
For $b_j$ linearly independent over the field of constants, the
differential Wronskian matrix $(V^i b_j)$ is invertible, hence the
coefficients of the first few terms of the translated series alone suffice
to prove their linear independence over $F$.

\paragraph{A divisorial check for discontinuous derivations.}
We use the above two facts by differentiating the coefficient field. Take
any $\C$-derivation $\partial$ mapping $C_t$ into itself. Extend it to be
zero on $F$, and then extend it to the algebraic part by separability. At a
prime divisor on $Y^\circ$ with discrete valuation ring $A$, we claim that
\[
       f\in A[[t]],\quad f\text{ algebraic over }C_t F
               \quad\Longrightarrow\quad
                         \partial f\in A[[t]][t^{-1}].
\]
Lift a separating transcendence basis of the residue field to
$u_1,\ldots,u_{n-1}$, all belonging to $A$, and choose a local uniformizing
parameter $s$. Reducing any relation modulo $s$ after cancelling the common
power of $s$ proves algebraic independence. Thus $F$ is a finite extension
of $\C(u_1,\ldots,u_{n-1},s)$. By Hensel's lemma, the remaining finite
separable extension can be lifted to a coefficient field
$k\subset\widehat A$ containing the $u_i$, hence $\widehat A=k[[s]]$. Using
linear disjointness and a transcendence basis, extend $\partial$ to
$k((t))$ so that it is zero on $k$. In $k((s))((t))$, by comparing
coefficients we know that the element $s$ is transcendental over $k((t))$.
Thus the extension which is zero on $k$ and $s$ is compatible and by
separability is zero also on $F$. By assumption, the image of $f\in A[[t]]$
in $k[[s,t]]$ is algebraic over $k((t))(s)$. Choose a separable polynomial
relation $P(s,f)=0$ with coefficients in $k[[t]][s]$ and with
$Q=P_Y(s,f)\ne0$. Then extending to the algebraic compositum gives
$\partial f=-(\partial P)(s,f)/Q$, thus avoiding termwise differentiation
of the series in $t$. Multiply the numerator by some finite power of $t$ to
clear the negative powers, and then by the Weierstrass preparation theorem
write $Q=t^a U(s,t)P_0(s,t)$, where $U$ is a unit and $P_0$ is a
distinguished polynomial in $s$. When $\alpha$ is any root of $P_0$ in some
finite extension of $k((t))$, the substitution $s=\alpha+u$ is well defined
since this root has positive $t$-adic valuation. Differentiating the
resulting polynomial identity coefficient by coefficient in powers of $u$,
we get
\[
 -\frac{(\partial P)(\alpha+u,f(\alpha+u,t))}
        {P_Y(\alpha+u,f(\alpha+u,t))}
   =\partial(f(\alpha+u,t))-(\partial\alpha)\partial_u f(\alpha+u,t).
\]
The right hand side has no pole in $u$. Thus the Weierstrass remainder of
the numerator after clearing the negative powers vanishes at all the roots
with the corresponding multiplicities, hence is identically zero, and the
resulting quotient belongs to $k[[s,t]][t^{-1}]$. Intersecting further with
$F((t))$ and comparing coefficients at this discrete valuation ring proves
the claim.

Therefore, each Laurent coefficient of
$W_\partial(f)=\Phi_{-t}\partial(\Phi_t f)$, regarded as a derivation
acting on $f\in F$, defines a regular vector field on $Y^\circ$. If $s$
defines an invariant prime divisor, applying the same claim to
$\Phi_t(s)/s$ shows that all these vector fields leave this prime divisor
invariant.

These vector fields span the tangent space at a general point. In fact, if
$z_i$ is a transcendence basis of $F$, then the $\Phi_t z_i$ are
algebraically independent over $F$. By \eqref{eq:alg}, their matrix of
differentials over $F$ has a nonzero minor, where we use the partial
derivatives with respect to some $n$ elements of a transcendence basis of
$C_t$ over $\C$. Apply $\Phi_{-t}$ to this minor. If all the Laurent
coefficients belonged to some proper $F$-subspace of the rational tangent
space, then a nonzero $F$-linear functional vanishing on this subspace
would also send all the transformed derivations to zero over $F((t))$,
contradicting the nonvanishing of this minor.

Evaluate the pullback of $\Omega_X^2(\log D)$ on two of the above vector
fields whose projections are linearly independent. Its possible divisorial
poles on this open set are all simple, and tangency removes those along the
invariant divisors. As for the remaining poles outside this open set, a
fixed multiple of $p^*E_U$ suffices to remove them. Clearing the Cartier
indices and taking the norm, we see that $P+NK-\pi^*(K_X+D)$ is
$\Q$-linearly equivalent to some effective divisor, where $N$ is taken
suitably. However, its degree is $d(P)-d(\pi^*(K_X+D))=-\lambda_0$, while
the degree of an effective divisor is nonnegative. This contradiction
proves \eqref{eq:twist}.
\end{proof}

\subsection{The contradiction on the dense event}
Take $K^+=K$ in Theorem~\ref{pwr:main}. This class is the dual of the
primitive line bundle and has degree zero against the current. By
\eqref{eq:twist}, the dimensions of the spaces of sections of its multiples
are unbounded after a fixed twist. The trace measure gives no mass to
proper algebraic subsets, and there is a dense leaf. Thus all the
hypotheses hold. As
explained after Corollary~\ref{pwr:shell}, this corollary and
Lemma~\ref{so:zero} apply both in ordinary charts and in adapted charts.
After excluding the cylinders, we obtain injective covering planes. By
density, they all have infinite area. The chart lifts of
Section~\ref{stube:setup} give both finite plaque totals,
hence Corollary~\ref{bwm:flags} gives a transported flag distribution. Then
by Lemma~\ref{lem:signed16} and the positivity of the mean of $\sigma$, we
obtain the bounds of Theorem~\ref{bda:main} on each fixed lift of finite
energy, in particular also on the lift minimizing the slopes.

Now we come back to the first conormal row vector. If it vanishes
identically on some parallel line of the first step, then all its Lie
derivatives also vanish identically on this line, contradicting their
linear independence at a general point. Thus Jensen's formula gives
$b_1\ge[c_1(\Lambda_q)]_\omega>0$. Since the slopes are arranged in
nondecreasing order, this bound alone implies positivity on every
successive quotient (Corollary~\ref{asim:main}).

Proposition~\ref{app:incompat} verifies the hypotheses needed for the
transverse comparison in \cite{GHX}. To see where the contradiction lies,
for a nonzero parallel normal vector, denote by $L_x(r)$ the circular mean
of $\log^+(\|x(z)\|/\|x(0)\|)$, and by $P_j$ the steps of the parallel
normal flag. For the smallest $j$ such that $x(0)\in P_j(0)$, the class of
$x$ in $P_j/P_{j-1}$ is nonzero and its norm is at most $\|x\|$. By the
area limit of \cite[Theorem~16.1]{GHX} and Jensen's formula on this
quotient, at almost every marked point we have
\[
 \liminf_{r\to\infty}\frac{L_x(r)}{r}\ge c\,b_j>0
 \qquad\text{for every }x(0)\ne0
\]
where $c>0$ depends on the marked point \cite[(20.1)]{GHX}. Since only
finitely many quotient lines occur, the exceptional set of measure zero can
be chosen independently of $x$. However, comparison with nearby leaves
gives a sequence of secants, and thus one and the same nonzero direction
$x$ common to all sectors, satisfying $L_x(2^n)=o(2^n)$
\cite[Proposition~19.3 and \S20.1]{GHX}. This contradiction proves
Proposition~\ref{prop:dense}.
\end{proof}
\section{Curve layers and the change of differential order}\label{sec:jets}

To control the contact between the branches of the algebraic limits, we
come back to the sequence \eqref{eq:bad} and the original equation of order
$m_f$. The equation on the ergodic component in \S\ref{sec:dense} has
already served its purpose.

At a regular point of a differential equation, the initial jet determines
the solution. At a singular point or when the order drops, how much of this
uniqueness can still be retained? We divide the limit curves into finitely
many layers. On each layer except the last one, we find a common equation
and relate its transverse variation to that of the original equation.

Choose three general sections of $A$ such that their ratios $x,y$ give
local coordinates at every intersection point among the countably many
curves in $\Rset$ and at a chosen smooth point on each curve. Require that
the order of $x-x(p)$ on each of the branches there be equal to the
primitive multiplicity $\mu$ of this branch. This also makes $x$
nonconstant on each curve. Very ampleness guarantees that each of these
countably many open conditions corresponds to a nonempty open set. The
remaining affine coordinates use the same denominator and are all analytic
functions of $x,y$ near the chosen points. By the chain rule in both
directions, the new ratios give the same ordinary jet fields over $\C(X)$.
After fixing $\Rset$, we enlarge the field for additional tests. For each
retained curve, we work on an ordinary disc on which the principal map
takes values in the common affine chart and $x'\ne0$. By locally uniform
convergence and differentiation, all the slopes of any fixed order converge
on smaller discs. Thus the original polynomial relations hold on an open
subset of the jet curve, hence on the whole jet curve.

\subsection{Finite algebraic stratification}

In the common affine chart, take the Zariski closure of the jet curves up
to order $m$ of the remaining curves, keeping also the point on the
surface. By first removing the other components, we see that each component
is the closure of the union of the whole jet curves contained in it. A
component not dominating the surface must project into a single curve. Only
the unique jet curve of this curve can occur in it, hence this component is
of dimension one.

Each component is contained in the original jet variety of order $m$ and of
dimension $m+1$. On a component dominating the surface, take the first
algebraic dependence occurring among $x,y_0,\ldots,y_r$, where
$1\le r\le m$. This gives a polynomial relation
\begin{equation}\label{eq:lower}
        P(x,y_0,\ldots,y_r)=0,\qquad P_{y_r}\ne0
\end{equation}
with the last partial derivative nonzero on some dense open set. For each
jet curve meeting this open set, differentiation determines successively
all the higher order coordinates rationally, first giving
\[
 y_{r+1}=-\frac{P_x+\sum_{j<r}P_{y_j}y_{j+1}}{P_{y_r}} .
\]
For the coordinates already recorded, these identities hold on the
component by density. The remaining identities extend the graph. Since
$\C(X)$ is finite over $\C(x,y)$, the function field of the component
has transcendence degree $r+1$ over $\C$, with transcendence basis
$x,y_0,\ldots,y_{r-1}$.

For a component whose dimension attains the maximum and is at least three,
apply \cite[Theorem~C.1]{GHX} to the total derivative on this field. In
fact, $\delta x=1$ and $\delta y_j=y_{j+1}$ ($j<r$) specify a derivation on
the transcendence basis, which extends uniquely by separability and agrees
on the coordinate open set with differentiation along each retained curve.
We use the finite covering by quotient charts and the non-nilpotent linear
parts at the zeros of the primitive vector fields. After dividing out the
kernel of the action on each chart, choose a common good open set on which
$P_{y_r}\ne0$, the vector field is nonzero, the action on the chart is
free, the maps in both directions are inverse to each other and regular,
and $Vx\ne0$. At the same time require that $x,y_0,\ldots,y_{r-1}$ form
local coordinates there. By generic separability, for this it suffices to
remove a proper closed set. After choosing the two rows below, we further
require both to be cyclic on this stratum throughout the good open set.
The model only needs to be proper. For estimating degrees, it suffices to take
a projective resolution of the graph of its rational coordinates.

As long as the maximum dimension is at least three, choose a component of
\emph{maximum} dimension. Complete the choice of its good open set by
including the cyclicity checks and graph exceptions below. Enclose the bad
set in a hypersurface of the projective jet closure which does not contain
this component. The restriction of this hypersurface will serve as $F_*$ in
Lemma~\ref{lem:visit}.

Choose a polynomial $G_i$ on the affine jet space which vanishes on this
hypersurface and on all the other components and is nonzero at the chosen
generic point. Take $\mathcal C_i$ to be the family of all the remaining
curves meeting $G_i\ne0$, and then repeat the above procedure for the
closure of the remaining whole jet curves. Since these closed sets strictly
decrease in a fixed Noetherian space, the procedure stops after finitely
many steps. When the dimension is at most two, put all the remaining curves
into one terminal family $\mathcal C_{\rm b}$. In this order, we have
\begin{equation}\label{eq:separator}
 G_i|_H\not\equiv0\quad(H\in\mathcal C_i),\qquad
 G_i|_C\equiv0\quad(C\text{ in any later family}).
\end{equation}
Thus a single polynomial suffices to separate one layer from \emph{all} the
layers after it, including the terminal family. Its order along a branch
will appear in the contact bound.

\paragraph{Bound for the terminal family.}
There are only finitely many labels on the non-dominant components. On the
dominant surfaces, we use the residue argument of Jouanolou and Ghys
\cite{Jou,Ghys} that if there are infinitely many invariant curves, then
one obtains a rational first integral. On a smooth projective model $Z$ of
a two-dimensional component mapping to $X$, the form $\xi=dy-y_1dx$ is
nonzero by separability. Apart from finitely many curves in the exceptional
set, the jet curves lift birationally to invariant divisors $E_i$ of $\xi$.
Suppose that there are infinitely many such divisors. The vector space of
finite complex linear combinations of these divisors maps by the
logarithmic derivatives of the transition functions into
$H^1(Z,\Omega^1_{\rm cl})$ in the analytic topology, and by
$0\to\C\to\OO\to\Omega^1_{\rm cl}\to0$ this target space is
finite-dimensional. For each basis element of the kernel, subtracting a
cochain of holomorphic closed forms from the corresponding linear
combination of $d\log$ of the local defining equations gives a global
closed meromorphic form with the prescribed residues. Extending this
linearly and then taking the wedge product with $\xi$, we obtain forms
whose pole orders have a fixed upper bound. Outside the fixed poles, by
invariance the simple pole cancels at a general point of each $E_i$, and at
the fixed poles the pole order increases by at most one. On the smooth $Z$,
bounds along divisors alone suffice. This second target space is also
finite-dimensional.

Two linearly independent residue sums in the new kernel give two closed
forms proportional over the meromorphic function field, whose quotient $F$
is nonconstant. Then $dF\wedge\xi=0$, and by projectivity $F$ is a rational
function. Apart from finitely many exceptional divisors of these rational
expressions, each invariant lifted curve is a component of a fiber of this
fixed pencil. Intersecting it with the nef pullback of $A$ gives a uniform
upper bound for the degree. Thus all $a_C$ in the terminal family are
bounded.

\subsection{The two systems of variations}

First variations alone cannot give a bound for the transverse residues.
Consider the integral curve $(s,0,N)$ of $V=x\partial_x+zy\partial_y$,
where $N$ is a positive integer. Taking $x=s$, the nearby solutions are
\[
                     y=A s^{N+B},\qquad z=N+B .
\]
At $A=B=0$, for every $N$, however large, the first variations are
meromorphic. The mixed variation $\partial_A\partial_B y=s^N\log s$ records
the change of the exponent. No finite covering can remove this logarithmic
term, so the second variational system has no meromorphic fundamental
matrix.

In the field $F$ of the original orbit, we use $\delta=V/(Vx)$ and
$y_j=\delta^j y$. Fixing $x$, we consider the first or second jets of
functions in the transverse variables with the constant term removed. In
the second order case, denote by $\Delta f$ the increment of $f$ in the
second variable with $x$ fixed (modulo the third power of the diagonal
ideal). Then
\[
 \Delta(fg)=f\Delta g+g\Delta f+\Delta f\,\Delta g,\qquad
             \nabla_\delta\Delta f=\Delta(\delta f).
\]
In the first order case, the product term is omitted. These are the usual
transverse jets of functions, whose connection is given by transport of the
sections $x=\mathrm{constant}$. A basis consists of $\Delta y_j$
($0\le j<m$) and, in the second order case, their unordered quadratic
products, and the rank $a$ is $m$ or $m+\binom{m+1}2$. The intrinsic
partial connection has no poles at ordinary points of the vector field.
Take any local function $t$ such that $Vt$ is a unit, and move the nearby
point $q$ along the flow to the corresponding section. Putting $T=V/(Vt)$,
the value of $\Delta_t f$ on a pair of points matched by $x$ is
\[
 \Delta_x f-(Tf)(q)\Delta_x t+\tfrac12(T^2f)(q)(\Delta_x t)^2
 \pmod{(\Delta)^3} .
\]
Indeed, the required $T$-flow time is $-\Delta_x t$. Uniqueness of the flow
guarantees that these transformations are inverse to each other and
compatible on overlaps. In this way we obtain algebraic frames and a
partial connection regular in codimension one, as required in
Section~\ref{sec:source}.

Over the lower stratum field, the above formulas still apply with $r$ in
place of $m$. In the first order case, the row vector $e=\Delta y$ is
cyclic over both fields. In the second order case, we want to find one and
the same linear combination of the original basis elements, with polynomial
coefficients in $x$ of degree $<a$, which is cyclic over both fields. At
either generic ordinary point, the images of the basis elements span the
corresponding space. In the derivative of order $j$, the new parameters are
the derivatives of order $j$ of the coefficients. Thus by triangular
interpolation, at either point we can prescribe successively the rows up to
order one less than the rank. These two nonempty open conditions in the
coefficient space must have a common solution. Write the monic relation on
the original orbit as
\[
       P_e=\sum_{j=0}^a A_j\delta^j,\qquad A_a=1 .
\]
This comparison involves three orders. The order of the original equation
is $m=m_f$, and on a stratum of order $r\le m$, the corresponding module
$M_{\rm low}$ has rank $r$ or $r+\binom{r+1}2$. In the simultaneous
projective limit of $(A_j)$, let $p\le a$ be the index of the last nonzero
coordinate, and let $b_j$ be the limits of the ratios of the coordinates to
this coordinate. We claim that the lower stratum row vector $e_{\rm low}$
satisfies the residual equation
\begin{equation}\label{eq:special}
          \sum_{j\le p} b_j\nabla_\delta^j e_{\rm low}=0,\qquad
             p\ge \rk M_{\rm low}
\end{equation}
along a retained curve, even if these ratios themselves depend on
additional functions on the sample.

Simply extending the coefficients from the generic point of a stratum may
give a different equation. In Remark~\ref{rem:order-drop}, for the same
limiting jet, the residual equation is of order one, while the equation
obtained by generic extension is of order three.

To specialize the row vector relation, take a smooth projective graph model
of the original field, keeping $[A_0:\cdots:A_a]$, the point on the
surface, and the finitely many higher jet coordinates used to express
$\nabla_\delta^j e=R_j$ by the above formulas. Before eliminating any
transverse differences by the actual scalar equation, first express each
$R_j$ in terms of this set of coordinates and their transverse differences.
On the open set where these coordinates are finite and $dx\ne0$, the
identity $\sum A_jR_j=0$ extends from the generic point in the tensor
product of the relative jet bundle with the common projective line bundle
of the coefficients.

Enlarge the good open set of the lower stratum to its graph $G$ by the same
set of finitely many higher coordinates (omitting the coefficient point),
and take its inverse image on the actual graph. For each reduced
irreducible component $E$ which does not dominate $G$, remove the closure
of its image from the lower stratum open set. On each dominant component
$E$, the map $\pi:E\to G$ is a submersion on some dense smooth open set,
and on this open set we also have $dx\ne0$ in the ambient graph $Y'$.
There, for $k=1,2$, we have maps between relative jets of functions
\[
 J^k(Y'/x)|_E\ \longrightarrow\ J^k(E/x)\
                 \longleftarrow\ \pi^*J^k(G/x).
\]
The left arrow restricts both variables defining the diagonal
simultaneously with $x$ fixed. Since the coordinate lists agree, the image
of each $R_j$ is equal to the image of the corresponding lower stratum
$R_j$ under the right arrow. Here the right arrow is injective, since the
relative coordinates of the lower stratum can be completed to coordinates
for the submersion. Thus in the pullback of the lower stratum bundle
twisted by the same line bundle we obtain $\sum A_j\pi^*R_j^{\rm low}=0$.
By local freeness, this identity extends to the whole reduced component
over $G$ (including its critical points). This argument does not require
defining a derivation on $E$.

On a retained curve, choose a general ordinary sample point over $G$ where
the $p$-th coordinate of the limiting tuple is nonzero. By properness,
the tuple lifts to the graph, and the above identity holds even if the
lift is a critical point of $\pi$. Dividing by this coordinate gives the
relation in \eqref{eq:special} with $b_p=1$.
By cyclicity, the first $\rk M_{\rm low}$ rows, starting with $e_{\rm low}$,
are linearly independent on the good open set of the lower stratum.
Hence $p\ge \rk M_{\rm low}$. Only ordinary differentiation on the source
passes to the limit.

In particular, the residual scalar operator annihilates every solution of
the lower stratum first variational equation for $h=\Delta y$, namely
\begin{equation}\label{eq:var}
                      \sum_{j=0}^r P_{y_j}\delta^j h=0 .
\end{equation}
In the second order case, applying the lower stratum cyclic row vector to a
horizontal dual vector likewise gives a solution of the residual equation.

\begin{remark}\label{rem:order-drop}
The following example isolates the specialization issue. In the affine
plane, take $x=e^z$, $g=e^{iz}$, $u=e^g$, $H(z)=\int_0^z u(\zeta)\,d\zeta$,
$y=e^H$. In this example, $D=x\,d/dx=d/dz$ and $P_1=Du$. Thus
\[
 u=Dy/y,\qquad P_1=igu,\qquad DP_1=P_1^2/u+iP_1 .
\]
The first dependence occurs at order three. Indeed, the field obtained up
to order two is $\C(x,y,u,g)$. Taking $R=2\pi n+\theta$ and
$z=\alpha e^{-R}-iR$ (where $0<\alpha<\pi$), we have $x\to e^{-i\theta}$,
$g=e^R+i\alpha+O(e^{-R})$ and
\[
 \Re H(z)=e^{e^R-R}\big(\sin\alpha+O(e^{-R})\big)
\]
by integrating horizontally from $-iR$, at which $H$ is purely imaginary.
In any polynomial relation, the leading term in the lexicographic order of
$y,u,g$ dominates upon choosing $\theta$ away from the zeros of its
coefficient in $x$.

The lower stratum graph $P_1=0$ has a dense family $y=b x^k$, where $k\ge0$
takes integral values and $b$ runs through some countably infinite set of
nonzero constants. For fixed $k$, this family is dense in $u=k$. On $u\ne0$
this graph is invariant, so by density all its finite order jet
prolongations lie in the corresponding actual closures. For the first
variation $h$, put $v=D(h/y)$. The lower stratum equation is $Dv=0$, while
the actual equation is
\[
          D^2v-(2P_1/u+i)Dv+(P_1/u)^2v=0 .
\]
Making the translation $z=\pi-2\pi i n+s$ (where $|s|<1$), we have
$g=-e^{2\pi n}e^{is}$, so $u\to0$ uniformly, and $y\to c\ne0$ by
$\int_0^\infty e^{-e^t}\,dt<\infty$. Including $b=c$ in the above family,
we have local convergence of all finite order jets to the corresponding
jets of $y=c$. Dividing by $(P_1/u)^2$ gives the first order residual
equation $D(h/c)=0$, thus excluding $h=c\log x$ locally. However, on the
dense open set $P_1=0$, $u\ne0$, the projective relation extends to
$D^2v-iDv=0$, which is still of order three at $u=0$.
\end{remark}

\section{Centered polynomials in the source}\label{sec:source}

At a visit, we need to determine the winding number of the coefficient
which becomes the leading coefficient after the drop of order, and at an
omitted point, we have to infer the behavior of the solution from the
Taylor coefficients at other points. Both problems lead to determinants
centered at a moving point on the source.

First consider only two functions. Fixing $z_0$, the Wronskian of $u(z)$
and $(z-z_0)v(z)$ is
\[
 uv+(z-z_0)(uv'-u'v).
\]
Putting $z_0=z$ after differentiation, only $uv$ remains, and making this
substitution before differentiation would give zero. Shifts of higher
orders will pick out Taylor coefficients of higher orders.

\subsection{Cost on the actual map}

Denote by $F$ the function field of the original lifted orbit over some
countable algebraically closed field of definition. Denote by $B$ the line
bundle spanned by the vector field, write $K=B^\vee$, $g'=\rho V$, and put
$\delta=V/(Vx)$. Consider a differential module of rank $a$, denoted by
$M$, over $F$, whose partial connection is regular on ordinary coordinate
charts outside a set of codimension at least two. Fix a rational cyclic row
vector $e$. The first and second order transverse systems of
Section~\ref{sec:jets} both have this property. We use
\[
              M^{\oplus L}\oplus {\bf1}^{\oplus k},\qquad
              n=aL+k,\quad k=O(L).
\]
In the source coordinate $z$, we construct a row vector with components
$P_i(z-z_0)e$ on the $L$ copies and components $Q_j(z-z_0)$ on the scalar
line bundles, where the auxiliary coefficients of the polynomials are all
constants. Take successively the covariant derivatives of orders
$0,\ldots,n-1$ with $D=d/dz$ along $g$, take the determinant of the
resulting rows, and \emph{then} put $z_0=z$. We may extract any coefficient
in the auxiliary constants. Moreover, we also allow each term of $P_i e$ or
$Q_j$ to be multiplied by a factor taken from a fixed finite set of
rational functions which specialize to finite values at the generic point
of the relevant samples. For fixed $L,k$, all coefficients belong to the
same determinant line bundle.

In a determinant with $n$ columns, the total order of differentiation grows
quadratically with $n$. If we clear the poles of the initial row as a
whole, the cost can be kept linear.

\begin{lemma}\label{lem:cost}
After clearing poles uniformly, the counting functions of zeros of these
coefficients, when nonzero, are at most $C n M_i+o_{n}(M_i)$, and the
characteristic of any nonzero tuple of projective coordinates formed by
these coefficients satisfies the same bound, where $M_i=T_A(f,r_i)$.
Moreover, using a common denominator, we may apply to the tuple a matrix
whose entries are polynomials of degree $O(n)$ in finitely many fixed
meromorphic functions with characteristic $O(M_i)$. The same characteristic
bound holds provided the resulting tuple is not identically zero.
The constant $C$ in the leading term is independent of $L$ and the shifts.
The lower-order terms may depend on the fixed tests.
\end{lemma}

\begin{proof}
Choose an effective Cartier twist $A_0$ which clears the poles of all
components, including the scalar components, in codimension one on ordinary
coordinate charts. Multiply the initial row by a local coefficient of the
canonical section of this twist. Since the terms arising from
differentiation of the multiplier all come from preceding rows, this
multiplies the determinant by the $n$-th power of this coefficient. Thus
after clearing poles, in additive notation, the determinant is a
meromorphic section of $nA_0+L\det M$ on the source. Take fixed Cartier
powers if necessary. The cost of a fixed denominator for the determinant
line bundle is $O(L)$. After centering, the auxiliary polynomials
contribute only numerical coefficients.

In a small algebraic coordinate chart near the exceptional set, expand the
result of taking successive $D$ derivatives as a linear combination of the
derivatives $\nabla_V^j$ along the vector field of the rows after clearing
denominators. Its coefficients are polynomials in the local speed $\rho$
and its ordinary derivatives, with numerical coefficients coming from the
various shifts. Before differentiating along the vector field, first
trivialize the twist locally. In a frame of the determinant line bundle,
each determinant formed by the derivatives along the vector field is
regular in codimension one, hence is regular on this smooth chart. After
removing the speed factors, each fixed expansion is bounded on compact
subcharts.

On a ramified local lift, divide all orders by the ramification index. In
this unit, the pole order of the $j$-th derivative of a meromorphic branch
with respect to the source variable is at most the original pole order plus
$j$. New poles can occur only over the deleted set or at the poles of the
speed. The integrated counting function of these poles counted with
multiplicities is $o_n(M_i)$ by Section~\ref{sec:time}.

The circular mean of the positive part of the logarithm of the absolute
value of each of finitely many derivatives of the speed is likewise
$o_n(M_i)$. In fact, the local coefficient is a branch of
$x'(z)/(Vx)(g(z))$, which is algebraic over the field generated by finitely
many meromorphic jet coordinates and $x'$. Differentiating the separable
equation, we see that the two-radius argument of Section~\ref{sec:time}
applies to this branch and its derivatives of each fixed order. It suffices
to start with the positive part of the logarithm of the absolute value of
the speed itself and make a telescoping sum for the successive logarithmic
derivatives (derivatives identically zero need no estimate). Together with
$T_{A_0},T_{\det M}=O(M_i)$, Jensen's formula gives the estimate for a
single coefficient. For a tuple, one may use in the proof the maximum norm
and a common local bound for the negative orders, or first cancel the
common zero divisor and then apply the same Jensen's formula. All tuples
and orders are fixed before letting $i\to\infty$.

For the polynomial matrix, let $h_1,\ldots,h_s$ be the fixed meromorphic
functions in its entries. Take reduced homogeneous lifts $u$ and $v$ of
the map given by the coefficient tuple and of $[1:h_1:\cdots:h_s]$,
respectively. Then
\[
 T_{[v]}(r_i)\le\sum_{j=1}^s T_{h_j}(r_i)+O(1)=O(M_i).
\]
Homogenize all matrix entries to the same degree $D=O(n)$. The output
coordinates are sections of bidegree $(1,D)$ on the product of the two
projective spaces, so the output tuple has norm at most
$C'\|u\|\|v\|^D$. Hence by Jensen's formula the output
characteristic plus the counting function of the common base divisor is
at most the first characteristic plus $D$ times the second, up to an
additive constant. For fixed $n$, the number of matrix entries affects
only this constant.
\end{proof}

Under the affine change $z=z_i+c_i s$ to the sampling disc, a term of total
shift $J$ acquires, in passing from $z$ to $s$, a factor
$c_i^{\binom n2-J}$. Thus the ratio of terms of equal weight is independent
of $c_i$. Below we shall take these additional factors into account one by
one.

\subsection{Computing the leading determinant}

When the order drops, the coefficients may tend to their respective limits
at different rates. To find the leading term of the determinant, we
distinguish these rates by means of the simultaneous local limits and the
divisor marks of Section~\ref{sec:law}.

On an ordinary part of the sample, the functions in $F$ having meromorphic
limits not identically infinite form a valuation ring, whose maximal ideal
consists of the functions tending to zero. The residue field consists of
meromorphic functions on the sample, since each operation can be checked
outside the discrete exceptional sets of the finitely many functions
involved. Denote this valuation by $\nu$. Since rationally independent
values require algebraically independent elements, its rational rank is
finite. Thus this ordered group has a finite series of convex subgroups
with successive quotients all of rank one. We first compare the leading
terms for the coarsest valuation and then compare the leading terms
successively in the residue fields.

For each of the above real valuations $v$, the derivation on the field at
the current step satisfies
\begin{equation}\label{eq:derval}
                         v(\delta f)\ge v(f).
\end{equation}
Here and below, the final residue class of $x$ is nonconstant. On the full
valuation ring, it follows from the local convergence away from the marks
that differentiation preserves the ring and its maximal ideal. If
$\nu f\ne0$, then on a fixed smaller disc free of zeros and poles, applying
the gradient estimate to the positive harmonic function $|\log|f_i||$ gives
$|\delta f_i/f_i|\le C|\log|f_i||$, where $f_i$ denotes evaluation in
sample coordinates, and $|X_i'|$ has a positive lower bound (here
$X_i=x\circ g_i$). Choose $b=f$ or $f^{-1}$ so that $\nu b>0$. Then on
smaller discs we have $b_i(\delta f_i/f_i)^N\to0$ for every positive
integer $N$. Hence we have
\[
       N\nu(\delta f/f)>-|\nu f|\qquad(N\ge1)
\]
when $\delta f\ne0$. After projection to the first real quotient group, we
obtain a non-strict inequality in this quotient group for every $N$, and
division by $N$ proves \eqref{eq:derval}. To carry on the argument, lift a
nonzero residue class to a unit for this quotient valuation. If its
derivative in the residue field is nonzero, the derivative of its lift is
also a unit for this quotient valuation. Thus whenever the residual value
is nonzero, the above comparison takes place in the remaining convex
subgroup. In the case of residual value zero, we use the stability of the
full valuation ring under differentiation. In this way the assertion is
proved successively.

To split the module at a real valuation, we first pass to the completion
and then to a finite normal extension. We first verify that the derivation
still satisfies \eqref{eq:derval}. By continuity, the estimate still holds
after completion. In a finite normal extension $E/K_0$ of the complete
field, the extension of the absolute value is unique (it suffices to apply
the equivalence of norms on a finite dimensional space to the successive
powers). Denote by $e,f$ the value group index and the residue degree
respectively. Considering the terms of largest absolute value, we see that
the products of representatives of the value group cosets with lifted basis
elements of the residue field are linearly independent, hence
$ef\le [E:K_0]$. The image of the action of the Galois group on the residue
field has order at most $f$. The kernel of this action maps by
$\sigma\mapsto(v(y)\mapsto
\overline{\sigma y/y})$
into the character group of the quotient of the value groups. As this
kernel acts trivially on residue classes, the map is well defined, and it
is injective. Otherwise, take $\sigma$ in the kernel of this character map
such that $\sigma y-y=z\ne0$. The sum of the conjugates $\sigma^j z$ for
$0\le j<\ord(\sigma)$ is zero, but after division by $z$, the residue class
of this sum is $\ord(\sigma)$, which is nonzero in characteristic zero.
There are at most $e$ characters, hence $[E:K_0]=ef$.

Take a monic lift of the separable minimal polynomial of a primitive
generator of the residue field and apply Hensel's lemma to lift this
generator. The resulting subfield has degree $f$ and the value group is
unchanged. The denominator obtained by implicit differentiation is a unit.
Expanding in the power basis, we obtain \eqref{eq:derval} on this subfield
by the linear independence of the residue classes of the basis elements.
For a representative $y$ of a value group coset of order $m$, choose $b$ in
this subfield such that the residue class of $y^m/b$ is one. Dividing $y$
by an $m$-th root of this unit, we obtain a representative $z$ satisfying
$z^m=b$, so that $\delta z/z=(\delta b/b)/m$ is integral. The adjusted $e$
representatives form an orthogonal basis over this subfield, which gives
the estimate on $E$, and all subextensions inherit the same estimate.

Now we can separate out the nonintegral scalar part of the connection. The
module splits as
\begin{equation}\label{eq:split}
                  \bigoplus_\xi (\xi I+\delta+B_\xi),\qquad
            v(B_\xi)\ge0,\qquad v(\xi-\eta)<0\quad(\xi\ne\eta).
\end{equation}
Take one representative for each class modulo the valuation ring, and take
zero for the class of integral elements. To prove this splitting, take the
monic relation $\delta^a+\sum_{j<a}A_j\delta^j$ in a cyclic basis. With
polynomials in $x$, since $\delta x=1$, one can prescribe the derivatives
of various orders at a formal center and thus obtain a cyclic row. If some
coefficient is nonintegral, take $t$ of absolute value
$\max |A_j|^{1/(a-j)}>1$ (one may adjoin a root if necessary). In the basis
$t^{-j}\nabla^j e$, the characteristic polynomial of the reduction of
$\nabla/t$ is $u^a+\sum\overline{A_j/t^{a-j}}u^j$. If there are distinct
roots, decompose into the generalized eigenspaces and lift the
decomposition. The off-diagonal commutator operator between distinct
residue spectra is invertible. After correction by the identity matrix plus
an off-diagonal matrix of valuation $b>0$, the resulting remainder has
valuation at least $\min(2b,b-v(t))$, since the derivative is divided by
$t$. This iteration converges and reduces the rank. If there is only one
root, it must be nonzero. In this case subtract as a scalar the trace of
the connection matrix divided by the rank. Since a change of basis only
adds a logarithmic derivative to the trace, the trace of the new connection
matrix is integral in every basis. If a nonintegral cyclic relation occurs
again afterwards, its reduction must have at least two distinct roots.
Adding back the scalar subtracted and combining equal classes, we obtain
the asserted splitting by induction.

In a module admitting an integral matrix representation, the minimal monic
relation of every cyclic vector is integral. Otherwise, after the preceding
scaling, the reduction would have a nonzero eigenvalue. Take a lift $y$ of
a corresponding eigenvector. Then the vectors $t^{-j}\nabla^j y$ have
nonzero reductions at every step, while in the recurrence the additional
scalar $j\delta t/t^2$ reduces to zero by \eqref{eq:derval}. Since the
operator norm of the fixed change of basis matrix is bounded, this
contradicts the boundedness of all $\nabla^j y$ in an integral frame.

The projection of the cyclic row onto each direct summand is still cyclic,
even after subtraction of the scalar. The successive derivatives of this
projection with respect to the resulting connection give an integral basis
whose reduction is still a cyclic basis. We can make these choices
separately in the various extensions.

Which direct summand carries the residue equation? Let $P=\sum A_j\delta^j$
be the monic relation of $e$. Then among the coefficients of largest
absolute value, the index of the last one is equal to the rank of the zero
block. Dividing by this coefficient and reducing, we obtain the relation of
this block in the projected cyclic basis. In fact, first divide with the
monic relation of the projection onto the zero block as right factor. By
right division with remainder, the element obtained by applying this
operator to $e$ generates the direct sum of the remaining summands.
Continue this process summand by summand. The constant term of the factor
corresponding to a nonzero class is equivalent to $(-\xi)^{d_\xi}$ (where
$d_\xi$ is its rank), and all the other coefficients have strictly smaller
absolute values. This follows by replacing $\delta$ by $\delta-\xi$ in an
integral monic operator and using \eqref{eq:derval}. In left
multiplication, differentiation of the coefficients on the right does not
increase their norms. This proves all the assertions, including the
assertion on the constant factor.

Along the above finite chain of valuations, repeat this process in each
reduced direct summand. At each step extend the finer valuation to the
finite residue field extension obtained at the preceding step, and after
completion apply the above finite extension argument to obtain the real
valuation estimate for the derivative.

In this way we obtain the terminal blocks of dimensions $d_b$. The block
obtained by following the zero class at every step has dimension $p$, which
is the index, starting from zero, of the last nonzero coordinate in the
projective limit $[A_0:\cdots:A_a]$. Its relation is obtained by dividing
this limit by the coefficient of index $p$. The leading factor of $A_p$ is
the product of $(-\xi_b)^{d_b}$ along all nonzero paths, the corresponding
factor being read at the \emph{first} nonzero step of each path. This
product should be understood recursively. First divide out the initial
factors and then reduce to the next field.

For the computation with respect to the source variable we use
$D=d/ds=X_i'\delta$. We may regard $X_i'$ and finitely many of its
derivatives as formal variables of valuation zero and differentiate
according to the chain rule. First use the Gauss valuation and then
substitute their limits. More precisely, adjoin $v_0,v_0^{-1},v_1,\ldots$
and put $\delta v_j=v_{j+1}/v_0$. All expansions in these symbols below are
Laurent polynomials in which only $v_0$ is inverted. The normalizations in
the splitting process use constants from the respective valued fields and
powers of $v_0$. Wherever the final leading coefficient is nonzero,
substitution in this coefficient is valid, since the relative valuations of
the finitely many discarded coefficients are all strictly positive. In this
comparison, the symbols take the values $X_i',X_i'',\ldots$, which converge
outside a discrete set. In particular, one can use the computation of
leading terms over the extension fields to find \emph{ratios} in the
original field. After cancellation of common factors, the coefficients of
valuation zero therein have the above residue classes in the original
residue field.

For a finite tuple, after multiplying in the proposed factors from the
original field, list all its coefficients with respect to the formal
variables. Suppose that at some real-valued valuation step, after division
by some scalar in the extension field, all the elements of the list are
integral and some residue class is nonzero. Then an original coefficient
with such a nonzero residue class has the same valuation as this scalar. If
we use this coefficient as the divisor instead, the residue classes differ
only by a common unit factor, and this factor again cancels in the
comparison at the next step. Equivalently, among the indices retained, we
need only retain those with the smallest valuation at the next step in
comparison with one another (in case of ties retain all of them), and
continue this process for this finite list. Any element of the original
list finally retained can be used as the divisor from the beginning. Since
the valuation at each step is an extension of the valuation on the original
residue field at the preceding step, the ratios obtained with this element
as denominator have the residue classes calculated above. A common power of
$v_0$ only translates all the indices. As long as some normalized component
is still nonzero after substitution, this argument applies equally to
projective tuples with components of zero residue class, and does not
require an analytic realization of a basis of the extension field.

Two paths contribute a difference factor just at their first separation.
Repeating this calculation in each block, we are finally left with a
determinant of consecutive rows on each terminal block. In particular, we
can compare the determinants directly before specializing any individual
solution.

\begin{lemma}\label{lem:factor}
For $L$ copies of $M$ and $k$ trivial columns, use the same splitting for
each copy and assign the all-zero path to the trivial columns. The leading
operation on the determinant consists of a common change of basis factor,
the product of the cross differences and a determinant of consecutive rows
on each terminal block. At the step where two paths first separate, the
cross difference is $X_i'(\eta-\xi)$, with multiplicity equal to the
product of the two ranks counting the copies. In each terminal block, the
row used is the projection of the input row, and differentiation uses the
residual connection on this block. As long as the coefficient under
consideration in the product of the terminal determinants is nonzero, this
rule still applies after coefficient extraction.
\end{lemma}

\begin{proof}
First consider the case of a single real-valued valuation. For the initial
consecutive rows, we can subtract a common scalar from the connection by
triangular row operations. For minors with nonconsecutive rows, we must use
the connection with the representative of the group already subtracted,
since the operations on consecutive rows need not leave minors with missing
rows unchanged. For shifted inputs, we should first perform the row
operations in the polynomial variable $t$ satisfying $Dt=1$, and only then
put $t=0$.

Group the scalar classes according to the largest distance $H>1$ so that
the distances within each group are all less than $H$, and then expand
according to the row indices assigned to the groups. After adding the
scalar $\zeta$ back to a group, the $j$-th row can be expressed as a linear
combination of the rows $i\le j$ after subtraction of the scalar, with
leading coefficients $\binom ji\zeta^{j-i}$. The terms involving
derivatives of the scalar have strictly lower degree in $H$ by
\eqref{eq:derval}. In fact, the coefficients satisfy
$c_{j+1,i}=D c_{j,i}+\zeta c_{j,i}+c_{j,i-1}$ (with initial value
$c_{0,0}=1$ and coefficients outside the triangle zero), and the norm of
their difference from the binomial terms is at most $H^{j-i-1}$ for $i<j$.
In a group of rank $d$, for distinct rows $i_1<\cdots<i_d$, the norm
obtained after division by the product of the differences within the group
is at most $H_1^{\sum i_j-\binom d2}$, where $H_1<H$ is the quantity
obtained by increasing the diameter of the group to at least one. Starting
with integral matrices and integral input rows, we obtain this bound by
induction using the same expansion. More precisely, for a list of rows with
sum of indices $S$, if we divide it into groups of ranks $d_g$, take in the
expansion the inner lists with sums of indices $S_g$. The norm of the outer
coefficient is at most $H^{S-\sum S_g}$, while the norm of the product of
the cross differences is $H^{\binom d2-\sum_g\binom{d_g}2}$. After division
the bound obtained is
\[
 H^{S-\binom d2}\prod_g
       (H_g/H)^{S_g-\binom{d_g}2}.
\]
This makes the induction applicable also to lists of nonconsecutive rows.
In the part of highest degree, only the consecutive indices $0,\ldots,d-1$
survive in each group. The determinant with entries the binomial
coefficients multiplied by the corresponding powers is equal to the
confluent Vandermonde product between the groups, with each derivative
column divided by the corresponding factorial. This identity follows by
letting the points within each group coalesce in the ordinary Vandermonde
determinant. Replacing the representative of a group by any member of the
group only changes the normalized product by a unit factor with residue
class one. This proves at the same time the stated leading term rule and
the bound for the case of missing rows used in the induction.

Use formal auxiliary variables of valuation zero and keep the whole product
of the residual determinants in the reduction at each step. Since the
normalizing factors are independent of the auxiliary variables, it suffices
that the specified coefficient of this product is still nonzero after the
last reduction.

The above conclusions apply to shifted copies of $e$ (namely the first
vector of the cyclic basis of each group after subtraction of the scalar),
as well as regular scalar multipliers of final valuation zero. In a single
terminal direct summand of basic rank $d$, the first $d$ derivatives of its
\emph{unshifted} projected cyclic row are linearly independent at the
generic point. In the cyclic basis after subtraction of the scalar, their
determinant is $(X')^{\binom d2}$. This determinant formula is for a single
unshifted row at the generic point, while the powers $t^j$ in the shifted
rows have already been kept in the preceding leading term calculation.
\end{proof}

\subsection{Removing the winding defect}\label{sec:wind}

Compare the original determinant with the determinant obtained by adding
scalar columns. The original difference factors cancel each other, while
the new difference factors pair each added column with each copy of each
nonzero block one by one. Thus, when $k=L$, the exponent in
\eqref{eq:windquot} is $L^2$, while the normalization bound given by
Lemma~\ref{lem:cost} is only $O(L)$. First let $i\to\infty$ with $L$ fixed,
and then let $L$ run through powers of two. The resulting $O(1/L)$ bounds
are then summable. The argument principle will then force the winding
number to be zero, which is precisely the case where
Lemma~\ref{lem:collision} gives a full meromorphic basis.

We compare two explicit sequences. In the $L$ nonscalar copies use
\[
          P_i(t)=\sum_{j=0}^{aL} b_{ij} u^j t^j,\qquad t=z-z_0 .
\]
The first sequence contains no scalar columns. In a terminal block of basic
rank $d$, its highest degree in $u$ is
\[
                       J_d=\binom{dL}2-L\binom d2 .
\]
In fact, expand according to the copies and remove the polynomial shifts
from each list of $d$ derivative rows assigned to a copy. To obtain a
nonzero minor, the remaining derivative indices must be distinct, and hence
their sum is at least $\binom d2$. The contribution in the case of equality
is the $L$-th power of the basic cyclic determinant multiplied by a
polynomial in $b_{ij}$ with numerical coefficients. Taking successively the
shifts $0,d,\ldots,(L-1)d$ in the successive copies, we see that this
polynomial is nonzero. Thus the product over the blocks is also nonzero.
Choose numerical values of $b_{ij}$ making this product nonzero, and
extract the coefficient of degree $\sum_b J_{d_b}$.

For the second sequence, add $k=L$ scalar columns with entries the
monomials $t^{pL},\ldots,t^{pL+k-1}$, and extract the same coefficient.
These added columns eliminate exactly the last $k$ rows of the zero
terminal block determinant, contributing the corresponding factorials,
while all the other terminal determinants remain unchanged (if $p=0$, the
added columns form a block by themselves). The frame factors cancel in the
ratio. By Lemma~\ref{lem:factor} and the above calculation of $A_p$, on a
sampled collar the quotient of the second determinant by the first
determinant is
\begin{equation}\label{eq:windquot}
              (c_{L,k}+o(1))
                \left(A_p(g_i)(X_i')^{a-p}\right)^{Lk},
                   \qquad c_{L,k}\ne0 .
\end{equation}
Here we use the \emph{uncleared} entries. At each splitting put the zero
subblock last and append the scalar columns at the end. Then
$c_{L,k}=\prod_{j=pL}^{pL+k-1}j!$, since all the other column permutations
are the same, and the signs of the new difference factors agree with the
signs of $-\xi$ in the constant terms. For example, at the first splitting,
the extra trivial columns contribute exactly the $Lk$-th power of the cross
factors with the nonzero blocks. Repeat this calculation inside the zero
block. Thus what we compare here are elements in the original field,
without having to specialize any individual phase separately. As a check on
the normalization, the difference of the two source weights is
$\binom{aL+k}2-\binom{aL}2-kpL-\binom k2=(a-p)Lk$.

For fixed $L$, choose rational numbers $b_{ij}$ such that the product of
the finitely many nonzero polynomials corresponding to $1\le d\le a$ is
nonzero at these values. In fact, the partitions of $a$ and the possible
values of $p$ give only finitely many test sequences. In the part of
highest degree, the terminal determinants in the denominator are all
products of nonzero numerical factors and powers of $X'$. Thus after
substitution of the actual derivatives they remain nonzero at ordinary
points satisfying $X'\ne0$.

To pass from global zero counting to local winding numbers, fix a source
window such that the area of its $3R$ disc is at most $B_0$, and apply
\eqref{eq:window} to both zero divisors after clearing denominators. Divide
the resulting counts by $L^2$ and let $L$ run through powers of two. By
Lemma~\ref{lem:cost} the limiting expectations are summable.

First take the disc limit for each fixed test. As in Section~\ref{sec:law},
take an inner closed disc and a slightly larger open disc, and impose a
strict cutoff on the disc of three times the radius of the latter. The mass
of the limiting measure on the open disc gives an upper bound for the upper
limit of the actual counts on the closed disc, and then Fatou's lemma and
\eqref{eq:window} give an upper bound for the expectation of this mass.
Discard all pairs of tests for which one of the actual tests is identically
zero. Such pairs of tests cannot realize the given partition on a sample
with nonzero leading coefficient. The estimate for the deleted locus and
the speed poles excludes the possibility of poles on the window after
clearing denominators. Use a common Cartier power if necessary. The factors
coming from $L\det M$ cancel each other, and the remaining factors used to
clear denominators differ at the divisor level only by $O(L)$ times fixed
local divisors.

Thus, for almost every sample, on sufficiently small circles centered at
any point in the window, the absolute value of the winding number of this
quotient divided by $L^2$ tends to zero. To see this, mark the zero sets
with their multiplicities and take local weak limits. Avoiding the marked
radii, we can bound the counts inside each smaller circle by the total mass
on the window. The circles in \eqref{eq:windquot} can be shrunk separately
for each $L$. The integer winding number of the expression in parentheses
there is independent of $L$, and from the markings of $A_p$ and $X_i'$ we
know that this winding number is fixed on sufficiently small collars.
Enlarging the covering by countably many windows and moving the root point,
we obtain
\begin{equation}\label{eq:zero}
            \operatorname{wind}\big(A_p(g_i)(X_i')^{a-p}\big)=0
\end{equation}
eventually on a small collar around \emph{every} visited point, almost
surely. The constants arising from changing back to the $z$ coordinate have
winding number zero. In terms of the limiting zero counts $\mu_{j,L}$ on an
open window $U$ and the fixed auxiliary divisor marking $\tau$, up to a
fixed Cartier factor, the argument principle gives
\[
 |m(w)|\le L^{-2}(\mu_{0,L}+\mu_{1,L})(U)+O(\tau(U)/L)
 \qquad (w\text{ in a smaller window}).
\]
Here $m(w)$ is the eventual winding number on the left-hand side of
\eqref{eq:zero}. The same upper bound holds for every $w$ in the smaller
window, although the collars and the starting index may depend on $w,L$. If
there is a puncture, all the windows lie in the punctured domain.

\subsection{Taylor determinants at one weight}\label{sec:hank}

For the omitted ends, we need to use several Taylor determinants at the
same time. Take products of the same weight so that the scaling on the
source cancels after passing to projective coordinates.

Use \emph{first} transverse jets and $e=\Delta y$. Suppose that the
equation on a given curve layer has order $r$. Its scalar variations $h$
are determined at an ordinary point by $h,\delta h,\ldots,\delta^{r-1}h$. By
Section~\ref{sec:jets}, each scalar variation is a solution of the residual
scalar equation of order $p\ge r$. Denote by $U_j(s)$ the rational row
vector acting on these $r$ initial data to give $[t^j]h(s+t)$. Here, when
the derivative of the parameter curve is rational, rationality is
understood on this parameter curve. The row vector $U_0$ is
$(1,0,\ldots,0)$.

For a positive integer $l$ and constant column vectors $v_0,\ldots,v_{l-1}$
taken from the standard basis, form
\begin{equation}\label{eq:hank}
               \det\left(U_{l+i-j}(s)v_j\right)_{0\le i,j<l}.
\end{equation}
Its weight is $l^2$. In forming the Taylor rows, we allow a scalar
multiplier $R$ from a fixed finite set to be applied to $h(s+t)$, where
this set contains $1$ and $x$. Take the projective vector consisting of
\emph{all} products of these determinants with
\begin{equation}\label{eq:budget}
                         \sum l\le L,\qquad \sum l^2=b .
\end{equation}
Use the same multiplier throughout any one block. At a point of the
parameter curve, to estimate from above the minimum of the local orders of
the components of this vector, by multilinearity we may take the column
vectors in \eqref{eq:hank} to be arbitrary local holomorphic column
vectors. If meromorphic column vectors are allowed, the cost increases by
at most the total order of the poles of these column vectors. The blocks of
size one include $x'h$ by linear combination with $h'$ and the value of $x$
at the initial point.

The key to estimating all these products simultaneously is to obtain them
by extracting coefficients from the same determinant line. The bound thus
obtained is independent of the number of coordinates.

\begin{proposition}\label{prop:taylor}
Fix a layer, $L,b,p$, and a partition of $a-p$ into the basic ranks of the
terminal blocks off the zero path. Then there exists a projective map
defined on the actual source, with characteristic at most
$C L M_i+o_L(M_i)$, which induces the vector \eqref{eq:budget} on generic
parts of the corresponding samples wherever this vector is not identically
zero. For a fixed layer and $L,b$, the number of maps needed has an upper
bound depending only on $a$. The constant $C$ is independent of $b,L$. A
multiplier fixed separately for a particular curve is permitted with a
constant depending on that curve.
\end{proposition}

\begin{proof}
The low shifts give a common nonzero factor on the blocks which disappear
in the scalar equation, while the higher shifts act only on the block which
remains. In this remaining block, we use part of the rows to prescribe the
initial data and the other rows to read off the Taylor coefficients.

Use $L$ copies and sufficiently many trivial columns to make the size of
the determinant of the terminal zero block equal to $N=(3a+6)L$, so that
$k=N-pL$. The row indices start from zero. In each copy put a polynomial of
low degree as in the preceding proof and give it an independent common
marker, and then add the following terms of high degree whose shifts are
all at least $q=(a+1)L$. These terms of high degree may have their own
markers (i.e. mutually independent constant indeterminates), and we shall
extract the coefficients of prescribed powers of these indeterminates.

Reserve consecutive intervals of length $2l$ starting from $q$ successively
for the blocks in \eqref{eq:budget}. In the interval starting at $c$ use
$l$ copies, one for each column. In copy $j$, give an active term the shift
$c+j$ and use the chosen multiplier. Reserve the rows $c+l+i$ for the $l$
active entries. Moreover, above all these intervals, reserve for each copy
an interval of length $p$, with these intervals pairwise disjoint. In each
used copy put a pivot term whose shift is the starting point of the
interval corresponding to this copy. Of the $p$ rows of this interval omit
only the row of index $d_j$ relative to the starting point (where
$0\le d_j<p$), and reserve all the other rows. In each unused copy reserve
all the $p$ rows and put only the pivot term in the range of high degrees.
The above choices reserve exactly $pL$ rows in all. Fill the remaining $k$
rows of the zero block with scalar columns having the corresponding shifts.
After centering, each scalar column has only one nonzero entry, namely the
factorial of its shift.

In each used copy extract one active marker and $p-1$ pivot markers, and in
each unused copy extract $p$ pivot markers. From the product of the other
terminal block determinants, extract the coefficient of degree
$\sum_{b'\ne0}J_{d_{b'}}$ in the auxiliary variable weighting the low
shifts, as in the preceding proof. Each such block has at most $aL$ rows,
so no high shift contributes to it. Thus all the high-degree markers are
used for the zero block, and each other block contributes its leading
coefficient in the same variable. Fix the coefficients of the low terms
so that the product of these leading coefficients is nonzero. This common
factor, the change of frame and the cross differences are all independent
of the intervals and the omitted pivot indices.

Divide row $j$ of the zero block by $j!$. Then the entry of a column of
shift $c$ in row $j$ is exactly the Taylor coefficient of order $j-c$
(taken to be zero when $j<c$). Each pivot can contribute only to its own or
later pivot rows, and since the earlier active rows have used up the active
markers, the pivot computation is triangular. For a used copy, this
computation takes the exterior product of the $p-1$ initial Taylor rows
left after omitting $d_j$. Identify the solution space by the first $p$
Taylor coefficients on the source. After expansion along the pivot rows,
what remains, up to a known sign, is the vector whose coefficient of index
$d_j$ is one and whose other coefficients are zero. For any choice, the
determinant of the change to this frame in each copy is the same. For the
active rows, later intervals cannot contribute to earlier rows. Hence the
determinant of the active rows is equal to the product of the various
\eqref{eq:hank} formed with the prescribed initial Taylor data of the
system of order $p$.

Finally, sum over the omitted indices with the first $p$ source Taylor
coefficients of the desired solution on the lower stratum as weights.
In the original $z$ coordinate, these coefficients are rational expressions
in a fixed finite collection of actual jet coordinates and ordinary
derivatives of $x$, evaluated at the root after centering. More precisely,
starting from the prescribed $r$ initial $\delta$-derivatives, we compute
the higher derivatives recursively using the monic form of the variational
equation on this stratum and then apply the chain rule. Write these rational
expressions on the good open set of the layer and lift their numerators
and denominators to the actual field. No denominator used is identically
zero there. The multipliers used for $L$ columns have degree $O(L)$ in
this fixed collection of variables.
In the sample coordinates, omitting the index $d_j$ decreases the
derivative weight of the active minor by $d_j$, while the Taylor
coefficient inserted makes up exactly $d_j$. Equivalently, one may also
scale each derivative row and each shifted column before expansion. The
remaining active weight is $b$, and this weight is common to the whole
projective vector. For an explicit check, let $J_0$ be the sum of all the
shifts used in the determinant of the zero block (including the shifts of
the scalar columns). Then
\[
 \binom N2-J_0
    =L\binom p2+b-\sum_{\rm active} d_j .
\]
The contribution of each pivot interval is $\binom p2$ minus its omitted
index (if any), and the contribution of each active interval is $l^2$. Put
$J_*=\sum_{b'\ne0}J_{d_{b'}}$. Counting the inserted coefficients, the
total weight is
\[
         \binom n2-\binom N2-J_*+L\binom p2+b .
\]
Thus neither the omitted indices nor the way of decomposing $b$ into a sum
of squares affects the scaling. The signs arising from the ordering of the
scalar columns and the omitted indices are all numerical signs and can be
corrected before summation. For any choice and whether a copy is used or
not, the product of the row factorials obtained in the determinant of the
zero block is the same, and so is the determinant of the initial
coordinates obtained in each copy.

Thus wherever at least one of the listed entries remains,
Lemma~\ref{lem:factor} gives the desired projective limit. Under this
common normalization, the terms with zero leading coefficient contribute
zero. By Lemma~\ref{lem:cost}, the whole projective vector satisfies the
asserted upper bound for the cost. For partitions which do not occur, the
corresponding identically zero tuples can simply be ignored. The choice of
the polynomials depends only on the dimensions of the final blocks and $p$.
In particular, the finite extension bases in \eqref{eq:split} have not been
used as actual test sections.
\end{proof}

\begin{remark}\label{rem:scalar}
We may also include in the same projective system purely scalar blocks
$H_l(R;s)$, where $R$ is a rational function on the lifted curve. In such
an interval, use $l$ scalar columns with entries $t^{c+j}R$ in place of the
active entries in the nonscalar copies. Leave the corresponding $l$ copies
unused and assign to them all their pivot rows. The other scalar columns
are still used to eliminate all the unreserved rows. More explicitly, if
there are $A$ nonscalar active columns and $S$ scalar active columns, then
there are altogether $pL-A$ pivot rows and $A+S$ active rows, and the
remaining $k-S$ rows are eliminated by monomials. No scalar active column
can occupy a pivot row, since all the active rows must first be filled with
the $A+S$ active entries. The total number of scalar columns is $k$, and
all the changes of basis remain unchanged. In particular, as long as the
total weight is the same, one may take arbitrary products of such blocks
and ordinary active blocks. We always include $R=x$. For a single algebraic
curve, we may also take a rational coordinate $w$ on its normalization and
lift it by a quotient of polynomials whose denominator is not identically
zero on this curve.
\end{remark}

\section{What a visit forces}\label{sec:visited}

When the order drops, how many meromorphic solutions remain? Vanishing of
the winding number gives a full basis of meromorphic solutions near each
preimage of a visited point. We then use both transverse variations to
bound the residue spectrum at zeros of the vector field.

\subsection{Passing a scalar equation through a loss of order}

Fix a preimage of a visited point on the normalization. On an inner disc
centered at this preimage, take the actual scalar equation of order $a$,
monic with respect to $D=d/ds$. Its operator is
\[
              (X_i')^a\sum_j A_j(g_i)((X_i')^{-1}D)^j .
\]
On small collars, we may arrange that $X'$ is finite and nonzero and that
the projective coefficients converge in the usual sense in the chart of
index $p$. Even if the area concentrates at the center, we only need to
avoid the discrete marked points and isolated exceptional values in the
punctured neighborhood.

Before multiplication by the outer multiplier, the matrix of the change to
derivatives on the source is triangular with diagonal entries
$(X_i')^{-j}$. On sufficiently small collars, the coefficient of order $p$
divided by $A_p(g_i)(X_i')^{a-p}$ tends uniformly to one. Under this
normalization, all the coefficients of higher order are negligible.
Dividing by the coefficient of order $p$, we obtain the limiting operator
\begin{equation}\label{eq:resop}
               (X')^p\sum_{j\le p} b_j ((X')^{-1}D)^j .
\end{equation}
Its coefficients are meromorphic at the center.

The actual system has a full basis of single-valued meromorphic solutions
on the disc. In fact, the trajectories here eventually avoid the deleted
set and the zeros and poles of the speed. The usual holonomy on the simply
connected source gives a horizontal frame. After pairing it with the cyclic
row, we can clear the common poles of the resulting functions by a monic
polynomial of bounded degree, and the Wronskian after clearing the poles
has bounded total zero order on the inner disc. Both bounds can be obtained
as follows. In codimension one, clear the poles of the fixed row and of the
determinant formed by its first $a$ iterates (including the row itself),
and apply \eqref{eq:window} to the fixed divisors. The horizontal
determinant frame is a unit there. Changing to derivatives on the source
introduces only the fixed power $\binom a2$ of $X_i'$, whose zeros and
poles have locally bounded total order by $X_i'=\rho_i Vx$ and the same
argument. The fixed rational expressions, $X_i'$ and their derivatives of
fixed orders likewise give an upper bound for the total order of the poles
of the coefficients of the actual operator. More explicitly, if $B_i$
clears the poles of the solutions, then the Wronskian after clearing the
poles is the pairing of
\[
 B_i^a(X_i')^{\binom a2}
     \det(e,\nabla_\delta e,\ldots,\nabla_\delta^{a-1}e)
\]
with the horizontal determinant frame. All the bounds here are local bounds
for a fixed sample. Take a subsequence so that the winding number is fixed
at $w$ for the coefficient of order $p$. Then the argument principle also
gives an upper bound for the total order of its zeros. The local divisor
marks of $A_p(g_i)(X_i')^{a-p}$ already bound this winding number.

Besides the loss of solutions due to the drop of order, the number of
solutions lost additionally is controlled by the winding number. We prove
this by tracing the linear conditions satisfied by the range of the
operator when its singularities coalesce.

\begin{lemma}\label{lem:collision}
Under the above assumptions, we have $w\ge0$. After clearing the poles of
the solutions, the limit equation has at least $p-w$ linearly independent
formal power series solutions. When $w=0$, equation \eqref{eq:resop} has a
full basis of convergent meromorphic solutions.
\end{lemma}

\begin{proof}
Translate the center to zero. Shrink the disc and take a subsequence so
that the relevant zeros and poles remaining in the disc all tend to zero.
Conjugate by a monic polynomial $B_i$ of fixed degree $b$, thus replacing
$D$ by $D-B_i'/B_i$. On collars, the relative change of the coefficient of
order $p$ is $o(1)$, since only the terms of higher order contribute and
the logarithmic derivatives are bounded there. If we denote by $R$ the
operator \eqref{eq:resop}, then the new monic limit of order $p$ is
$\widetilde R=s^bRs^{-b}$. The chosen basis of actual solutions is now
holomorphic.

Clear the poles of the coefficients of the conjugated operator by a monic
polynomial $H_i$ of degree fixed at a bounded value $k$. By the winding
number, the resulting coefficient of order $p$ is the product of a
holomorphic unit and a monic polynomial of degree $k+w$. By comparison on
an arbitrarily small fixed annulus, the zeros of this polynomial all tend
to the center. Dividing on the left by this unit, we obtain holomorphic
operators
\[
                Q_i\longrightarrow Q=s^{k+w}\widetilde R .
\]
In fact, by the maximum principle, convergence on the annulus implies
holomorphic convergence in the interior. The divisor of the highest order
coefficient of $Q_i$ is exactly the zero divisor of $H_i$.

We count formal solutions by computing the index. For a nonzero holomorphic
operator $P=\sum c_jD^j$ at a point, put $l(P)=\max(j-\ord c_j)$. On the
space of formal power series, we have
\[
 \dim\ker P-\dim\operatorname{coker}P=l(P).
\]
In a local parameter $t$, the coefficient of $t^{n-l}$ in $Pt^n$ is a
nonzero polynomial in $n$, since it is a linear combination of distinct
falling factorials with the nonzero leading term data as coefficients. When
the starting index is greater than all the nonnegative integral roots of
this polynomial, the map from the tail starting at $N_0$ to the tail
starting at $N_0-l$ is triangular and invertible. This also proves the
formula when $l$ is negative.

At a zero of $H_i$ of order $h$, choose a basis of holomorphic solutions in
echelon form such that the orders $n_1,\ldots,n_a$ of the basis elements
are distinct. These orders are exactly the $a$ roots of the initial
polynomial of degree at most $a$, hence the highest order derivative term
must occur, and $l(Q_i)=a-h$. The same criterion excludes other linearly
independent formal solutions, hence the dimension of the local cokernel is
$h$. From the Vandermonde determinant in the leading term of the Wronskian
we obtain $\sum n_j=\ord\operatorname{Wr}+\binom a2$, which is uniformly
bounded. Choose $N_0$ greater than both this bound and $a$. All the local
cokernel conditions involve only the first $N_0-l(Q_i)\le N_0+k$ terms of
the output.

To retain all the above conditions when the points coalesce, take
$N=N_0+k$. By the Chinese remainder theorem, under the identification by
remainders upon division by the monic polynomial, these local conditions
give a $k$-dimensional annihilator in the dual space of $\C[s]/(H_i^N)$.
When $k=0$, this annihilator is zero. For each fixed polynomial input $u$,
the remainder of $Q_i u$ converges to the remainder of $Qu$ modulo $s^{kN}$
by Cauchy division on the annulus with the following kernel
\[
 \frac{H_i(\zeta)^N-H_i(s)^N}{(\zeta-s)H_i(\zeta)^N}.
\]
Any limit of these annihilators in the Grassmannian still has dimension
$k$. It annihilates the formal image of $Q$, since the first $kN$ terms of
the output depend only on finitely many terms of the input. Thus
\begin{equation}\label{eq:collisionindex}
 p\ge\dim\ker Q=l(Q)+\dim\operatorname{coker}Q
                      \ge p-(k+w)+k=p-w .
\end{equation}
When $w=0$, equality holds throughout, and $l(Q)=p-k$. Then $s^{p-k}Q$ is
an Euler operator with holomorphic coefficients and highest order Euler
coefficient one, and its formal solutions converge. In fact, for
sufficiently large $n$, the modulus of the denominator in the coefficient
recurrence is at least $c n^p$, while the modulus of the coefficient with
shift $j\ge1$ is at most $C R_0^{-j}n^p$ (where $R_0>0$ is a constant). It
suffices to use an exponential majorant $C' A^n$ satisfying
$(C/c)\sum_{j\ge1}(A R_0)^{-j}<1$ and divide the resulting $p$ solutions by
$s^b$.
\end{proof}

\begin{remark}
For scalar ordinary differential equations, the loss of solutions in
\eqref{eq:collisionindex} can be attained. For $1\le w\le p$, take
$D^{p+1}+n s^wD^p+(n/2)D^{p-w}$ and let $n\to\infty$. Its Wronskian has no
zeros. The indicial polynomial of the limit operator after multiplication
by $s^w$ is $(z)_{p-w}((z-p+w)_w+1/2)$ (in falling factorial notation). The
second factor has no integral roots, and comparison of Laurent coefficients
shows that what remain are exactly the polynomials of degree less than
$p-w$.
\end{remark}

By \eqref{eq:zero}, the winding number is zero at every point of the
native domain. Near an ordinary point, by \eqref{eq:special}, every scalar
solution of the system on the lower stratum is a linear combination of
these meromorphic solutions with constant coefficients. By cyclicity,
its successive derivatives recover the dual vector. Thus for the
transverse jets on this stratum up to order two we obtain a full
meromorphic horizontal basis in the source parameter. At a simple visit,
this conclusion holds on the normalization itself.

\subsection{Uniformity in the singular locus}

In a smooth finite chart of the model of the lower stratum, take a
reduced irreducible branch of the inverse image of the jet curve. Since
we retain the point on the surface, the jet curve is birational to the
original curve. Thus the primitive parameter $s$ on the normalization of
the chart branch satisfies $v=s^e$ after a local change, where $v$ is a
parameter on the normalization of the original curve and $e$ is at most the
order of the chart group. Write the local vector field $V$ as
$V(\gamma(s))=a(s)\gamma'(s)$. The flow on the invariant curve lifts to its
normalization, hence $a$ is holomorphic. At a zero of the vector field, by
uniqueness $a$ vanishes. We first compute all the primitive weights before
further taking a common cover with the source of a visit, which is used
only to test horizontality.

Any visit (even a ramified visit) gives a uniform bound for the residue
spectrum in the chart, while a simple visit further enables us to compare
the horizontal lattice with a rational frame on the normalization.

\begin{lemma}\label{lem:visit}
At a visited zero, the order of $a$ is one, and on a fixed layer there are
only finitely many possibilities for the list of ratios of the eigenvalues
of $dV$ to $a'(0)$. On the chart, the regular normal quotient lattice is
logarithmically stable there, and the spectrum of its Euler residue is
uniformly bounded. At simple visits, when comparing the horizontal lattice
of the first variation with the rational frame given by
$h,\delta h,\ldots,
\delta^{r-1}h$,
the pole orders of the changes of basis in both directions are controlled
on the set of simple visit points by a divisor of total degree $O(a_C)$.
\end{lemma}

\begin{proof}
On the saturated normal quotient, the first variation is induced by
$\partial_s-dV/a(s)$. In fact, first differentiate the flow at fixed time
and then substitute $dt=ds/a(s)$. Adjusting the time to match the section
adds a tangent vector. Since $V(\gamma)=a\gamma'$, this formula preserves
the tangent line in the meromorphic sense.

Let $m_0$ be the multiplicity of the arc. The leading coefficient of
$\gamma'$ after division by $s^{m_0-1}$ spans the fiber of the saturated
tangent line. If $l=\ord a>1$, then the limiting tangential eigenvalue is
zero, while a nonzero eigenvalue still remains on the quotient space. Thus
$s^l\nabla_{\partial_s}$ has a nonzero residue eigenvalue in a regular
lattice, even after a finite cover which changes the exponent to
$1+e'(l-1)$. However, in a meromorphic horizontal basis, this operator
strictly raises the Laurent order. By placing the stable regular lattice
between two powers of the horizontal lattice, we see that the residue
action must be nilpotent, a contradiction. Hence $l=1$. Make a change of
parameter so that $a(s)=\alpha s$ by integrating the regular part of
$1/a(s)-1/(\alpha s)$, where $\alpha=a'(0)$. This change of coordinate
preserves the ramification index. When comparing lattices using $v=s^e$, we
return to the initial parameter. An invertible reparametrization preserves
Euler residues.

We next explain how meromorphicity constrains the ratios of eigenvalues. In
formal coordinates, put $V=S+N$ in Poincar\'e--Dulac normal form, where
$S=\sum\lambda_i x_i\partial_{x_i}$, $[S,N]=0$, and the linear part of $N$
is nilpotent. In each degree, the homological operator of nonzero weight is
the sum of a nonzero scalar and a nilpotent operator. Comparing
successively the coefficients of the invariant curve gives
\[
        \gamma_i=c_i s^{w_i},\qquad w_i=\lambda_i/\alpha,\qquad
        c_i=0\ \text{unless }w_i\in\Z_{>0},\qquad N(\gamma)=0 .
\]
In fact, products of the coefficients already computed can contribute in
degree $j$ only to the resonant $j\alpha$ block, while on all the other
blocks the coefficient equations are invertible.

The spectrum of the first order normal residue on the quotient space
consists of $-w_i$, with one minimum weight in the support removed by the
saturated tangent line, and on the dual space the signs are reversed. A
meromorphic horizontal basis on a finite cover forces these numbers to be
rational. In fact, by taking intersections with the various powers of the
horizontal lattice, one induces a filtration on the stable lattice modulo
the parameter. On each subquotient, the Euler derivative acts by
multiplication by the corresponding integral index. Hence the product of
the distinct linear factors indexed by these degrees annihilates the
residue. This proves semisimplicity on the cover, and hence also
semisimplicity of the residue before multiplication by the ramification
degree.

So far we have used only the first variation. To examine the further
information given by the second variation, choose $j$ such that $c_j\ne0$,
take $x_j=c_j s^{w_j}$ as a moving section, and put $x_i=s^{w_i}(c_i+u_i)$,
$u_j=0$, then clear the denominators by a finite cover. On each jet system
of finite order, these are invertible Laurent transformations. Formal
coordinate substitution along an arc of positive order is well defined, and
changing the section to finite order requires only division by a nonzero
Laurent series. The equations in the new coordinates are $s u_i'=H_i(u)$,
where
\[
 H_i=\frac{w_j c_j}{\lambda_j c_j+N_j(c+u)}
         \bigl(\lambda_i(c_i+u_i)+N_i(c+u)\bigr)-w_i(c_i+u_i).
\]
Only finitely many terms contribute to each transverse degree. All the
factors of nonpositive weight have zero constant term, while the remaining
weights in the support are all positive. The same argument still holds for
any fixed degree in all the variables centered at $c$.

The derivative $dN_c$ is triangular with respect to the weights, with
nilpotent diagonal blocks, since differentiation of the nonlinear terms at
$c$ adds positive weights in the support. By commutativity it annihilates
$S(c)$. Thus $dH_0$ is nilpotent, since in the section coordinates it is
exactly the map induced by $dN_c/\alpha$ on the quotient space modulo
$S(c)$. The degree filtration gives nilpotence on second-order jets as
well. The horizontal lattice forces this residue operator to be semisimple,
hence it must be zero. On the section, this means that $N$ is proportional
to $S$ through degree two, since the denominator in the formula for $H$ is
a unit. The flow of $S$ is transverse to this section at $c$ and preserves
both vector fields. Taking this flow as the last coordinate, we obtain
\begin{equation}\label{eq:resonance}
            N(c+v)=h(v)S(c+v)\pmod{(v)^3},\qquad h(0)=0 .
\end{equation}
The quadratic terms here will enable us to differentiate the ratios of
eigenvalues along the singular locus.

On a smooth dense stratum $T$ of any irreducible algebraic subset of the
zero set, label the distinct nonzero eigenvalues and their Jordan types on
some \'etale open set. If the ratios of eigenvalues are nonconstant, shrink
this open set so that the differential of one of the ratios is everywhere
nonzero. Choose coordinates along $T$ to separate the generalized
eigenspaces of the nonzero eigenvalues from that of the zero eigenvalue,
with the nonzero blocks of the form $\lambda_j(z)I+J_j$ (where $J_j$ is a
constant nilpotent matrix). Since the tangent space of $T$ is contained in
the kernel for the zero eigenvalue, these first derivatives of the
coordinates can be prescribed by choosing a normal frame. With respect to
the ideal of $T$, all terms up to first order are resonant for the constant
semisimple part at the point. Thus in the formal normalization we can
remove the nonresonant terms by transformations agreeing with the identity
up to this order. In fact, the linear vector field preserves the ideal of
$T$, hence the inverse homological operator on nonzero weights preserves
the square of this ideal.

Let $m_*$ be the minimum weight in the support, $d$ any tangent direction
to $T$, and put $L_1=dh(0)$. On the minimum weight block of the support,
taking the first derivative of \eqref{eq:resonance} in the direction $d$
gives
\[
                 (d\lambda_{m_*})c_{m_*}
                   =L_1(d)\lambda_{m_*}c_{m_*}.
\]
Only a single positive weight factor in the support can give this minimum
weight. For a vector $e$ in any nonzero block $j$, projecting the mixed
derivative along $d,e$ to the block of the vector itself gives
\[
                (d\lambda_j)e=L_1(d)\lambda_j e+
                                 h''(d,e)\lambda_j c_j .
\]
No other positive weight factor in the support contributes to this
projection. If $c_j\ne0$ and its weight is greater than $m_*$, then
projecting the same mixed derivative to the minimum weight block gives
$h''(d,e)=0$. When $c_j=0$, the last term is already zero, and the minimum
weight block has been treated above. Thus the differentials of all the
ratios of nonzero eigenvalues are zero, a contradiction.

By Noetherian induction, only finitely many tables of ratios remain.
Primitivity determines the scale. The greatest common divisor of the
positive integral weights on the support must be one, since otherwise even
after the inverse formal transformation one would obtain on the original
arc only powers of $s^d$ for some $d>1$. For each table of ratios and
support, there is only one primitive tuple of positive integers. This
proves the finiteness of the normalized lists.

Next we still need to compare the lattices at simple visits. The normal
connection is regular at ordinary points, and at the zeros visited, the
residue spectra now have a uniform bound. For meromorphic horizontal
vectors and their dual vectors, the lowest order is in either case the
negative of some residue eigenvalue, hence the relative pole orders in both
directions are bounded.

On the good open set, we use the rows $\nu_j=dy_j-y_{j+1}dx$, $0\le j<r$ to
make the comparison with the scalar frame. These rows and a rational left
inverse are all regular on this open set. For this left inverse, one can
evaluate on the coordinate vectors $\partial_{y_j}$. On the closed graph
connecting the proper model and the projective jet closure, we pull back
the finite charts and retain the closure of the good open set. We first use
these rows and the left inverse in the ambient space and then restrict to
the annihilator of the saturated tangent. Outside the fixed hypersurface
$F_*$ chosen before \eqref{eq:separator}, both matrices are regular. On a
finite affine trivializing cover with local equation $f$, their entries all
belong to the localization at $f$. Thus multiplication by some fixed power
$f^N$ clears the denominators of all the entries, even for arcs passing
through intersections of bad components. Along a smooth parameter disc, the
annihilator is a direct summand, hence restriction brings no additional
loss.

The degree of the pullback of $F_*$ is $O(a_C)$. In fact, the degrees of
the pole divisors of the successively obtained $dy_j/dx$ are all $O(a_C)$,
as follows from the pole orders of differentials and $\deg K_{E_C}\le0$.
Denoting the pole degree by $P$, we have $P(dg)\le2P(g)$ and
$\deg Z(dx)\le 2P(x)$, whence $P(y_{j+1})\le2P(y_j)+2P(x)$. The same linear
bound holds for every fixed rational jet expression generically defined on
the curve. The degree of the common pole divisor of the homogeneous
coordinates gives an upper bound for the degree of the map, since removing
base points can only decrease the degree.

At bad points, the positive orders of this divisor can absorb the uniform
constant bound for the residues. At simple visits, the fundamental matrix
is already meromorphic in $v$, hence after dividing the orders by $e$, the
comparison on the finite charts descends. More precisely, if $F_*^N$
locally clears the denominators of both matrices and $B$ is an upper bound
for the loss due to the residues on the chart, then at a bad point the
multiplicity $f_u$ of the hypersurface on the normalization causes a loss
of at most $Ne f_u+B$ on the chart. At these points we have $f_u\ge1$, and
elsewhere no loss needs to be counted. Thus we can take on the
normalization the divisor $(N+B)F_*|_{E_C}$, whose pullback under a
covering of degree $d$ gives a loss of $O(d a_C)$ on the set of simple
visits.
\end{proof}

\begin{remark}
Meromorphicity on a finite covering and descent to the primitive parameter
are two different questions. For
$V=2x\partial_x+3y\partial_y+\frac12 z\partial_z$ along $(s^2,s^3,0)$, the
transverse solutions with $x$ fixed contain the factors $s^3,s^{1/2}$.
After the substitution $s=t^2$, the jets of all finite orders are
meromorphic, but a horizontal basis cannot descend to the primitive
parameter disc. The root bound below uses the stable chart lattice at
every visit. We use the horizontal lattice on the normalization only at
simple visits.
\end{remark}

\section{Two omitted values}\label{sec:ends}

A meromorphic horizontal basis at every visit gives no control at an
omitted point. For example, $\partial_s-1$ on $\C^*$ has an irregular
singularity at infinity. Below we consider the two omitted points together.
If both ends are regular singular, we shall pair the residues at the two
ends in the next section.

Here we use the Taylor determinants of the first variation. Irregularity
gives rise to a quadratic term in the block size. To compare it with the
linear bound on the original source domain, we compute the contributions of
the two ends and the interior to the degree of the same projective map.

\subsection{The two types of source}

Fix a curve atom $C$ and two specified points on its normalization. If the
invariant event that both points are omitted on the whole native domain has
positive conditional probability, we condition on this event. By
Proposition~\ref{tr:omitted} we obtain a rational normalization with the
two ends at $0,\infty$. In its coordinate $w$, if the source domain has no
puncture, we have
\begin{equation}\label{eq:types}
                   w=c\exp(\alpha s),\qquad c\alpha\ne0 .
\end{equation}
If the source domain has a puncture, after translating the puncture to zero
we have
\begin{equation}\label{eq:mono}
                   w=cs^d,\qquad c\ne0,\quad d\in\Z\setminus\{0\}.
\end{equation}
For the computation on a fixed type, we may interchange the two ends and
use $d>0$ as the absolute covering degree. All other values are visited
simply. For a compatible projective test of degree $D_*$ in $w$ in the
first case or in $s$ in the second case, its contribution is $D_*/a_C$ or
$D_*/(d a_C)$ times the original mass of this event, respectively. Before
summing these contributions, we apply the linear height bound to the same
list consisting of finitely many actual tests.

For the summation, the tests used must be common to all curves in the
layer. A curve, two specified omitted values and the covering degree
together determine an invariant event. On this event, the projective
expression on ordinary open sets is determined by the equation on the
layer alone.
For fixed $L,b$, we sum the limiting area densities of \emph{all} the
finitely many tests in Proposition~\ref{prop:taylor}. Where the determined
tuple is nonzero, at least one test coincides with it as a map on some open
set, and then by continuation also on its domain of definition. The
resulting sum is almost everywhere no less than the required area density,
while an identically zero tuple contributes zero. Thus there is no need to
make any measurable choice of splittings or extensions of valuations.

For the polarized subsystem, we first apply a linear projection with
constant coefficients to the actual tuple. The height bound still holds
after projection, so there is no need to compare the two area densities
pointwise. Once the original distribution is fixed, we can list all the
individual multipliers below.

\subsection{Hankel facts}

For a scalar function germ $f$, write
\[
 H_l(f;s)=\det\left([t^{l+i-j}]f(s+t)\right)_{0\le i,j<l}.
\]
Reversing the order of the columns gives the usual Hankel matrix of
coefficients starting with index one. In particular,
\begin{equation}\label{eq:invert}
 H_l(f(1/s);s)=(-s^{-2})^{l^2}H_l(f;1/s).
\end{equation}
To verify this formula, consider the Taylor determinant with $2l$ rows
formed by $t^j,t^j f(s+t)$ ($0\le j<l$). Removing the first $l$ columns
gives the above determinant. The substitution $u=1/(s+t)-1/s$ multiplies
the whole determinant by $(-s^{-2})^{\binom{2l}2}$. Multiply all the
columns by the same unit $(1+t/s)^{l-1}$ with constant term one and then
change the two polynomial bases back. The product of the determinants of
the two changes of basis is $(-s^{-2})^{2\binom l2}$, which proves
\eqref{eq:invert}. Translations and nonzero affine scalings have the
analogous weight $l^2$. To use inversion, we restrict to the
\emph{polarized} subsystem. Within each block we use the same initial
column and take the polynomial coefficients in this column. Since the
initial $\delta$ derivatives are intrinsic, all products of weight $b$ in
this subsystem have the same inversion factor.

Even with only two columns, this distinction is essential. In
\eqref{eq:hank} take $l=2$ and put $f(u)=u-1$ in column zero and
$g(u)=(u-1)^2/2$ in column one. At $u=1$, the determinant $f_2g_2-f_3g_1$
of the Taylor coefficients is zero. After the substitution $u=1/s$, its
value at $s=1$ becomes $1/2$. The term obtained by interchanging these two
columns exactly cancels this difference upon polarization.

The determinant of a given order may be zero. To reach a specified weight,
we need to control the gaps between the orders for which the determinant is
nonzero. A long gap means that the function germ admits a rational
approximation of high accuracy, while the differential equation limits the
order of approximation.

\begin{lemma}\label{lem:pade}
In parts (1) and (2), let $f$ be a nonrational analytic function germ at
zero.
\begin{enumerate}
\item There exist arbitrarily large $l$ such that $H_l(f;0)\ne0$. If $f$
satisfies a fixed nontrivial linear differential equation over $\C(t)$
(with a rational function, possibly zero, on the right hand side), then the
ratio of two successive such indices is bounded. For the same fixed
equation, when the center varies among ordinary points, the multiplicative
bound and the starting threshold can be chosen uniformly. For finitely many
fixed singular centers, different constants may be taken separately.
\item If the equation is of first order, the gaps themselves are bounded.
For $f(t)=P(t)\exp(\alpha t)$, where $P$ is a nonzero rational function and
$\alpha\ne0$, this bound is uniform in the ordinary points taken as centers
when $P$ is fixed.
\item Let $f$ be a meromorphic function germ with a pole of order $m>0$ at
zero, and decompose it into its principal part and analytic part, written
as $f=f_-+f_+$. If $H_{l-m}(f_+;0)\ne0$ and $l>m$, then
$\ord_0 H_l(f;s)=-2ml$.
\end{enumerate}
\end{lemma}

\begin{proof}
Put $c_j=[t^{j+1}]f$. The form $\langle T^i,T^j\rangle=c_{i+j}$ on
polynomials is nondegenerate on the space of polynomials of degree $<l$ if
and only if this index is one of the above indices (where $0$ is always
allowed). For such an index, take the monic polynomial of degree $l$
denoted by $Q$ which is orthogonal to the polynomials of degree $<l$. If
all higher moments obtained by pairing with $Q$ are zero, then the
coefficients satisfy a recurrence relation, whence $f$ is rational. Let
$l+b$ be the first index such that $\langle Q,T^{l+b}\rangle\ne0$. In the
basis obtained by adjoining $Q,TQ,\ldots,T^bQ$, the new vectors are
orthogonal to the old ones, and the matrix of pairings among the new
vectors has all its antidiagonal entries nonzero and becomes triangular
after reversing the order of the columns. Hence $l+b+1$ is the next index,
and the radicals of all the intervening matrices contain $Q$.

The reciprocal polynomial $q(t)=t^l Q(1/t)$ has constant term one. There
exists a polynomial $p$ of degree at most $l$ such that the difference
$f-p/q$ has order $2l+b+1$. Into a differential equation of order $j$ with
polynomial coefficients we substitute $p/q$. If the residual of the
inhomogeneous equation is nonzero, then after multiplication by $q^{j+1}$
the resulting numerator has degree at most $(j+1)l+O(1)$ and order at least
$2l+b+1-j$. If the residual is zero, then the difference satisfies the
homogeneous equation, and its order is limited by the possible integral
roots of the initial polynomial and is at most $j-1$ at an ordinary point.
This proves the gap bounds and their uniformity, also after subtraction of
a fixed principal part.

To compute the pole, note that the matrix of the principal part at the
varying center has rank at most $m$, since its denominator has degree $m$.
After reversing the order of the columns, expand the determinant of the sum
of the matrices by minors. The term which can give the pole of highest
order comes from the last $m$ rows and the same number of last columns of
the matrix of the principal part. Its leading coefficient matrix is
invertible, since after removal of the alternating signs, $\binom{-m}{n}$
is a polynomial of degree $m-1$ in $n$ with nonzero leading coefficient,
and successive translates span the space of polynomials of degree $<m$.
This term has order $-2ml$, and the complementary minor is nonzero. In
fact, for a minor of order $q\le m$ with row and column index sets $I,J$
(numbered from zero), its pole order is at most
$q(m+1)+\sum_{i\in I}i+\sum_{j\in J}j\le q(m+2l-q)$. The last upper bound
is strictly increasing up to $m$ when $l>m$, and at order $m$ it is
attained only at the above position.
\end{proof}

For later use, we point out that $\det(\binom{\lambda}{l+i-j})$ is nonzero
when $\lambda$ is not an integer, or when $\lambda$ is an integer and
$|\lambda|\ge l$. In fact, if this determinant is zero, then there exist
polynomials $p,q$ of degree $<l$ such that $q(t)(1+t)^\lambda-p(t)$
vanishes to order at least $2l$. Cancel the common power of $t$. Before
cancellation, the polynomial $(1+t)(p'q-pq')-\lambda pq$ has degree at most
$2l-2$ and vanishes to order at least $2l-1$, and in the course of
cancellation the upper bound for the degree decreases twice as fast as the
required order of vanishing decreases, hence this polynomial must be
identically zero. This forces the above power function to be expressed as a
rational function with numerator and denominator both of degree $<l$, a
contradiction. For $\exp(t)$, the same argument with $p'q-pq'-pq$ (or the
factorial Vandermonde formula) shows that the corresponding determinant is
also nonzero.

\subsection{Degree of the test on a sphere}

For a nonzero vector of rational functions $U$ on $\PP^1$, put
$m_u(U)=\min\ord_u U_j$, where the minimum is taken over all nonzero
components. Removing the common local orders gives the projective degree
$-\sum_u m_u(U)$. Thus to give a lower bound for the degree, it suffices to
give upper bounds for the local minima.

Here all the tests use the scalar row $h$ of the variational equation on
the lower stratum, with the initial coordinates taken to be
$h,\delta h,\ldots,\delta^{r-1}h$. Repeated differentiation makes these
tests rational functions on the sphere of \eqref{eq:mono}, or rational
functions in $w$ in the case of \eqref{eq:types}. The cost of a meromorphic
change of the initial coordinates is at most $L$ times its local pole
order. Even when measuring the degree on the $w$-sphere, we always
differentiate with respect to the source coordinate.

More precisely, if $F$ is a nonzero evaluation of some product of blocks on
meromorphic initial columns, and the pole orders of these columns are
bounded above respectively by $p_j$ at $u$, then
\[
       m_u(U)\le \operatorname{ord}_u F+\sum_jp_j .
\]
In fact, the order of each term in the evaluation is at least
$m_u(U)-\sum_jp_j$. In the polarized system, a column repeated $l$ times
should be counted $l$ times. The columns used to estimate the minimum may
vary with $u$, while the family of rational functions $U$ remains fixed.

For \eqref{eq:types}, in the pure scalar block $w=c\exp(\alpha s)$,
$H_l(w;s)$ is a nonzero constant multiple of $w^l$. It gives $m_u\le0$ away
from the two ends when the weight is $l^2$ and $L=l$.

In \eqref{eq:mono}, suppose that the variational equation on the lower
stratum has at least one irregular end, namely, its $\theta=s\,d/ds$-module
has no stable meromorphic lattice at this end. By the preceding visit argument, all
solutions are locally meromorphic at the interior points. At each such
point, there must be a nonrational scalar germ among these solutions.
Otherwise, by continuation the whole basis would be rational, and hence
there would be stable lattices at both ends. For a fixed curve and
covering, take a scalar component of a member of a basis and use the
corresponding initial column
$v(s)=(h,\delta h,\ldots,\delta^{r-1}h)^{\rm t}$. Then
\[
                 U_j(s)v(s)=[t^j]h(s+t).
\]
The maximal pole order of this column is controlled by a divisor $P$ in the
interior, and
\begin{equation}\label{eq:Pdegree}
                               \deg P\le C d a_C.
\end{equation}
This follows from the uniform comparison with horizontal lattices at simply
visited points in Lemma~\ref{lem:visit}. Before the final summation, it
suffices to have an upper bound for the pole orders depending on the
individual curve.

As long as the total weight in \eqref{eq:budget} is the same, we may test
the local minimum by blocks of different sizes at different points. At a
regular center of $h$, choose an index from Lemma~\ref{lem:pade}, and at a
pole use the last assertion of that lemma. In this way we obtain a sequence
of indices with bounded ratios of consecutive terms such that the order of
$H_l(h;s)$ is nonpositive. For a fixed equation, the constants are uniform
at ordinary centers. The exceptional centers form only a finite set, since
all solutions of the rational equation are meromorphic at the interior
points. Starting with the remaining weight $b'$, take an available
$l\le\sqrt{b'}$ of size at least $c\sqrt{b'}$ as long as $b'$ is
sufficiently large. Summing a geometric series, we see that this procedure
uses at most $C_*\sqrt b$ columns in all. The bounded remainder is filled
up by scalar blocks of size one of $x$, which contribute factors $x'(s)$,
and the latter can vanish only on a fixed finite set. Thus, when
$L\ge C_*\sqrt b+O_*(1)$,
\begin{equation}\label{eq:interior}
               \sum_{s\in\C^*}m_s\le L\deg P+O_*(1).
\end{equation}
The starred constants may depend on the curve and the covering. At each
point substitute the local solution columns and use multilinearity. At an
ordinary center, $P=0$ and $x'\ne0$, so the upper bound there is zero.
Hence only finitely many centers give rise to errors.

If there is a solution of the form $R(s)e^{\alpha s}$, where $R$ is a
nonzero rational function and $\alpha\ne0$, then in the above construction
we may replace $C_*\sqrt b+O_*(1)$ by $\sqrt b+o_*(\sqrt b)$ when $b$ is
sufficiently large. In fact, for this fixed solution, the gaps between the
indices are uniformly bounded at ordinary centers. The remainder left by
the first square is $O_*(\sqrt b)$, and by the preceding argument the
remaining squares use $O_*(b^{1/4}+1)$ columns in all. The finitely many
poles are treated by the last assertion of Lemma~\ref{lem:pade}. It is
precisely this improvement making the leading constant universal that we
need in the subsequent summation over the curves.

\subsection{The possible irregularity}

We first fix the curve and the covering. By comparison of degrees, we shall
exclude any irregular end in the exponential case, and exclude the case
where both ends are irregular in the monomial case.

At an end, take a local coordinate $u$ vanishing at this end, and consider
the monic scalar relation of $\Theta=u\,d/du$ on the cyclic row $h$. If
this relation is $\Theta^r+\sum_{j<r}c_j\Theta^j$, put
\[
             \lambda=\max\bigl(0,\max_{j<r}
                   \{-\ord_u c_j/(r-j)\}\bigr).
\]
A stable lattice exists if and only if $\lambda=0$, by the cyclic argument
of Section~\ref{sec:source}. If $\lambda>0$, multiply the successive
derivatives of the respective orders by $u^{j\lambda}$ in some Puiseux
extension. Then the matrix of $u^\lambda\nabla_\Theta$ is integral, and its
reduction has a nonzero eigenvalue. The pairing of the first cyclic row
with a corresponding eigenvector in the space of initial data is nonzero,
since otherwise all its successive pairings would be zero. For any
prescribed order $j$, after evaluation on a lift of this eigenvector, the
leading term of the Taylor coefficient in the coordinate $u$ is the same
nonzero factor times
\[
                     \frac{(\xi u^{-1-\lambda})^j}{j!},
                         \qquad \xi\ne0.
\]
This can be obtained either by induction or by using the falling factorials
of $\Theta$. On passing back to the original initial coordinates, the pole
cost per column is fixed, independently of $j$. The valuation computed in
the finite extension gives the same upper bound for the minimum of the
rational coefficients. Thus, for weight $b=l^2$, the factorial determinant
gives the estimate $m_0\le-(1+\lambda)b+O_*(l)$ in the coordinate vanishing
at this end. In the exponential case, $D$ is a nonzero constant multiple of
$\Theta$, and this upper bound becomes $-\lambda b+O_*(l)$ on the
$w$-sphere. At the other exponential end, use the scalar block of $w$,
whose order is $O(l)$. It follows that the projective degree would grow
quadratically, contrary to Proposition~\ref{prop:taylor}. Thus, in the
exponential case both ends are regular.

In the monomial case, we have to compare the two ends in coordinates
reciprocal to each other, so we always use the polarized system. Evaluation
on the same column is evaluation of a homogeneous polynomial, so the
preceding upper bounds for the minimum still hold within this subsystem.
Formula~\eqref{eq:invert} increases the order at infinity by $2b$ when we
pass from the local coordinate $1/s$ to differentiation with respect to the
source coordinate $s$. This formula also allows us to reverse the
orientation of $s$ when computing the degree.

If both ends are irregular, the sum of their minima is bounded above by
$-(\lambda_0+\lambda_\infty)b+O_*(l)$. Taking $L$ to be a sufficiently
large fixed multiple of $l$ and applying \eqref{eq:interior}, we again
violate the degree bound. Now suppose that there is exactly one irregular
end and put it at infinity and the regular end at zero. Then the minimum at
infinity is at most $(1-\lambda)b+O_*(l)$.

\paragraph{Monodromy at the regular end.}
We assert that the monodromy group at zero is trivial. We always retain the
original cyclic row on the pullback sphere and use the same polarized
tests, taking the reciprocal of the source coordinate by means of
\eqref{eq:invert} when necessary.

Suppose that the local monodromy group is nontrivial. In a meromorphic
logarithmic frame, integrating the system with coefficients $O(1/s)$ along
rays, we see that the solutions have at most polynomial growth on sectors
of bounded opening. Hence the single-valued solutions themselves are
meromorphic, and so are the single-valued combinations obtained after
removing the power factors or logarithmic terms.

For an eigenvalue different from one, take an eigenfunction
$s^\alpha U(s)$, where $\alpha\notin\Z$ and $U$ is a holomorphic unit (its
integral order has been absorbed into $\alpha$). Dividing its initial
column by the value of this eigenfunction at $s$, we obtain a meromorphic
column of fixed pole order. In $z=t/s$, the normalized germ reduces modulo
$s$ to $(1+z)^\alpha$. The binomial determinant gives $m_0\le-l^2+O_*(l)$
for weight $l^2$. Here and below, passing from $[z^k]$ to $[t^k]$ decreases
the order by exactly $l^2$, since the sum of the indices involved in each
term of the determinant is always this number.

If all the eigenvalues are one, choose a Jordan chain of length two in the
solution space, which gives solutions
\[
                 B(s),\qquad A(s)+B(s)\log s,\qquad B\ne0,
\]
where $A,B$ are meromorphic functions. In fact, we may take $B$ to be the
monodromy increment of the second solution divided by $2\pi i$. Subtract
$\log s$ times the first initial column from the second initial column,
freezing the logarithm at the moving center. The resulting column is
meromorphic, since the undifferentiated logarithm cancels in each of the
finitely many derivatives. In terms of the relative increment, the scalar
obtained by evaluation is
\[
             A(s(1+z))+B(s(1+z))\log(1+z).
\]
Write $a_0=\ord A$ (possibly infinite), $b_0=\ord B$. If $a_0\ge b_0$, then
after division by $s^{b_0}$ we obtain a nonrational leading germ, namely,
the sum of a nonzero multiple of $(1+z)^{b_0}\log(1+z)$ and a rational
term. By Lemma~\ref{lem:pade}, we obtain the asserted bound for $m_0$ along
some unbounded sequence of $l$.

Suppose that $a_0<b_0$. In this case the rational terms of lower orders may
mask the logarithmic term, and we shall separate their contributions within
the same polarized system. Put $M=\max(0,-a_0)$ and $n=\max(0,b_0)$, denote
by $v_h$ the initial column of a solution $h$, and write $g=A+B\log s$.
Insert the meromorphic column
\[
          s^{-b_0}\big(v_g+(s^{-n}-\log s)v_B\big)
\]
throughout the block. Putting $Z=1+z$, we see that the relative germ
becomes
\[
             F_s(z)=s^{-b_0}\big(A(sZ)+B(sZ)(\log Z+s^{-n})\big).
\]
For $l\ge M+n$, we assert that
\begin{equation}\label{eq:logorder}
 \ord_s\det\big([z^{i+j+1}]F_s(z)\big)_{0\le i,j<l}
                 =-M(M+b_0)-n^2 .
\end{equation}
Here the order of the columns has been reversed. Regard this matrix as a
bilinear form on the space of polynomials of degree $<l$ in $T$. To
separate the principal part, the additional term from the first solution
and the logarithmic term, adjoin a square root of $s$ and use the basis
\[
 \begin{array}{ll}
 s^{(M+b_0)/2}T^{n+i} & (0\le i<M),\\
 s^{w_j}(1+T)^M T^j & (0\le j<l-M),\qquad
 w_j=\max(0,n-j-\tfrac12).
 \end{array}
\]
Before scaling this is a basis with constant coefficients, since $T$ is a
unit modulo $(1+T)^M$. The determinant of the change of basis occurs twice,
with total order $M(M+b_0)+n^2$. We prove below that the new bilinear form
is integral and its reduction is invertible.

The first $M$ rows and columns (if any) give after reduction
$A_{-M}\binom{-M}{2n+1+i+j}$, where the subscripts of $A,B$ denote Laurent
coefficients. In fact, we have $M+b_0-n>0$ if $M>0$, so both terms
containing $B$ vanish after scaling. By the polynomial translation argument
in Lemma~\ref{lem:pade}, the displayed block is invertible.

Multiplying a basis polynomial by $(1+T)^M$ increases the required index by
$M$ and multiplies the generating germ by $Z^M$. Thus, when there are one
or two such factors, a nonlogarithmic term at index $k$ before this shift
can only come from an $s^q$ term in $A,B$ with $q\ge k$, since $q+M\ge0$.
The order of the logarithmic part before scaling is always
nonnegative. Put $h_j=j+\tfrac12+w_j=\max(n,j+\tfrac12)$. For the entries
in the cross positions, we have $k=n+i+j+1$, hence
$k-b_0-n+w_j=i+\tfrac12+h_j-b_0>0$. The first scaling also makes the
logarithmic term vanish.

In the remaining square block put $k=i+j+1$. The orders of the two
nonlogarithmic parts are respectively at least
\[
             h_i+h_j-b_0,\qquad h_i+h_j-b_0-n .
\]
When $n>0$, the second lower bound is zero for $i,j<n$ and strictly
positive otherwise. In the block of order $n$, the logarithmic term
vanishes after scaling. The surviving entries are $B_k$ with $k\ge n$,
since $B_q=0$ for $q<n$. This gives an invertible anti-triangular block
with anti-diagonal entries $B_{b_0}$, and all the entries in the cross
positions between it and the remaining part vanish. When $n=0$, both lower
bounds are strictly positive everywhere.

Finally, for $i=n+i'$ and $j=n+j'$, only the logarithmic term survives. Put
$p=2M+b_0$ and $v=2n-b_0+i'+j'$. Then the entries are
\[
 B_{b_0}[z^{p+1+v}] Z^p\log Z
       = B_{b_0}(-1)^v\int_0^1 x^v(1-x)^p\,dx .
\]
Both exponents are nonnegative integers. This identity follows by
differentiating the binomial coefficient with respect to its upper
parameter. Up to signs and a nonzero constant factor, what we obtain is
exactly the Gram matrix of monomials with respect to a positive weight
function. The determinant of an empty block is one. This proves
\eqref{eq:logorder}.

Passing back to $t$ and taking into account the fixed pole cost per column,
we obtain $m_0\le-l^2+O_*(l)$. Thus, in all cases, the degree of the vector
previously used in the interior and at infinity is at least
$\lambda l^2-O_*(l)$ along some unbounded sequence of $l$, provided that we
take $L$ to be a sufficiently large fixed multiple of $l$, which
contradicts the linear bound.

Thus, on the source sphere, the monodromy group at the regular end is
trivial, and all solutions are meromorphic at zero. Some scalar solution is
nonrational. Substituting its initial column into the principal Hankel
determinants at zero, we obtain $m_0\le O_*(l)$ for arbitrarily large $l$,
which forces $\lambda\le1$ at infinity.

This bound gives a lattice at infinity stable under $\partial_s$. In fact,
putting $u=1/s$, we see that the cyclic basis $u^j\nabla_\Theta^j h$ is
stable under $-u\Theta$ by the definition of $\lambda$. Here we use the
cyclic \emph{row} representing $h$. Take horizontal lattices at all finite
points, and choose a rational frame of the row space. At each finite
ordinary point of the frame and the connection, the fundamental matrix is
holomorphic and invertible, and hence the lattice generated by this frame
is equal to the horizontal lattice. Multiply all the rows of the frame by
the same nonzero polynomial so that they lie in the horizontal lattices at
the finitely many remaining finite points. Then enlarge the lattice at
infinity by multiplying it by $u^{-N}$ with $N$ sufficiently large so that
it contains these rows. Since $\partial_s=-u^2\partial_u$, this lattice is
still stable.

The rational rows satisfying these lattice conditions form a
finite-dimensional space over $\C$, since the pole divisor of each
coordinate has a fixed upper bound. By construction, this space spans the
whole row space over $\C(s)$ and is invariant under $\nabla_{\partial_s}$.
In a complex basis, the latter acts by a constant matrix. Evaluation on a
horizontal dual vector gives a system of equations with constant
coefficients. Expressing the original row in terms of these generators, we
see that the scalar solutions are sums of products of rational functions
and $\exp(\alpha s)$ (where the polynomial factors have been incorporated
into the rational functions).

Since distinct exponential functions are linearly independent over $\C(s)$,
each exponential part is itself a solution. To see this linear
independence, it suffices to take a ray along which the real parts of the
exponents are separated from one another and consider the dominant term.
Thus there exists a nonzero scalar solution $R(s)\exp(\alpha s)$ with
$\alpha\ne0$, since otherwise there would be a rational fundamental matrix
and hence this end would necessarily be regular.

Every formal Laurent series solution at infinity is also rational. In fact,
the above rational rows give a differential surjection from the constant
matrix module to the row bundle over $\C(s)$. Evaluating the generators on
a formal solution gives a formal Laurent series solution of the constant
matrix system. Considering the term of lowest order in $1/s$, we see that
on the blocks with nonzero exponents there is only the zero solution, while
the blocks with zero exponent give polynomials. Passing back to the
rational frame gives the desired conclusion.

\subsection{Uniform cost of a positive exponent in the remaining case}
\label{sec:sum}

We now let the curve and the covering vary. For atoms $C$ for which, given
$C$, two fixed points are almost surely omitted and at least one end is
irregular, we need to give a summable upper bound for their positive
rational exponents. By Proposition~\ref{tr:omitted} and the preceding
analysis, only the monomial type remains in this case.

We first reduce the case of the two ends to one number at the regular end,
still using the original row $\Delta y$ and the tests common to this layer.
Put
\[
                n_0=\max_{h\ne0} |\ord_0 h|
\]
on the whole scalar solution space at the regular end of the source sphere.
The usual elimination on a finite-dimensional space of Laurent series shows
that this number is finite. Let $B_C^+$ be the maximum of all positive
rational roots of the initial polynomials of the scalar variational equation
on this layer at the two ends in the \emph{primitive normalization coordinates}
(taken to be zero if there are no such roots). We claim that
\begin{equation}\label{eq:n0}
                           d B_C^+\le n_0+C d a_C .
\end{equation}
At the regular end, we see from the falling factorial determinant that the
initial roots measured in the source parameter are precisely the distinct
orders of the leading terms of an echelon basis. At infinity, take the
largest positive rational root in a given congruence class modulo $\Z$.
Since the number obtained by adding any positive integer to it is no longer
a root, the coefficients can be solved for successively, so that it gives a
formal solution with this root as exponent. We choose this largest root
after pullback. If $v=u^e a(u)$ and $a(0)\ne0$, then
$v\partial_v=(e^{-1}+O(u))u\partial_u$. Since $u\partial_u$ preserves
$(u)$, even at an irregular point the initial polynomial $I(z)$ becomes
$I(z/e)$ up to a nonzero factor, and hence all the roots are multiplied by
$e$.

The constant matrix argument likewise shows that formal Puiseux series
solutions are also rational. For a rational solution vanishing at infinity,
its order of vanishing there is at most equal to the total order of its
poles on the finite plane, and the latter is bounded above by $n_0+\deg P$
(this follows from \eqref{eq:Pdegree}). This proves \eqref{eq:n0}.

To control $n_0$ \emph{jointly}, take $b=\lfloor L^2/16\rfloor$ in the
projective system of Proposition~\ref{prop:taylor}, polarized within each
block, with the pure scalar $x$ available. The multipliers are fixed
throughout the layer. With this weight, on each fixed curve and its fixed
covering, the exponential solution with a rational prefactor gives
\eqref{eq:interior} for all sufficiently large $L$.

At infinity, first take a block of size $\lfloor\sqrt b\rfloor$, and then
successively subtract from the remainder the largest possible square. The
total weight of these blocks is exactly $b$, and their total size is
$\sqrt b+o(\sqrt b)$. For each block use the solution $R(s)e^{\alpha s}$
and divide its initial column by the value of this solution at the center.
The normalized Taylor entries have constant leading coefficients
$\alpha^j/j!$ at infinity. The initial derivatives of various orders with
respect to $\delta$, after division by this scalar, have pole orders
$O(d a_C)$, and this estimate is uniform in the curve. In fact, the
ordinary derivatives divided by $R(s)e^{\alpha s}$ are bounded at infinity
for each fixed order $<r$. In passing to $\delta$ one needs $1/x'(s)$ and
its derivatives of bounded orders, whose pole orders are $O(d a_C)$, since
the degree of $x$ is $O(d a_C)$. Thus
\[
                              m_\infty\le C L d a_C .
\]

At zero, we use several blocks of the same suitably chosen size. Take a
solution of order $N$, where $|N|=n_0>0$. Use this solution in each block
of size $n_0$ and divide its initial column by its value at the variable
center. Its ordinary derivative of order $j$ divided by the solution itself
has pole order at most $j$. Thus the cost of each position in its initial
column is at most $C d a_C$, independently of $N$. The binomial coefficient
determinant of the leading terms gives an upper bound $-n_0^2+C n_0 d a_C$
for the minimum of this block. When $N>0$, the entries of orders higher
than the degree of the leading monomial may have zero leading coefficients.
After multiplication by the weight factor $s^j$ of each Taylor entry of
order $j$, the whole matrix reduces to the binomial coefficient matrix,
which is still invertible at size $|N|$. Altogether
$\lfloor L/(3n_0)\rfloor$ such blocks are used, and their total weight is
$O_*(L)$, so that these blocks can be accommodated for all sufficiently
large $L$.

To make up the remaining weight, we use the exponential solution with a
rational prefactor and another $\sqrt b+o_*(L)$ columns, in the same way as
in the proof of \eqref{eq:interior}. At zero, the pole order of this
initial column may be as high as $n_0+C d a_C$. If this scalar has a pole
of order $m>0$, then the contribution $-2ml$ given by some available index
in Lemma~\ref{lem:pade} absorbs the extra $ml$. If this scalar is
holomorphic, its ordinary derivatives are also holomorphic. Thus the cost
of the remaining columns is at most $C L d a_C+O_*(1)$ (including the last
bounded remainder). When $n_0=0$, only these columns are used. For the
degree $D_L$ of this same system, we obtain
\begin{equation}\label{eq:degree}
                  \liminf_{L\to\infty} D_L/L
                           \ \ge\ n_0/3-C d a_C .
\end{equation}
All the constants on the right hand side are uniform, and by
\eqref{eq:invert} either orientation can be used. The threshold for the
size of the squares may still depend on the curve and the covering.

We sum over the curve atoms $C$ satisfying the following conditions. Given
$C$, a pair of fixed points is almost surely omitted, and at least one end
is irregular. This is precisely the case needed below in treating two high
marks, and only the monomial type occurs in this case. Let $p_{C,d}$ be its
original unconditional mass at absolute degree $d$, so that
$\sum_{d\ge1}p_{C,d}=a_C\beta_C$. On this layer we use a fixed finite list
of polarized tests covering all possible residual ranks and block
partitions. Combining the common height bound and \eqref{eq:degree} with
the normalization of Proposition~\ref{tr:omitted}, we obtain
\[
 \sum_{C,d}p_{C,d}\frac{D_L(C,d)}{L d a_C}\le C_1,\qquad
 \liminf_L\frac{D_L(C,d)}{L d a_C}
                  \ge\frac{B_C^+}{3a_C}-C_2 .
\]
The second bound uses \eqref{eq:n0} and holds separately for each type.
Since $\sum_d p_{C,d}=a_C\beta_C$, Fatou's lemma allows the thresholds to
vary. Applying the bound $O(L)$ to the whole finite list of tests and
absorbing the $C d a_C$ term, we obtain
\begin{equation}\label{eq:tailirr}
                   \sum_{C\ {\rm of\ this\ type}}\beta_C B_C^+
                          <\infty .
\end{equation}
At an irregular end, this summability estimate takes the place of the
residue pairing.

\begin{remark}\label{rem:example}
For the rank one equation $h'=(1+N/s)h$ (where $N\in\Z$), put $h=s^N e^s$
and $B_l=H_l(h;s)/h(s)^l$. In the initial coordinate $h$, this is precisely
the polarized block. It is a polynomial in $1/s$ of degree $l\min(l,|N|)$
with nonzero constant term. In fact, its Taylor entry of order $j$ is
$\sum_{k=0}^j\binom Nk s^{-k}/(j-k)!$. When $|N|\ge l$, use the binomial
coefficient determinant. When $0\le N<l$, the coefficient of $s^{-Nl}$ is
the determinant with entries $1/(l-N+i-j)!$ (entries involving factorials
of negative integers are taken to be zero). Multiplying row $i$ by
$(l-N+i)!$ gives the Vandermonde determinant of falling powers. When
$-l<N<0$, apply Lemma~\ref{lem:pade}(3) with $m=-N$. The complementary
analytic minor has entries $1/(l+i-j)!$ and is also nonzero. Thus, when
$L=16k$ with $k\ge |N|$ positive, the coordinates $B_k^{16}$ and $B_{4k}$
have the same weight $L^2/16$, while their quotient has pole order $12k|N|$
at zero. The degree of the projection to these two coordinates alone is at
least $3L|N|/4$. We see from this that even if the singularity at infinity
is irregular, a linear bound in the number of columns can still detect the
exponent at zero.
\end{remark}

\section{Selecting the finite boundary}\label{sec:choose}

We must choose a finite boundary so that its cost on the remaining branches
is arbitrarily small. Even if the weighted degrees are summable, direct
estimation by pairwise products of degrees may fail. To give a numerical
example, put $a_n=2^n$ and $\beta_n=4^{-n}$ for $n\ge1$. Then
$\sum_n\beta_na_n=1$, but the estimate involves the product
\[
 \left(\sum_{k\le N}a_k\right)
 \left(\sum_{n>N}\beta_na_n\right)\longrightarrow2 .
\]
The geometry gives a better bound. Along an unchosen branch, we need only
use one chosen branch passing through the last common blowup center to
trace the whole path, and the estimate involves only the maximum order of
contact. Within each nonterminal layer, the differential equation will
force contacts exceeding a local threshold to occur at omitted points.

For two branches passing through the same point, let $q(H_u,C_v)$ be the
order of agreement of the Puiseux expansions measured in the primitive
parameter of the \emph{first} branch. Given primitive parametrizations
$\phi,\psi$, it is the supremum over all Puiseux series $\sigma$ of
positive order of the minimum of the orders of the coordinates of
$\phi(v)-\psi(\sigma(v))$. In the chosen local coordinates, write the first
branch as $t=x-x(p)=v^\mu$ and $y=h(t)$. Then $q=\mu z$, where $z$ is the
largest possible exponent at which a difference first occurs in the
expansions in $t$. In fact, if the order of agreement is greater than
$\mu$, one can make $t$ agree exactly by multiplying the other parameter by
$1+O(v^{q-\mu})$. Since the order of the other coordinate is at least the
order of $t$, this does not lower the order of agreement. The formula also
holds in the minimal case.

\paragraph{From blowups to one contact.}

For two distinct branches, let $m_j,n_j$ be their multiplicities at the
successive common centers and $q_j$ the maximum order of agreement there
measured in the parameter of the first branch. An analytic change of
coordinates preserves this order, since on Puiseux series both the change
and its inverse preserve agreement to each order. If there is a next common
center, write the blowup as $(u,v)\mapsto(u,uv)$, where we choose a general
$u$ downstairs and center $v$ at this common center. Upstairs, the orders
of $u$ are $m_j,n_j$. If $m_j/m_{j+1}=n_j/n_{j+1}$, then
\[
                        q_j\ge q_{j+1}+m_{j+1}.
\]
In fact, after making $u$ agree exactly, the orders of the two $v$ measured
in the parameter of the first branch are both at least $m_{j+1}$. When
$q_{j+1}\le m_j$, this is already sufficient. For an order of agreement
$d>m_j$ upstairs, normalize $u$ on the second branch to a pure power, and
correct the parameter of the second branch used for comparison by
multiplying it by a factor $1+O(t^{d-m_j})$ (here $t$ denotes the primitive
parameter of the first branch). The extra discrepancy in $v$ thus
introduced has order at least $m_{j+1}+d-m_j$, and multiplication by $u$
gives the conclusion.

For any finite path $0,\ldots,k$ consisting of common centers, we claim
that
\begin{equation}\label{eq:path18}
              \sum_{i=0}^k m_i\le 2q_0 .
\end{equation}
As long as the ratios are equal, cancellation term by term gives
$\sum_{i=0}^j m_i\le m_0+q_0-q_j$. If the ratios are equal throughout, the
claim follows from $q_0\ge m_0$. At the first $j$ where the ratios are
unequal, write
\[
       A=m_j,\qquad B=m_{j+1},\qquad B'=A\,n_{j+1}/n_j\ne B .
\]
Making $u$ agree exactly gives $q_j\ge A+\min(B,B')$, so that it remains
only to prove that the sum from $j+1$ to $k$ is bounded above by this last
quantity.

After a mismatch occurs, we can follow the orders in the two coordinates
simultaneously. At the center $j+1$ take $u$ and a general second
coordinate, and multiply all the orders on the second branch by $A/n_j$,
keeping this scaling factor unchanged thereafter. The pairs of orders
$(x,y),(x',y')$ have initial values $(A,B),(A,B')$, and their determinant
is nonzero. If the two branches have a next common center, their tangent
lines must coincide, so that the strict order relations between the two
entries in each of the two pairs of orders are the same (in fact, if the
two entries of one pair are equal, the corresponding tangent line coincides
with neither coordinate axis, and if the two entries of each pair are
equal, the determinant is zero). On blowing up, we subtract the smaller
entry from the larger one in both pairs of orders, which keeps the
determinant unchanged and also preserves the initial inequality
$(x-x')(y-y')\le0$.

We now follow $\Phi=x+\min(y,y')$. If $x>y$, this quantity decreases by
$y$. If $y>x$ and $y\le y'$, the new minimum is at most $y-x$. If $y>x$ and
$y'<y$, then $x'\ge x$, hence the new minimum is at most $y'-x'\le y'-x$.
In all cases, the decrease of $\Phi$ is at least the multiplicity
$\min(x,y)$ of the first branch. At the last center, $\Phi$ is still not
less than this multiplicity, and thus its initial value $A+\min(B,B')$
gives an upper bound for the sum over the whole tail. Adding the sum over
the initial part, we obtain a total sum of at most $m_0+q_0\le2q_0$, which
proves \eqref{eq:path18}.

We now compare one branch with all the selected branches. Let
$Q=\max_{C\in T,v}q(H_u,C_v)$ (the maximum of the empty set is taken to be
zero). The contribution of the relative canonical divisor along $H_u$ is
equal to the sum of the multiplicities at the centers of blowing up on its
path. Since the union of the reduced inverse image of $D$ and all the
exceptional curves always has simple normal crossings, the strict transform
of some selected branch must pass through each such center. A branch
passing through the last center follows the whole path and thus gives the
upper bound $2Q$ for this sum.

For a nonempty path, the endpoint lies on some exceptional component and
hence on the strict transform of at most one selected component. If there
is such a component, continue to blow up at the common centers with this
smooth branch until the two are separated. Factoring out the equation of
the exceptional divisor at each step, we see that the sum of the additional
multiplicities is equal to the order of this branch on $H_u$ at the
endpoint. Thus the sum of the contributions of the canonical divisor and
the strict transform of the selected component is still at most $2Q$ by
\eqref{eq:path18}. For an empty path, there are at most two selected
components, each smooth and of order at most $Q$.

The reduced exceptional part over the original point is bounded above by
the total pullback of the first exceptional divisor there, hence its
contribution, if present, is at most $m_0\le Q$. The strict transforms of
the components of $D$ cancel in the upper bound. At a point of $D$, the
pullback of $D$ also covers every exceptional component over this point.
Thus
\begin{equation}\label{eq:branch}
  0\le w_T(u)\le j_T(u)\le
                  (3-\one_{\{e(u)\in D\}})Q .
\end{equation}

\begin{remark}
Take $H=(s^m,s^{3m+1})$ and take as the only selected branch
$C=(t^n,t^{n+1})$ (where $n\ge2$). Then $Q=m(1+1/n)$. After the first
blowing up, in the coordinates $(x,y/x)$, the selected branch is $(t^n,t)$
and is tangent to the exceptional divisor. After the second blowing up, the
point of $H$ in the coordinates $(x,y/x^2)$ lies only on the new
exceptional component. The multiplicities at the two centers are both $m$,
and the final exceptional order is $m$. Thus we have $j=3m$, $w=3m-1$ when
$D$ is empty, and $j=w=2m$ when $D=(x=0)$. Letting both integers tend to
infinity proves that the bounds for $j$ and $w$ in the local comparison are
both optimal, independently of any area law.
\end{remark}

\subsection{A threshold shared by both branches}

Within each nonterminal layer we need a contact threshold beyond which
two branches have the same initial polynomial and the exponent at which
they first differ is a rational root. The thresholds of the two branches
must then also be the same.

For \eqref{eq:lower} linearized along a branch, put
\[
 \begin{gathered}
 \mathcal L_h=\sum_{j=0}^r A_j(t)(\Theta)_j,\quad
     A_j=t^{-j}P_{y_j}|_h,\quad\Theta=t\,d/dt,\\
 I_h(s)=\sum_j [t^\ell] A_j(t)\,(s)_j,\quad
       \ell=\min_j\ord_t A_j .
 \end{gathered}
\]
Here the parentheses denote falling factorials. The initial polynomial
is nonzero. Write $S_h=\{z\in\Q:I_h(z)=0\}$ and
$R_h=\max(\{0\}\cup\{|z|:z\in S_h\})$, where neither the positive nor the
negative sign can be neglected. Changing the choice of determination of the
branch only multiplies the whole initial polynomial by a nonzero scalar,
hence these data are intrinsic to the branch. For each branch, take
\begin{equation}\label{eq:threshold}
                   L_h=C_0\left(1+\sum_G|\ord_t G(h)|\right)
\end{equation}
where the sum runs over a fixed finite list of jet polynomials, none of
which vanishes identically on any curve in the layer $\mathcal C_i$.
The list contains the partial derivative of $P$ with respect to the last
variable, the separator $G_i$ from \eqref{eq:separator}, and the numerators
and denominators needed
to estimate the bad-locus divisor in Lemma~\ref{lem:visit}. For the latter,
use homogeneous jet coordinates and the defining hypersurface. Its order is
equal to the order of the numerator after evaluation minus the product of
the degree of the hypersurface and the common order of the coordinates.
Only one nonzero coordinate and a fixed bound on the pole orders are
needed. Taking an embedding with one affine coordinate equal to one, we see
that, measured in $t$ units, the common order of the coordinates lies
between a fixed negative lower bound and zero. By construction, the
numerator of the hypersurface equation is generically nonzero on each
curve in $\mathcal C_i$. Taking $\tau_H(u)$ to be the sum of the absolute
values of the orders of the functions in the list in the primitive
parameter plus the multiplicity of $F_*$, we obtain
\[
 \mu L_h\le C(\mu+\tau_H(u)),\qquad
              \sum_{u}\tau_H(u)\le C a_H
\]
by the degree estimate for rational functions at the end of that lemma. At
the branch points under consideration, the pole order of $y_j$ is at most
$j-1$ for $j\ge1$ in $t$ units, and the remaining coordinates of the
surface are analytic functions of $x,y$. Replacing $h$ by a branch first
differing from it at the exponent $z$ changes each polynomial in the list
by a term of order at least $z-C$. Thus, when $C_0$ is sufficiently large,
agreement to an order exceeding $L_h$ suffices to keep all the orders in
the list, the threshold and the whole initial polynomial unchanged, since
$\ell$ is bounded above by the order of the term coming from $P_{y_r}$. By
\eqref{eq:separator}, this excludes all subsequent layers, including
$\mathcal C_{\rm b}$.

Suppose now that the two branches lie in the same layer and that their
Puiseux expansions first differ at an exponent $z>L_h$. Subtract the two
equations. The terms of degree at least two in the difference of the
branches have order $\ge2z-C>z+\ell$. Comparing the coefficients of the
terms of degree $z+\ell$, we get $I_h(z)=0$. The same argument applies
to two distinct conjugate expansions of a branch when $z>L_h$.

A single visit suffices to exclude roots beyond this threshold. More
precisely, at a visited point we have $R_h\le L_h$ for a sufficiently large
fixed constant $C_0$. In the meromorphic system of the first variation, let
$e_0$ be the scalar row with $h$ as the variation, and take the cyclic
lattice generated by $e_0,\nabla_\Theta e_0,\ldots,\nabla_\Theta^{r-1}e_0$.
On the chart cover, take the dual lattice of the regular normal quotient
lattice. By Lemma~\ref{lem:visit}, this lattice is stable under the
logarithmic connection at a visited zero, while at an ordinary point the
connection itself is regular. By the argument of Section~\ref{sec:source},
the coefficients of the cyclic relation are all integral. In fact, the
module spanned by all the iterates is contained in the lattice obtained by
increasing the allowed pole order of the stable lattice by a fixed amount,
and hence is finitely generated. Its reduction is cyclic, so by Nakayama's
lemma the first $r$ iterates generate this module. Thus $\ell=\ord_t A_r$,
and the residue polynomial corresponding to $\Theta$ after a suitable
normalization is exactly $I_h$. In the local parameter $s$ of the chart we
have $\Theta=(e\mu)^{-1}s\partial_s$. The change from the frame $\nu_j$ to
the cyclic lattice is a triangular transformation with constant
coefficients applied to $t^j\nu_j$. From this and the rational comparison
in that lemma, we see that its distance in terms of orders from the regular
lattice on the chart is at most $C e(\mu+\ord_u F_*)$. Filtering the
reduction by intersections with the successive powers of the latter
lattice, we see that the residue eigenvalues are taken from the original
bounded list by first shifting the values in the list by integers of
absolute value at most the above distance and then dividing by $e\mu$. More
concretely, the resulting upper bound is $C(1+\ord_u F_*/\mu)$, which can
be absorbed by $L_h$ by the preceding formula for homogeneous orders. This
comparison uses the stable lattice on the chart and does not require taking
a horizontal basis on the primitive parameter disc. At a regular singular
point of the scalar equation, whether the point is visited or omitted, the
same computation identifies $I_h$ with the residue polynomial.

On the countable intersection lists, we call a mark high if $R_h>L_h$.
Almost surely, each high mark is unvisited on the curve to which it
belongs. By the finiteness of the number of layers and the result of
Section~\ref{sec:visited} concerning the whole domain, this holds
simultaneously for all marks. By lifting and Picard's theorem, a
nonconstant map from the plane or the once-punctured plane to an elliptic
curve omits no point. If the normalization is a rational curve, at most two
points are omitted. Thus there are at most two high marks.

If there are two high marks, the result of Section~\ref{sec:ends} almost
surely applies. If either end is an irregular singular point, the orders of
contact beyond the threshold with other solutions of the same equation
$P=0$ in the same layer, measured in the primitive parameter, are bounded
above by $B_H^+$, and this upper bound is summable with weights $\beta_H$
by \eqref{eq:tailirr}.

\subsection{The regular pair and rational denominators}

Two comparisons are needed. For different curves in the same layer, high
contact does not necessarily imply equality of the multiplicities $\mu$,
and thus even if the initial polynomials are the same, $\mu R_h$ may be
different. Clearing the denominators will give a common value $W_h$. For
the two regular ends of a \emph{single} curve, we compare $\mu R_h$ itself
directly, since the additional denominator factors are the same.

For a high mark, let $E_h$ consist of all the Puiseux exponents with
nonzero coefficients up to and including $L_h$. The denominator is taken to
be the positive denominator of a fraction in lowest terms, and the least
common multiple of the empty set is taken to be one. Put
\[
 D_h=\operatorname{lcm}_{z\in S_h\cup E_h}\operatorname{den}(z),
 \qquad W_h=D_hR_h .
\]
In the same layer, if two branches agree to an order exceeding $L_h$, their
data $S_h,E_h,R_h,W_h$ are exactly the same. We have
\begin{equation}\label{eq:tors}
 D_h=\operatorname{lcm}\big(\mu,\{\operatorname{den}(z):z\in S_h\}\big)
    =\mu n_h,\qquad
 n_h=\operatorname{lcm}_{z\in S_h}\operatorname{den}(\mu z).
\end{equation}
In fact, if $\mu\nmid D_h$, by primitivity the transformation
$v\mapsto\exp(2\pi iD_h/\mu)v$ gives a different conjugate branch. This
transformation keeps the truncation unchanged, hence the exponent at which
the two first differ must be a rational root of the initial polynomial. Its
denominator would then have to divide $D_h$, whereas the transformation
acts nontrivially on this term. On the other hand, the denominators of all
the exponents in $E_h$ divide $\mu$. This proves the first equality, and
the second equality follows by taking the valuations at each prime. Thus,
when the order of contact exceeds the threshold within the same layer, we
have $q\le\mu R_h\le W_h$.

\begin{remark}
For a local check, write $c=m/n>0$ in lowest terms and consider the
equation $t(\Theta-1)^2y-y(\Theta-1)y=0$. The branches $ct$ and
$ct(1+t^c)/(1-t^c)$ are both solutions of this equation, since $u=y/t$
satisfies $\Theta^2u=u\Theta u$. They first differ at the exponent $1+c$,
with respective multiplicities $1,n$. Both initial polynomials have roots
$1,1+c$. If the truncation is made at an order below $1+c$, the values of
$\mu R_h$ may be different, but the values of $W_h=n(1+c)$ are the same.
This checks only the local denominator rule.
\end{remark}

Now suppose that the two high marks on a curve are both regular singular
points. At every other point, take the horizontal lattice in the row vector
bundle on the normalization. As proved in Section~\ref{sec:ends}, each such
point is visited with multiplicity one, hence this lattice exists. At the
two ends take the above cyclic lattices. This gives a vector bundle
$\mathcal E$ on $\PP^1$ equipped with a connection having logarithmic poles
only at these two ends. Its residue spectra are $\{\mu_i z:I_i(z)=0\}$,
since $v\partial_v=\mu_i\Theta$. With respect to the rational frame
$\nu_j$, a divisor of degree $O(a_H)$ gives an upper bound for the
distances of the lattices, as follows in the interior from
Lemma~\ref{lem:visit} and at the two ends from the triangular
transformation via $t^j$. Thus, by means of the two inclusions given by the
corresponding direct sums of positive and negative line bundles, we see
that each splitting degree $d_j$ satisfies $|d_j|\le C a_H$.

Take the split logarithmic connection with residues $0,-d_j$ on each
summand. The difference between it and the given connection is a global
endomorphism multiplied by $dw/w$. When the summands are arranged in
decreasing order of degrees, this endomorphism is block upper triangular,
and the diagonal blocks corresponding to summands of the same degree are
constant matrices (in fact, the matrix entry from degree $d_j$ to degree
$d_i$ is a section of $\OO(d_i-d_j)$). Thus, on a diagonal block of degree
$d$, the two residues are respectively $B$ and $-d\,\mathrm{Id}-B$. The
elements of the two spectra can be paired so that the sum of each pair is
$-d_j$, from which we obtain
\begin{equation}\label{eq:pair}
                  n_0=n_\infty,\qquad
       |\mu_0 R_0-\mu_\infty R_\infty|\le C a_H .
\end{equation}
In fact, $\lambda\mapsto-d_j-\lambda$ preserves rationality and the
denominator in lowest terms, and changes the absolute value by at most
$|d_j|$. These properties hold for each pair of matched elements.

\subsection{Finite selection}

For each $H$, fix beforehand the countable set $U_H$ of places over its
intersection points with the other labels. Denote by $q_C(H,u)$ the maximum
obtained by comparison with the branches of $C$ at the image point of $u$
(taken to be zero if there are no such branches). For any fixed $C\ne H$,
we have
\begin{equation}\label{eq:fixedcost}
                \sum_{u\in U_H}q_C(H,u)\le a_C a_H .
\end{equation}
In fact, take a point on $H$ not belonging to $C$, take two hyperplanes
passing through this point and having no common zero on $C$, and then take
a third hyperplane not passing through this point. They define on $C$ a
plane projection whose image does not pass through the image of the chosen
point. By the degree formula, there is an equation of degree at most $a_C$
vanishing on the projected curve but not at this image point (for a
constant map it suffices to take a line). Its homogeneous pullback is not
identically zero on $H$ and has order at least $q_C(H,u)$, since a local
equation vanishing on the branch used for comparison preserves the order of
agreement. This proves the upper bound for the sum and holds also for
singular branches.

For the curves with high marks, choose a cutoff value of $\log W_H$. At
first we include all curves not exceeding this cutoff value, as well as all
curves without high marks. Within the same layer, a curve not included can
have high order contact with a chosen curve only when the cutoff value
separates its two ends. For a regular pair, the length of the interval
formed by such cutoff values is equal to the logarithm of the ratio of the
two values, and the residue comparison \eqref{eq:pair} controls the
integral of the extra cost over this interval. Only after fixing the cutoff
value do we take a finite subset from them.

\begin{proposition}\label{prop:finite18}
For any prescribed finite subset of $\Rset$ and any $\epsilon>0$, there
exists a finite set $T$ containing this subset such that
\begin{equation}\label{eq:finite18}
 \sum_{H\notin T}\beta_H\left(
 |b_D(H)|+\sum_{u\in U_H}\gamma_H(u)
                \max_{C\in T}q_C(H,u)\right)<\epsilon .
\end{equation}
Here the outer sum runs over $\Rset\setminus T$.
\end{proposition}

\begin{proof}
We treat the nonterminal layers one by one in the order of
\eqref{eq:separator}. Fix the finitely many curves chosen in the preceding
layers and denote their total degree by $K$. Except for the high order
contacts within the present layer, the costs have the following summable
upper bound
\[
 E_H=\beta_H\left((K+C_D)a_H+
            \sum_{u\in U_H}\gamma_H(u)\mu_u L_u\right).
\]
In fact, since the genus is at most one and the degrees are fixed, we have
$|b_D(H)|\le C_D a_H$. The cost of the previously chosen curves before
weighting is at most $K a_H$ by \eqref{eq:fixedcost}. For the last term,
use $\mu_u L_u\le C(\mu_u+\tau_H(u))$, $\sum_u\tau_H(u)\le C a_H$ and
$\sum_u(\mu_u-1)\le2a_H+2g_H-2$ (the last inequality follows by applying
the Riemann--Hurwitz formula to a general base point free pencil on the
normalization, since each local degree is at least the multiplicity of the
corresponding branch). Use $\gamma_H(u)\le1$ for the terms involving
$\tau_H(u)$ and $\mu_u-1$, and the last bound in \eqref{eq:budgetlaw} for
the constant term. This covers all comparisons with the subsequent layers
and the low order contacts within the present layer.

Put $W_H=\max W_u$, where the maximum is taken over the high marks of $H$
(taken to be zero if there are no high marks). For the time being we
include the countable family $U(\theta)$ of all $H$ in this layer
satisfying $W_H\le e^\theta$. For comparisons within this layer, take the
supremum over $C\in U(\theta)$ (the supremum of the empty set is defined to
be zero). If on some excluded curve this supremum exceeds $\mu_u L_u$ at
$u$, then the value obtained in some actual comparison must exceed this
bound. The other member paired with it has the same $W_u$, hence
\[
                       W_u\le e^\theta<W_H .
\]
Thus one high mark accounts for this contact and the other accounts for the
exclusion of this curve. For the irregular case, we need a bound
independent of $\theta$. Put $I_H=2\beta_H B_H^+$ when $H$ has two high
marks and at least one of them is irregular, and otherwise put $I_H=0$. In
the irregular case, by the initial-root test, the extra cost is at most
$I_H$, since a root $z$ becomes $\mu_u z$ in primitive units. The $I_H$ are
summable by \eqref{eq:tailirr}.

For a regular pair, put $A_u=\mu_uR_u$. The remaining extra cost is bounded
by the following nonnegative function
\[
 F(\theta)=\sum_{H,u}\beta_H\gamma_H(u)A_u\,
      \one_{\{\log W_u\le\theta<\log W_H\}},
\]
where the sum is taken only over regular pairs and their two high marks. To
each curve there corresponds at most one nonempty interval. Denote the
larger end by $u'$. Then $W_H/W_u=A_{u'}/A_u$ by \eqref{eq:pair}. By
Tonelli's theorem we get
\begin{equation}\label{eq:tonelli18}
 \int_0^\infty F(\theta)\,d\theta
 \le\sum_{H:\,A_u<A_{u'}}\beta_H A_u\log(A_{u'}/A_u)
 \le\sum_{H:\,A_u<A_{u'}}\beta_H(A_{u'}-A_u)
 \le C\sum_H\beta_H a_H<\infty .
\end{equation}
Choose $s$ sufficiently large so that $U(s)$ contains the prescribed labels
of this layer and the sum of $E_H+I_H$ outside $U(s)$ is small, and then
take $\theta\ge s$ so that $F(\theta)$ is small. Here only the contribution
of regular pairs needs to be integrated.

After fixing this $\theta$, reduce $U(\theta)$ to a finite subset $T_i$,
retaining the prescribed labels. The comparisons involving the originally
excluded curves can only decrease. For a newly excluded curve, the cost of
each high order contact within the layer before weighting is at most
$W_H\le e^\theta$, and there are at most two such places. Thus the
additional cost is at most
\begin{equation}\label{eq:truncate18}
        \sum_{H\in U(\theta)\setminus T_i}
                         (E_H+2e^\theta\beta_H).
\end{equation}
Since $a_H\ge1$, this tail sum can be arbitrarily small. The bound for low
order contacts already covers all subsequent choices.

In the terminal family, all curves have degree at most $b$. At each place
the maximum cost over comparisons within this family is at most $b^2$ by
\eqref{eq:fixedcost}. The summable majorant in this case is
$\beta_H((K+C_D)a_H+b^2\sum_u\gamma_H(u))$. Choosing a finite subset so
that the remaining tail sum is sufficiently small and distributing the
allowable error among these finitely many steps, we obtain
\eqref{eq:finite18}.
\end{proof}

\begin{proof}[Proof of Theorem~\ref{thm:target}]
Apply Proposition~\ref{prop:finite18} to the original distribution (taking
$\epsilon<\eta/3$), and only at this time resolve the chosen boundary. By
Proposition~\ref{prop:dense}, for the lifted distribution we have
$G_T\le0$.

Combining \eqref{eq:add}, \eqref{eq:branch} and \eqref{eq:finite18}, we get
\[
 \eta\le
 \sum_{H\notin T}\beta_H\left(
 |b_D(H)|+3\sum_{u\in U_H}\gamma_H(u)\max_{C\in T}q_C(H,u)
 \right)<3\epsilon.
\]
This contradicts the choice of $\epsilon$.

\end{proof}

\part{Algebraically degenerate curves and the exceptional set}
\section{The contribution of a fixed image}\label{eps:intro}

Theorem~\ref{thm:target} treats the case of dense image. Each remaining
nonconstant entire curve whose image is not contained in $D$ factors
through the normalization of an integral algebraic curve of genus at most
one. We shall first determine the optimal coefficient when the image curve
is fixed, and then, in order to obtain a common exceptional set, prove that
for any given positive threshold only finitely many curves need a
coefficient higher than this threshold.

\subsection{The optimal correction}

Write $L=K_X+D$ and keep the metrics and the lower limit of the radius of
integration in Section~\ref{sec:claim}. Changing the smooth metrics causes
a change of $O(1)$ in the characteristic, which may have an effect in the
case of equality in \eqref{eps:analytic}.

For a fixed integral algebraic curve $C\not\subset D$, use $\nu:E\to X$ to
denote $\nu_C:\widetilde C\to X$ and put
\[
 \begin{gathered}
 a_C=A\cdot C,\qquad d_C=L\cdot C,\qquad g_C=g(E),\\
 S_C=(\nu^{-1}D)_{\rm red},\quad q_C=\#S_C,\quad
 \delta_C=\max(0,2g_C-2+q_C).
 \end{gathered}
\]
Measured in units of $T_A/a_C$, the inequality on the surface requires
$d_C$, while the second main theorem on $E$ guarantees $\delta_C$ to
leading order. Taking the maximum with zero improves the lower bound for
rational curves with fewer than two marks. Dividing the positive part of
the shortfall by $a_C$, we get the correction term
\[
                 \lambda_C=\frac{\max(0,d_C-\delta_C)}{a_C}.
\]
In both genera, the lower bound for the count is attained to leading order.

\begin{proposition}[Optimal correction on a fixed image]\label{eps:sharp}
Suppose $g_C\le1$. For all nonconstant entire maps into $C$, $\lambda_C$ is
the smallest common nonnegative coefficient of $T_A$ on the right hand side
of \eqref{eps:prescribed}. It is also the smallest such coefficient in
\eqref{eps:analytic} when an additional $o(T_A)$ is allowed.
\end{proposition}

\begin{proof}
Lift the map by the normality of the source, write $f=\nu h$ and put
$\tau(r)=T_A(f,r)/a_C$. For every line bundle $M$ on $E$, we have
$T_M(h,r)=(\deg M)\tau(r)+O(1)$. In fact, the difference of two curvature
forms of equal mass on a compact curve is precisely the form obtained by
applying $\ddc$ to some bounded smooth function, hence
$T_L(f,r)=d_C\tau(r)+O(1)$ and $\Nbar_D(f,r)=\Nbar_{S_C}(h,r)$.

The derivative of $h$ is a meromorphic section of $h^*T_E(-S_C)$ with a
simple pole at each visit to a mark and no other poles. The residue of the
logarithmic derivative there is exactly the local degree. With a smooth
metric, the mean of the positive part of the logarithm of the norm of this
section is
\[
 O_h\big(1+\log r+\log(1/s)+\log(1+T_A(f,r+s))\big),
 \qquad 0<s\le1,\quad r\ge2 .
\]
In fact, cover $E$ by finitely many small coordinate neighborhoods with
rational local parameters. At a mark, take the logarithmic derivative of a
parameter vanishing there. Away from the marks, translate the parameter so
that it becomes a bounded invertible function on a smaller coordinate
neighborhood. In both cases apply the two-radius logarithmic derivative
estimate proved in deriving \eqref{ct:two} (taking $j=1$). The
characteristics of these rational functions are $O_h(1+T_A)$. Applying
Jensen's formula and dropping the counting term for zeros, we get
\[
      (2g_C-2+q_C)\tau(r_i)
              \le\Nbar_D(f,r_i)+o(H_i).
\]
By the nonnegativity of the count, the coefficient on the left hand side
can be replaced by $\delta_C$. Further, since
$d_C\le\delta_C+\lambda_C a_C$, we obtain \eqref{eps:prescribed} with
$\lambda_C$ in place of $\varepsilon$.

If $T_A/\log r\to\infty$, then the dyadic subdivision argument used in
proving \eqref{eq:smt-outside} shows that outside a set of finite length we
have $T_A(f,r+1/T_A(f,r))\le2T_A(f,r)$. Taking $s=1/T_A(f,r)$ gives the
error $o(T_A)$.

Otherwise, take on $E$ a positive form of mass one, whose characteristic is
$\tau+O(1)$. The increasing area function must be bounded, for otherwise
the characteristic would grow faster than logarithmically. By the removable
singularity theorem for maps of finite area, $h$ extends across infinity to
$\PP^1$. Thus $E=\PP^1$ and $h$ is a rational map of degree $k\ge1$. By the
Riemann--Hurwitz formula, the number of distinct finite preimages of $S_C$
is at least $kq_C-(2k-2)-1$ and is nonnegative, hence is at least
$k\delta_C$. In this case $\tau=k\log r+O(1)$ and each finite preimage
contributes $\log r+O(1)$.

To prove optimality in the case of rational normalization, follow the
exponential map by a projective transformation so that the two omitted
points contain as many marks as possible. Then $\tau=r/\pi+O(1)$ and
$\Nbar_D=\delta_C\tau+O(\log r)$. On an elliptic curve take the covering
$\C\to\C/\Lambda$, where $\Lambda$ has covolume one. Counting the points of
a translate of the lattice shows that each marked value contributes
$\pi r^2/2+O(r+\log r)$, while the flat area form gives
$\tau=\pi r^2/2+O(1)$. Both examples satisfy the prescribed growth
conditions at arbitrarily large radii (with outer radius increment
$\epsilon_i=1$ and $H_i=T_A(f,r_i)$), thus excluding all smaller
nonnegative coefficients.
\end{proof}

\subsection{The exceptional set}

For $\theta>0$, put
\[
  \mathcal B_\theta=
  \{C\not\subset D:\ C\text{ integral},\ g_C\le1,\ \lambda_C>\theta\}.
\]
By $\delta_C\ge2g_C-2+q_C$, each curve in $\mathcal B_\theta$ violates
\eqref{eps:geom-bound}. The converse can fail only when the normalization
is rational and there are fewer than two marks. When
$\theta=\varepsilon/2$, either of the two sets suffices for
Theorem~\ref{eps:main}, and we use the smaller one.

We first assume that Theorem~\ref{eps:geom} holds. The proof of finiteness
begins with Lemma~\ref{eps:bounded} and ends in \S\ref{eps:selection}. This
proof uses the dense case, Theorem~\ref{thm:target}, independently of
Theorem~\ref{eps:main}.

\begin{proof}[Deduction of Theorem~\ref{eps:main} from Theorem~\ref{eps:geom}]
Take
\[
             Z_\varepsilon=D\cup
                   \bigcup_{C\in\mathcal B_{\varepsilon/2}}C .
\]
For curves with dense image, apply \eqref{eq:smt-outside} and
\eqref{eq:target}. Otherwise write $f=\nu h$ as above. The image curve
satisfies $\lambda_C\le\varepsilon/2$, hence Proposition~\ref{eps:sharp}
directly gives \eqref{eps:prescribed}. In \eqref{eps:analytic}, for this
fixed map, the remaining $\varepsilon T_A/2$ absorbs the $o(T_A)$ term.
\end{proof}

When $\lambda_C=\varepsilon$, the bounded error disappears in
\eqref{eps:prescribed}, but may decide whether \eqref{eps:analytic} holds.
In the case where the guaranteed counting term is zero, the deciding factor
is whether a certain curvature form on the normalization is identically
zero.

\begin{proposition}[Which curves have to be removed?]\label{eps:equality}
Fix the smooth metrics and take the lower limit of the radius of
integration to be one. For \eqref{eps:prescribed}, the smallest exceptional
closed subset containing $D$ is
\[
                       D\cup\bigcup_{C\in\mathcal B_\varepsilon}C.
\]
For \eqref{eps:analytic}, it is necessary and sufficient to add to this set
the curves $C\not\subset D$ satisfying $g_C\le1$ and
$\lambda_C=\varepsilon$ and having the following property
\[
 \delta_C>0\quad\text{or}\quad
 \nu^*\big(c_1(L)-\varepsilon c_1(A)\big)\not\equiv0
                         \quad\text{as a smooth form}.
\]
\end{proposition}
\begin{proof}
The dense case follows from \eqref{eq:smt-outside} and \eqref{eq:target}.
For algebraic images, the cases of strict inequality follow from
Proposition~\ref{eps:sharp}, since the margin suffices to absorb $o(T_A)$
when $\lambda_C<\varepsilon$, while equality is allowed in
\eqref{eps:prescribed}.

Suppose $\lambda_C=\varepsilon>0$ and write
$\theta=\nu^*(c_1(L)-\varepsilon c_1(A))$, whose total mass is $\delta_C$.
When $\delta_C=0$ and $\theta=0$, the characteristics cancel exactly. In
all other cases we construct a map which violates \eqref{eps:analytic} at
all sufficiently large radii.

When the genus is zero, let $S_0$ be a pair of points containing as many
marks of $S_C$ as possible. When the genus is one, take $S_0=\varnothing$.
Then $\#(S_C\setminus S_0)=\delta_C$. On $E$ solve the equation
\[
             \ddc U=\theta-\sum_{p\in S_C\setminus S_0}[p].
\]
Since the right hand side has mass zero, there exists a real-valued
potential $U$. At a remaining mark with local parameter $t$, this potential
is the sum of $-\log|t|$ and a smooth function. It is smooth everywhere
else and bounded from below. It is nonconstant, since either there are
still poles or $\theta$ is a nonzero smooth form. Write $m=\inf_E U$ and
take an unramified universal covering $u:\C\to E\setminus S_0$.

We make the mean on the unit circle sufficiently small, so that control on
a semicircle alone suffices to force the means for all sufficiently large
radii to be larger. Choose $a,b\in\C$ whose images avoid the marked points
and satisfy
\[
  m<U(u(a))<\infty,\qquad
  U(u(b))<\tfrac12\big(U(u(a))+m\big).
\]
This is possible since deleting finitely many points does not change the
infimum. As $t\downarrow0$, the maps $h(z)=u(a+(b-a)e^{tz})$ converge
uniformly on the unit circle to $u(b)$. Fix a sufficiently small $t>0$ such
that $M_1(U\circ h)<(U(u(a))+m)/2$, where $M_r$ denotes the mean with
respect to the probability measure on the circle. Since $h$ is unramified
and avoids $S_0$, the pullback of these point masses is precisely the
reduced divisor of visits to $D$. With the chosen lower radius, applying
Jensen's formula to $f=\nu h$ gives
\[
 T_L(f,r)-\varepsilon T_A(f,r)-\Nbar_D(f,r)
      = M_r(U\circ h)-M_1(U\circ h).
\]
On the open left semicircle, $h(re^{i\phi})\to u(a)$ as $r\to\infty$. On
the other semicircle, we only need to use the lower bound. Applying Fatou's
lemma to $U\circ h-m$ gives $\liminf M_r(U\circ h)\ge (U(u(a))+m)/2$. Hence
for all sufficiently large $r$, the difference is strictly positive.

The image of each map violating the inequality is Zariski dense in the
image curve containing it, so every closed exceptional set must contain
this curve. All possible cases of equality lie in the finite set
$\mathcal B_{\varepsilon/2}$.
\end{proof}

\paragraph{Four lines.}
The conic in Huynh's example \cite[Introduction, after (0.0.7)]{HuThesis}
illustrates the distinction in the case of equality. In $\PP^2$ take
$A=\OO(1)$ and let $D$ consist of the three coordinate lines and the line
$X_0-2X_1+X_2=0$. On the conic $C$ parametrized by $[1:t:t^2]$, these four
lines cut out only three distinct points, corresponding respectively to
$t=0,1,\infty$. The linearly nondegenerate curve $f(z)=[1:e^z:e^{2z}]$
avoids the coordinate lines. Substitution into the equation of the fourth
line gives $(e^z-1)^2$, so each visit has multiplicity two. Thus
\[
 \Nbar_D(f,r)=r/\pi+O(1)=\tfrac12 T_A(f,r)+O(1).
\]
Since $a_C=d_C=2$ and $\delta_C=1$, we have $\lambda_C=1/2$. When
$\varepsilon=1/2$, Proposition~\ref{eps:equality} requires us to exclude
$C$ in \eqref{eps:analytic}, while in \eqref{eps:prescribed} we may retain
it.

\paragraph{Necessity of the dependence on the error.}
Take $X=\PP^1\times\PP^1$ and the six fibers over $0,1,\infty$ in the two
directions. Here $L=A=\OO(1,1)$. For $C_n=\{y=x^n\}$ we have
$(a_{C_n},d_{C_n},q_{C_n})=(n+1,n+1,n+2)$, so $\lambda_{C_n}=1/(n+1)$. The
map $(e^z,e^{nz})$ attains precisely this difference in the leading term,
since the full inverse image of the boundary is $(2\pi i/n)\Z$. Any closed
exceptional set valid for all $\varepsilon>0$ would contain each of these
curves and hence the whole surface.

\paragraph{Why the map is fixed in \eqref{eps:prescribed}.}
On the same surface take $b_j=e^{-3j}$ and
\[
        f_j(z)=(x,x+b_jx(x-1)),\qquad x=e^z.
\]
These distinct graph curves satisfy $a_C=d_C=3$, $q_C=5$ and $\lambda_C=0$.
However, on $|z|\le j+1$, the quotient of the second coordinate by $x$ is
$1+O(e^{-2j})$, and the two other roots $1-1/b_j,-1/b_j$ are outside the
range of the $x$-coordinate. Hence for $j$ sufficiently large and
$2\le r\le j+1$,
\[
  T_L(f_j,r)=T_A(f_j,r)=2r/\pi+O(1),\qquad
  \Nbar_D(f_j,r)=r/\pi+O(\log r)
\]
with uniform constants for product metrics. In counting, we count $x=1$
only once. At $r_j=H_j=j$ and $\epsilon_j=1$, this contradicts the version
of \eqref{eps:prescribed} allowing the map to vary in the case
$\varepsilon<1/2$. Any fixed proper closed subset contains at most finitely
many of the graph curves. Letting $j$ be arbitrarily large relative to $r$
also rules out the possibility of a common exceptional set of radii with a
common initial radius in \eqref{eps:analytic}.

\subsection{Reduction to unbounded degree}

In the case of bounded degree, infinitely many exceptions would give a
moving family of curves with the same numerical data. As in
Proposition~\ref{ar:sweep}, the deformation of this family gives a nonzero
section of the logarithmic normal bundle. Taking degrees then gives the
desired inequality even with zero error.

\begin{lemma}\label{eps:bounded}
For each fixed $B>0$, there are only finitely many integral algebraic
curves $C\not\subset D$ satisfying $a_C\le B$ and $d_C>2g_C-2+q_C$.
\end{lemma}
\begin{proof}
Replace $A$ by some very ample power of it. Curves of bounded degree lie in
a finite union of Hilbert schemes of finite type. In fact, the arithmetic
genera of these curves are nonnegative, and a general birational projection
to the plane gives an upper bound for the arithmetic genus.

Stratify the integral algebraic curves not contained in $D$ so that
$d_C,g_C,q_C$ are constant on each stratum. Over an open subset of each
irreducible parameter space, extend the smooth normalization of the generic
curve and its finite birational map to a family. In characteristic zero, we
may further shrink this open subset so that the reduced inverse image of
the boundary is finite \'etale over the base and has the same support as
the full inverse image. In the resulting smooth proper family, the degrees
of line bundles are locally constant. Noetherian induction on the closed
complement gives a finite stratification.

On a positive-dimensional stratum, the distinct curves sweep out $X$. By
generic smoothness, there is a parameter direction in which the general
curve moves transversely at its generic point. This direction gives a
nonzero section of the quotient bundle of $\nu^*T_X(-\log D)$ by the
saturation of the image of $T_E(-S_C)$.

In fact, \'etale locally on the base, the marked points give pairwise
disjoint sections. Locally lift this parameter direction so that it is
tangent to these sections. Each pulled-back boundary equation is a unit
times a fixed power of a local equation of some section, so its logarithmic
derivative is regular. The difference of two lifts is a vertical
logarithmic vector and is zero in the quotient bundle. If $R_C$ is the zero
divisor of the logarithmic differential and $Q_C$ is the quotient line
bundle, then taking determinants gives
\[
 d_C=2g_C-2+q_C-\deg R_C-\deg Q_C\le 2g_C-2+q_C .
\]
See \eqref{ar:det} and the proof of Proposition~\ref{ar:sweep}. Since the
numerical data are constant on the stratum, only zero-dimensional strata
can give exceptions.
\end{proof}

Now suppose that Theorem~\ref{eps:geom} fails for some $\theta>0$. By
Lemma~\ref{eps:bounded}, we may choose curves $C_i$ of genus at most one
such that $a_i=A\cdot C_i\to\infty$ and
\[
 d_i-(2g_{C_i}-2+q_i)>\theta a_i,\qquad
 d_i=(K_X+D)\cdot C_i,\quad q_i=\#\nu_{C_i}^{-1}D .
\]
By ampleness we have $0\le q_i\le D\cdot C_i$ and $|d_i|+q_i=O(a_i)$. Since
$-2\le2g(E_i)-2\le0$ (where $E_i=\widetilde C_i$), we may take a
subsequence such that $(d_i-q_i)/a_i\to\eta\ge\theta>0$.

After division by the degree, the genus term disappears. The next four
sections will rule out the case where this limiting excess is positive. We
may replace $A$ by some very ample power of it, multiplying $\theta$ and
$\eta$ by the same positive factor at the same time.

\section{A common equation for curves of unbounded degree}\label{epsind:section}

Each curve satisfies equations of its own. To compare the contacts between
different limiting curves, we need a common differential equation after
passing to a subsequence. In this step, the genus is allowed to grow
sublinearly. For integral algebraic curves $C_i\not\subset D$ and their
normalizations
$\nu_i:E_i\to X$, write
\[
 a_i=A\cdot C_i,\quad d_i=(K_X+D)\cdot C_i,\quad
 D_i=(\nu_i^{-1}D)_{\rm red},\quad q_i=\#D_i .
\]
Suppose that
\begin{equation}\label{epsind:bad}
 a_i\longrightarrow\infty,\qquad g(E_i)=o(a_i),\qquad
 \eta=\lim_i(d_i-q_i)/a_i>0 .
\end{equation}
From Section~\ref{epstime:sec} onwards, we require $g(E_i)\le1$.

Choose $x,y$ as a separating transcendence basis of $\C(X)/\C$. On $E_i$
put $y_{0,i}=\nu_i^*y$ and $y_{j+1,i}=dy_{j,i}/d(\nu_i^*x)$. The function
$\nu_i^*x$ is nonconstant for all sufficiently large $i$, since the degrees
of the components of the fibers of a fixed rational function are bounded,
as is seen by clearing denominators in a fixed linear system.

We take a subsequence on which each fixed differential relation either
eventually holds or eventually fails (the starting index may depend on the
relation). The identities which persist define a common differential field.
The product formula on the compact normalizations takes the place of
Jensen's formula in \S\ref{ct:section}.

\begin{proposition}\label{epsind:reduction}
After passing to a subsequence, the first common equation among the slopes
of various orders has finite order $m\ge2$. The graph curves up to order
$m$ lie in an irreducible projective variety $Z_0\subset X\times(\PP^1)^m$
dominating $X$, and for any fixed proper closed subset of $Z_0$, the curves
are eventually all not contained in it. Its coordinates
$y_1,\ldots,y_{m-1}$ are algebraically independent over $\C(X)$, while
$y_m$ is algebraic over the field generated by them. Thus $\dim Z_0=m+1$.
The rational derivation given by $\delta x=1$ and $\delta y_j=y_{j+1}$ for
$0\le j<m$ defines a line field tangent to these graph curves, on which all
higher order slopes are determined by rational expressions.
\end{proposition}

\subsection{Stabilizing equations}

Choose a rational vector field $v_i$ on $E_i$ with few zeros and poles
relative to the degree. In genus zero, take $t\,d/dt$ in a rational
coordinate whose zero and pole both avoid $D_i$. In genus one, take the
vector field induced by $d/dz$ on the universal cover, where the lattice
has covolume one. In higher genus, take the vector field dual to a nonzero
holomorphic differential. The sum of the degrees of the zero and pole
divisors is at most $2+2g(E_i)=o(a_i)$.

Choose a countable algebraically closed subfield $k\subset\C$ over which
all the data can be defined, including the normalizations, vector fields,
coordinates and finitely many coordinate charts of the logarithmic
cotangent bundle. Only countably many coefficients are needed.

Take a finite tuple $u$ generating $k(X)$ over $k$ and containing $x,y$.
Evaluate the corresponding differential polynomials over $k$ by pulling
back $u$ to $E_i$ and differentiating along $v_i$. On a diagonal
subsequence, each polynomial is either eventually zero or eventually
nonzero as a rational function. The identities which eventually hold form a
differential ideal. It is prime since the product of two polynomials
outside this ideal is nonzero on a common tail. The fraction field $F$ of
the quotient ring carries a derivation $\partial$ and a filtration
\[
 F_j=k(u,\partial u,\ldots,\partial^ju),\qquad
 F_0=k(X),\qquad F=\bigcup_jF_j .
\]
In fact, every proper closed subset of $X$ contains at most finitely many
$C_i$. Each $h\in F^\times$ has a representative $h_i\in k(E_i)^\times$ for
all sufficiently large $i$, unique up to eventual equality. For any fixed
finite sequence of field operations and differentiations, evaluation
commutes with these operations on a common tail.

The same subsequence works also over $\C$. For a fixed polynomial with
complex coefficients, choose a $k$-basis of the space spanned by its
coefficients and write the polynomial as a linear combination of these
basis elements with coefficients which are polynomials over $k$. By
geometric integrality, these basis elements remain linearly independent
over each $k(E_i)$ in $\C(E_i)$. Thus it suffices to check the simultaneous
vanishing of finitely many polynomials over $k$. Clearing denominators
gives the same conclusion for rational expressions.

In $F$, we always take differentials relative to $k$. If $\partial h=0$ for
$h\in F^\times$, then for all sufficiently large indices, $h_i$ is constant
on $E_i$. Its value may vary with the curve, but its local order at every
point is zero.

Put $y_0=y$ and $y_{j+1}=(\partial y_j)/(\partial x)$ in $F$. If the order
at which algebraic dependence first occurs is $m$, then the identities over
$\C$ which eventually hold define the asserted irreducible graph closure.
By stabilization, the ideal formed by these identities is prime. On a fixed
affine chart, a finite set of generators of this ideal vanishes on all
sufficiently late graph curves in the sequence. Conversely, a polynomial
outside the ideal vanishes identically on at most finitely many graph
curves. The same argument with the coefficients shows that algebraic
independence up to order $m-1$ still holds over $\C(X)$.

Take a separable equation $P(x,y_0,\ldots,y_m)=0$ such that $P_{y_m}\ne0$
at the generic point. Differentiating gives
\[
 y_{m+1}=-\frac{P_x+\sum_{j<m}P_{y_j}y_{j+1}}{P_{y_m}} .
\]
By separability, the derivation given on the transcendence basis has a
unique extension. This formula agrees with differentiation on each graph
curve meeting this open set and can be iterated on this open set. We still
need to rule out the case of algebraic independence at all orders and the
case $m=1$.

\subsection{The product formula on the sequence}

On the normalization of each curve, every principal divisor has degree
zero. To pass this identity to the common field, we need a bound for the
quotient of the sum of the absolute values of the orders at all points by
the degree of the curve.

For a nonzero rational function $h_i$, denote by $b_i(h_i)$ the degree of
its pole divisor. For each fixed $h\in F^\times$, we have
$b_i(h_i)=O_h(a_i)$. For the generators of $k(X)$, clear denominators. For
sums and products use subadditivity, and for inverses use the equality of
the degrees of the zero and pole divisors. For derivatives use
\[
 b_i(v_i h_i)\le 2b_i(h_i)+\deg (v_i)_\infty
\]
when the derivative is nonzero. In fact, ordinary differentiation increases
the pole order at each pole by at most one, and the additional pole divisor
from multiplication by the local coefficient of the vector field is at most
the pole divisor of this vector field.

Normalize the orders at each point and compensate by the mass of this
point. Enumerate $F^\times$ as $h_1,h_2,\ldots$ and assign the value $1$ to
the missing representatives at the beginning. Choose weights $\alpha_j>0$
such that
\[
 \sum_j\alpha_j\left(1+\sup_i 2b_i(h_{j,i})/a_i\right)<\infty .
\]
For $p\in E_i$, put
\[
 \ell_{i,p}=\sum_j\alpha_j|\ord_p h_{j,i}|,\qquad
 w_{i,p}(h_j)=\frac{\ord_p h_{j,i}}{\ell_{i,p}},\qquad
 c_{i,p}=\frac1{\ell_{i,p}},
\]
where the last two expressions are used only when $\ell_{i,p}>0$. The
quotient of the sum of the lengths by $a_i$ is bounded, so each length is
finite. Give $(w_{i,p},c_{i,p})$ mass $\ell_{i,p}/a_i$ in
$\prod_j[-1/\alpha_j,1/\alpha_j]\times[0,\infty]$. Denote the resulting
measure by $\mu_i$ and take a subsequential weak limit $\mu$ on this
compact metrizable space.

The continuous partial sums $S_N(w)=\sum_{j\le N}\alpha_j|w(h_j)|$ are at
most one on the support of $\mu_i$, and hence are also at most one on the
support of $\mu$. Moreover,
\[
 \int(1-S_N)\,d\mu
   =\lim_i\int(1-S_N)\,d\mu_i
   \le \sum_{j>N}\alpha_j\sup_i\frac{2b_i(h_{j,i})}{a_i}
   \longrightarrow 0.
\]
Thus $\sum_j\alpha_j|w(h_j)|=1$ almost everywhere. For each $j$, the open
set given by $c>1/\alpha_j$ and $w(h_j)\ne0$ has zero $\mu_i$-mass, and
hence also zero $\mu$-mass. At $c=\infty$, the valuations of all functions
are almost surely zero, which contradicts the normalization.

Every field identity holds eventually. The valuation laws for sums and
products are closed conditions and hence pass to the limit, and by
countability these laws pass to the limit simultaneously. The valuations
are all trivial on $k$. Since the divisor of each $h_{j,i}$ has degree zero
and the coordinates are bounded and continuous, we have
\[
   \int w(h_j)\,d\mu=0,\qquad \int |w(h_j)|\,d\mu<\infty .
\]
This gives \eqref{ct:product}. The last coordinate distinguishes the two
laws of differentiation. For $\partial h\ne0$, we eventually have
\[
 \big(w_{i,p}(h)-w_{i,p}(\partial h)-c_{i,p}\big)_+
 \le \frac{\ord_p (v_i)_\infty}{\ell_{i,p}} .
\]
The integral of the right hand side is at most
$\deg (v_i)_\infty/a_i=o(1)$. The left hand side is a bounded continuous
test function extended by zero at $c=\infty$, hence $w(\partial h)\ge w(h)$
almost everywhere at $c=0$.

On $c\ge c_0>0$, the total mass at the zeros and poles of the vector fields
is at most $(2+2g(E_i))/(c_0a_i)=o(1)$. Thus every point of the support
satisfying $0<c<\infty$ is a limit of samples avoiding these zeros and
poles. In fact, it suffices to take successively smaller open neighborhoods
in $c>c_0$ for some constant with $c_0<c$.

Fix $h\in F^\times$. If $\partial h=0$, then the representatives $h_i$ are
constant for all sufficiently large $i$, hence $w(h)=0$. Otherwise,
starting from some index depending on $h$, evaluation commutes with
differentiation. At the chosen samples, the values are all integral
multiples of $c_{i,p}$, and differentiation lowers a nonzero order by one
step. Since $c_{i,p}\to c>0$, a limiting value of zero forces the
approximating orders to be eventually zero, hence the derivative is
integral. Thus $\partial R_w\subset R_w$, and $w(\partial h)=w(h)-c$ when
$w(h)\ne0$. By normalization, a nonzero value exists almost everywhere. Its
difference from the value of the derivative shows that $c$ belongs to the
value group, hence the value group is $c\Z$. Since these two laws are
mutually exclusive, we can now use the marginal distribution on the
valuations.

This construction also recovers the degrees of line bundles. Evaluating an
$F$-point $P$ of a fixed projective $k$-variety, we obtain by properness
morphisms $P_i$ with source $E_i$ for sufficiently large $i$. For every
line bundle $\mathcal L$ on this variety defined over $k$, after equipping
its fiber at $P$ with the model lattices over $R_w$, the degree is equal to
\begin{equation}\label{epsind:degree}
             \lim_i \frac{\deg P_i^*\mathcal L}{a_i}.
\end{equation}
For a very ample line bundle, take coordinates $[1:b_1:\cdots:b_s]$ and
omit the zero components. The model order of the first coordinate section
is $-\min(0,w(b_1),\ldots,w(b_s))$. Using the same formula on $E_i$ and
weak convergence for this bounded continuous test function, we obtain the
asserted limit, and taking differences gives the general case. In
particular, this formula applies to the determinant bundles of the
universal bundles on Grassmann bundles, and by the direct summand property,
the model lattices of these universal bundles are precisely the
intersections with the ambient lattices.

\subsection{Excluding independent slopes}

Suppose that all the slopes are algebraically independent over $k(X)$. We
apply the contact argument of Section~\ref{ct:section} in the common field,
and then compare the degree of the determinant bundle of the graph with the
degrees on the individual curves. Write $W_j=F\,dF_j\subset\Omega^1_{F/k}$
and $S_j=W_j/W_{j-1}$, where $W_{-1}=0$. After extending
$\nabla(dh)=d(\partial h)$ by the connection rule, the maps
$S_j\to S_{j+1}$ are all surjective, hence the ranks are nonincreasing
starting from two. Since
\[
 \theta_j=dy_j-y_{j+1}dx,\qquad
 \nabla\theta_j=(\partial x)\theta_{j+1},
\]
by triangularity and separability the successive iterates of $\theta_0$ are
independent of each other, hence the stable rank is one or two. The above
product formula and laws of differentiation satisfy exactly the hypotheses
of Proposition~\ref{ct:symbol}, which gives $\deg S_j\le0$ at every stable
level $j\ge1$.

Even without the condition $\ker\partial=k$, the differentials of constants
lie below the stable levels. At a stable positive level $r$, choose a
transcendence basis $t$ of $F_r/F_{r-1}$. By separability and equality of
the ranks of adjacent levels, the tuples $\partial^jt$ with $j\ge1$ freely
generate $F$ over $F_r$. If a constant involves a tuple of highest order
$\partial^jt$ with $j\ge1$, then the coefficients of $\partial^{j+1}t$ in
its derivative are precisely the partial derivatives of this constant with
respect to the components of this tuple. These partial derivatives vanish,
hence this tuple can be eliminated. After descending order by order to
$F_r$, we see that the partial derivatives relative to $F_{r-1}$ all vanish
by comparing the coefficients of $\partial t$. Thus this constant is
algebraic over $F_{r-1}$, hence its differential over $k$ belongs to
$W_{r-1}$. The ground field for counting coefficients is still $k$.

Write $\mathcal E=\Omega_X^1(\log D)$. Its generic fiber over $F$ is $W_0$.
Let $\mathcal C$ be the kernel line of contraction with $\partial$,
generated by $\theta_0$, and let $\mathcal G$ be the graph of this
contraction map in $\mathcal E\oplus\OO_X$. Equip each of them with the
Grassmannian model lattices. Their projections in $W_0$ are both integral
with respect to the differential lattice $\Lambda_w$. In fact, the regular
coordinate differentials and logarithmic coordinate differentials at the
center of $w$ are all logarithmically integral. In type (II), by the graph
condition or the vanishing of the contraction, the result of contraction is
integral, hence the uniformizer calculation after Lemma~\ref{ct:logspan}
gives integrality in the usual sense.

As in Theorem~\ref{ct:main}, we estimate the degree of the determinant
bundle of the graph in both rank cases. In the case of rank one, choose a
stable level $l\ge1$ and the smallest $j$ such that
$\nabla^j\theta_0\notin W_l$. The composite map
\[
  \det\mathcal G \xrightarrow{\ \Psi\ } \mathcal C
     \xrightarrow{\ \nabla^j\bmod W_l\ } S_{l+1}
\]
is an isomorphism over $F$. In fact, $\Psi$ sends two rows $(a,s),(b,t)$ of
the graph to $ta-sb$, and by the minimality of $j$, all terms involving
derivatives of the scalar multiplier in the second arrow vanish. Both maps
preserve the lattices, the former by saturation and the latter by
\eqref{ct:stable}. In the case of stable rank two, projection identifies
the graph at the generic point with $W_0$, and the first symbol map itself
is already an isomorphism, so the composite map still preserves the
lattices. Thus in both cases we have $\deg\det\mathcal G\le0$.

On the compact normalizations, we must also count the poles of $v_i$. The
saturated graph $\mathcal G_i$ projects surjectively onto those rows whose
contraction with $v_i$ is regular. Even at crossing points, the logarithmic
differentials take values in the same line bundle $\Omega^1_{E_i}(D_i)$.
Thus at $p$, the length of the image in the principal parts is at most
$\one_{D_i}(p)+\ord_p(v_i)_\infty$. This gives
\[
 \deg\det\mathcal G_i\ge d_i-q_i-\deg(v_i)_\infty .
\]
Divide both sides by $a_i$. Since the degree of the polar divisor of the
vector field is $o(a_i)$, we obtain from \eqref{epsind:degree} that
$\deg\det\mathcal G\ge\eta>0$, which contradicts the bound given by the
stable symbol. Thus an algebraic dependence must occur at some finite
order.

\subsection{Excluding order one}

Suppose $m=1$. Resolving the singularities of the slope surface $Z_0$, we
obtain a smooth projective surface $Y$ whose projection $p:Y\to X$ is
generically finite. By separability, the form $\xi=dy-y_1dx$ is nonzero.
From some term on, all the graph curves meet the isomorphism locus of the
resolution, and their lifts $\Gamma_i$ are invariant under $\xi$ and map
birationally to $C_i$. Every proper closed subset of $Y$ contains only
finitely many lifts, since its image in $Z_0$ is a proper closed subset. We
may take these lifts to be pairwise distinct.

Apply the argument for the terminal family in Section~\ref{sec:jets}. On
the smooth projective surface $Y$, infinitely many distinct invariant
divisors $\Gamma_i$ give linearly independent residue vectors. As in that
section, two linearly independent residue sums give two closed logarithmic
forms annihilating the foliation, and their ratio is a nonconstant rational
first integral $h$.

Write $h=s_1/s_0$ using sections of a fixed line bundle $M$. In
characteristic zero, tangency on a dense open set ensures that from some
term on, this function is constant on each $\Gamma_i$, hence each such
curve is a component of some member of this pencil. Since $p^*A$ is nef, we
have
\[
           a_i=p^*A\cdot\Gamma_i\le p^*A\cdot M .
\]
The degree of this pencil is fixed, which contradicts unboundedness. This
proves Proposition~\ref{epsind:reduction}.

\section{Time on a sequence of algebraic integral curves}\label{epstime:sec}

We now use $g(E_i)\le1$. Take a subsequence such that all the
normalizations have the same genus. By Proposition~\ref{epsind:reduction},
their lifts up to order $m$ all lie on the same first equation $Z_0$ of
dimension $d=m+1$. Every fixed proper closed subset of $Z_0$ contains at
most finitely many lifts. We use this genericity property by first fixing
finitely many test conditions and then letting $i$ tend to infinity.

Write $y_0=y$, $y_{j+1}=dy_j/dx$. At the generic point of $Z_0$, the
equation in $y_m$ is separable over $\C(X)(y_1,\ldots,y_{m-1})$.
Differentiation gives a rational vector field satisfying $\delta x=1$,
$\delta y_j=y_{j+1}$ for $j<m$, and $\delta y_m$ is a rational function on
$Z_0$. From some term on, the separant and the fixed denominators are all
nonzero at the generic point of each lift. Thus these lifts are integral
curves of the same contact line field, and for fixed rational functions on
$Z_0$, differentiation commutes with restriction wherever defined.

The birational constructions in the proofs of Theorems~\ref{quo:reduction}
and~\ref{log:charts} apply to this common equation. In fact,
\cite[Theorem~C.1]{GHX} requires an integral projective variety and a
nonzero rational derivation. Here $Z_0$ is an integral projective variety
and $\delta x=1$. For the adapted charts, we also have a dominant map
$Z_0\to X$ and a simple normal crossings boundary $D$. These data determine
the model $U\to Z_0$ before any curve is lifted. Denote the projection by
$\pi:U\to X$, and take the projective resolution $w:W\to U$ of
Section~\ref{sec:time}. The generic points of the lifts eventually all lie
in the common isomorphism locus, so by properness we obtain morphisms
$E_i\to W$ and then $g_i:E_i\to U$ satisfying $\pi g_i=\nu_i$. Since proper
birational morphisms send proper closed subsets to proper closed subsets,
genericity also passes to these two models. We keep the ordinary small
charts, the primitive line $B$, its dual $K$, the deleted locus
$Z=U\setminus U^\circ$ and the reduced transverse divisor $P$ of
Section~\ref{sec:time}. Let $H_0$ be a very ample class on $Z_0$, and
denote its pullbacks also by $H_0$.

For $S_i=\deg g_i^*H_0$, we have $S_i=O(a_i)$. In fact, by homogeneous
representations, every fixed rational function on $X$ has degree $O(a_i)$
on $E_i$. For a nonconstant meromorphic function $b$ on $E_i$, the degree
of the poles of $db$ is at most $2\deg b$, and since the genus is at most
one, the degree of its zeros does not exceed that of its poles. This gives
$\deg(db/dx)\le2\deg b+2\deg x$, and the constant case is clear. By
iteration and fixed rational representations, we obtain the degree bounds
for all fixed projective lifts, including the lifts to $W$ (since canceling
common factors can only decrease the degree). Comparing further with an
ample class, we can bound the absolute value of the degree of any fixed
line bundle on $W$ by $O(a_i)$.

For visits and poles, we only need each of finitely many fixed sections to
restrict nontrivially. The Wronskian requires more. Every nonzero linear
combination must not vanish identically after restriction, even if its
coefficients vary with the curve. We obtain this stronger property by
choosing sections on the original surface.

\begin{lemma}\label{epstime:main}
Take any nonzero holomorphic tangent vector field $v_i$ on $E_i$, and write
$dg_i(v_i)=\rho_i V(g_i)$ in a primitive frame. For any divisor, denote by
$\deg_0$ and $\deg_\infty$ the degrees of its positive and negative parts
respectively. For every fixed closed subset $Z'\supset Z$ of codimension at
least two in $U$, we have
\begin{equation}\label{epstime:time}
 \#g_i^{-1}Z'+|\deg g_i^*K|+
       \deg_0\rho_i+\deg_\infty\rho_i=o(a_i).
\end{equation}
Moreover, $w^*K$ is pseudo-effective, and
\begin{equation}\label{epstime:trans}
 \deg g_i^*P=\#\nu_i^{-1}D+o(a_i).
\end{equation}
For each fixed $j\ge0$, in a local algebraic primitive frame we have
\begin{equation}\label{epstime:jets}
 (-\ord_p v_i^j\rho_i)_+
 \le (-\ord_p\rho_i)_++j\one_{\{g_i(p)\in Z\}}.
\end{equation}
All orders are computed on ordinary charts and then divided by the local
covering index.
\end{lemma}

\begin{proof}
Take a local parameter $u$ at $p$ and write $dg_i(\partial_u)=\beta_i V$.
The coefficients $\beta_i$ represent a meromorphic section of
$K_{E_i}\otimes g_i^*B$ (taking a common Cartier power and then dividing by
the corresponding exponent). On the punctured parameter disc make the
substitution $u=s^n$ to kill the monodromy of the chosen sheet in the
chart, and the period $n$ is bounded above by the maximal group order
$n_0$. By finiteness, the lift $Y$ to the smooth chart extends across the
origin. If $Y'=\widetilde\beta V(Y)$, then
\[
 \ord_p\beta_i=(\ord_s\widetilde\beta-n+1)/n.
\]
The shift of order comes from differentiating the covering map. Poles occur
only over $Z$. Passing to the chosen vector field gives
$\ord_p\rho_i=\ord_p\beta_i+\ord_p v_i$, where
$\deg\operatorname{div}(v_i)=2-2g(E_i)\le2$.

\paragraph{Reduced visits.}
In Lemma~\ref{lem:time}, the pointwise construction of \eqref{eq:reduced17}
depends only on the tangency of the germs. Given $\epsilon>0$, this
construction gives finitely many nonzero test sections $\sigma_\alpha$ of
degrees $k_\alpha$ on $Z_0$ and thresholds $M_\alpha>0$ satisfying
$\sum_\alpha k_\alpha/M_\alpha<\epsilon$. At each visit to $Z'$, at least
one test section has order on the base at least $M_\alpha$.

Indeed, taking a fixed test section vanishing on the image of $Z'$ suffices
to treat all sufficiently large least increment orders $e$ of $Y$, since
the order of this section is at least $e/n_0$. For the remaining finitely
many $e$, on each open stratum, the regular flow tests, the graph tests
\eqref{eq:graph17} for poles of higher order and the simple-pole recurrence
give order at least $N/n_0$ at a cost of $o(N)$. For simple poles, use the
integral finite \'etale splitting cover of Section~\ref{sec:time}.
Excluding the full radial components and applying Lemma~\ref{srf:radial}
give the dimension bound there. Induction on the closed complements then
gives a finite list as in \eqref{iend:budget}.

We now use genericity. For all sufficiently large $i$, each test section
restricts to a nonzero section on the curve, hence its zero divisor has
degree $k_\alpha S_i$. Dividing each degree by the corresponding threshold
and summing, we obtain $\#g_i^{-1}Z'\le\epsilon S_i$ for all sufficiently
large $i$, as required.

\paragraph{Poles with their full orders.}
The reduced estimate counts one unit at each pole. To control the remaining
orders uniformly for all curves, we use ideals. On an affine chart, put
$\nu=\ord_s$ along $Y$, taking the minimum for both ideals and column
vectors. Write $q=-\nu\widetilde\beta$ and $D_0=(q-1)_+$. For the
coefficient ideal $I_V$ of the local vector field, we have
$\nu I_V=\nu Y'+q\ge D_0$. For each irreducible closed subvariety $C$ of
the zero set of $V$, denote its ideal by $\mathfrak a_C$ and put
$D_C=\min(D_0,\nu\mathfrak a_C)$. Denote by $C_j$ the irreducible
components of the whole zero set of $V$ on this chart. By the
Nullstellensatz, $(\prod_j\mathfrak a_{C_j})^B\subset I_V$ for some
$B\ge1$. Taking orders and truncating at $D_0$, we get
$D_0\le B\sum_j D_{C_j}$.

We estimate $D_C$ by induction on $\dim C$. At the generic point of $C$
apply \eqref{eq:graph17}. To make the components of $F$ regular on the
affine chart, multiply this column vector by a common denominator $u$ which
is a unit at this point. This adds to the matrix a term $(Vu/u)\Id$, which
vanishes on $C$, so the matrix is still invertible after shrinking the
neighborhood. Trivializing the test line bundle and clearing the remaining
denominators (including those of the inverse matrix), we thus obtain a
regular function $h$ generically nonzero on $C$ and an integer $b\ge1$
satisfying
\[
 h^b\sigma_N\in (F)+\mathfrak a_C^N,\qquad
 h^bF\in (VF)+\mathfrak a_C^N
\]
with regular coefficients. By genericity and the quasi-finiteness of the
charts, for all sufficiently large $i$, these finitely many rational
expressions are all defined at the generic points of the lifted germs. Put
$r=\nu h$, $t=\nu\mathfrak a_C$, $m=\nu F$. Along the germ, from
$(VF)(Y)=\widetilde\beta^{-1}(F(Y))'$ we get
\[
 br+\nu\sigma_N\ge\min(m,Nt),\qquad
 br+m\ge\min(m+q-1,Nt).
\]
If $q-1>br$, then $br+m\ge Nt$, hence $Nt\le\nu\sigma_N+2br$. When
$m=+\infty$, the conclusion follows directly from the first inequality. If
$q-1\le br$, then $D_C\le br$. Thus the cost of the denominator is only a
truncated order. When $r\ge D_C$, the truncated term in the following
inequality already suffices to control $D_C$. When $r<D_C$, use the
preceding estimates. Thus
\[
 D_C\le N^{-1}\nu\sigma_N+B_N\min(D_C,r)
 \le N^{-1}\nu\sigma_N+B'_N\sum_{C'}D_{C'} .
\]
Here $B_N\ge\max(1,b,2b/N)$. To prove the second inequality, apply the
Nullstellensatz to the components $C'$ of $C\cap\{h=0\}$ and truncate the
orders at $D_0$, these components being all of smaller dimension. First
choose $N$ so that the test cost $k_N/N$ is as small as required. Then
$B'_N$ is fixed, and we choose test sections on the centers of lower
dimension to absorb this factor. By induction on the dimension and taking a
finite covering by charts, we obtain for each fixed $\delta>0$,
\[
 D_0\le\sum_\alpha c_\alpha\nu\sigma_\alpha,\qquad
 c_\alpha\ge0,\qquad \sum_\alpha c_\alpha k_\alpha<\delta .
\]
Divide the orders by $n$ when returning to $u$. At a pole we have
$-\ord_p\beta_i=1+(q-1)/n\le1+D_0/n$, and summing over the poles gives
$\deg_\infty\beta_i\le\#g_i^{-1}Z+\delta S_i$. It suffices to divide by
$a_i$ and then let $i\to\infty$ and $\delta\downarrow0$ successively.

\paragraph{Wronskians from the surface.}
A rational first integral may be constant on each curve, with its value
varying from curve to curve. Thus its numerator and denominator may
restrict to linearly dependent sections on each curve. Take a basis of
$H^0(X,bA)$ of size $N\asymp b^2$. The restrictions of these basis elements
to $E_i$ are linearly independent as long as $a_i>bA^2$, since then no
effective divisor of class $bA$ contains $C_i$. Pull this basis back to $U$
and form the determinant with the derivatives $V^j$, $0\le j<N$ as rows. We
get a section of
\[
                Nb\pi^*A+\binom N2 K
\]
after taking a common Cartier power. As in Lemma~\ref{lem:time}, this
follows from the triangularity of the changes of frame and normality. This
section is nonzero on each sufficiently late curve of the sequence. Indeed,
on a regular germ, multiplication by $\beta_i^{\binom N2}$ gives the
ordinary Wronskian on the source, and in a basis of distinct orders its
leading term contains a nonzero Vandermonde determinant. Thus we see that
$w^*K$ is pseudo-effective by letting $b\to\infty$. On each sufficiently
late curve of the sequence, the same construction gives
\[
 -\frac{2b}{N-1}a_i\le\deg g_i^*K
   =2g(E_i)-2+\deg_\infty\beta_i-\deg_0\beta_i .
\]
Letting first $i\to\infty$ and then $b\to\infty$, we get
$|\deg g_i^*K|+\deg_0\beta_i=o(a_i)$. Since the zero divisor of the vector
field on the source has bounded degree, we now get \eqref{epstime:time}. In
a ramified chart, differentiating a Puiseux expansion by the regular vector
field $v_i$ lowers the order by at most one. Outside $Z$ the coefficient is
holomorphic in the ordinary coordinate, which proves \eqref{epstime:jets}.

\paragraph{The boundary.}
At a transverse hit with local reduced equation $h$, the function $Vh$ is a
unit. If $\ord_s h(Y)=k$, then $\ord_s\widetilde\beta=k-1$, hence the
coefficient of $g_i^*P$ is $k/n=1+\ord_p\beta_i$. At a visit to an
invariant branch, the vector field must vanish, since otherwise the
lifted coefficient $\widetilde\beta$ would be holomorphic and uniqueness
of the flow would force $C_i\subset D$. At a zero of the vector field,
the minimum order of the components of $V(Y)$ is at least the least
increment order $e$, while the minimum order of the components of $Y'$
is $e-1$. Thus $\ord_p\beta_i\le-1$, and no transverse branch occurs. Since the transverse
branches are pairwise disjoint, even over a crossing point this comparison
counts each parameter only once. Hence
\[
 -\deg_\infty\beta_i
 \le\deg g_i^*P-\#\nu_i^{-1}D
 \le\deg_0\beta_i ,
\]
which proves \eqref{epstime:trans}.
\end{proof}

\section{Exact sampling on the normalizations}\label{epslaw:section}

For the sequence in \eqref{epsind:bad} satisfying $g(E_i)\le1$, we
construct a measured family of discs as in Theorem~\ref{ar:limits}. The
same discs are used for all resolutions and subsequent tests. Take $A$ very
ample and equip it with its embedding metric, and fix a countable
algebraically closed field $k_0$ as a field of definition of $X,D,A$.

The marked points have area zero, so matching the areas alone is not
sufficient to determine the counting. We make the following arrangements so
that the integral of the multiplicity at each point is one. On the sphere
we move the common boundary of two discs, and on the torus we translate one
disc and count each sheet.

\begin{lemma}\label{epslaw:sampling}
For each $E_i$, there exists a finite measure $\tau_i$ of bounded total
mass on the space of pairs $(\Delta,h)$, each pair consisting of an open
Euclidean disc and a map from some neighborhood of its closure to $E_i$
which is locally biholomorphic on this neighborhood. Write
\[
 I_i(\mu)=\int\left(\int_\Delta h^*\mu\right)d\tau_i(\Delta,h).
\]
For every finite signed measure $\mu$ on $E_i$, we have
\begin{equation}\label{epslaw:upper}
                    I_i(\mu)=\mu(E_i).
\end{equation}
For any holomorphic map $u:E_i\to Y$ into a compact Hermitian manifold with
area form $\omega$ on curves, we have
\begin{equation}\label{epslaw:length}
 \int\operatorname{length}_\omega
       ((u h)|_{\partial\Delta})\,d\tau_i
           \le C\left(\int_{E_i}u^*\omega\right)^{1/2}
\end{equation}
where the constant is absolute. Moreover, $dh(\partial_z)=v_i\circ h$,
where $v_i$ takes at most two values among the global holomorphic vector
fields on $E_i$.
\end{lemma}

\begin{proof}
On $\PP^1$ take a rational coordinate $t$. For $1\le R\le2$, use both discs
\[
    t=z,\quad |z|<R,\qquad
    t=1/z,\quad |z|<1/R,
\]
giving each family the measure $dR$. For each $R$, the two images partition
the sphere except for $|t|=R$. For any given point, there is at most one
$R$ for which the point lies on the missing circle. Thus even for measures
with atoms, Fubini's theorem gives \eqref{epslaw:upper}. The two boundary
maps have equal lengths. If $u^*\omega=F^2\,dA$ in the coordinate $t$, then
the sum of the two length integrals is
\[
 2\int_{1<|t|<2}F\,dA\le 2(3\pi)^{1/2}
                    \left(\int_{E_i}u^*\omega\right)^{1/2}.
\]
The vector fields on the source are $\partial_t$ and $-t^2\partial_t$, both
regular on the sphere.

On $E_i=\C/\Lambda_i$, normalize the lattice to have covolume one and
denote by $dP$ the Haar probability measure. Take the unit disc and
$h(z)=P+[z]$, with measure $dP/\pi$. For each point $Q$ of the torus, the
integral of its multiplicity is one. Indeed, integrating the sum of the
indicator functions of the conditions $|Q-P+\lambda|<1$ with respect to $P$
over a fundamental parallelogram, we get before normalization exactly the
disc area $\pi$, since the translates of this parallelogram tile the plane.
This proves \eqref{epslaw:upper} even if the injectivity radius tends to
zero. Writing $u^*\omega=F^2\,dP$, we get by translation invariance the
mixed length $2\int F\,dP$, which proves \eqref{epslaw:length}. All these
discs use the same translation vector field.
\end{proof}

On the sphere, the test on $E_i$ may depend on the chosen vector field. In
this case, for two positive measures, the mixed integral is at most the sum
of their masses. Indeed, for each vector field, we may integrate its
corresponding measure over both families to estimate the contribution of
this vector field. The vector field on each disc is fixed, so we may keep
its label as a mark. Lemma~\ref{epstime:main} applies to both choices,
since the cost of a nonzero holomorphic vector field on the source is only
its zero divisor, which has degree at most two.

On the sampled discs write $f_i=\nu_i h$ and put $M_i=a_i$. The mixed area
corresponding to the embedding of $X$ is $M_i$, and the mixed curvature
integral of $K_X+D$ minus the reduced counting is exactly $d_i-q_i$. Thus
we use \eqref{epsind:bad} in place of \eqref{eq:bad}, still making the same
normalization by $M_i$.

For a finite set $T$ of curves defined over $k_0$ and not contained in $D$,
take the resolution $\pi:Y\to X$ of Section~\ref{sec:law} defined over
$k_0$, with boundary $B$ and divisor $J$. Denote by
$\widetilde\nu_i:E_i\to Y$ the lift of the normalization map. Cancelling
the base divisors in a homogeneous presentation of the rational inverse map
gives an upper bound $O_T(a_i)$ for the embedding degree of this lift. This
degree is at least a positive constant times $a_i$ since
$\pi^*\omega_A\le C_T\omega_Y$. We fix $T$ and take $i$ sufficiently large
so that $C_i$ does not belong to this finite list.

The degree of the correction divisor $J$ contributes once to the curvature
and once to the counting. Exact averaging makes these two contributions
cancel each other on each normalization, so the original excess is still
preserved when enlarging the boundary.

\begin{proposition}\label{epslaw:add}
On $X$ there exists an original distribution whose weights
$\Rset,\beta_C,\gamma_C$ of Section~\ref{sec:law} satisfy
\eqref{eq:budgetlaw}. With this same set of weights, for every finite
subset $T\subset\Rset$ we have
\begin{equation}\label{epslaw:ineq}
 \eta\le
 \sum_{C\in\Rset\setminus T}\beta_C
 \left(b_D(C)+\sum_{u\in e^{-1}R}w_T(u)\gamma_C(u)\right),
 \qquad R=\sum_{C\in T}C ,
\end{equation}
where $e$ denotes the normalization map of the limit curve $C$.
\end{proposition}

\begin{proof}
By \eqref{epslaw:length}, the mixed boundary length is
$O_T(\sqrt{a_i})=o(M_i)$ on each fixed model including $X$. Since the
mixing measure has bounded mass, \eqref{ar:hyp} holds on $X$. First apply
Theorem~\ref{ar:limits} on $X$. The conditional law \eqref{ar:rootmarginal}
and the defect bound \eqref{ar:jointdefect} give these weights and
\eqref{eq:budgetlaw} before any $T$ is chosen. Since $k_0$ and the label
set are both countable, we may list all the relevant intersection points
on each normalization at once. This original marginal distribution remains
unchanged when further subsequences are taken for the various resolutions.

We may also record countably many projective maps and effective divisors
on $E_i$, provided that the maps have degree $O(a_i)$ and the divisors
have degree $O(a_i)$, with constants allowed to depend on the test. Indeed,
\eqref{epslaw:upper} gives the required mixed estimates after pullback
from $E_i$ by $h$. The proof of \eqref{eq:window} and the argument
treating the marks simultaneously in Section~\ref{sec:law} depend only
on these estimates and the original disc distribution.

In particular, under the joint coupling, almost surely, a reduced mark of
degree $o(a_i)$ is eventually absent from every compact subset of the
native domain. In a window with a strict area cutoff imposed on the triple
disc, the expected local mass of such a mark tends to zero. By exchange, we
may center such windows at almost every ordinary point, so that they cover
even critical points and atoms. Since each mark has mass one, local weak
convergence to zero implies eventual absence. For projective tuples,
Fatou's lemma shows that the integral of the limiting ordinary area density
does not exceed the lower limit of the normalized mixed areas.

Now fix $T$ and put $\widehat f_i=\widetilde\nu_i h$. For the embedding
class $H_Y$ on $Y$, the mixed area is
$M_i^Y=\deg\widetilde\nu_i^*H_Y\asymp_T M_i$. Apply Theorem~\ref{ar:limits}
on $Y$ along a further subsequence for which $M_i^Y/M_i$ converges.
Multiplying the lifted probability law by this limit, we recover the
original denominator $M_i$.

In Proposition~\ref{prop:add}, the First Main Theorem for $J$ gave a
one-sided estimate with an additive constant depending on the map. Here we
compute the two contributions directly on $E_i$. Put
$j_i=\deg\widetilde\nu_i^*J$. Since $0\le J\le\pi^*R$, we have
$0\le j_i\le R\cdot C_i=O_T(a_i)$. For $n_i=[f_i^{-1}D]+\widehat f_i^*J$
and $\theta=\pi^*c_1(K_X+D)+c_1(J)$, the identity \eqref{epslaw:upper}
gives
\[
 \int\left(\int_\Delta\widehat f_i^*\theta-\|n_i|_\Delta\|\right)d\tau_i
   =(d_i+j_i)-(q_i+j_i)=d_i-q_i.
\]
The cancellation here uses the full multiplicities of $J$, while each
original mark is counted only once. The mixed count $q_i+j_i$ is
$O_T(M_i)$. Pointwise we have $n_i\ge[\widehat f_i^{-1}B]$, since $J$
covers the new components outside $\pi^{-1}D$. Eventually no image curve is
contained in $D+R$.

With these global estimates, the local argument of
Proposition~\ref{prop:add} applies to the same discs. In changing the root
we use the bounded ratio $f_i^*\omega_A/\widehat f_i^*\omega_Y$. For a
nonconstant projection, applying the local boundary estimate to a fixed
rational inverse on a circle avoiding its base points, we see that the two
native domains coincide. Thus the projection recovers the original marginal
law and preserves the ratio of mass to degree on each uncontracted curve.

The collapse argument \eqref{eq:collapse} uses smooth convergence on
collars, Hurwitz's theorem and the local flux of $J$. On each disc the
choice of components is independent of the root. As in that proof, the
lengths of the images of these components along the boundary tend to zero,
which, together with the lower bound for their areas, ensures that on
compact subsets of the immersion locus avoiding the concentration points,
the exterior indicator function eventually agrees with its value at the
root. Theorem~\ref{ar:budget} applies with the original denominator. Thus
as before, by \eqref{ar:unremoved} on the whole exterior law and
Proposition~\ref{ar:sweep} over $k_0$, we obtain the exterior exchange and
the joint lower count. This proves \eqref{eq:add}, where the lifted law is
allowed to depend on $T$.

We claim that $G_T\le0$. Otherwise the event of being dense has positive
mass. Conditioning on this invariant event preserves exchange, while the
positive excess is divided by the mass of the event. Now applying
Proposition~\ref{tr:transfer} to $(Y,B)$, we obtain a \emph{fixed} dense
entire map $v:\C\to Y$ satisfying
\[
 \lim_{r\to\infty}
 \frac{T_{K_Y+B}(v,r)-\Nbar_B(v,r)}{T_{H_Y}(v,r)}>0 .
\]
This contradicts \eqref{eq:smt-outside} of Theorem~\ref{thm:target}
(already proved in Section~\ref{sec:choose}). Hence \eqref{eq:add} gives
\eqref{epslaw:ineq}.
\end{proof}

\section{Centered determinants and finite selection}\label{eps:selection}

Keep the subsequence and the sampling law of Proposition~\ref{epslaw:add}.
To apply the finite selection argument of
Sections~\ref{sec:jets}--\ref{sec:choose}, we need the same differential
identities and the same estimates for the centered tests. The common
equation provides these identities, and we obtain the corresponding
estimates by constructing the determinants on the compact normalizations
before sampling.

\subsection{The field and the family of tests}

Denote by $F^{\rm sl}=\C(Z_0)$ the field of unparametrized jets, with total
derivative $\delta=d/dx$. The field constructed using $v_i$ in
Section~\ref{epsind:section} was used to exclude independent slopes. Its
field of constants may differ from that of $F^{\rm sl}$, and $F^{\rm sl}$
itself may also contain nonconstant first integrals. For each fixed
$b\in F^{\rm sl}$, Proposition~\ref{epsind:reduction} gives
\begin{equation}\label{eps:eval}
 b\ne 0\quad\Longrightarrow\quad
 b_i=b(g_i)\in\C(E_i)^\times\ \text{eventually},\qquad
 (\delta b)_i=\frac{v_i b_i}{v_i x_i},
 \qquad x_i=x\circ\nu_i .
\end{equation}
Here all pullbacks are through $Z_0$. For any fixed finite list, these
identities hold simultaneously for all sufficiently large $i$, with the
starting index depending on the list.

Choose new ratios $x,y$ as in Section~\ref{sec:jets} after fixing the
countable set $\Rset$ of curve atoms. By the chain rule, on some dense open
set the change of slopes is triangular and has a rational inverse over
$\C(X)$. This change preserves $F^{\rm sl}$ and the line field and only
rescales the total derivative. Thus the model $U$ and the estimates of
Lemma~\ref{epstime:main} are preserved.

For each curve atom, take an ordinary local patch of the sample in the
common affine chart on which the derivative of $x$ is finite and nonzero.
Differentiating the smoothly convergent maps gives convergence of each
fixed slope. The original polynomial identities hold here and hence on the
whole jet curve, just as required in Section~\ref{sec:jets}. On the
two-dimensional components dominating $X$, the pencil argument of that
section gives an upper bound for the degrees in the terminal family. The
remaining terminal components contribute only finitely many labels. In the
earlier layers no uniform upper bound for the degrees is needed.

Choose a countable algebraically closed field of definition for the models,
the layers, the two cyclic rows and all the subsequent countable lists of
tests. After fixing the original law, we may enlarge this field keeping
$k_0$ and $\Rset$ unchanged, and work in the corresponding subfield of
$F^{\rm sl}$. By \eqref{eps:eval}, the degree estimates preceding
Lemma~\ref{epstime:main} and \eqref{epslaw:upper}, we can record on the
same discs all nonzero rational functions of this subfield and their zero
and pole divisors.

Moreover, we need to mark the pullback of the divisor $A_{\rm clr}$ used
below to clear denominators, all the frame divisors of the rows and the
initial cyclic determinant. For each vector field on the source, mark
separately the zeros and poles of $v_i x_i$. These functions need not
belong to $F^{\rm sl}$, but their degrees are $O(a_i)$ by the derivative
estimate on $E_i$. The original marginal law is thus preserved.

For the additional scalar or vector tests in the countable list, first take
a diagonal subsequence so that each test is either eventually identically
zero or eventually nonzero. We shall verify below that every test needed on
the samples belongs to the latter class.

\subsection{A degree bound before sampling}

Take either transverse variation module $\mathcal M$ of
Section~\ref{sec:jets}, of rank $a$ and with cyclic row $e$. Passing to a
transversal, we see that the intrinsic partial connection is regular at
ordinary points. As in Section~\ref{sec:source}, take $L$ copies of
$\mathcal M$ and $k$ trivial summands, where $k=O(L)$ and $n=aL+k$.

Polynomials in the covering coordinate need not descend to the torus.
Centering retains only their values and derivatives at the origin of the
translated coordinate. These are numerical coefficients, so the determinant
gives a global test on $E_i$.

\begin{lemma}\label{eps:center}
For the centered tests of Lemma~\ref{lem:cost}, each nonzero coefficient
after clearing denominators has a zero divisor of degree at most
$C n a_i+o_n(a_i)$ on $E_i$. The degree of a nonzero tuple of projective
coordinates formed by these coefficients is also at most this bound. The
same projective degree bound holds after applying a polynomial matrix
of degree $O(n)$ with a common denominator, provided the resulting tuple
is nonzero. The variables are taken from a fixed finite list of
meromorphic functions each of degree $O(a_i)$. Thus on the original
sampled discs, the corresponding mixed zero counts and mixed projective
areas are at most
\[
                     C n M_i+o_n(M_i).
\]
Here the constant may depend on the fixed systems and multipliers, but is
independent of the shifts in the auxiliary polynomials, $L$, the number of
coordinates and $i$. All little-oh estimates are for fixed tests as $i\to\infty$.
\end{lemma}

\begin{proof}
Introduce a formal variable $t$. On $E_i$, apply the sum of the connection
along $v_i$ and $\partial_t$ to the row with entries $P_j(t)e$ and $Q_h(t)$
respectively in the summands. First form the determinant with the rows of
orders $0,\ldots,n-1$ and then put $t=0$. This operation commutes with
taking coefficients in the auxiliary indeterminates. Since
$dh(\partial_z)=v_i\circ h$, the pullback is precisely the test on the
actual source (take $t=z-z_0$ in the construction and put $z_0=z$ after
differentiation). Thus for the chosen vector field, the determinant on each
disc is the pullback of the same meromorphic determinant on the
normalization.

Choose an effective Cartier divisor $A_{\rm clr}$ on $U$ to clear the
denominators of the original rows and the multipliers in the finite list in
codimension one. Such a divisor exists since on this quotient model
finitely many polar Weil divisors can be bounded by a single Cartier
divisor. By triangularity, multiplying the whole input row by a local
equation multiplies the determinant by the $n$-th power of this equation.
Thus all the coefficients after clearing denominators take values in the
same pullback of
\[
                   n A_{\rm clr} + L\det\mathcal M .
\]
The determinant line bundle is extended reflexively in codimension one. On
quotient charts, we take a Cartier power of fixed index and then divide the
resulting orders by this index. The ratios of the coefficients are
intrinsic. Equivalently, one can also use a rational frame of
$\det\mathcal M$ and clear denominators by an additional twist by $L$ times
a fixed divisor.

We need a common pole bound independent of the number of coefficients. On a
small ordinary smooth chart (including the exceptional points therein),
trivialize the twisting line bundle and expand the derivatives of various
orders in terms of the derivatives $\nabla_V^j$ of the cleared input rows
along the vector field. The multipliers are polynomials in
$\rho_i,v_i\rho_i,\ldots,v_i^{n-1}\rho_i$ with numerical coefficients
coming from the shifts. Since the connection is regular in
codimension one, the determinants obtained by differentiation along the
vector field are regular in the determinant frame in codimension one and
hence regular on this smooth chart. Over $Z$, compute orders after the
bounded local covering and divide back. By formula~\eqref{epstime:jets},
the pole divisor of the \emph{whole coordinate tuple} is bounded by the
divisor with coefficients
\[
  \binom n2\left((-\ord_p\rho_i)_++\one_{\{g_i(p)\in Z\}}\right).
\]
Indeed, by the product rule, row $j$ uses at most $j$ times the divisor in
parentheses for $0\le j<n$, and there are no such poles outside $Z$. By
\eqref{epstime:time}, the degree of this common pole bound divided by $a_i$
is
\[
 \binom n2
 \frac{\deg_\infty\rho_i+\#g_i^{-1}Z}{a_i}
 \longrightarrow 0\qquad\text{for each fixed }n .
\]
The quadratic factor disappears because we first take the limit along the
sequence of curves and then increase the size of the determinant.

On $E_i$, the absolute values of the degrees of the fixed determinant line
bundle and twisting line bundle are both $O(a_i)$. Hence after adding the
common pole divisor, the degree of the line bundle in which the cleared
coefficients take values is at most $C n a_i+o_n(a_i)$, which gives the
upper bound for the degree of the zero divisor of each nonzero section.
After cancelling the common base divisor, the induced projective map also
satisfies the same degree bound. In a rational frame, this degree equals
the negative of the sum over all points of the local minimum orders of the
coordinates. Thus taking the same power of all coordinates and then
dividing by the exponent, we see that this bound also holds for rational
powers of line bundles.

For the polynomial matrix, homogenize the functions in the fixed list
together with $1$. The resulting projective degree is $O(a_i)$, since the
sum of the pole degrees is $O(a_i)$. The bidegree $(1,O(n))$ on the two
projective spaces increases the degree by $O(na_i)$, independently of the
number of entries. Apply \eqref{epslaw:upper} to the effective zero
divisors and the projective area measures. For the two vector fields on the
sphere, add the two bounds. Since $M_i=a_i$, the assertion follows.
\end{proof}

\subsection{Specialization, visits and the choice of a finite set}

The numerical argument of Proposition~\ref{prop:finite18} involves only the
limit curves and their weights. To apply this argument, we have to derive
anew the contact bounds at the points of visit and the estimates at the
omitted ends from the tests on the varying sources.

\begin{proposition}\label{eps:choose}
For the original weights of Proposition~\ref{epslaw:add} and each
$\delta_0>0$, there exists a finite set $T\subset\Rset$ such that
\[
 \sum_{H\in\Rset\setminus T}\beta_H
 \left(|b_D(H)|+
 \sum_{u\in U_H}\gamma_H(u)\max_{C\in T}q_C(H,u)\right)<\delta_0 .
\]
Here $U_H$ lists the places over the points of intersection with the curves
represented by the other labels, and $q_C(H,u)$ is the maximum order of
Puiseux agreement with a branch of $C$ when expressed in a primitive
parameter at $u$, as in Section~\ref{sec:choose}. The maximum over the
empty set is taken to be zero.
\end{proposition}

\begin{proof}
The proof of Proposition~\ref{prop:finite18} used the original source
through Sections~\ref{sec:jets}--\ref{sec:ends}. Here the image of each
$f_i$ lies on an algebraic curve. For rational sources, record the choice
of chart in Lemma~\ref{epslaw:sampling} and stabilize separately for the
two charts whether each centered test is zero or nonzero. In the coupling,
the chart label on each sample is eventually constant. On the torus,
translation only changes the point of evaluation on $E_i$.

\paragraph{Specialization of the two systems.}
The two cyclic row vectors and their monic scalar equations are all
constructed over the fixed field $F^{\rm sl}$. Cyclicity depends only on
the freedom to prescribe finitely many derivatives of polynomials in $x$ at
an ordinary point, since $\delta x=1$.

For \eqref{eq:special}, we specialize an identity on a fixed projective
graph of the equation and finitely many higher slopes. On each component
dominating the graph of the lower stratum, the identity of relative jets
of functions restricts to an identity in the pullback of the relative jet
bundle on that graph. Indeed, by generic smoothness the pullback map on
these jets is injective on a dense open set. By local freeness the identity
extends to the whole component. The good open set of the lower stratum
already excludes the images of the non-dominating components.

At an ordinary point over this open set, the limit tuple lifts by
properness and \eqref{eps:eval}. The extended identity holds even at a
critical point of the projection. Hence every scalar solution of the
system on the lower stratum satisfies the residual equation. By cyclicity,
the order of this equation is at least the rank of that system.

\paragraph{Valuations and the leading coefficients.}
On an ordinary point neighborhood of the sample, the elements of the
countable field whose limits are not identically infinity form a valuation
ring. For each sum, product or inversion, we put the functions involved and
the result of the operation in the same finite list. By \eqref{eps:eval},
the identities hold on some common tail. We take limits on a smaller
ordinary disc avoiding the relevant marks and use reciprocals at infinity
(the disc may depend on the list). By countability, all assertions hold on
the same event of full measure.

The derivation $d/dx$ is independent of affine changes of the source
coordinate. Where the derivative of $x$ is nonzero, differentiation
preserves this valuation ring and its maximal ideal. If the limit function
is identically zero or infinite, we take a smaller disc free of zero and
pole marks and apply the gradient estimate for harmonic functions to
$\pm\log|b_i|$ on it to obtain
\[
        \left|\frac{(\delta b)_i}{b_i}\right|
                     \le C |\log|b_i|| .
\]
Since the logarithm grows more slowly than any positive power, for every
positive rational number $\lambda$, the valuation of $\delta b/b$ is
greater than $-\lambda$ times the absolute value of the valuation of $b$
(this also covers the case where the derivative is zero). Hence we have
\eqref{eq:derval} on each successive real quotient. Thus the finite rank
splitting and Lemma~\ref{lem:factor} both apply to the same valued field.
We specialize only the coefficients of the ratios in the original field.
The ordinary derivatives of $x$ with respect to the sample coordinate
converge on the chosen patches, which is just what is needed for the final
substitution of the formal variables.

\paragraph{Winding and Taylor coefficients.}
The change from $z$ to $z_i+c_i s$ multiplies a centered determinant of
total shift $J$ by $c_i^{\binom n2-J}$, as described in
Section~\ref{sec:source}. In \eqref{eq:windquot} take $k=L$, and let $p$ be
the index of the last nonzero coefficient in the projective limit. By the
computation with consecutive rows, wherever the specified partition occurs
and $X'=d(x\circ f_{\rm lim})/ds\ne0$, the leading denominator is nonzero,
and the choice of the index also ensures that the leading numerator is
nonzero at a general point. Therefore, on the tail after stabilization,
neither test expression can be identically zero. Up to a factor tending
uniformly to one on ordinary collars, the quotient of the determinants
before clearing denominators is equal to a nonzero constant times
$(A_p(g_i)(X_i')^{a-p})^{L^2}$, where $X_i'$ denotes the derivative of $x$
with respect to the sampled coordinate.

On a fixed local window with a strict area cutoff condition, divide the
zero counts after clearing denominators by $L^2$ (the factor by which this
quotient multiplies the winding number). Take $L$ to be powers of two. By
Lemma~\ref{eps:center} and \eqref{eq:window}, the expected \emph{limiting}
counts after division are $O(1/L)$, which is summable along this sequence,
and the number of possible partitions has an upper bound depending only on
the fixed rank.

By \eqref{epstime:time} and Proposition~\ref{epslaw:add}, the common pole
marks disappear locally, and the remaining factors for clearing
denominators cost only $O(L)$ times fixed local divisors. Thus, as in
\eqref{eq:zero}, the argument principle shows that the winding number at
every point visited by a typical sample must be zero. We first take the
limit in $i$ for each fixed $L$ and then sum, so each limit involves only
derivatives of fixed orders of $\rho_i$.

For the Taylor test of Proposition~\ref{prop:taylor}, the consecutive
determinant has size $O(L)$. The extra multipliers are polynomials of
degree $O(L)$ with a common denominator in a fixed finite list of slope
coordinates and ordinary derivatives of $x$. These derivatives are computed
using $v_i$ on $E_i$ and have degree $O(a_i)$ when the order is fixed.
Inserting one initial Taylor coefficient recovers the omitted pivot index
and hence the common weight.

Lemma~\ref{eps:center} gives the upper bound $CLM_i+o_L(M_i)$ for the whole
projective vector, and the same holds after applying a linear projection
with constant coefficients before taking the limit, provided the projected
tuple is not identically zero. If the specified limit tuple is nonzero,
one of the finitely many partitions must give a nonzero leading term on
some ordinary open set, so the corresponding actual tuple cannot vanish
identically on a tail.

For each layer and each fixed $L$, sum the limiting area densities over all
possible residual orders and block partitions as in Section~\ref{sec:ends}.
The multipliers are common to the layer. This finite sum gives the uniform
upper bound needed to prove \eqref{eq:tailirr}, without the need to choose
the partition measurably. In the exponential case, the scalar block of $w$
is needed only for a fixed curve and a fixed pair of omitted points.

\paragraph{The two local cases.}
Fix a closed disc in the native domain and take a slightly larger disc
still relatively compact in this domain. By \eqref{epstime:time} and the
argument for marks of small degree in Proposition~\ref{epslaw:add}, on the
larger disc the actual lifts eventually avoid the deleted set and the zeros
and poles of the speed. In fact, the absolute value of a nonzero fractional
order on a quotient chart is at least $1/n_0$, where $n_0$ is an upper
bound for the covering orders on the finitely many charts. Thus the same
estimate also controls the reduced support.

The pulled-back connection is now regular on a simply connected disc and
hence admits a horizontal frame. The rational frame divisors, $X_i'$ and
the initial cyclic determinant have locally bounded zero and pole counts by
\eqref{eps:eval}, Lemma~\ref{epstime:main} and the simultaneous marks.
After passing to the source parameter, we obtain for each system the limit
operator \eqref{eq:resop}. Since both winding numbers are zero,
Lemma~\ref{lem:collision} gives full meromorphic solution bases on the
source.

The first comparison is made on the chart cover. At any visit (even a
ramified one), the logarithmically stable lattice and the residue bound of
Lemma~\ref{lem:visit} give $R_h\le L_h$ as in Section~\ref{sec:choose}.
Thus, by countability of the intersection lists, for a curve with two high
marks, conditional on this curve, almost surely both marks are omitted.

Proposition~\ref{tr:omitted} then gives simple visits to all the remaining
points. At such a visit, the source parameter is a local parameter on the
normalization. Only now do we use the horizontal lattice of first
variations on the normalization itself.

For irregular ends, the above Taylor bound gives the degree estimate on the
original sources needed for \eqref{eq:tailirr} (including the scalar case
of Remark~\ref{rem:scalar}). The rest of the computation involves only
the equations on the lower stratum for the two types of limiting source.

The numerical choices here use the original weights throughout. The degree
and ramification bounds in the proof of Proposition~\ref{prop:finite18}
together with \eqref{eq:budgetlaw} make the low contact costs summable. For
a pair of regular ends, the residue matching in \eqref{eq:pair} gives
$|\mu_0R_0-\mu_\infty R_\infty|=O(A\cdot H)$ and $n_0=n_\infty$. In fact,
the sum of the paired residues is the negative of a splitting degree. When
they are rational, their denominators in lowest terms are the same, and the
absolute value of the difference of their absolute values is at most the
absolute value of this degree.

Within the same layer, before truncation, a pair of regular ends incurs an
extra cost only when the cutoff separates the two ends. By
\eqref{eq:tonelli18}, we can choose arbitrarily large cutoffs while keeping
this cost small. After fixing this cutoff, the extra cost of truncation is
controlled by the summable tail \eqref{eq:truncate18}. As in
Proposition~\ref{prop:finite18}, we make the selection finite before
passing to the next layer.
\end{proof}

\begin{proof}[Conclusion of the proof of Theorem~\ref{eps:geom}]
By Section~\ref{eps:intro}, it suffices to exclude \eqref{epsind:bad} for
curves of genus at most one. Proposition~\ref{epsind:reduction} gives a
common equation of order $m\ge2$. Fix the weights of
Proposition~\ref{epslaw:add} and choose $T$ according to
Proposition~\ref{eps:choose} with $\delta_0<\eta/3$. By \eqref{eq:branch}
we obtain $w_T(u)\le3\max_{C\in T}q_C(H,u)$. Applying \eqref{epslaw:ineq}
with the same weights, we get
\[
 0<\eta\le\sum_{H\notin T}\beta_H
 \left(|b_D(H)|+3\sum_{u\in U_H}
      \gamma_H(u)\max_{C\in T}q_C(H,u)\right)
 <3\delta_0<\eta .
\]
Only this one finite choice of $T$ requires a lifted law. The contradiction
thus obtained completes the proof of Theorem~\ref{eps:geom} and hence also
that of Theorem~\ref{eps:main}.
\end{proof}

\subsection{The case of log general type}

When $K_X+D$ is big, by means of the same effective divisor we can compare
the characteristic and the intersection numbers of $K_X+D$ with those of
$A$ respectively.

\begin{corollary}\label{eps:big}
If $K_X+D$ is big, then there exist a proper closed subset $Z\supset D$ and
$c>0$ depending only on the pair and $A$ such that every nonconstant entire
curve whose image is not contained in $Z$ satisfies
$\Nbar_D(f,r)\ge cT_A(f,r)$ outside a set of radii of finite length
depending on the map. In particular, every nonconstant entire curve into
$X\setminus D$ has image contained in $Z$. For the same $Z$ and $c$, every
integral algebraic curve $C$ of geometric genus at most one with
$C\not\subset Z$ satisfies
\[
                2g_C-2+q_C\ge c A\cdot C .
\]
\end{corollary}
\begin{proof}
Write $m(K_X+D)\sim A+F$, where $m>0$ is an integer and $F$ is an effective
divisor. Let $Z$ be the union of $Z_{1/(2m)}$ in Theorem~\ref{eps:main},
$\supp F$, and the finitely many curves of genus at most one which fail to
satisfy \eqref{eps:geom-bound} for $\theta=1/(2m)$.

For a map whose image is not contained in this union, the First Main
Theorem gives $mT_{K_X+D}\ge T_A-O_f(1)$, so by \eqref{eps:analytic} we
have $\Nbar_D\ge T_A/(2m)-O_f(1)$ outside the exceptional radii. Excluding
in addition a bounded interval for each map, we may take $c=1/(3m)$. Since
$T_A(f,r)\to\infty$, the image of a nonconstant map omitting $D$ must be
contained in $Z$.

For a curve in the statement, we have $m(K_X+D)\cdot C\ge A\cdot C$ by
$F\cdot C\ge0$, and then applying \eqref{eps:geom-bound} gives
$2g_C-2+q_C\ge (A\cdot C)/(2m)$.
\end{proof}

\appendix
\part{The model and the geometry of the lifted current}

\section{A birational model of the foliation}\label{main:model}\label{quo:sec}

Let $Z_0$ be the projective closure of the first differential equation in
Section~\ref{sec:time}, endowed with its rational contact line, and denote
the dense jet lift by $f_m$. For the charts in \eqref{quo:zero}, we use the
construction of \cite[\S3 and Appendix~C]{GHX}. Here the equation comes
from a positive excess, and the curve may meet the boundary.

After removing the divisorial ramification, we can compare primitive vector
fields on the overlaps. Modifying the radial components will allow us to
exclude analytic ends in \S\ref{iend:sec}, while for normal transport we
retain controlled ramification over certain invariant branches of the
inverse image of the boundary.

\subsection{Finite charts and the reduction theorem}

We call a generator of the saturated line bundle on a smooth chart
\emph{primitive}. Equivalently, its coefficients have no common divisorial
factor.

We use effective stabilizers. A chart is called \emph{small} if it is
unramified in codimension one. Any two small smooth covers of the same
quotient space must be locally isomorphic. For this, take representatives
of the two finite maps such that each central fiber consists of only one
point. In a small ball about the first lift point, by finiteness the
inverse images of the two branch loci both have codimension at least two,
and by stratified transversality their common complement is simply
connected. Lift the map on this complement to the second chart and extend
the coordinate functions by Hartogs' theorem. Finiteness ensures that the
image remains near the second center. Starting with an inverse branch at a
common unramified point, after shrinking the neighborhoods we obtain the
inverse map germ by the identity theorem. Thus primitive frames differ only
by a unit, and at a smooth point of the quotient space, comparison with the
identity map shows that the stabilizer is trivial.

On a proper model $U$ with small charts, let $S$ be the reduced image of
the zeros of the primitive vector fields. The saturated line bundle $B$ on
the charts and its dual $K=B^\vee$ descend to the quotient in codimension
one. A uniform power descends, since averaging a frame with trivial
stabilizer character at the center gives an invariant frame. It follows
that $K$ is $\Q$-Cartier. In a primitive frame we may write
$V_{\rm rat}=rV$. The rational dual frame represents $K$ by $-\Div(r)$,
hence for any regular function $h$, the derivative $V_{\rm rat}h$ gives a
section of $\OO(K)$ whose coefficient on the cover is $Vh$. Taking powers
to clear the index gives the Cartier version.

Small analytic charts induce small algebraic charts. Averaging the
coordinates linearizes the action of the stabilizer, hence this quotient
and the linear quotient have isomorphic completed local rings. By
\cite{Art}, take a common algebraic \'etale neighborhood and pull back the
linear cover. Analytifying the resulting cover gives a small cover of the
original space germ. By the uniqueness just proved, the primitive line
bundles can be identified without making a formal identification
beforehand.

Saturate the rational line in the algebraic tangent bundle of the cover. A
local generator is still primitive in the analytic sense since its zero
scheme has codimension at least two. Its reduced zero set is invariant, and
its image under the finite quotient map is closed. Compatibility on the
\'etale overlaps determines the algebraic set $S$. We take finitely many
compact subcharts of such affine open sets. Since the chart maps to $U$ are
quasi-finite and dominant, all rational functions on the charts are
algebraic over $\C(U)$.

If at every lift of a component of $S$ there are coordinates $(b,x)$ such
that the component is defined by $x=0$ and the foliation is generated by
the following vector field, we call this component a \emph{full radial
component}.
\[
      E=\sum_{i=1}^c a_i x_i\partial_{x_i},
      \qquad a_i\in\mathbb Z_{>0},\quad \gcd_i a_i=1.
\]
On a proper birational model of $Z_0$ we require
\begin{equation}\label{quo:zero}
 \begin{gathered}
  \text{small smooth finite abelian quotient charts,}\\
  \text{nonnilpotent linear part at every primitive zero,}\\
  \text{no full radial component.}
 \end{gathered}
\end{equation}

\begin{theorem}\label{quo:reduction}
The first equation $Z_0$ admits a normal proper birational model $U\to Z_0$
satisfying \eqref{quo:zero}, and the curve $f_m$ has a dense holomorphic
lift to $U$.
\end{theorem}

\begin{proof}
The scheme $Z_0$ is integral and projective. By $\delta x=1$, its rational
contact line has a nonzero rational generator, hence
\cite[Theorem~C.1]{GHX} applies to this generator. To pass to primitive
vector fields on small quotient charts and eliminate full radial
components, we apply \cite[Lemmas~3.3 and~3.4, proof of Theorem~3.1]{GHX}.
These steps depend only on the rational line and its reduction.

By Chow's lemma and resolution of singularities, take a projective
resolution dominating this proper model. Its rational inverse over $Z_0$ is
defined at the generic point. Along the dense curve $f_m$, canceling common
zeros extends the projective coordinates across the exceptional parameter
values. Projecting to $U$ gives the desired lift, which is dense by
birationality.
\end{proof}

In the interpolation for analytic ends, equality may give formal radiality
at a single point. The next criterion promotes this local information to
full radiality of the whole component, and precisely such components are
excluded by the model.

\begin{lemma}[{\cite[Lemma~3.2]{GHX}}]\label{srf:radial}
Suppose that the first two conditions above hold. Assume that on an
irreducible algebraic zero stratum of codimension $c$ in a small chart, the
linear part at a general point has $c$ nonzero eigenvalues whose ratios are
fixed positive rational numbers. Then the image of the stratum is dense in
a component which is smooth on the cover and disjoint from all other
components, and the above ratios are the same everywhere on this component.
If at some such lift the foliation is formally radial in coordinates
adapted to the center, then this component is full radial.
\end{lemma}

\subsection{Charts adapted to the inverse boundary}\label{log:adapt}

Denote by $\Delta=\sum_i\Delta_i$ the reduced boundary denoted by $D$ on
$X$ in the main argument, and fix a sufficiently large prime number $q$. If
the primitive vector field is tangent to a prime divisor of the inverse
image of the boundary at its generic point, we call this prime divisor
invariant. The remaining prime divisors are called transverse.

\begin{theorem}\label{log:charts}
The model in Theorem~\ref{quo:reduction} can be chosen to have the
following properties, where $\pi_U:U\to X$ is its projection.
\begin{enumerate}[label=\textup{(\roman*)}]
\item In the small charts, all transverse branches of $\pi_U^{-1}\Delta$
are smooth, pairwise disjoint and everywhere transverse to the primitive
vector field.
\item Mark all invariant prime divisors along which the multiplicity of
some $\pi_U^*\Delta_i$ is not divisible by $q$. There is a second
compatible system of smooth finite abelian quotient charts, ramified in
codimension one precisely along the marked prime divisors with ramification
index $q$. This system of charts is obtained by locally adjoining $q$-th
roots of the equations of the marked branches over the small charts, and
these charts have algebraic \'etale presentations.
\item On this second system of charts, called adapted charts, the
differential identifies the abstract primitive line bundle with the
pullback of $B$. The zero set of the anchor map is the reduced inverse
image of $S$, and its linear part is nonnilpotent at every zero. Away from
the transverse branches, the pullback of every local equation of $\Delta_i$
admits a holomorphic $q$-th root.
\end{enumerate}
\end{theorem}

\begin{proof}
Apply the construction in the proof of \cite[Theorem~3.5, pp.~33--35]{GHX}
to $Z_0\to X$. This map is dominant, and $\Delta$ has simple normal
crossings. In the rank-one reduction, since $Z_0$ dominates $X$, the common
smooth principal open set can be shrunk to lie outside the inverse image of
the boundary. Adjoin $q$-th roots of the pulled-back boundary equations and
normalize before equivariant resolution. Passing first to the small charts
and then to the ramified charts, the computation of primitive vector fields
in that proof gives (i)--(iii). This construction involves only divisors
and rational vector fields and depends neither on the positivity of
$K_X+\Delta$ nor on whether the curve meets $\Delta$. The lifting argument
of Theorem~\ref{quo:reduction} applies equally to the modified model.
\end{proof}

\section{Ordinary leaves and their universal coverings}\label{main:ordinary}

For the current of Section~\ref{sec:dense}, put $R=w_*R_W$,
$W^\circ=w^{-1}(U^\circ)$, and choose $U^\circ$ as in
Section~\ref{sec:time}. Then $w$ is an isomorphism here, and the set
removed from $U$ has codimension at least two. Denote by $W^*$ the part of
$W^\circ$ outside the inverse images of the invariant boundary components.
By uniqueness of solutions of ordinary vector fields, a typical dense leaf
does not meet these inverse images, hence the group actions on the adapted
charts are free over these leaves. The transverse measure is ergodic and
atomless, and every proper algebraic subset has zero trace mass.
\subsection{Ordinary leaves, coverings and interchange of marks}\label{ptr:sec}

Consider a regular one-dimensional holomorphic foliation on a second
countable complex manifold $M^\circ$. An \emph{ordinary leaf} means a
maximal connected integral manifold with the topology induced by
continuation along plaques. A \emph{transverse measure} is locally finite
on each transversal of a countable flow box atlas and invariant under
holonomy. Integration of plaques against this measure gives the
Ruelle--Sullivan current \cite{RS}.

Conversely, every positive closed current directed by this regular line
field is obtained in this way. In a product flow box, only the component of
the tangent matrix along the plaques can be nonzero. Closedness implies
that both real distributional derivatives of its measure along the plaques
vanish, hence the measure decomposes as the product of Lebesgue area
measure on the plaques and a transverse measure, and these transverse
measures are compatible under holonomy on the overlaps.

We use completed measures and Borel representatives. A transverse null set
is disjoint from almost every leaf, since its images under countably many
local plaque chains are all null sets, while a set of trace measure zero
may still meet every leaf.

The mass transport principle of Ab\'ert and Biringer \cite[Theorem~1.7]{AB}
allows the interchange of two marks sampled according to Riemannian area.
In addition, we need to interchange a mark sampled according to area with a
point mass and distinguish different lifts of the same endpoint to the
covering plane. These lifts can be tracked by reversing paths.

\begin{lemma}[{\cite[Lemma~5.1]{GHX}}]\label{ptr:lift}
On all ordinary leaves, the endpoints can be interchanged in integration
over ordered pairs of points on the same leaf, each pair being counted only
once. In flow boxes, the measure used is the product of two plaque measures
and a transverse measure. The plaque measures can be any two Borel kernels
of locally finite positive measures compatible on the overlaps, and are
interchanged together with the marks.

The union of the leaves with universal cover $\C$ is a Borel set. For any
Borel choice of a nonzero tangent vector $e(p)$, the normalized covering
$y_p:\C\to M^\circ$ satisfying $y_p(0)=p$ and $y_p'(0)=e(p)$ is a Borel
function of $p$ in the compact-open topology. On these leaves, one can also
count all homotopy classes of paths relative to the endpoints and reverse
the paths when interchanging the endpoints.
\end{lemma}

\subsection{Exclusion of analytic ends on ordinary leaves}\label{iend:sec}

The existence of an analytic end necessarily forces it to have high order
contact with one of finitely many test sections. Interpolation can make the
sum of the ratios of the degrees to the orders of contact arbitrarily
small, thus excluding the occurrence of such ends on almost every leaf.

\begin{proposition}\label{iend:main}
For almost every ordinary leaf of $R_W$, there is no nonconstant
holomorphic disc in $W$ with center in $W\setminus W^\circ$ mapping the
punctured disc into this leaf. The same holds on $U$.
\end{proposition}

\begin{proof}
We follow the argument of \cite[Proposition~5.3]{GHX} on $U$. Since
$W^\circ=w^{-1}(U^\circ)$ and $w$ is an isomorphism there, any such disc on
$W$ projects to a disc $\gamma$ on $U$ with the same property. From a fixed
set of local generators of the ideal of $U\setminus U^\circ$, choose $u$
satisfying $u\circ\gamma\not\equiv0$, and reparametrize so that
$u\circ\gamma=t^b$, $b\ge1$.

A power substitution of degree $n$ (at most the maximal order $n_0$ of the
chart groups) kills the monodromy on the free locus of the action. By
finiteness, the resulting lift $y$ to the small chart extends. Pulling back
$u$ shows that the lowest order $e$ of the nonzero coordinate increments
satisfies $e\le nb$. In a flow box, each connected part of the punctured
disc lies in a single plaque, since its transverse coordinate is continuous
and takes values only in the countable set of labels of this leaf.

Thus $y'=\rho V(y)$. Dividing the derivative of one coordinate by the
corresponding nonzero component of the vector field gives a meromorphic
$\rho$. It is holomorphic at a regular center, while at a zero of the
vector field it must have a pole, since otherwise by uniqueness of
solutions of the initial value problem, $y$ would be constant.

\paragraph{Interpolation.}
For fixed $b$ and any $\epsilon>0$, we construct finitely many test
sections $\sigma_i$ of degrees $k_i$ and thresholds $M_i>0$ such that
\begin{equation}\label{iend:budget}
 \sum_i k_i/M_i<\epsilon,\qquad
 \text{every $\gamma$ satisfies }\ord_0(\sigma_i\circ\gamma)\ge M_i
 \text{ for some }i .
\end{equation}
These test sections and thresholds apply uniformly to all germs with the
given fixed data.

The degrees are all taken with respect to the very ample class $H=H_0$ on
$Z_0$ in Section~\ref{sec:time}, whose pullback is still denoted by $H$.
The pointwise construction for \eqref{eq:reduced17} before integration uses
only tangency on the punctured disc, the local differential equation and
the order $e$. At a regular center we use the test sections of the flow, at
a pole of order at least two we use \eqref{eq:graph17}, and at a simple
pole we use the graded coefficient conditions. There are only finitely many
possible $e\le n_0 b$.

For each type, on a dense open set of each stratum of centers, we obtain
order at least $N$ upstairs at a cost of $o(N)$, and take $M_i=N/n_0$
downstairs. Allocate at most half of the total budget to these finitely
many choices, and divide the remaining budget among the components of the
closed complements. Induction on dimension gives \eqref{iend:budget}.
\paragraph{Transverse measure.}
Fix a chart, $u,b$ and rational numbers $r,a>0$ satisfying $a<r^b$. On each
normalized disc $\gamma:D_r\to U$ mark the parameter $a^{1/b}$ so that its
image point lies on a transversal in $\{u=a\}$ carrying the measure $\nu$.
Countably many choices suffice to cover all germs. Indeed, one can shrink
the source domain and choose countably many transversal patches in the
smooth locus of $\{u=a\}$ where the vector field is transverse.

The condition on the center, the identity $u\circ\gamma=t^b$, the inclusion
of the image of the punctured disc in $U^\circ$ and the tangency there are
all Borel conditions in the compact-open topology (for the latter two, one
can verify them by exhausting the punctured disc by countably many compact
annuli). By tangency, the image of the connected punctured disc lies on the
same leaf. Since $u\circ\gamma=t^b$, the local inverse along the leaf at
any $t\ne0$ uniquely determines the whole disc. By the Lusin--Souslin
theorem, we obtain a Borel set $A_0$ of marks and a Borel family $\gamma_p$
of discs. Put $D_r^*=D_r\setminus\{0\}$. Under the evaluation map on
$A_0\times D_r^*$, each $q$ has at most $b$ preimages, with at most one for
each root of $t^b=u(q)$. As in Lemma~\ref{ptr:lift}, partition
$A_0\times D_r^*$ according to the countably many plaque chains from the
mark to the terminal flow box, each time choosing the first admissible
chain, and further subdivide so that $t\mapsto t^b$ is injective on each
piece. On each piece, the holonomy map sends the initial labels injectively
to the terminal labels and preserves their measure. For each fixed label,
the terminal plaque coordinate as a function of $t$ is injective and has
nonzero derivative. Thus the change of variables counts each preimage
exactly once. Using $U^\circ\simeq W^\circ$, for every nonnegative Borel
$(1,1)$-form $\Omega$ on $W$, we have
\[
     \int_{A_0}\int_{D_r^*}\gamma_p^*\Omega\,d\nu(p)
                  \le b\int_W\Omega\wedge R_W.
\]
Since the divisor of the test section $\sigma$ has zero trace measure, the
discs on which this section vanishes identically form a null family.

For a test section of degree $k$, take the semipositive form
$\Omega=\ddc\tfrac12\log(\|\sigma\|^2+s^2)+k\omega_H$, where $s>0$ and
$\omega_H$ is the projective curvature, and its pairing is $kR_W\cdot H$.
The pullback factors through $Z_0$ and is smooth at the origin, so for
$s>0$ no mass is lost by deleting the center. By local $L^1$ convergence
and the Poincar\'e--Lelong formula, as $s\downarrow0$, these positive
measures almost surely converge on the \emph{whole} disc to the divisor of
zeros. Testing against a continuous cutoff function with support contained
in $D_r$, taking values between zero and one and identically one near the
origin, we see that the vanishing order at the center is at most the lower
limit of the integrals on the punctured disc. By Fatou's lemma, the
integral of this vanishing order is at most $bkR_W\cdot H$.

Summing in \eqref{iend:budget} with weights $1/M_i$, we get
$\nu(A_0)\le b(R_W\cdot H)\epsilon$. Let $\epsilon\downarrow0$ and then
saturate this countable union under holonomy.
\end{proof}

\begin{corollary}\label{iend:leaf}
Almost every ordinary leaf has universal cover $\C$, is Zariski dense in
both $W$ and $X$, and has no analytic end as above even after a finite
change of the disc parameter.
\end{corollary}
\begin{proof}
By Section~\ref{sec:dense}, through almost every mark there is a
nonconstant entire map into the ordinary open set, with the images of both
its lift and its projection dense. Lifting it to the universal cover of the
leaf, we can exclude the disc case by Liouville's theorem. Density and
Chow's theorem exclude the compact leaf case. Disintegrating the measure in
countably many flow boxes gives the assertions for almost every leaf.
Density can also be tested by the ranks of the evaluation maps of sections
of all positive integral degrees on a plaque, these ranks being measurable
in the plaque label. A finite change of parameter would still give a disc
as in Proposition~\ref{iend:main}.
\end{proof}
\paragraph{Averages on the covers.}
Take a lift of the mark as the center of each covering plane, so that the
affine coordinate is unique up to similarity. Pull back the plaque measures
and functions and count each preimage. When changing marks, use the path
classes in Lemma~\ref{ptr:lift}, with the initial mark still distributed
according to the measure on the original plaque.

\section{Integration on the covering planes}\label{main:averages}

There is no preferred unit of length on the covering planes. Below we
recall two estimates independent of this choice. The ratio theorem converts
the estimates on the individual planes into degrees on any measurable union
of leaves, and we then compute these degrees on $W$ and in the finite
charts of $U$.

\subsection{A maximal inequality without choosing an affine scale}\label{amax:sec}

Consider a measured lamination each of whose leaves is covered by the
complex plane. Take a countable atlas with a holonomy-invariant transverse
measure and measurable affine coordinates on the covering planes. An
intrinsic measure $\lambda$ on the planes is measurable, locally finite on
almost every plane, and satisfies the change of variables formula under
similarities. Denote by $\mathfrak m_\lambda$ the measure obtained by
integrating this measure on the original plaques against the transverse
measure. For leaves with periods, disc integrals count all lifts, and the
interchange of marks counts all path classes, as in Lemma~\ref{ptr:lift}.

A \emph{transported probability lift} means the measured lamination
obtained by attaching to each mark $p$ a parameter whose probability
distribution $\rho_p$ depends measurably on the mark. Take a countable
system of measurable parallel trivializations. Parallel transport along
plaque chains is a measurable isomorphism between the parameter fibers and
depends only on the leafwise homotopy class with endpoints fixed. Constant
paths correspond to identity maps, concatenation of paths to composition,
and reversal of paths to inversion.

For each plaque chain $\gamma$ from $p$ to $q$, we require that outside a
transverse null set the parallel transport map $T_\gamma$ satisfy
$(T_\gamma)_*\rho_p=\rho_q$. Choose versions constant in the parallel
coordinates of each plaque, and discard at one time all exceptional labels
of these countably many overlap maps and their images under holonomy maps.
If $\tau$ is the transverse measure on the base, then on the transversal
with parameter $a$ the lifted transverse measure is $d\tau(p)\,d\rho_p(a)$.
This measure is invariant under the lifted holonomy, including parallel
transport along closed paths.

Fix on the planes a smooth positive speed $v$ measurable in the mark, such
that $v|dz|$ is intrinsic (an immersion into a smooth model gives such a
speed). The unit of length $1/v(p)$ may vary with the mark.

For the ratio maximal inequality for nonsingular group actions, see Hochman
\cite{Hochman}.

\begin{theorem}[{\cite[Theorem~6.1]{GHX}}]\label{amax:main}
Let $\lambda,\nu$ be intrinsic positive measures of finite total plaque
mass. At marks in the support of the denominator measure, put
\[
        M_{\nu,\lambda}(p)=\sup_{r>0}
                 \frac{\nu(D(p,r))}{\lambda(D(p,r))}.
\]
Then there is an absolute constant $C$ such that
\begin{equation}\label{amax:weak}
  \mathfrak m_\lambda\{M_{\nu,\lambda}>s\}
              \le\frac C s\,\mathfrak m_\nu(\text{all marks})
                       \qquad(s>0).
\end{equation}
In particular, for $\lambda$-almost every mark, every disc centered at this
mark satisfies $\nu(D(p,r))\le C_p\lambda(D(p,r))$. The estimate also holds
on each fixed transported probability lift, with the total plaque masses
computed on this lift.
\end{theorem}

\paragraph{Recurrence.}
Here and on transported lifts, denote by $L_p$ the leaf through $p$ or its
covering plane. Count each mark once in the first case and all lifts in the
second. Let $\lambda,\omega$ be intrinsic positive measures of finite total
plaque mass, and suppose that $\lambda(L_p)=\infty$ for almost every leaf
with respect to the transverse measure. If a measurable set $E$ has finite
$\omega$-mass on almost every $L_p$ with respect to the same transverse
measure, then it is an $\mathfrak m_\omega$-null set. In fact, for
$E_j=E\cap\{p:\omega(E\cap L_p)\le j\}$, Lemma~\ref{ptr:lift} gives
\[
 \int_{E_j}\lambda(L_p)\,d\mathfrak m_\omega(p)
 =\int\omega(E_j\cap L_q)\,d\mathfrak m_\lambda(q)
 \le j\,\mathfrak m_\lambda(\text{all marks}).
\]
Thus each $E_j$ is a null set, and their union covers $E$ up to a null set.

\subsection{A ratio theorem for Jensen averages}\label{ajr:sec}

For the ergodic theorem on hyperbolic leaves with Poincar\'e area, see
Dinh, Nguy\^en and Sibony \cite{DNS}. On the covering planes, we use Jensen
integrals relative to the area induced by the projective model.

We continue to use the measured covering planes in \S\ref{amax:sec}, with
standard Borel data and measurable centered coordinates. Suppose that
$\omega=v^2dA$ has finite positive total plaque mass and infinite mass on
almost every plane. For an intrinsic signed measure $\xi$ of finite total
variation on the plaques taken together (so that $\mathfrak m_{|\xi|}$ is
finite), put
\[
            [\xi]_\omega=
            \frac{d(\mathfrak m_\xi|_{\mathcal I})}
                 {d(\mathfrak m_\omega|_{\mathcal I})},
\]
where $\mathcal I$ is the sigma field of saturated Borel events completed
after restriction. A saturated event of zero area has zero transverse
measure in each flow box, hence is a null set for any measure obtained by
plaque integration against this transverse measure. Choosing saturated
representatives for the level sets at rational levels gives saturated
versions of these derivatives, which take the same value at all marks on
the same plane.

In any affine coordinate, for $\mu\ge0$, Tonelli's theorem gives
\[
 J_R(\mu;p)=\int\log^+\frac{R}{|p-q|}\,d\mu(q)
           =\int_0^R\mu(D(p,t))\,\frac{dt}t .
\]
For a signed measure, take the difference of the integrals of the positive
and negative parts whenever at least one of them is finite. When
$J_R(|\mu|;p)<\infty$, both converge absolutely.

\begin{theorem}[{\cite[Theorem~6.2]{GHX}}]\label{ajr:main}
Let $\xi=f\omega$ be an intrinsic density with
$f\in L^1(\mathfrak m_\omega)$. At $\mathfrak m_\omega$-almost every mark
$p$, we have $J_R(|\xi|;p)<\infty$ for every $R>0$, and
\begin{equation}\label{ajr:ratio}
      \lim_{R\to\infty}\frac{J_R(\xi;p)}{J_R(\omega;p)}
                                          =[\xi]_\omega(p).
\end{equation}
At these marks, for every $\varphi\in C_c(D_1)$ we also have
\begin{equation}\label{ajr:test}
 \lim_{R\to\infty}\frac1{\omega(D(p,R))}
 \int \varphi\!\left(\frac{z-p}R\right)
     \big(d\xi(z)-[\xi]_\omega(p)\,d\omega(z)\big)=0 .
\end{equation}
Both limits above hold along all radii and hold simultaneously for any
fixed countable sequence. The same conclusions hold on each fixed
transported probability lift.

When $f^-$ is integrable and $\xi^+$ is locally finite on almost every
plane, the Jensen ratio formula \eqref{ajr:ratio} still holds in the
extended real sense, where $[\xi]_\omega$ denotes the increasing limit of
$[(f^+\wedge n)\omega]_\omega$ minus $[f^-\omega]_\omega$.
\end{theorem}

\subsection{Two line bundles of the field and traces on finite charts}\label{stube:setup}

We return to $w:W\to U$ and $W^\circ\simeq U^\circ$ in \S\ref{sec:dense}.
The saturated line $B_W$ on $W$ and the saturated line $B$ on the small
charts of $U$ agree on this open set, but may differ along the exceptional
divisor. The anchor map sends a frame to its corresponding vector field
$V$, whose zero set has codimension at least two. Condition
\eqref{quo:zero} concerns the charts of $U$. We distinguish the field dual
$K=B^\vee$ from the canonical class $K_U$ of the model.

Write $\pi=\pi_Uw:W\to X$. If $m$ is the order at which a dependence first
occurs, then $\dim W=m+1$. On a dense open set, by separability the map to
the lower order jet space with coordinates $x,y,y_1,\ldots,y_{m-1}$ is
\'etale. On this open set the line projects to a nonzero tangent direction
in $X$, and successive differentiation recovers the jet coordinates. By
Corollary~\ref{iend:leaf}, almost every leaf is covered by the plane, is
Zariski dense in both $W$ and $X$, and has no analytic end even after a
finite change of parameter.

Restrict the transverse measure to any measurable union of ordinary leaves.
By plaque integration the resulting $R'_W\le R_W$ is closed on $W^\circ$,
and by trivial extension it is also closed on $W$ \cite{Sib85}. Every
proper algebraic subset still has zero trace measure. Put $R=w_*R_W$ and
$R'=w_*R'_W$.

\subsubsection*{Traces on finite charts}

First consider ordinary small charts with free regular open set $U^\circ$.
For adapted charts, we take roots along the marked invariant components as
in \S\ref{quo:sec}, removing the additional branch locus from $U^\circ$
only when computing the trace and including it in the analytic set deleted
below. By uniqueness of integral curves on the regular locus and analytic
continuation, a dense ordinary leaf is disjoint from every invariant prime
divisor. By diffuseness, this additional locus on the base also has zero
trace measure. Thus in adapted charts, although the integrals below on
$U^\circ$ use a smaller free open set, the total mass after projection
remains unchanged. We retain all unramified transverse components.

Over a relatively compact ball in the coarse space, averaging the squared
coordinate norm over the group gives a bounded strictly plurisubharmonic
function $\varphi$ on the finite cover. Its Hessian controls chart area on
a smaller chart. The function descends smoothly on the free locus. Choose a
smooth function $\theta\ge0$ compactly supported in this ball of the coarse
space and identically one on a smaller ball.

Add a suitable constant so that $\varphi\ge2$, and scale the tuple of
holomorphic functions $h$ defining the deleted set downstairs so that
$|h|<1$. For a smooth nondecreasing convex function $\chi$ which is zero on
$(-\infty,0]$ and satisfies $\chi'=1$ on $[1,\infty)$, put
\[
              \varphi_\epsilon=\chi(\varphi+\epsilon\log|h|).
\]
For each $\epsilon>0$, this function is smooth and plurisubharmonic on the
free locus and is zero near the deleted set. This family of functions is
uniformly bounded. Applying Stokes' formula on the ball of the coarse space
gives
\[
  0\le\int\theta\,dd^c\varphi_\epsilon\wedge R
       =\int\varphi_\epsilon\,dd^c\theta\wedge R\le C .
\]
The pullback of $dd^c\theta$ to $W$ is smooth and bounded. On compact
subsets of $U^\circ$ in the ball, these Hessians converge smoothly to
$dd^c\varphi$. On this open set, integrating the lifted current against the
invariant form $dd^c\varphi$ gives the integral downstairs multiplied by
the order of the group. Thus by Fatou's lemma, the trace on the chart
remains finite up to the deleted set.

Trivial extension \cite{Sib85} gives closed lifts on the charts. These
lifts agree on the part where the action is free and have zero trace on the
omitted set, hence are compatible with one another. The same construction
also applies to each saturated restriction. Compatible analytic sets
descending to a proper analytic subset of $U$ have zero trace, since the
inverse image of this subset in the projective variety $W$ is a proper
algebraic subset.

In a regular vector field frame $V=\partial_t$, let $d\tau$ be the product
of the Euclidean plaque area $dA_t$ and the transverse measure. We use
compatible smooth chart norms obtained by averaging over finite groups and
a partition of unity, and countably many relatively compact regular flow
boxes. The measure $d\tau$ is locally equivalent to the trace measure. On a
measurable partition subordinate to a finite chart covering,
$\int |V|^2\,d\tau$ is finite even if the total time area is infinite. For
a globally smooth chart function $f$, apply Stokes' formula on the closed
lifts to move $dd^c$ from $f$ to each function of the partition of unity.
After division by the orders of the respective groups, we can sum on
$U^\circ$ since the deleted set has zero trace. The integrals cancel one
another since the partition of unity sums to one.

After taking one and the same suitable power, the line bundles on the
charts descend to Cartier line bundles. Applying the above calculation to
the logarithm of the ratio of two metrics on this power (which is a
globally smooth chart function), we see that the pairing with the smooth
chart curvature is equal to the pairing with the curvature of a Cartier
metric on the coarse space.

\subsection{Curvature of tuples of sections and effective divisors}\label{submass:sec}

For a nonzero tuple of sections $(s_i)$ of a metrized line bundle $L$, put
$u=\sum_i\|s_i\|^2$. By convex composition off the zero set and then by
continuity across the zero set, we obtain
\[
 dd^c\tfrac12\log(u+\epsilon)+\frac{u}{u+\epsilon}c_1(L)\ge0
                                                     \qquad(\epsilon>0).
\]
For a single defining section, Stokes' formula and the dominated
convergence theorem show that every effective divisor has nonnegative
degree with respect to any positive closed current of bidimension $(1,1)$
giving zero mass to every proper subvariety.

On compatible smooth quotient charts, we divide by the orders of the
respective chart groups and integrate by means of a partition of unity on
the underlying space, using the closed lifts of finite mass in
\S\ref{stube:setup} and a smooth invariant partition of unity obtained by
finite averaging.

For an ideal given by compatible local tuples of generators, we use this
partition of unity to take a weighted sum of the squared norms of the
tuples of generators. On a smaller chart, this gives a smooth positive
definite metric on some tuple of generators. Indeed, take any tuple of
generators with positive weight at the point. All the other tuples of
generators are obtained by multiplying it on the left by some holomorphic
matrices, hence on a smaller neighborhood the metric matrix is bounded
below by some positive multiple of the identity matrix. For tuples of
generators satisfying $g'=Ag$ and $g=Bg'$, the maps $[v]\mapsto[Av]$ and
$[v']\mapsto[Bv']$ are smooth and inverse to each other on the closures of
the corresponding projective graphs. In fact, by continuity, $BAv=v$ holds
on every limiting line of the graph of $[g]$, and $ABv'=v'$ holds on every
limiting line of the graph of $[g']$. Thus the logarithm of the ratio of
the norms is smooth on the graph, and its first derivatives are bounded on
compact subsets. We use these comparisons on a finite covering.

\section{A reflection estimate and a local gradient inequality}
We denote the scalar operator by
$\mathcal L=\partial_z\partial_{\bar z}=\Delta/4$, where $\Delta$ is the
Euclidean Laplace operator. Let $\mu$ be a locally finite positive measure
on a plane open set $\Omega$, and let $F\in L^1_{\rm loc}(\Omega)$ satisfy
$\partial_{\bar z}F=\pi\mu$ in the sense of distributions. Denote by $dA$
and $ds$ the area and arc length respectively, and put
$2\partial_z=\partial_x-i\partial_y$. On any disc $D'\Subset\Omega$, the
Cauchy kernel identity and Weyl's lemma give
\begin{equation}\label{plf:rep}
           F(z)=H(z)+\int_{D'}\frac{d\mu(a)}{z-a}
\end{equation}
where $H$ is holomorphic on $D'$. At points satisfying the growth condition
below, summation over dyadic scales gives absolute convergence. At these
points we use this representative, which is independent of the choice of
$D'$. Indeed, the change in the integral is holomorphic near the point and
cancels the change in $H$ almost everywhere, hence throughout the
neighborhood.

\begin{theorem}[{\cite[Theorem~9.2]{GHX}}]\label{plf:reflect}
In the above setting, we have
\begin{equation}\label{plf:zero}
 \mu\big\{x:\ F(x)=0,\quad
       \mu(D(x,r))=O_x(r^{1+\alpha})
          \text{ for some }\alpha>0\big\}=0 .
\end{equation}
\end{theorem}

\paragraph{Local gradient bound.}
We shall apply the following gradient estimate to flags and their
rescalings. If $u$ is locally integrable and $dd^c u$ is a measure, then
for $1\le q<2$, $a,t>0$ and $D=D_{a+t/2}$, we have
\begin{equation}\label{ala:local}
 \|2\partial_z u\|_{L^q(D_a)}
 \le C_q t^{2/q-1}\big(t^{-2}\|u\|_{L^1(D)}+|dd^c u|(D)\big).
\end{equation}
Choose a smooth radial probability density $\rho$ with support contained in
$D_{1/2}$, and put $\rho_t(z)=t^{-2}\rho(z/t)$. By the mean value property,
$K_t=1/z-\rho_t*(1/z)$ vanishes outside $D_{t/2}$. Since
$\partial_{\bar z}K_t=\pi(\delta_0-\rho_t)$, we have in the sense of
distributions
\[
  2\partial_z u=2(\partial_z\rho_t)*u+K_t*(dd^c u)
\]
and since $K_t(z)=t^{-1}K_1(z/t)$ and $K_1\in L^q$, Young's inequality
gives \eqref{ala:local}.

\part{Normal transport and the growth alternatives}
\section{Invariant laws on complete flags}\label{main:flags}

We construct a holonomy-invariant law on complete normal flags in two
steps. We first minimize over the radii to obtain a law of finite energy
(\S\S\ref{bwf:sec}--\ref{bwm:sec}), and then minimize among these laws to
order the slopes of the successive quotients (Theorem~\ref{bsf:main}). Both
steps depend on a local estimate for the vector field speed.

\subsection{Pointwise estimates for complete flags}\label{pla:sec}

In a smooth chart, let $V$ be the image of a holomorphic frame $b$ of the
abstract vector field line bundle $B$, and write $y'=gV(y)$, $v=|y'|$,
$w=|g|\|b\|$. Lift a parallel basis adapted to the normal flag to column
vectors $u_1,\ldots,u_m$ in the ambient space. For $0\le i\le m$, denote by
$\Pi_i$ the orthogonal projection onto $\langle V,u_1,\ldots,u_i\rangle$,
and put
\[
 e_i=\log\|(V\wedge u_1\wedge\cdots\wedge u_i)\otimes b^\vee\|.
\]
Then $e_0$ is the logarithm of the norm of the anchor map. Changing the
lifts does not change $e_i$, while changing the adapted parallel basis only
adds a constant.

The trace on the moving plane records its volume change, and the
off-diagonal block records the motion of the plane itself. Even near
non-nilpotent zeros, these quantities together still control the vector
field time.

\begin{lemma}[{\cite[Lemma~10.1]{GHX}}]\label{pla:time}
There exists a local matrix $A$ whose difference from the coordinate
Jacobian matrix $dV$ is $O(|V|)$ and which satisfies
\begin{align}
         2\partial_z e_i&=g\tr(\Pi_i A)+O(v),
                                             \label{pla:first}\\
 c\|(1-\Pi_i)gA\Pi_i\|^2-Cv^2
 &\le\Delta e_i\le C\|(1-\Pi_i)gA\Pi_i\|^2+Cv^2 .
                                             \label{pla:second}
\end{align}
If the linearization at every zero is non-nilpotent, then uniformly on a
finite compact covering we have
\[
 w\le C\left(v+\sum_{i=0}^m
       (|\partial_z e_i|+\|(1-\Pi_i)g A \Pi_i\|)\right).
\]
After adjustment of the constants, the same conclusions also hold for the
coordinate Jacobian matrix $dV$.
\end{lemma}

\subsection{Two-point normal parallel transport on parabolic planes}\label{bwf:sec}

On the measured affine planes of \S\ref{ajr:sec}, denote by $\int_{\rm pl}$
the plaque integral, and put $\mathcal L=\partial_z\partial_{\bar z}$. We
make the following assumptions.

\begin{enumerate}[label=\textup{(\alph*)},leftmargin=2em]
\item The standard Borel data in \S\ref{ajr:sec} are equipped with a
measurable intrinsic reference area which is smooth and positive along
plaques, has finite total plaque mass and has infinite mass on almost every
plane (an example is $\nu\,dA$ below).
\item The measurable intrinsic length $w(z)|dz|$ is smooth and positive
along plaques and satisfies
\[
       \int_{\rm pl}|\mathcal L\log w|\,dA<\infty,
             \qquad \int_{\rm pl}\mathcal L\log w\,dA=0 .
\]
\item Let $N=Y^*E$, where $E$ is a Hermitian holomorphic vector bundle of
rank $m\ge2$ on a compact Hermitian target space, and $Y$ is measurable and
holomorphic along plaques. We allow compatible finite quotient charts with
equivariant vector bundles and invariant metrics. We compute derivatives in
compatible local holomorphic lifts and require $\nu=|Y'|^2>0$ and
\[
   \int_{\rm pl}\nu\,dA<\infty,\qquad
   \int_{\C}\nu\,dA=\infty\quad\text{on almost every plane}.
\]
\item In holomorphic frames, the measurable family of isomorphisms
$G(p,q):N_q\to N_p$ is jointly holomorphic in the two variables along each
plane and satisfies $G(p,q)G(q,z)=G(p,z)$. The transport is invariant under
changes of covering coordinates, including the simultaneous application of
the same deck transformation to both endpoints. For fixed $c,C>0$, assume
that whenever $|q-p|\le c/w(p)$ we have
\begin{equation}\label{bwf:small}
      \|G(p,q)\|+\|G(q,p)\|\le C,\qquad
                            \nu(q)\le Cw(p)^2 .
\end{equation}
\item For fixed $p$ and $1\le j<m$, consider the holomorphic map
\[
 h_{p,j}(q)=(Y(q),[\Lambda^j G(p,q)])
 \in\PP\bigl(\operatorname{Hom}(\Lambda^j E,\Lambda^j N_p)\bigr).
\]
Use the metric given by the Chern splitting. Fix uniform constants
$\delta,C>0$ and $k_0\in\mathbb N$. Whenever the image of a circle under
$h_{p,j}$ has length $\ell<\delta$, we require that some $k$-fold traversal
($1\le k\le k_0$) admit a closed lift of length at most $Ck\ell$ in a
single relatively compact coordinate neighborhood, and that this lift be
compatible with local holomorphic lifts along the circle. After a unitary
identification of $N_p$ with $\C^m$, use a fixed finite atlas for each $j$.
\end{enumerate}

For a complete flag $0=P_0\subset\cdots\subset P_m=N$, denote by $v_j$ a
parallel generator of $\det P_j$.

\begin{theorem}[{\cite[Theorem~10.2]{GHX}}]\label{bwf:main}
Under conditions \textup{(a)--(e)}, there exists a probability lift in the
sense of \S\ref{amax:sec} to the complete flags in $N$, which is invariant
under parallel transport and satisfies
\begin{equation}\label{bwf:finite}
             \int_{\rm pl}|\mathcal L\log\|v_j\||\,dA
                     <\infty\qquad (1\le j<m).
\end{equation}
\end{theorem}

The proof in \cite[\S10]{GHX} takes averages of the exterior powers of
$G(p,q)$ on annuli. For application to the normal bundle, we recall below
an integral inequality.

\subsubsection*{Integration convention}
Suppose that $u$ is intrinsic, measurable, smooth along plaques and bounded
above, and that $(\mathcal L u)^-$ is integrable. Then
\begin{equation}\label{bwf:integration}
 \int_{\rm pl}|\mathcal L u|\,dA<\infty,\qquad
                   \int_{\rm pl}\mathcal L u\,dA\le0 .
\end{equation}
In fact, by Jensen's formula and the generalized form of
Theorem~\ref{ajr:main}, for any reference area in \textup{(a)} we have
\[
 \frac2\pi[\mathcal L u\,dA]_\omega
   =\lim_{r\to\infty}\frac{M_r u-u(0)}{J_r(\omega;0)}\le0
\]
since $J_r(\omega;0)\to\infty$. Thus the conditional expectation of the
positive part does not exceed the conditional expectation of the integrable
negative part. Integration gives the above two conclusions, which also hold
on probability lifts invariant under parallel transport.

\subsection{Bott parallel transport in finite charts}\label{bwm:sec}

We return to the case in Section~\ref{sec:dense} where cylinders have been
excluded, with $w:W\to U$ and $B$ as in \S\ref{stube:setup}, and almost
every leaf has an injective parametrization $y:\C\to W^\circ$. For the
normal metric and flags, we use the adapted charts in
Theorem~\ref{log:charts}. In the chart formulas, $TU$ denotes the tangent
bundle of the chart and $N_U$ its quotient by the image of the anchor
where the vector field does not vanish. We take a smooth invariant metric
on the whole tangent bundle and the induced metric on this quotient.
The differential identifies the abstract primitive line bundle on the
adapted chart with the pullback of the one on the ordinary chart.

We retain the reference area on $W$ and write $y_U=w\circ y$. Since the
plane avoids the invariant branches, it lies entirely in the regular open
set of the adapted charts where the group action is free. For $K=B^\vee$,
Lemma~\ref{lem:time} gives
\begin{equation}\label{bwm:degree}
                  K\cdot R=w^*K\cdot R_W=0 .
\end{equation}

\paragraph{Univalence in chart time.}
On a ball invariant under the stabilizer, we take a weighted average using
the character at the center to choose a frame satisfying $g_*V=\chi(g)V$.
On compact subcharts, the flow $\phi(s)$ starting from the lifted marked
point exists on a uniform time disc and avoids the zeros of the vector
field by uniqueness. The inverse image of the deleted set does not contain
the initial time and hence is discrete. Its complement is connected and
projects into the same ordinary leaf. Thus any omitted time would give an
analytic end, which has been excluded by Corollary~\ref{iend:leaf}.

Ramification does not shrink the time disc. In an adapted coordinate $t$
with invariant branch $t=0$, the flow satisfies $t'=t\,u$, where $u$ is
holomorphic. Hence a trajectory starting off the branch cannot reach this
branch in finite chart time.

The variational equation gives $\|\phi'(s)-\phi'(0)\|\le C|s|\|\phi'(0)\|$,
and integration along chords proves univalence on a fixed disc. If
$g\phi(a)=\phi(b)$, put $Ts=b+\chi(g)(s-a)$. On the convex domain where
both times lie in this disc, uniqueness gives $g\phi(s)=\phi(Ts)$. When
$a,b$ are sufficiently small, by finiteness of the group the first
$\ord(g)$ iterates of $a$ all stay in this disc, and then univalence gives
$T^{\ord(g)}a=a$. The orbit average is a fixed point of $T$, hence its
image is fixed by the group element, and freeness of the action gives
$g=1$. Thus the projected trajectory is univalent.

In the metric induced by some Cartier power, put $w_U=\|y_U'\|_B$. For the
chosen frame $b$, the affine coordinate $Z(s)$ of the projected orbit
through $p$ satisfies $|Z'(0)|w_U(p)=\|b(p)\|\asymp1$. By Koebe's theorem,
the inverse map exists on $|q-p|<2c/w_U(p)$ and takes values in the fixed
time disc. Then by the Cauchy estimate, on the disc of half the radius the
modulus of its derivative is bounded above by $Cw_U(p)$.

\begin{corollary}\label{bwm:flags}
The direction lift $Y=(y_U,[V])\in\PP(TU)$ has finite plaque area. For each
$m\ge1$, there exists a transported probability lift to complete normal
flags satisfying \eqref{bwf:finite} in the quotient metric of the chart
tangent bundle. Here the differentials of the holonomy maps give the
parallel transport.
\end{corollary}
\begin{proof}
Since the derivatives are bounded on compact charts, both the embedding
area on $W$ and the chart area on $U$ are bounded below by some fixed
positive multiple of the area of the spatial projection. The area of this
projection is infinite (otherwise extension across the point at infinity
would give a rational curve). Thus both areas have infinite mass on the
plane, and by \S\ref{stube:setup} both have finite total plaque mass, which
verifies condition (a) of Theorem~\ref{bwf:main}.

Apply \eqref{bwf:integration} to the logarithm of the norm of the anchor
map, which is bounded from above. By \eqref{pla:second}, up to a chart area
term, its Hessian controls the vertical energy of $[V]$, thus proving the
assertion on $Y$. When $m=1$, the flag is unique.

When $m\ge2$, take the above length $w_U$. The Hessian of its logarithm is
the curvature of $K$ up to a normalization factor, hence (b) follows from
\eqref{bwm:degree}. The normal bundle is the pullback of the universal
quotient bundle on $\PP(TU)$ by $Y$, and (c) follows from the area estimate
and the projection to $U^\circ$.

For (d), a parallel frame on the plane gives joint holomorphicity. In chart
time, the variational equation gives bounds for the differential of the
flow and its inverse. This still controls the transport in both directions
on the quotient bundle and the speed of $[V]$ even when $|V|$ is very
small, thus proving \eqref{bwf:small}.

For (e), the projection of a sufficiently short image loop lies in a single
finite quotient chart. On the common open set of free action, the endpoint
of its lift is the image of the starting point under some group element.
With $N_p$ fixed, the action on the universal quotient bundle induces an
action on the projectivized Hom bundle, hence the two endpoints in this
bundle are also related by the same group element. After repeating the loop
as many times as the order of this element, the lift is closed, and by the
invariance of the metric, the length of each turn remains unchanged. By
compactness and the uniform bound on the group orders, the entire closed
lift of each sufficiently short loop lies in a single coordinate
neighborhood, which may depend on the loop.
\end{proof}

\subsection{Measured planes and reference area}\label{bda:sec}

From now on, we choose the radii according to the area on $W$, even for
quantities measured in the charts of $U$. In an affine coordinate centered
at the marked point, put
\[
 \omega=y^*c_1(H_W)=v^2dA,\qquad
 m(r)=\omega(D_r),\qquad T(r)=J_r(\omega;0).
\]
Here $H_W$ is endowed with its embedding metric. The chart area is
$v_U^2dA$, where $v_U=\|y_U'\|$.

\section{Ordering of the slopes of the normal quotient bundles}\label{main:slopes}

\subsection{Area and curvature on transported flags}\label{dch:sec}

Fix a transported probability lift to complete normal flags satisfying
\eqref{bwf:finite}, as in Corollary~\ref{bwm:flags}. Let $P_j$ be the
steps of the normal flag $P$ and $\widehat P_j$ their inverse images in
the chart tangent bundle, where $\widehat P_0$ is the line spanned by
the vector field. Choose nonzero parallel volume elements
$\xi_j\in\det P_j$, put $\xi_0=1$, and write
\[
 \begin{aligned}
  h_j&=\log\|\xi_j\|_U,&
  e_j&=\log\|a_U\|+h_j,\\
  F_j&=2\partial_z e_j,&
  \kappa_j&=(\Delta e_j/2\pi)dA,\qquad 0\le j\le m ,
 \end{aligned}
\]
where $B_U=B$ is the abstract primitive line bundle on the adapted charts
of $U$, and $a_U:B_U\to TU$ is its anchor map. Changing the parallel volume
elements only adds constants to the logarithmic norms, hence both $F_j\,dz$
and $\kappa_j$ are intrinsic.

The same curvature formula relates the absolute mass of each signed source
and the energy of the moving flag to the areas of the transported planes.

\begin{proposition}\label{dch:main}
Each $|\kappa_j|$ has finite total plaque mass, and the chart areas of the
point and of the planes $\widehat P_j$ in the ambient space also have
finite total plaque mass. Let $\chartenergy$ be the sum of the squares of
the speeds of the point and the planes multiplied by a sufficiently large
constant, and put $\nu=\chartenergy\,dA$. Then we have
$\sum_{j=0}^m|\kappa_j|\le\nu$ in the sense of measures, and almost surely,
for every $t>0$, we have
\begin{equation}\label{jtr:max}
 \sum_{j=0}^m|\kappa_j|(D_t)\le\nu(D_t)\le C_{y,P}m(t).
\end{equation}
\end{proposition}
\begin{proof}
By Corollary~\ref{bwm:flags}, the plaque areas of the point and the
direction of the vector field are both finite. Thus, by \eqref{pla:second}
and the curvature of the universal quotient bundle, the Hessians of the
logarithmic norms of the anchor map and $\det N$ are integrable. For the
intermediate ranks, it suffices to use \eqref{bwf:finite} directly.

Since $e_j$ is the logarithmic norm of an exterior product in the ambient
space in \S\ref{pla:sec}, both the integrability of the squares of the
vertical speeds and the measure inequality follow from \eqref{pla:second}.
Applying Theorem~\ref{amax:main} to $\nu$ with $\omega$ as denominator
gives \eqref{jtr:max}.
\end{proof}

\paragraph{Pointwise estimates in the finite quotient charts.}
\label{ddk:sec}
For $w_U=\|y_U'\|_{B_U}$, Lemma~\ref{pla:time} gives the uniform estimates
\begin{equation}\label{ddk:bounds}
 |F_j|\le Cw_U,\qquad \chartenergy\le Cw_U^2,\qquad
 w_U\le C\left(\sqrt{\chartenergy}+\sum_{j=0}^m|F_j|\right).
\end{equation}
In $y_U'=gV$ we have $|g|\asymp w_U$. Since $V$ and $A$ are bounded on
compact subcharts, the speed of the point, the absolute values of the
traces after multiplication by $g$ and the Hilbert--Schmidt norms of the
blocks $(1-\Pi_i)gA\Pi_i$ are all bounded by $Cw_U$. For the matrix $A$ in
the Chern variational equation, the norm of each block is just the
corresponding vertical Pl\"ucker speed, which proves the first two
estimates. Conversely, these speeds and the speed of the point are all
$O(\sqrt{\chartenergy})$, and combining this with the non-nilpotency in
Theorem~\ref{log:charts} gives the last estimate.

\begin{theorem}\label{bda:main}

Suppose we are in the setting of \S\ref{bwm:sec}, including the intrinsic
form $F\,dz$ whose signed source $\sigma$ has positive conditional mean,
and the estimates \eqref{eq:log1}--\eqref{eq:log2} of
Section~\ref{sec:dense}. There exists a transported probability lift to
complete normal flags satisfying \eqref{bwf:finite}. On each fixed such
lift, almost surely, the following estimates hold for every parallel
normal frame $(v_{1,U},\ldots,v_{m,U})$.
\begin{equation}\label{bda:input}
 m(r)=O_{y,\epsilon}(r^{1+\epsilon})\quad(\epsilon>0),
 \qquad
 \sum_{k=1}^m M_r\log^+\|v_{k,U}\|\ \text{has finite order}.
\end{equation}
\end{theorem}
\begin{proof}
The existence is given by Corollary~\ref{bwm:flags}. Fix any such lift
of finite energy and temporarily take \(\Omega=\omega+\nu\) as the smooth
positive reference area on the lifted space. For the projection \(p\)
to the base space, applying the Jensen ratio theorem on the two spaces
gives
\[
[\sigma]_{\Omega}
=\frac{[\sigma]_\omega^{\rm base}\circ p}{[\Omega]_\omega^{\rm lift}}>0,
\qquad 1\le [\Omega]_\omega^{\rm lift}<\infty
\quad\text{almost surely}.
\]
Indeed, the Jensen integrals of \(\sigma,\omega\) are unchanged under
lifting, while \(\nu\) has finite total plaque mass. The two reference
areas on the lifted space have the same null sets.

The proof of \eqref{eq:log1}--\eqref{eq:log2} only uses pointwise estimates
with upper bound $Cw_U$, hence it also applies to coefficients depending on
the flag. In a fixed affine coordinate, $\omega\le\Omega$ gives the disc
estimate for $\Omega$. By the finite and positive limiting ratio, we have
$o(1+J_r\omega)=o(1+J_r\Omega)$ on the event that $\Omega$ is of finite
order (make these comparisons at the fixed marked point before
renormalizing the affine coordinate). The means of the sources need not be
positive. For each $0\le j\le m$, partition the lifted space according to
the least positive integer $n$ satisfying $[\kappa_j+n\sigma]_\Omega>0$,
and all these pieces are saturated. On each piece, apply the signed growth
lemma to $F_j+nF$, whose source is bounded in absolute value by
$(1+nC)\Omega$ and whose coefficient is bounded in absolute value by
$C_n w_U$, and the finiteness of the order of $1+J_r\Omega$ implies that of
$1+J_r\omega$. At a fixed marked point, changing the affine unit only
affects the constants in the logarithmic estimates. Finally apply the same
lemma to $F$ on the base space.

Subtracting $nF$ gives the first estimate below. For the speed, use
\eqref{ddk:bounds} and the Cauchy--Schwarz inequality in the following form
$\int_{D_r}\sqrt{\nu/dA}\,dA\le\sqrt{\pi}r\sqrt{\nu(D_r)}$. Thus, on each
fixed lift, almost surely, for every $\epsilon>0$ we have
\begin{equation*}\tag{\ref*{bda:input}a}\label{eq:fixed-flag-integrals}
 \int_{D_r}|F_j|\,dA=O(r^{2+\epsilon})\quad(0\le j\le m),
 \qquad \int_{D_r}w_U\,dA=O(r^{2+\epsilon}).
\end{equation*}
Since the speed depends only on the base space, taking the marginal
distribution of the probability lift on the base space gives the descent of
this estimate to the base space.

For every parallel vector \(\xi\ne0\), the variational equation on the
quotient bundle shows that the absolute value of the radial derivative of
its logarithmic norm is bounded by \(Cw_U\), hence
\[
M_r\log^+\|\xi\|\le\log^+\|\xi(0)\|
      +\frac C{2\pi}\int_{D_r}\frac{w_U(z)}{|z|}\,dA(z)
      = O_{\xi,y,\epsilon}(r^{1+\epsilon}).
\]
By smoothness the contribution of the inner disc is bounded. On
\(2^k<|z|\le2^{k+1}\), the contribution is \(O(2^{k(1+\epsilon)})\). These
estimates on the base space hold on every subsequent probability lift. For
the individual \(F_j\), repeat the above argument on the chosen lift.
\end{proof}
The mass on the plane is infinite, hence $T(r)/\log r\to\infty$. By
monotonicity and $m(r)\log2\le T(2r)$, the two functions have the same
order $d=\operatorname{ord}m(r)=\operatorname{ord}T(r)\le1$.

Among the transported probability lifts in Theorem~\ref{bda:main}, we
seek one whose conditional slopes are nondecreasing. Changing only $P_j$
amounts to choosing a line in $P_{j+1}/P_{j-1}$, hence it suffices to
compare adjacent slopes (Theorem~\ref{bsf:main}). We first work on any
transported probability lift satisfying \eqref{bwf:finite}.
The estimates \eqref{bda:input} on the base space hold on every such lift.

\subsection{Logarithmic norms and field speed}\label{jtr:sec}

The correction term $1/a$ in the Cauchy kernel cancels the leading term at
infinity. A sublinear mean estimate along some sequence of discs suffices
to reduce the entire function remainder to a constant.

\begin{lemma}\label{sfl:kernel}
Let $F\in L^1_{\rm loc}(\C)$ be smooth near the origin and satisfy
$\partial_{\bar z}F=\pi\kappa$ in the sense of distributions. Suppose that
the complex measure satisfies $|\kappa|(D_r)=O(r^s)$ at infinity ($0<s<2$),
and that along some unbounded sequence the disc mean of the absolute value
of $F$ is $o(r)$. Then almost everywhere we have
\begin{equation}\label{sfl:pot}
 F(z)-F(0)=\int_{\C}\left(\frac1{z-a}+\frac1a\right)d\kappa(a).
\end{equation}
When $s<1$, the disc mean of the absolute value of the uncorrected
transform tends to zero.
\end{lemma}
\begin{proof}
Fix $\max(1,s)<t<2$. The disc mean of the absolute value of the corrected
kernel is at most $C/r+1/|a|$ for $|a|\le2r$, and at most $2r/|a|^2$
outside this range. By dyadic summation and smoothness near zero, the mean
of the absolute value of the integral is $O(r^{t-1})$. When $s<1$, the
uncorrected kernel gives $O(r^{s-1})$ by the estimates $C/r$ and $2/|a|$.
Subtract the corrected transform from $F$. By the Cauchy kernel identity,
the resulting difference is an entire function, and the mean of its
absolute value along the given sequence is $o(r)$. By the interior
derivative estimate it is a constant, while the transform is continuous at
zero and takes the value zero there.
\end{proof}

The first estimate below reduces the entire remainder in the Cauchy formula
for $F_j$ to a constant. The second estimate will play the same role for
the cutoff tests in Appendix~\ref{app:comparison}.

\begin{theorem}\label{boa:main}
On each fixed lift of \S\ref{dch:sec}, almost surely, for every
$\epsilon>0$ and $0\le j\le m$ we have
\begin{align}
 r^{-1}\int_{D_r}|F_j|\,dA
                 &= O_{y,P,\epsilon}(r^{1+\epsilon}),
                                      \label{boa:means}\\
 \int_{D_r}w_U\,dA&= O_{y,\epsilon}(r^{2+\epsilon}).
                                      \label{boa:speed}
\end{align}
The second estimate also holds at almost every marked point on the base
space.
\end{theorem}
\begin{proof}
Fix the lift before discarding any null set. Dividing the first estimate of
\eqref{eq:fixed-flag-integrals} by $r$ gives \eqref{boa:means}, and the
second estimate is just \eqref{boa:speed}. Since $w_U$ is independent of
the flag, we push only the latter estimate down to the base space.
\end{proof}

\subsubsection*{Constant differential forms when the order is less than one}

When the order is less than one, the Cauchy integral converges absolutely
at infinity, and the remaining constant is intrinsic as the coefficient of
a differential form.

\begin{proposition}\label{jtr:drift}
On the saturated part $d<1$ of the same lift, almost surely we have
\begin{equation}\label{dch:tail}
  F_j(z)=c_j(\infty)+\int_{\C}\frac{d\kappa_j(a)}{z-a},
  \qquad
  c_j(\infty)=F_j(0)+\int_{\C}\frac{d\kappa_j(a)}a .
\end{equation}
The differential form $c_j(\infty)\,dz$ is intrinsic and measurable on this
lift, and $c_0(\infty)=0$.
\end{proposition}
\begin{proof}
For $d<s<1$, it follows from \eqref{jtr:max} that at infinity we have
$|\kappa_j|(D_t)=O_{y,P,s}(t^s)$. Dividing \eqref{boa:means} by $\pi r$
shows that for every $\epsilon>0$, the disc mean of $|F_j|$ is
$O(r^\epsilon)$, hence is $o(r)$. Lemma~\ref{sfl:kernel} gives
\eqref{dch:tail}, where the correction term converges absolutely.

When $j=0$, the logarithm $e_0$ of the norm of the anchor map is bounded
from above. Since $T(r)=O(r^s)$, Jensen's formula and \eqref{jtr:max} give
$M_r|e_0|=O(r^s)$, and radial integration gives
$\|e_0\|_{L^1(D_{2r})}=O(r^{s+2})$. Now applying \eqref{ala:local} with
$q=1$ and $a=t=r$ gives that the disc mean of $|F_0|$ is $O(r^{s-1})$. By
Fubini's theorem, the disc mean of the absolute value of the Cauchy
integral also satisfies the same estimate. When $|a|\le2r$, the integral of
the absolute value of the kernel over $D_r$ is $O(r)$. When $|a|>2r$,
integrate the upper bound $2/|a|$ with respect to $|\kappa_0|$ on
successive dyadic annuli. Both means tend to zero, hence $c_0(\infty)=0$.

The absolutely convergent Cauchy integral of the smooth source transforms
as a differential form. Its difference from $F_j$ is therefore intrinsic
and measurable.
\end{proof}

\subsection{Changing one step of the flag}\label{bsf:sec}

In the setting of Proposition~\ref{dch:main}, let $m\ge2$, and suppose that
in each chart the linearization of the vector field at each zero is
non-nilpotent. For transported flags of finite energy, take $\omega=v^2dA$
on $W$ and the quotient metric on $U$. Take $h_i$ as in \S\ref{dch:sec},
and put
\[
        \mathcal L=\partial_z\partial_{\bar z},\qquad
        \mathscr D_i=\int_{\rm pl}\mathcal L h_i\,dA,
\]
where the plaque integral includes the flag kernel. Further put $h_0=0$,
and denote by $\mathscr D_i(A)$ the integral restricted to $A$.

\begin{theorem}\label{bsf:main}
There exists a transported probability lift of finite energy to complete
normal flags such that on every saturated restriction of this lift we have
\begin{equation}\label{bsf:convex}
       2\mathscr D_j\le\mathscr D_{j-1}+\mathscr D_{j+1}
                                \qquad(1\le j<m)
\end{equation}
and hence the conditional slopes of the logarithmic norms on the successive
line quotient bundles are almost surely nondecreasing. If the first slope
is strictly positive, then all the other slopes are also strictly positive.
\end{theorem}

\begin{proof}
We follow the proof of \cite[Theorem~11.5]{GHX}. The change in the
curvature assumption affects only the estimates before minimization.
Corollary~\ref{bwm:flags} gives the initial distribution.
Proposition~\ref{dch:main} and \eqref{ddk:bounds} give the curvature,
energy and speed estimates on each fixed lift. The required growth bounds
are \eqref{bda:input}, proved here for the signed source.
Theorem~\ref{boa:main} and Proposition~\ref{jtr:drift} give the estimates
for averages and the sublinear case. In the minimization procedure of
\cite[\S11]{GHX}, one can replace a single step of the flag on any
saturated set while keeping the flag unchanged on the remaining part, and
the contributions of the unchanged terms cancel each other. Thus the
rank-two comparison gives \eqref{bsf:convex} on every saturated
restriction.

In particular, with respect to the sigma-algebra $\mathcal I$ of saturated
sets, the conditional slopes
\[
  s_i=\mathbf E[\mathcal L(h_i-h_{i-1})/v^2\mid\mathcal I]
\]
are nondecreasing. The integrability for $i=m$ follows from
Proposition~\ref{dch:main}.
\end{proof}

\section{Concentration near the zeros of the field}\label{main:zeros}

In order to integrate by parts near the zeros of the vector field, we
suitably modify the method of \cite[\S12]{GHX} and use the fixed twist in
Lemma~\ref{dense:twist} to give Wronskian sections.

\subsection{Comparison of logarithmic poles}\label{poles:comparison}

We use a comparison principle for generalized Lelong numbers inspired by
Demailly \cite[Theorem~2.1]{DemLelong}. On a complex space with local
embeddings, smooth functions are locally the restrictions of smooth
functions on the ambient space. In finite quotient charts, we take
invariant smooth functions and invariant positive closed currents on the
covering spaces which are compatible under changes of charts. As in
\S\ref{submass:sec}, we integrate by means of a partition of unity and
divide by the order of the group. Since the terms involving derivatives of
the partition of unity cancel each other, applying Stokes' formula chart by
chart gives the global Stokes' formula.

The following quantity describes the boundary term lost in integration by
parts outside $Z$. Expressing it as a limit of positive integrals over
shrinking shells, we can use it to compare different tuples of defining
functions.

\begin{lemma}\label{pwr:comparison}
Let $R$ be a positive closed current of bidimension $(1,1)$ and $Z$ a
compact analytic set of trace measure zero. Take a compactly supported
smooth function $\chi\ge0$ which is identically one near $Z$. For a function
locally of the form $u=-\log\|g\|$, where $g$ is a holomorphic tuple with
common zero set contained in $Z$ and the norm comes from a smooth
Hermitian metric, define
\[
 \mathfrak d_R(u)=\int_{Z^c}\chi\,\ddc u\wedge R
                              -\int u\,\ddc\chi\wedge R .
\]
This number is finite and independent of the choice of $\chi$. For any
smooth probability density $\psi$ with support relatively compact in
$(0,\infty)$, we have
\begin{equation}\label{pwr:limit}
 \mathfrak d_R(u)=\lim_{j\to\infty}
  \frac1j\int_{Z^c}\chi\psi(u/j)\,du\wedge d^cu\wedge R .
\end{equation}
Let $v$ have the same properties, with pole set $Z$. If $u\le h v+O(1)$
near $Z$ for some $h>0$, then $\mathfrak d_R(u)\le h\mathfrak d_R(v)$.
\end{lemma}

\begin{proof}
Write $\rho_j(t)=\psi(t/j)/j$ and choose $\theta_j$ such that
$\theta_j(t)=t$ for $t\le0$ and $\theta_j''=-\rho_j$. This function is
constant for $t$ sufficiently large, hence $\theta_j(u)$ is smooth even at
the poles. For $j$ sufficiently large, it agrees with $u$ on the support of
$\ddc\chi$. Outside $Z$ we have
$\ddc\theta_j(u)=\theta_j'(u)\ddc u-
\rho_j(u)\,du\wedge d^cu$.
By Stokes' formula, the integral with index $j$ on the right hand side of
\eqref{pwr:limit} is equal to
\[
   \int_{Z^c}\chi\theta_j'(u)\,\ddc u\wedge R
                                -\int u\,\ddc\chi\wedge R .
\]
The log norm formula gives a fixed smooth form as an upper bound for
$\ddc u$ outside the poles. Since $0\le\theta_j'\le1$ and the difference in
the above expression is nonnegative, Fatou's lemma shows that the weighted
negative part has finite mass. Then the dominated convergence theorem gives
\eqref{pwr:limit}, and applying Stokes' formula outside $Z$ shows that this
quantity is independent of the choice of the cutoff function.

For $A>h$, put $w_t=\min_{\rm sm}(u+t,Av)$, where the minimum is smoothed
by a centered mollifier so that the smoothed minimum agrees exactly with
the original minimum when the absolute value of the difference of the two
arguments is greater than one. Fix $t$. Near $Z$ we have
$Av-u\ge(A-h)v-O(1)$, hence the minimum here is equal to $u+t$, so that
$w_t-u$ extends smoothly near $Z$ as the constant $t$. Using the same
integration convention for $w_t$, we obtain from Stokes' formula and the
vanishing of the trace measure on $Z$ that
$\mathfrak d_R(w_t)=\mathfrak d_R(u)$. By concavity and the property that
the first partial derivatives are nonnegative and have sum one, we obtain a
uniform upper bound for $\ddc w_t$ outside $Z$. On compact subsets of $Z^c$
we eventually have $w_t=Av$, and the reverse Fatou lemma gives
$\mathfrak d_R(u)\le A\mathfrak d_R(v)$. It suffices to let
$A\downarrow h$.
\end{proof}

\subsection{Zero degree and concentration of the singular ideal}\label{pwr:section}

For a nonzero coherent ideal $J$ on $U$, choose a norm given by smooth Hermitian
metrics on local generating tuples, take $\chi=1$ and put
$e_J(R)=\mathfrak d_R(-\log\|J\|)$. For $R=w_*R_W$ in \S\ref{stube:setup},
the set $V(J)$ has trace measure zero. Comparison in both directions shows
that this defect is independent of the choice of generators and metric. For
the reduced set $S$, write $e_S=e_{I_S}$.

We estimate the upper bound of this defect by comparing two characteristics
of the Wronskian. Under the following assumptions, its degree with respect
to the current grows at most linearly with the number of sections, while
its order of vanishing along the singular ideal grows faster.

\begin{theorem}\label{pwr:main}

Consider a rational foliation with a Zariski dense leaf. Let $K$ be the
dual of the saturated line bundle of the foliation on the ordinary small
charts of \S\ref{quo:sec}, viewed downstairs as a $\Q$-Cartier class. Let
$S$ be the reduced image of the zero sets of its primitive vector fields.
Let $K^+$ be a $\Q$-Cartier class on $U$ admitting a fixed twist $H$ pulled
back from a very ample class on $Z_0$ and satisfying condition
\eqref{pwr:growth} below, where $r_+$ is the Cartier index of $K^+$.
Suppose that the positive closed current $R_W$ of bidimension $(1,1)$ has
zero trace mass on every proper algebraic subset. If
$R_W\cdot w^*K=R_W\cdot w^*K^+=0$, then
\begin{equation}\label{pwr:zero}
                         e_S(R)=0,\qquad R=w_*R_W .
\end{equation}
Similarly, for any ideal $J$ satisfying $V(J)\subset S$, we have
$e_J(R)=0$.
\end{theorem}

\begin{proof}
Let $r_K$ be the Cartier index of $K$. Our hypothesis is
\begin{equation}\label{pwr:growth}
             \sup_{a\ge0,\ r_+\mid a} h^0(U,H+aK^+)=\infty .
\end{equation}
By \eqref{pwr:growth}, we can choose $N$ linearly independent sections of
some $H+aK^+$, which are still linearly independent on every regular germ
of the dense leaf. Taking a basis with distinct orders of vanishing in a
flow coordinate, we obtain a nonzero Wronskian $\mathcal W$. Changes of
frame and of the vector field generator both act on the rows in a
triangular way, so $\mathcal W^{r_K}$ is a section of
\begin{equation}\label{pwr:class}
           r_K\left(NH+NaK^++\binom N2 K\right).
\end{equation}
By normality, this section extends across subsets of codimension two. The
derivative rows contribute $K$ and the sections contribute $K^+$. Since
$aK^+$ is Cartier, agreement in codimension one shows that on each small
chart this section differs from the same power of the primitive Wronskian
only by a unit factor.

In a chart of dimension $d$, let $I=(V_1,\ldots,V_d)$ be the coefficient
ideal of $V$. By induction, the coefficient in $V^i$ of $\partial^\alpha$
belongs to $I^{|\alpha|}$. Indeed, $V$ preserves each $I^k$, and raising
the order of differentiation contributes a factor $V_j$. Expand the
determinant in rows consisting of ordinary partial derivatives. The
multi-indices in each nonzero term must be distinct. Put
$q=\binom{d+M-1}{d}$. At most $q$ indices have order less than $M$, so
\begin{equation}\label{pwr:order}
        \mathcal W\in I^{M(N-q)}\qquad(q<N).
\end{equation}
Take $N=2q$. On a finite covering, the Nullstellensatz gives a uniform $h$
such that $I^h\subset I_S\OO_{\rm chart}$. For $P=\mathcal W^{r_K}$, we
have
\[
 -\log\|I_S\|\le\frac{2h}{r_K MN}(-\log\|P\|)+O(1).
\]
Indeed, on each chart $P^h$ belongs to the pullback of $I_S^{r_K MN/2}$. In
the comparison take $Z=\{P=0\}$, which contains $S$ and has trace measure
zero, so replacing $S$ by $Z$ in the first integral of $e_S(R)$ does not
change the value of the integral. Outside $Z$, the form $\ddc(-\log\|P\|)$
is the curvature of \eqref{pwr:class}. By Lemma~\ref{pwr:comparison} and
$K\cdot R=K^+\cdot R=0$ we obtain
\[
 0\le e_S(R)\le\frac{2h}{r_K MN}\mathfrak d_R(-\log\|P\|)
                 =\frac{2h}{M}R_W\cdot w^*H .
\]
Let $M\to\infty$. If $V(J)\subset S$, then the inclusion $I_S^b\subset J$
and the same comparison give $e_J(R)\le b e_S(R)=0$.
\end{proof}

We also need this vanishing on finite covers and flag bundles. An upper
bound for the pushforward current suffices to control the contribution
near the inverse image of the zero set.

\begin{corollary}\label{pwr:shell}
In the setting of Theorem~\ref{pwr:main}, let $\pi:Y\to U$ be a holomorphic
map from a compact complex space which may be equipped with compatible
finite quotient charts. Let $Q$ be a positive closed current of bidimension
$(1,1)$, of finite mass with respect to a smooth metric, with zero trace
mass on $Z=\pi^{-1}S$, and satisfying $\pi_*Q\le C R$. In the quotient
case, $Q$ is given by compatible invariant positive closed currents on the
covering spaces. Mass and trace are computed in the charts, while $\pi_*Q$
is computed using the current on the coarse space given locally by
$|G|^{-1}p_*Q_{\rm chart}$, where the quotient map $p$ has group $G$.

Let $J$ be a coherent ideal with zero set contained in $Z$ (in the quotient
case, it may be given by compatible invariant ideals on the charts). Choose
a norm given by smooth Hermitian metrics on local generating tuples and
put $u=-\log\|J\|$. Then outside $Z$, $\ddc u$ is absolutely integrable with
respect to $Q$ and the signed integral is zero. For fixed $0<c<C'$,
we have
\begin{equation}\label{pwr:energy}
 \int_{cj\le u\le C'j}du\wedge d^cu\wedge Q=o(j).
\end{equation}
On compact subblocks of the charts, the projective energy of the tuple of
generators is finite up to the poles. The shell estimate still holds after
changing local generators and metrics on these subblocks.
\end{corollary}
\begin{proof}
For $v=-\log\|I_S\|$, choose the metrics on the local generating tuples
to be smooth in local embeddings of the coarse space $U$. Taking $\chi=1$ in
\eqref{pwr:limit}, we can extend the nonnegative shell forms by zero near
$S$ and pull them back to the charts of $Y$. Thus by $\pi_*Q\le CR$ and
\eqref{pwr:zero} we obtain
\[
  0\le\mathfrak d_Q(v\circ\pi)\le C\mathfrak d_R(v)=0 .
\]
By the Nullstellensatz and compactness, some fixed power of the pullback
ideal $I_S\OO_Y$ is contained in $J$ on each chart, hence there exists
$h>0$ such that $u\le h(v\circ\pi)+O(1)$. Lemma~\ref{pwr:comparison} gives
the curvature assertion. Taking $\psi$ positive on $[c,C']$ gives the shell
estimate.

For local generators $g$, absorb the mixed terms in the log norm formula
into half of the vertical form, so that the vertical energy of $[g]$ is
bounded by a constant multiple of $-\ddc u$ plus a fixed multiple of a
smooth area form.

Changing generators or metrics amounts to adding to $u$ a bounded function
of finite gradient energy. Indeed, for another tuple of generators
$\tilde g=A g$, write $g=B\tilde g$ as in \S\ref{submass:sec}. At each
point of the closure of the graph of $[g]$, every vector in the
corresponding line satisfies $BA v=v$, hence $Av\ne0$ for $v\ne0$.
The logarithm of the ratio of the norms is smooth here, and its gradient
is controlled by the norms of the
derivatives of the base point and its projective lift. It suffices to
enlarge the shell by a fixed amount and use the square integrability of
these two derivatives.
\end{proof}

For the current in Section~\ref{sec:dense}, ergodicity shows that every
nonzero saturated restriction $R'_W$ is proportional to $R_W$. Take
$K^+=K$. The growth condition \eqref{pwr:growth} follows from
\eqref{eq:twist}, and we have $K\cdot R'=0$ by Lemma~\ref{lem:time}, hence
Theorem~\ref{pwr:main} applies to $R'=w_*R'_W$. In applying
Corollary~\ref{pwr:shell}, take $\pi=\Id_U$ and $Q=R'$ and use the
compatible currents on the charts in \S\ref{stube:setup}.

We have constructed the Wronskian in ordinary small charts. To pass to
adapted charts, we use the compatible closed lifts of finite mass in
\S\ref{stube:setup}. Take a metric on the coarse space and put
$v=-\log\|I_S\|$. For $\psi\ge0$ as in \eqref{pwr:limit}, put
$\beta_j=j^{-1}\psi(v/j)\,dv\wedge d^cv$ and extend it by zero near $S$. On
an adapted chart with group $\Gamma$, denote the quotient projection by $p$
and denote by $\widetilde R'$ the closed lift of $R'$ to all sheets. For
$0\le\chi\le1$ with support contained in a compact subchart, the projection
formula gives
\[
 \int\chi\,p^*\beta_j\wedge\widetilde R'
 \le |\Gamma|\int \beta_j\wedge R'=o(1).
\]
For the ideal $I_{\rm ad}$ of the adapted anchor map, we have locally
$(I_S\OO_{\rm chart})^h\subset I_{\rm ad}$, where $h$ can be chosen
uniformly, by Theorem~\ref{log:charts} and the Nullstellensatz. Thus
$-\log\|I_{\rm ad}\|\le h(v\circ p)+O(1)$, and applying the comparison
lemma on the compact system of charts shows that the defect of the
invariant norm of the adapted anchor map is zero. This use of the
projection formula requires no lower bound estimate for the differential of
the quotient map. At isolated zeros, we directly apply the projective
estimate and the strip estimate below on the smooth adapted chart.

\subsection{Radial estimate in the field time}\label{ff:section}

The following estimate will be used both at isolated zeros and in the
parameter charts of \cite[\S15.1]{GHX}. In the complex time coordinate of
the vector field, take the Euclidean norm $|\cdot|_{\rm time}$ for
differentials and let $d\tau$ be the product of the corresponding area
measure and the transverse measure.

In the puncture coordinate, the square of the logarithmic speed carries the
weight $|s|^{2b+2l}$. Closedness and a lateral cutoff give the extra factor
$|s|^{-l}$ needed below.

\begin{lemma}\label{ff:bound}
On the punctured product domain $0<|s|<r_0$ with lateral variables $h$, let
$T$ be a positive closed current directed by $V$, with time measure
$d\tau$. Put $u=-\log|s|$, and take a smooth nonnegative cutoff function
$\theta(h)$ with compact support. Suppose that on its support we have
$|V\log s|\asymp |s|^{b+l}$, where $b\ge0$ and $l>0$. Assume
\[
 \int |s|^b|d\theta|_{\rm time}\,d\tau<\infty,\qquad
 \int_{j\le u\le 2j}\theta|V\log s|^2\,d\tau=o(j).
\]
Then near $s=0$ we have
\begin{equation}\label{ff:gain}
                    \int\theta |s|^{2b+l}\,d\tau<\infty .
\end{equation}
\end{lemma}
\begin{proof}
On this support put $d\sigma=du\wedge d^cu\wedge T\asymp |s|^{2b+2l}d\tau$,
and take a smooth nondecreasing cutoff function $\rho(u)$ which is zero
near the outer boundary and identically one for sufficiently large $u$. Put
$\Phi_L(u)=\rho(u)/(e^{-lu}+e^{-lL})$.

Multiply $\theta\Phi_L(u)d^cu\wedge T$ by a smooth cutoff function
decreasing from one to zero on $j\le u\le2j$ with derivative $O(1/j)$, and
apply Stokes' formula. For fixed $L$, by the upper bound $\Phi_L\le e^{lL}$
and the shell energy estimate $o(j)$, the resulting error is $o(1)$. Since
$\ddc u=0$, $\Phi_L'\ge0$ and $\Phi_L|V\log s|\le C|s|^b$, by Fatou's lemma
we get
\[
 \int\theta\Phi_L'(u)\,d\sigma
       \le C\int |s|^b |d\theta|_{\rm time}\,d\tau .
\]
For sufficiently large $u$, as $L\to\infty$ we have
$\Phi_L'(u)\to l e^{lu}$. Applying Fatou's lemma again proves
\eqref{ff:gain}.
\end{proof}

\paragraph{A criterion in a projective chart.}
Let $p$ lie over $S$ on an ordinary small chart or an adapted chart,
possibly after a further finite root cover. Denote the positive closed
lifted current by $R$, and suppose, as for small charts in
\S\ref{stube:setup}, that its projection is bounded by a constant multiple
of the original current. On the unramified open set of full trace measure
we use the vector field time.

Let $v$ be the pullback of $-\log\|I_{\bar p}\|$ from the image point
$\bar p$. Take a cutoff function isolating $p$ and apply \eqref{pwr:limit}.
By positivity, this limit is bounded by a constant multiple of the defect
on the base space, and by Theorem~\ref{pwr:main} this defect is zero. For
any holomorphic tuple $G$ having $p$ as an isolated zero, by the
Nullstellensatz we have locally $u=-\log|G|\le h v+O(1)$, and hence by
Lemma~\ref{pwr:comparison} we get $\mathfrak d_R(u)=0$. Decomposing $VG$
into the components orthogonal and parallel to $G$, we obtain
\begin{equation}\label{ff:projective}
 \int |d[G](V)|_{\rm FS}^2\,d\tau<\infty,\qquad
 \int_{cj\le u\le Cj}\frac{|VG|^2}{|G|^2}\,d\tau=o(j)
\end{equation}
locally for $0<c<C$. The first estimate uses
$-\ddc u=[G]^*\omega_{\rm FS}$. The squared norm of the projection of
$VG/|G|$ onto the line spanned by $G$ is $4|\partial u(V)|^2$. To control
this term, apply \eqref{pwr:limit} with $\psi$ positive on $[c,C]$.

On the product domain of Lemma~\ref{ff:bound}, suppose that
$G=(s^D,s^Dh,\ldots)$ and $|G|\asymp|s|^D$, where $D>0$. Take $\theta$
identically one on $|h|\le1$ and supported in $|h|<2$. It then suffices to
verify $|V\log s|\asymp |s|^{b+l}$ there and $|Vh|\gtrsim |s|^b$ on
$1\le |h|\le2$.

In fact, $h$ consists of bounded affine coordinates of $[G]$ in a compact
subset of the chart $G_1\ne0$. Thus the first estimate controls $|Vh|^2$,
and on the support of $d\theta$ the latter controls
$|s|^b|d\theta|_{\rm time}$ up to a constant factor. Since
$|V\log s|\lesssim |VG|/|G|$ and $-\log|G|=-D\log|s|+O(1)$, the second
estimate controls the energy on radial shells.

\subsection{Cut-off functions at isolated zeros}\label{so:sec}

To make the derivative of the cutoff function with respect to the vector
field time sufficiently small, we need an estimate for the first power of
the speed. When the algebraic multiplicity of zero as an eigenvalue of the
linearization is at most one, the second assertion below gives this
estimate.

\begin{lemma}\label{so:zero}
Let $p$ be an isolated zero of the vector field on an ordinary small chart
or an adapted chart. For the coordinate radius $r$, the lifted current $R$
satisfies $\mathfrak d_R(-\log r)=0$. If the algebraic multiplicity of zero
in $dV_p$ is at most one, then for $0<c<C$ we have
\begin{equation}\label{ff:abs}
       \int_{\{e^{-Cj}<r<e^{-cj}\}}
                  \frac{|V|}{r}\,d\tau=o(j).
\end{equation}
Under this multiplicity assumption, there exist smooth invariant cutoff
functions $0\le\chi_j\le1$ which are identically one near $p$, have
successively shrinking supports and satisfy
$\int |d\chi_j|_{\rm time}\,d\tau\to0$.
\end{lemma}
\begin{proof}
Applying the above criterion to the coordinate tuple gives the first
assertion. For any tuple $G$ having $p$ as an isolated zero, there exists
$h>0$ such that $-\log|G|$ lies between $-\log r-O(1)$ and $-h\log r+O(1)$,
so that \eqref{ff:projective} applies to the shells in \eqref{ff:abs}. When
$dV_p$ is invertible, it suffices to take directly the coordinate tuple and
use $|V|\asymp r$.

Otherwise, choose coordinates $(X,t)$ such that the linear part is of the
form $(AX,0)$, where $A$ is invertible. By the inverse function theorem,
$x=VX$ together with $t$ gives new coordinates, in which we have
\begin{equation}\label{ff:form}
 Vt=t^\ell b(t)+O(r|x|),\qquad
 Vx=Ax+O(r)(|x|+|t|^\ell),
 \qquad b(0)\ne0,\quad\ell\ge2 .
\end{equation}
In fact, $Vt$ has no linear term, and since the zero is isolated, it cannot
vanish identically on $x=0$. The second equality is obtained by applying
$(x,Vt)$ to $VX$ in the original coordinates. The two radii are comparable,
hence we may enlarge the shells by adjusting $c,C$.

Take $G=(x,t^\ell)$. On $|x|\ge|t|^\ell$ we have $|Vx|\gtrsim|x|$ and
$|V|/r$ is bounded, hence by \eqref{ff:projective} we know that
\eqref{ff:abs} holds on this region. In the projective chart $h=x/t^\ell$
on $t\ne0$, the bound $|h|\le2$ gives $r\asymp|t|$ and
\[
 Vh=Ah+O(|t|),\qquad
 |V|/r\asymp |V\log t|\asymp |t|^{\ell-1}.
\]
Taking $s=t$, $D=\ell$, $b=0$, $l=\ell-1$, by the above criterion we get
\eqref{ff:gain}, so that the contribution from $|h|\le1$ is $O(1)$.

Finally, take an invariant norm in coordinates linearizing the group
action, and choose a smooth cutoff function of $-\log r/j$ which is zero
when the argument is less than one and one when it is greater than two. On
this shell the absolute value of its time derivative is at most
$C|V|/(jr)$, which proves the assertion.
\end{proof}

\section{The common Cauchy transform and two cases of growth}\label{main:alternatives}

After subtracting suitable constants, the rescaled logarithmic derivatives
converge to constant multiples of the same Cauchy transform. The slopes
determine these coefficients, while the constants subtracted may vary with
the scale. To control these constants, we use the cutoff functions at
isolated zeros in \S\ref{main:zeros}. Here we assume for the moment that
\eqref{asi:degrees} holds, which will be verified later for the minimizing
flag in Corollary~\ref{asim:main}.

\subsection{The common Cauchy transform at record radii}\label{acm:sec}

On the measured planes in \S\ref{ajr:sec} (including any transported lift),
fix $d=\operatorname{ord}m<s<2$. Maximizing $m(t)t^{-s}$ over $t\ge r$, we
obtain arbitrarily large record radii $R$ satisfying
\begin{equation}\label{acm:record}
                 m(tR)\le t^s m(R)\qquad(t\ge1).
\end{equation}
To cover the smoothed mass in Appendix~\ref{app:comparison}, we allow
$s\le s_*<2$ to vary and let $R\to\infty$, where the normalizing mass
$M=M(R)$ satisfies
\begin{equation}\label{acm:scale}
       M\to\infty,\qquad m(tR)\le t^s M\quad(t\ge1).
\end{equation}
Take a typical marked point as the origin and put $S_R(a)=a/R$. For an
intrinsic density $\xi$, write
\[
        \mu_R=\frac{(S_R)_*\omega}{M},\qquad
        \xi_R=\frac{(S_R)_*\xi}{M} .
\]
All measure limits below are taken in the vague topology.

\begin{theorem}\label{acm:main}
Fix countably many intrinsic complex measures $\xi$ which are absolutely
continuous on plaques and have finite total absolute plaque mass. Under
\eqref{acm:scale}, almost surely, the family $\mu_R$ is relatively compact,
and every limit $\mu$ satisfies
\begin{equation}\label{acm:mass}
   \mu(\overline D_t)\le\max(1,t^s)\quad(t>0),\qquad
   \mu(\overline D_1)=1\quad\text{if }M=m(R).
\end{equation}
If the exponent varies, take its upper limit. Along every such convergent
sequence, we have simultaneously for all the specified densities
\begin{equation}\label{acm:weak}
                    \xi_R\longrightarrow[\xi]_\omega\mu .
\end{equation}
Their total variations may also be included.

For the source terms $\kappa_j$ in this family, put
$d_j=[\kappa_j]_\omega$. Suppose that $F_j\in L^1_{\rm loc}(\C)$ is smooth
near the marked point, satisfies $\partial_{\bar z}F_j=\pi\kappa_j$, and
the disc mean of its absolute value is $o(r)$ along some unbounded sequence
(as is the case for $2\partial_z e_j$ in Theorem~\ref{boa:main}). For a
smooth nondecreasing radial cutoff function $\psi$ which is zero on $D_7$
and one outside $D_9$, put
\begin{equation}\label{acm:kernel}
 \begin{split}
  G(z)&=\int_{\C}\left(\frac1{z-a}+\frac{\psi(a)}a\right)
                                                      d\mu(a),\\
  c_j^\psi(R)&=F_j(0)+
          \int_{\C}\frac{1-\psi(a/R)}a\,d\kappa_j(a).
 \end{split}
\end{equation}
In $G$, the second term of the integrand is understood to be zero near
$a=0$. Then for every $1\le p<2$, in $L^p_{\rm loc}(\C)$ we have
\begin{equation}\label{acm:common}
    \frac{R}{M}F_j(Rz)
           =\frac{R\,c_j^\psi(R)}{M}
                         +d_jG(z)+o(1).
\end{equation}

If $\limsup s<1$, take $s_*<1$ on the tail of the sequence, and then in
\eqref{acm:common} we may take
\begin{equation}\label{acm:sublinear}
       c_j(\infty)=F_j(0)+\int_{\C}\frac{d\kappa_j(a)}a,
                  \qquad G(z)=\int_{\C}\frac{d\mu(a)}{z-a} .
\end{equation}
In this case, if the disc mean of the absolute value of $F_j$ tends to zero
along some unbounded sequence, then $c_j(\infty)=0$.
\end{theorem}

\begin{proof}
By \eqref{acm:scale}, the family $\mu_R$ is relatively compact in the vague
topology. Taking limits on open discs and letting the radii decrease gives
the upper bound in \eqref{acm:mass}. When $M=m(R)$, the closed unit disc
retains mass at least one. In the estimates of this proof the subscript
$y$ includes the extra parameter when working on a lift. By
Theorem~\ref{amax:main}, on the common set of full measure fixed before
choosing the sequence, we have
\[
       |\xi_R|(D_A)\le C_{y,\xi}\,m(AR)/M\le C_{y,\xi}A^{s_*}
                  \qquad(A\ge1).
\]
For $\phi\in C_c(D_A)$, take $\varphi(z)=\phi(Az)$, apply \eqref{ajr:test}
at radius $AR$ and multiply by the bounded factor $m(AR)/M$, which gives
\eqref{acm:weak}.

Put $K(z,a)=(z-a)^{-1}+\psi(a)/a$. Fix one radius $R_0$ of the sequence.
By the maximal estimate and \eqref{acm:scale} at $R_0$ with scaling factor
$t/R_0$, we have $|\kappa_j|(D_t)=O(t^{s_*})$ at infinity. Thus
Lemma~\ref{sfl:kernel} gives the equality below. For fixed $A\ge1$, as
$R\to\infty$ along the sequence with $\mu_R\to\mu$, we have
\[
 \frac R M(F_j(Rz)-c_j^\psi(R))
    =\int K(z,a)\,d(\kappa_j)_R(a)
    \longrightarrow d_jG(z)\quad\text{in }L^p(D_A).
\]
In the following error estimates the implied constants may also depend
on the fixed source $\kappa_j$ and the fixed upper bound $s_*$.
For $|a|>B>2A+10$ the kernel is $O_A(|a|^{-2})$. Summing over
dyadic annuli, we see that the tails for both the rescaled measures and
their limits are controlled by $O_{y,A}(B^{s_*-2})$. On a bounded set, cut
off the singularity continuously at distance $\epsilon$. By Minkowski's
inequality the error is controlled by $O_{y,A,B,p}(\epsilon^{2/p-1})$. For
the remaining part add a smooth outer cutoff function and then apply
\eqref{acm:weak}. When $s_*<1$, omit the correction term. The tail is then
$O_{y,A}(B^{s_*-1})$ and the last assertion of Lemma~\ref{sfl:kernel}
applies.
\end{proof}

Since $\partial_{\bar z}G=\pi\mu$ is real-valued, $\Re(G\,dz)$ is closed in
the sense of distributions. Its real-valued primitive
$u\in W^{1,p}_{\rm loc}(\C)$ ($1<p<2$) satisfies $2\partial_z u=G$ and
$\Delta u=2\pi\mu$.

\subsection{Isolated zeros with at most one slow variable}\label{asi:sec}

Apply Proposition~\ref{dch:main} with the metric on the finite charts of
$U$, where the linearization of the vector field at each zero is
non-nilpotent. On the transported probability lift take complete flags of
finite absolute curvature, and as in Theorem~\ref{acm:main} put
$F_i=2\partial_z e_i$, $\kappa_i=(\Delta e_i/2\pi)dA$ and
$d_i=[\kappa_i]_\omega$. Suppose that
\begin{equation}\label{asi:degrees}
          d_0=0,\qquad b_i=d_i-d_{i-1}>0\quad(1\le i\le m).
\end{equation}
We only need positivity of the conditional slopes. At each isolated zero of
the vector field where the algebraic multiplicity of zero in the
linearization is at most one, suppose there exist smooth cutoff functions
$0\le\chi_L\le1$ which are identically one near this zero, have shrinking
supports and satisfy
\begin{equation}\label{asi:shell}
          \int_{\rm pl}|d\chi_L|_{\rm time}\,d\tau
                                       \longrightarrow0 .
\end{equation}
Here $d\tau$ is the product of $w_U^2dA$ and the transverse measure. In
affine coordinates we have $|d\chi|_{\rm time}=|d\chi|/w_U$. We average
over the charts. By compactness and local finiteness of the branches, there
are only finitely many isolated zeros.

For a sequence $u=(u_0,\ldots,u_m)$, put $\delta_0u=u_0$, and for $i\ge1$
put $\delta_i u=u_i-u_{i-1}$. Using the common transform and centers in
\eqref{acm:common}, write
\[
    f_i^R(z)=\frac R M F_i(Rz),\qquad
                   C_i^R=\frac R M c_i^\psi(R).
\]
Write $f^R=(f_i^R)_{i=0}^m$ and $C^R=(C_i^R)_{i=0}^m$. We allow all scales
satisfying \eqref{acm:scale} with exponents bounded above by $s_*<2$ and
with $\mu_R\to\mu\ne0$. When $M=m(R)$, this includes every sequence of
record radii $R\to\infty$ with $s\le s_*<2$ along which $\mu_R$ converges
vaguely, since \eqref{acm:mass} guarantees that the limit is nonzero. When
$s_*<1$, we may use \eqref{acm:sublinear} instead. Put
$A_R=1+\max_i|C_i^R|$.

\begin{theorem}\label{asi:main}
On almost every marked plane, along every such sequence we have
\begin{equation}\label{asi:gate}
     \frac{1}{A_R}\min_{1\le i\le m}|\delta_i f^R|
                          \longrightarrow0\quad\text{locally in measure}.
\end{equation}
There exists $\eta\in(0,1)$ depending only on the vector fields on the
charts such that whenever
\begin{equation}\label{asi:small}
                 A_R^{1-\eta}M^{-\eta/2}\longrightarrow0 ,
\end{equation}
we have
\begin{equation}\label{sfl:gate}
 \min_{1\le i\le m}\frac{|\delta_i f^R|}{b_i}
                  \longrightarrow0\quad\text{locally in measure}.
\end{equation}
In this case, $G$ takes at most $m$ values almost everywhere.
\end{theorem}

\begin{proof}
Let $\chartenergy$ be the energy density in Proposition~\ref{dch:main}, so
that $|\kappa_i|\le \chartenergy\,dA$. Put
\[
        W_R(z)=\frac R M w_U(Rz),\qquad
        N_R(z)=\frac R M\sqrt{\chartenergy(Rz)} .
\]
On each fixed disc, by Theorem~\ref{amax:main} and \eqref{acm:scale} we get
$\|N_R\|_2=O_{y,P}(M^{-1/2})$. By \eqref{ddk:bounds} we get
\begin{equation}\label{asi:speed}
       |f^R|\le C W_R,\qquad W_R\le C(|f^R|+N_R).
\end{equation}
On compact subcharts, write $y_U'=gV$ for the derivative of the map to $U$
(where $|g|\asymp w_U$), and put $A=DV$. For the ambient projections
$\Pi_i$ in \S\ref{pla:sec}, by Lemma~\ref{pla:time} we get
\begin{equation}\label{asi:flag}
 F_i=g\tr(\Pi_i A)+O(\sqrt{\chartenergy}),\qquad
 |g|\|(1-\Pi_i)A\Pi_i\|\le C\sqrt{\chartenergy},\qquad |g||V|\le C\sqrt{\chartenergy} .
\end{equation}
In the trace formula, the metric error is $O(|g||V|)$.

\paragraph{Exclusion of isolated zeros.}
Choose pairwise disjoint neighborhoods of the isolated zeros covered by
\eqref{asi:shell} such that their closures contain no other zeros. Let $E$
be the union of these neighborhoods, and $\chi_L$ the sum of the cutoff
functions with shrinking supports therein. By the upper bound
$\chi_L|\kappa_i|+
C|d\chi_L|_{\rm time}\,d\tau$
given by \eqref{ddk:bounds} and the decay in \eqref{asi:shell}, the total
absolute mass of $\lambda_{i,L}=\pi^{-1}\partial_{\bar z}(\chi_L F_i)\,dA$
on plaques tends to zero.

Before choosing the marked point, first take a subsequence such that these
total masses are summable. Conditional expectation is a contraction in
$L^1$, hence almost surely we have $\ell_L=([\lambda_{i,L}]_\omega)_i\to0$.
By $|\chi_L F_i|\le |F_i|$ and \eqref{boa:means}, the disc mean assumption
holds for each cutoff function. Put $\mathbf d=(d_i)_i$. For each fixed
$L$, by Theorem~\ref{acm:main} we get
\[
 f^R=C^R+\mathbf d G+o(1),\qquad
 \chi_L(y_U(Rz))f^R=D_L^R+\ell_L G+o(1).
\]
From any subsequence take a further subsequence along which $N_R$ and all
the errors tend to zero almost everywhere. We claim that on this set of
full measure, $f^R(z)\to0$ along the indices satisfying $y_U(Rz)\in E$.
Otherwise, on some subsequence satisfying $|f^R(z)|\ge\epsilon>0$, the
estimates \eqref{asi:speed}--\eqref{asi:flag} give $|V|\le C N_R/\epsilon$,
so that the image points approach the listed zeros.

Choose $z'$ in the same set of full measure such that
$\Delta_{z,z'}G=G(z')-G(z)\ne0$ (by $\partial_{\bar z}G=\pi\mu\ne0$ this
can always be done). Fix $L$ such that $|\ell_L\Delta_{z,z'}G|<\epsilon/2$
and $\ell_L\ne\mathbf d$. At $z$ the cutoff function is eventually
identically one. By the second expansion we get
$|\chi_L f^R|(z')\ge\epsilon/3$, hence $y_U(Rz')$ also approaches the
listed zeros, and the cutoff function there is eventually identically one
as well. Subtracting the formulas at the two points gives
$(\mathbf d-\ell_L)\Delta_{z,z'}G=0$, a contradiction.

\paragraph{Power estimate.}
On the compact complement of $E$, we assert that there exists some
$0<\eta<1$ such that
\begin{equation}\label{asi:power}
       \min_{1\le i\le m}|\delta_i f^R|
            \le C W_R^{1-\eta}N_R^\eta .
\end{equation}
Take the analytic closure of the graph of the direction line of the vector
field, and adjoin invertible frames $B$ whose first column spans this line.
Put $D=B^{-1}AB$. We assert that where $V=0$ and $D$ is upper triangular,
we have $\prod_{i=1}^m D_{ii}=0$ (the columns are numbered starting from
zero).

Otherwise, since the zeros with invertible linearization have been
excluded, we have $D_{00}=0$. Thus zero is a simple eigenvalue of $A$, and
its eigenspace is just the limiting direction line of the vector field
spanned by the first column of $B$. By the choice of the cutoffs, this zero
is non-isolated. Take $m$ independent coefficients of the vector field as
coordinates $u$. By the identity theorem, the last coefficient vanishes
identically on the curve $u=0$. Hence $V=C(u,t)u$, where $C(0,0)$ is
injective with image $\operatorname{im}A$. Therefore, every limiting
direction line of the vector field is contained in $\operatorname{im}A$,
whose projectivization is disjoint from the projectivization of the kernel.

Apply the analytic Nullstellensatz on the graph with \emph{all} adapted
invertible frames adjoined. Locally, some power of this product belongs to
the ideal generated by the coefficients of the vector field and the
strictly lower triangular entries of $D$. Now restrict to unitary frames.
By compactness, there exists some $0<\gamma<1$ such that the absolute value
of this product is bounded above by $C(|V|+\sum_{i>j}|D_{ij}|)^\gamma$. In
an adapted unitary frame, \eqref{asi:flag} gives the upper bound
$O(N_R/W_R)$ for the quantity in parentheses and gives
$\delta_i f^R=(R/M)gD_{ii}+O(N_R)$. If $N_R<W_R$, taking the $m$-th root
gives \eqref{asi:power} with $\eta=\gamma/m$. Otherwise apply
\eqref{asi:speed}.

Along the chosen subsequence, combining the first expansion with
\eqref{asi:speed} gives $W_R/A_R=O_z(1)$. Outside $E$ we apply
\eqref{asi:power}, and on $E$ we use the above convergence. Since $A_R\ge1$
and $N_R\to0$, we obtain \eqref{asi:gate} by the subsequence criterion.

Under \eqref{asi:small}, $\sqrt M N_R$ is locally bounded in $L^2$, so that
$A_R^{1-\eta}N_R^\eta$ tends to zero locally in measure. Take a further
subsequence along which it tends to zero almost everywhere. In
\eqref{asi:power} multiply this factor by $(W_R/A_R)^{1-\eta}=O_z(1)$.
Since $b_i>0$ for every index, the same criterion gives \eqref{sfl:gate}.

Take a common subsequence along which each center difference $\delta_i C^R$
converges on the Riemann sphere to a constant $B_i$. By \eqref{acm:common}
and \eqref{sfl:gate}, we can take a further subsequence such that the
errors and the minimum converge almost everywhere. Thus for almost every
$z$, there exists an index $1\le i\le m$ such that $B_i$ is finite and
$B_i+b_iG(z)=0$. Therefore, $G(z)$ takes values almost everywhere in the
finite set formed by such $-B_i/b_i$.
\end{proof}

\begin{corollary}\label{asi:sub}
Suppose that \eqref{asi:degrees} and \eqref{asi:shell} hold. Put
\begin{equation}\label{asi:near}
 d_*=\frac{1-\eta}{1-\eta/2}<1 ,
\end{equation}
where $\eta$ is the exponent in \eqref{asi:power}. For $d_*<\alpha<1$, any
sequence in Theorem~\ref{asi:main} satisfying $M\ge R^\alpha$ satisfies
\eqref{sfl:gate}. Almost surely one of the following two cases holds.
\begin{enumerate}
\item $d\le d_*$. Among the coefficients $\delta_i c(\infty)$
($1\le i\le m$) there are both zero and nonzero terms.
\item $d=1$. There exists a sequence of record radii $R\to\infty$ with
exponents decreasing to one along which $m(R)=R^{1+o(1)}$. Each transform
$G$ obtained from a subsequential limit of $\mu_R$ along this sequence
takes at most $m$ values almost everywhere.
\end{enumerate}
\end{corollary}

\begin{proof}
For the cutoff centers, by \eqref{jtr:max} and $d\le1$, summing over dyadic
intervals from $1$ to $9R$ gives the estimate
$c_i^\psi(R)=O_{y,P,\epsilon}(R^\epsilon)$. By smoothness, the integral near
zero is finite. When $s_*<1$, the integral in \eqref{acm:sublinear}
converges absolutely, and hence the alternative centers $c_i(\infty)$ are
fixed and finite. In both cases, $M\ge R^\alpha$ gives
$A_R=O_{y,P,\epsilon}(R^{1-\alpha+\epsilon})$. Since
$1-\eta-\alpha(1-\eta/2)<0$, taking $\epsilon>0$ sufficiently small gives
\eqref{asi:small}.

Take record radii satisfying $M=m(R)$, so that $\mu(\overline D_1)=1$. For
$d<s<1$, take $C^R=Rc(\infty)/M$. If all the differences are zero, we have
$c_0(\infty)=0$ by Proposition~\ref{jtr:drift}, and hence $A_R=1$. Then
\eqref{asi:gate} forces $G=0$, contrary to $\partial_{\bar z}G=\pi\mu$.
Therefore there exists at least one nonzero difference, so that
$A_R\asymp_{y,P} R/M\to\infty$. After division throughout by $R/M$, the common
expansion converges locally in measure to $c(\infty)$. Again by
\eqref{asi:gate}, at least one difference must be zero.

If $d>d_*$, take $d_*<\alpha<d<s$ and arbitrarily large $r$ satisfying
$m(r)>r^\alpha$. Maximizing $m(t)t^{-s}$ over $t\ge r$ gives a record
radius $R$ satisfying $M\ge R^\alpha$. When $d<1$, choose $s<1$. In this
case all finite limits of $\delta_i C^R$ are zero, so that \eqref{sfl:gate}
again forces $G=0$, giving a contradiction. When $d=1$, let $s\downarrow1$
and $\alpha\uparrow1$, and take any fixed lower bound exponent in $(d_*,1)$
to apply Theorem~\ref{asi:main}.
\end{proof}

\subsection{Two cases of growth on the diffuse current}\label{asim:sec}

\begin{corollary}\label{asim:main}
For the current of Section~\ref{sec:dense}, suppose that the dimensions of
the spaces of sections in \eqref{eq:twist} are unbounded for a fixed twist
and that the dual of the primitive line bundle has degree zero against this
current. Suppose also that the first conormal row constructed there is
regular, that its source line bundle has positive degree and that the
first $m$ Lie derivatives of the row, starting at order zero, are linearly
independent at a general point. Then the transported probability lift
of finite energy in Theorem~\ref{bda:main} can be chosen to satisfy
\eqref{asi:degrees} and \eqref{asi:shell}. Thus Theorem~\ref{asi:main} and
the dichotomy of Corollary~\ref{asi:sub} apply to the diffuse part. In
particular, $m\ge2$.
\end{corollary}

\begin{proof}
When $m=1$ take the unique flag, and otherwise take the distribution given
by Theorem~\ref{bsf:main}. By Proposition~\ref{dch:main}, the absolute
curvature and the energy are both finite, so that Theorems~\ref{boa:main}
and~\ref{acm:main} both apply to this lift. When $d<1$,
Proposition~\ref{jtr:drift} also applies.

\paragraph{Coefficients on the base space and the anchor map.}

Take any nonzero saturated restriction $R'_W$ on the base, and put
$R'=w_*R'_W$ and $K=B_U^\vee$. Lemma~\ref{lem:time} gives $K\cdot R'=0$.
Applying the proof of Corollary~\ref{pwr:shell} to the ideal of the anchor
map in these quotient charts gives $\mathfrak d_{R'}(-e_0+C)=0$. Taking the
cutoff function identically equal to one, we see that the integral of
$\kappa_0$ on this restriction is zero.

The projection of any saturated restriction of the flag lift to the base
has bounded invariant density, and hence by ergodicity it is a constant
multiple of the base distribution. By the ratio theorem, almost surely
$[\kappa_0]_\omega=0$, and we further have $[c_1(\Lambda_q)]_\omega>0$ by
the positive degree condition of Section~\ref{sec:dense}. Under the
original normalization, for each fixed probability lift we have
$[c_1(\Lambda_q)]_\omega=d(\Lambda_q)/d(H_W)>0$, since both Jensen
integrals agree with the corresponding integrals on the base.

\paragraph{The first quotient.}
Apply the first conormal row to a nonzero parallel vector in the first
line. In a local frame, this gives a holomorphic section of
$\Lambda_q^\vee$ whose norm is bounded above by a constant multiple of the
norm of this vector. If this section vanishes identically, then by
parallelism all the successive Lie derivatives annihilate this vector,
contrary to their linear independence on the dense plane.

For $s$ obtained by evaluation, take a common power $a$ such that
$a\Lambda_q$ is Cartier. Raising the pairing to this power gives a
single-valued holomorphic section on the plane. Divide both its divisor and
the Jensen formula by $a$. By plaque integration, a typical center avoids
the discrete zeros. With this convention,
$\ddc\log\|s\|=[\operatorname{div}s]+c_1(\Lambda_q)$. Since
$\log\|s\|\le h_1+O(1)$, the Jensen formula at a typical marked point gives
$J_r(\kappa_1-\kappa_0)\ge J_r(c_1(\Lambda_q))-O(1)$, and hence
$b_1\ge[c_1(\Lambda_q)]_\omega>0$. These signs remain unchanged on each
saturated restriction. When $m\ge2$, it follows from $\Delta=4\mathcal L$
that the conditional slopes in \S\ref{bsf:sec} satisfy $b_i=(2/\pi)s_i$.
Thus, on each saturated restriction, \eqref{bsf:convex} gives
$b_{i+1}\ge b_i$ almost surely. This proves \eqref{asi:degrees}.

Lemma~\ref{so:zero} gives \eqref{asi:shell} independently of the choice of
the flag. When $m=1$, neither case is possible, since a single coefficient
cannot be both zero and nonzero, while the constancy of $G$ contradicts
$\partial_{\bar z}G=\pi\mu$ and $\mu(\overline D_1)=1$.
\end{proof}

\section{Application of the transverse comparison theorem}\label{app:comparison}

The transverse comparison measures area on the smooth model $W$ and
measures parallel normal vectors in the charts of $U$. We need to obtain
these two estimates simultaneously on the same measured family of planes.

\begin{proposition}\label{app:incompat}
In the setting of Section~\ref{sec:dense}, the transported flag
distribution of Corollary~\ref{asim:main} does not exist.
\end{proposition}

\begin{proof}
To apply the transverse comparison in \cite[\S\S14--20]{GHX}, we first
determine the order of area growth on $W$ and then normalize the
logarithmic differentials in the adapted charts of $U$.

\paragraph{Excluding order less than one.}
The proof of \cite[Theorem~14.1]{GHX} uses the two cases in
\cite[Corollary~13.4]{GHX}, which are given here by
Corollary~\ref{asim:main}. The row with values in $\Lambda_q^\vee$ has
already given the positive slopes in \eqref{asi:degrees}. In what follows,
from this construction we only need these slopes, the common Cauchy
expansion and the cutoff estimate \eqref{asi:shell}. By
Theorem~\ref{log:charts}, these finite charts are all algebraic, and the
linear parts at the zeros are non-nilpotent.

Use the flag space in \cite[\S14.3, (14.6)]{GHX}. Over an adapted chart
$C\to C/\Gamma$, it is the quotient $\operatorname{Fl}(TC)/\Gamma$ of the
full tangent flag bundle, and over the free locus it is the usual flag
bundle. Since the generic fiber has a dense affine cell, adjoining the flag
variables commutes with taking the Galois closure of the field extension
corresponding to the chart. Therefore, over a single dense open set of $U$,
the normalization $\widehat Y$ in this Galois closure is obtained by base
change from a finite \'etale cover, simultaneously for all flags.

For a saturated event $A$, integrate the transported flag graphs over
$w(W^*)$ with respect to the unnormalized measure restricted to $A$. By the
transport property, the resulting current is closed there, its projection
is at most $R$, and by Proposition~\ref{dch:main} its mass is finite.
Restriction to the common open set loses no mass, since the dense planes
meet the deleted set only at discrete points.

Lift to all $N$ sheets of $\widehat Y$. The sum over the sheets of the
squared norms of bounded local embedding coordinates forms a bounded
plurisubharmonic potential for the sum of the corresponding area forms.
Therefore, the cutoff argument of \S\ref{stube:setup} shows that the local
mass remains finite up to the deleted set. The trivial extension $Q_A$ is
closed \cite{Sib85} (see also \cite[Ch.~III, Theorem~2.3]{Cadg}), its
projection is at most $NR$, and the inverse image $\widehat S$ of the zero
set of the anchor map has zero trace mass.

For each symmetrized tuple $\mathcal H_j$ in the proof of
\cite[Lemma~14.5]{GHX}, the Galois-invariant function
$\tilde u_j=\log\|\mathcal H_j\|$ descends to $u_j$. Normalize the sheets
over a disc in a typical plane, and denote the resulting finite map by
$\varpi$. Since this plane avoids the zeros of the anchor map, $\tilde u_j$
is smooth here. Stokes' formula gives $N\ddc u_j=\varpi_*(\ddc\tilde u_j)$,
with no atoms at the branch points. In the branch coordinate $z=s^e$, the
pushforward of a smooth density is $O(|z|^{2/e-2})\,dA_z$, hence locally
integrable. By Corollary~\ref{pwr:shell}, $\eta_j=\ddc u_j$ has finite
absolute plaque total and satisfies
\[
 N\,\mathfrak m_{\eta_j}(A)
 =\int_{\widehat Y\setminus\widehat S}\ddc\tilde u_j\wedge Q_A=0 .
\]
Since this holds for every saturated event $A$, we have $[\eta_j]_\omega=0$
by \S\ref{ajr:sec}.

For the parameter tests, we only need the conditional means to tend to
zero. Following \cite[Lemma~15.2]{GHX}, apply the criterion after
Lemma~\ref{ff:bound} on the finite root cover in $(s,y)$, with $h=Z$ where
$s\ne0$. For the forms $B_j\,dz$ in \cite[(15.10)]{GHX}, only the
derivatives of the cutoffs contribute to
$\lambda_j=\partial_{\bar z}B_j\,dA$, and the tail estimates there make the
absolute plaque totals tend to zero. Before choosing a typical plane,
extract a subsequence for each of the countably many tests so that these
totals are summable along this subsequence. Since conditional expectation
does not increase the $L^1$ norm, almost surely $[\lambda_j]_\omega\to0$.

Suppose that $d<1$ on a set of positive measure. On such a typical plane,
the multipliers of the local time forms are bounded, and hence
$|B_j|\le C_j w_U$. Thus \eqref{boa:speed} gives the disc mean estimate in
Theorem~\ref{acm:main}. Fix $d<s_*<1$ and take record radii with exponent
$s_*$, so that $a_R=m(R)/R\to0$.

For the symmetrized potentials, we still have to exclude the constant term
in the Cauchy transform. Each $u_j$ is bounded above and smooth near a
typical unramified marked point. By Theorem~\ref{amax:main}, we have
$|\eta_j|(D_t)=O(t^{s_*})$ at infinity. Following the proof of
Proposition~\ref{jtr:drift}, combining the Jensen formula with
\eqref{ala:local} gives for the disc mean of $|2\partial_z u_j|$ the upper
bound $O(t^{s_*-1})$, which tends to zero, so that the constant in
\eqref{acm:sublinear} is zero. Since $[\eta_j]_\omega=0$,
Theorem~\ref{acm:main} gives
\[
             2(\partial_z u_j)(R\,\cdot)=o(a_R)
             \quad\text{in }L^p_{\rm loc},\qquad 1<p<2 .
\]
Applying the same mass estimate respectively to the sums over all sheets of
the squared norms of the projective speed and the embedding speed, we see
that both speeds at $Rz$ are $O(\sqrt{m(R)}/R)=o(a_R)$ in local $L^2$.

At this time, the separation argument in \cite[Lemma~14.5]{GHX} gives the
scalar estimates on each sheet. In the same extraction of a subsequence we
also include the cutoff tests in \cite[(15.11)--(15.13)]{GHX}. By
countability, on a common set of full measure we can obtain these
expansions along the same subsequence. Since
$\partial_{\bar z}G=\pi\mu\ne0$, we can choose in this set a $z$ satisfying
$G(z)\ne0$.

In the chart chosen in \cite[Proposition~15.1]{GHX}, all the sheets have
the same leading coefficient $B_*G(z)$, where $B_*$ is the sum of the $b_i$
satisfying $1\le i\le m$ and $\delta_i c(\infty)=0$. By
Corollary~\ref{asi:sub} we have $B_*>0$. For each sufficiently large fixed
$j$, by \cite[(14.3)]{GHX} we have
\[
 \frac{B_j(Rz)}{a_R}=w_j(Rz)B_*G(z)+o(1),\qquad
 w_j=\frac{1}{|\Gamma_p|}\sum\theta\chi_j .
\]
The sum runs over the products of the lateral and radial cutoff functions
on all the chart lifts and root sheets. We divide only by the order of the
chart group $\Gamma_p$ at the center $p$. Since $w_j$ is bounded, we have
$B_j(Rz)\to0$. Hence the constant in \eqref{acm:sublinear} corresponding to
the source term $\lambda_j/\pi$ is zero.

On the chosen sheet, $(s,Z)\to(0,0)$, so eventually one product of cutoff
functions must be equal to one and all the other products are nonnegative,
whence eventually $w_j(Rz)\ge1/|\Gamma_p|$. Letting $R\to\infty$ with $j$
fixed in \eqref{acm:common}, we obtain
\[
 \frac{|[\lambda_j]_\omega|}{\pi}|G(z)|
 =\lim_{R\to\infty}\frac{|B_j(Rz)|}{a_R}
 \ge \frac{B_*}{|\Gamma_p|}|G(z)| .
\]
This contradicts the fact that $[\lambda_j]_\omega\to0$ along the chosen
subsequence. Hence almost surely $d=\operatorname{ord}m=1$.

\paragraph{The normalized differentials.}
On the lift of Corollary~\ref{asim:main} take $\omega=y^*c_1(H_W)$, and in
each chart use the logarithmic norms $e_i$. Let $F_i=2\partial_z e_i$ and
$\kappa_i=\ddc e_i$, and put
\[
 W_i=\frac{F_i-F_{i-1}}{b_i},\qquad
 \sigma_i=\pi^{-1}\partial_{\bar z}W_i\,dA
         =\frac{\kappa_i-\kappa_{i-1}}{b_i}\quad(1\le i\le m).
\]
Each $b_i$ is positive, measurable and constant on each plane. In a
parallel frame, the flag is a transverse coordinate, so $W_i\,dz$ is
measurable in the mark and smooth on each plane. The saturated sets
\[
         \{d=1,\ \min_i b_i\ge 1/l\},\qquad l=1,2,\ldots,
\]
cover almost all marks. Fix one of these sets of positive mass and
normalize its transverse measure, keeping $\omega$ and all the conditional
ratios unchanged. Under this restriction,
\[
 |\sigma_i|\le l(|\kappa_i|+|\kappa_{i-1}|),\qquad
 [\sigma_i]_\omega=(d_i-d_{i-1})/b_i=1 .
\]
Thus, Proposition~\ref{dch:main} gives finite absolute plaque totals for
the real sources. The disc means of $|W_i|$ with respect to Lebesgue area
are $O_{y,P}(r^{1/2})$ by \eqref{boa:means}.

To verify the convergence condition of \cite[Theorem~16.1]{GHX}, for a mark
$p$ write $m_p(r)=\omega(D(p,r))$, and for fixed $1<s<2$ let
\[
 B_p(r)=s\int_1^\infty m_p(tr)t^{-1-s}\,dt,\qquad
 P_p(r)=B_p(r)/r .
\]
Since the order is one, these quantities are all finite. Let $M=B_p(R)$. By
a change of variables we obtain $m_p(tR)\le B_p(tR)\le t^sM$ for $t\ge1$.
Fix $d_*<\alpha<1$ as in Corollary~\ref{asi:sub}. Every sequence for which
$M\ge R^\alpha$ and for which $\omega(p+R\,\cdot)/M$ has a nonzero vague
limit satisfies \eqref{acm:scale}. Taking $p$ as the origin in
\eqref{sfl:gate}, we obtain
\[
  \min_i\frac{|W_i(p+Rz)|}{P_p(R)}
    =\min_i\frac{|\delta_i f^R(z)|}{b_i}
      \longrightarrow0
  \quad\text{locally in Lebesgue measure}.
\]
To deduce a positive linear lower bound for the area from the fact that the
order is one, \cite[Theorem~16.1]{GHX} also uses two facts. The disc means
of $|W_i|$ have sublinear growth by \eqref{boa:means}, and the above
convergence holds for every sequence satisfying the mass and vague limit
conditions. Hence the theorem applies to the chosen restriction.

\paragraph{Transverse comparison.}
Since \S\ref{sec:dense} has excluded cylinders, almost every ordinary plane
is injective. By uniqueness, each such dense leaf is disjoint from the
invariant branches, so all its points are free points in adapted charts.
For limit points over the ramification locus, we take the smooth metric and
the non-nilpotent linearization upstairs as required in \cite[\S18.1]{GHX}.

When we condition on a saturated event of positive probability, the weight
given to the base distribution is the ratio of the conditional probability
of this event given the base point to its unconditional probability. This
density is bounded and constant along the leaves, so the transverse measure
is still atomless. By Proposition~\ref{dch:main}, the total energy on
plaques is finite, and we have $[\kappa_0]_\omega=0$ by
\eqref{asi:degrees}. Hence \cite[Theorem~20.1]{GHX} excludes this case of
positive mass.
\end{proof}

\section*{Origin of the Research and Use of Artificial Intelligence}
\markright{Origin of the Research and Use of Artificial Intelligence}
\addcontentsline{toc}{part}{Origin of the Research and Use of Artificial Intelligence}
Recent progress on Vojta's conjecture and the logarithmic
Green--Griffiths--Lang theorem for surfaces \cite[Theorem~1.2]{GHX}
prompted us to reexamine the weak second main theorem in
\cite[Theorem~1.3]{GHX}. Can we obtain the coefficient predicted by Vojta's
conjecture and remove the assumption that $K_X+D$ is big?

We put these questions to \mbox{GPT-6.3}. The first part of the proof deals
with a fixed Zariski dense curve. The intersection points of the curve with
the boundary may disappear under rescaling. To take these intersection
points into account, the argument combines Poisson sampling with the
Riemann--Hurwitz formula on limits of finite area.

We then asked whether the exceptional set could be chosen independently of
the curve. The difficulty lies in controlling algebraic curves of unbounded
degree. The proof of Theorem~\ref{eps:geom} obtains a common differential
equation along a subsequence and takes averages directly on the
normalizations, thus keeping track of both the degrees and the intersection
counts.

Our role in the search was to formulate the questions and guide successive
attempts. \mbox{GPT-6.3} generated the proof presented here and was also
used to examine the arguments, look for counterexamples and revise the
manuscript.

We hope that this preliminary version will stimulate further interest in
the Green--Griffiths--Lang conjecture and the second main theorem in higher
dimensions. We will subsequently bring out a revised version with a more
polished exposition.

\phantomsection
\markright{References}

\par\bigskip
\begingroup\small
\noindent\textsc{Bin Guo and Lei Hou}\par\nobreak
\noindent Academy of Mathematics and Systems Science, Chinese Academy
of Sciences, Beijing 100190, China\par\nobreak
\noindent\href{mailto:guobin181@mails.ucas.ac.cn}{\texttt{guobin181@mails.ucas.ac.cn}}
\quad\href{mailto:houlei@amss.ac.cn}{\texttt{houlei@amss.ac.cn}}
\par\medskip
\noindent\textsc{Song-Yan Xie}\par\nobreak
\noindent State Key Laboratory of Mathematical Sciences, Academy of
Mathematics and Systems Science, Chinese Academy of Sciences,
Beijing 100190, China\par\nobreak
\noindent School of Mathematical Sciences, University of Chinese
Academy of Sciences, Beijing 100049, China\par\nobreak
\noindent\href{mailto:xiesongyan@amss.ac.cn}{\texttt{xiesongyan@amss.ac.cn}}
\par\endgroup
\end{document}